\pdfoutput=1
\documentclass[11pt,a4paper]{article}
\usepackage[T1]{fontenc}
\usepackage[utf8]{inputenc}
\usepackage{tikz}
\usetikzlibrary{arrows.meta}
\usepackage{lmodern,microtype,mathtools,amssymb,amsthm,booktabs,tabularx}
\usepackage[margin=26mm]{geometry}
\usepackage[dvipsnames]{xcolor}
\usepackage[pdfusetitle,colorlinks=true,linkcolor=MidnightBlue,citecolor=MidnightBlue,urlcolor=MidnightBlue,hypertexnames=false]{hyperref}
\usepackage{enumitem}
\setlist{nosep}
\newtheorem{theorem}{Theorem}[section]
\newtheorem{lemma}[theorem]{Lemma}
\newtheorem{proposition}[theorem]{Proposition}
\newtheorem{corollary}[theorem]{Corollary}
\theoremstyle{definition}
\newtheorem{definition}[theorem]{Definition}
\newtheorem{remark}[theorem]{Remark}

\newcommand{\EVI}{\mathrm{EVI}}
\newcommand{\CAT}{\mathrm{CAT}}

\newcommand{\Lip}{\operatorname{Lip}}
\newcommand{\slope}{|\partial\phi|}
\newcommand{\Tcone}{\mathbb T}
\numberwithin{equation}{section}
\title{Splitting the squared distance:\texorpdfstring{\\}{ }EVI gradient flows beyond one-sided curvature}
\author{Vaios Laschos\texorpdfstring{\\[-1pt]\small\texttt{vaios@kausable.ai}}{}}
\date{}
\begin{document}
\maketitle
\begin{abstract}
Two opposite hypotheses on the squared distance give convergence of the implicit Euler scheme to an evolution variational inequality (EVI) gradient flow: convexity (\(\CAT(0)\) spaces, generalized geodesics of Ambrosio, Gigli and Savar\'e) and semiconcavity with an angle condition (Alexandrov spaces with curvature bounded below). At an Euler step, convexity controls arrival and semiconcavity departure. We split the squared distance to each observer into a semiconvex arrival part and a semiconcave departure part whose increments telescope along the chain. An angle inequality then gives a unique global \(\EVI_\lambda\) flow and Euler convergence for weakly geodesically \(\lambda\)-convex energies. On the tetrahedral soap-film cone of Plateau's laws one finite convex potential has two exact proximal minimizers, excluding the joint comparison, and branching rays violate the angle condition; yet every finite metric-graph cone admits the split, with \(O(\sqrt\tau)\) error from finite initial slope and \(O(\tau)\) for link girth \(>\pi\). The split also covers connected finite Euclidean simplicial complexes of dimension at most two and their Wasserstein spaces, and Hellinger--Kantorovich space over compact convex Euclidean bases of diameter \(<\pi/2\), through zero mass. Arrival can also be tested along curves chosen from the anchor, for energies convex along them; following Ohta and P\'alfia, this gives flows of lower semicontinuous, geodesically semiconvex potential and interaction energies on Wasserstein spaces over bases satisfying their semiconvexity and commutativity conditions, such as a smooth surface of mixed curvature without conjugate points. On a smooth strictly convex non-Euclidean normed plane the Euler scheme for a nonconstant affine energy converges, yet no EVI trajectory exists. Over the hyperbolic plane, ordinary Wasserstein geodesics obstruct the split near Dirac masses.
\end{abstract}
\setcounter{section}{-1}
\section{Introduction}

On a Hilbert space \(H\), the gradient flow of a proper, lower semicontinuous, \(\lambda\)-convex energy \(\phi:H\to(-\infty,+\infty]\) with effective domain \(D:=\{\phi<+\infty\}\) is governed by the steepest-descent differential inclusion \(-\dot u_t\in\partial\phi(u_t)\) \cite[Section~1.4]{AGS}, reducing to \(\dot u_t=-\nabla\phi(u_t)\) when \(\phi\) is smooth. By the subdifferential characterization of \(\lambda\)-convexity, \(v\in\partial\phi(u)\) holds if and only if \(\phi(w)-\phi(u)\ge\langle v,w-u\rangle+\tfrac{\lambda}{2}\|u-w\|^2\) for every \(w\in D\). Setting \(v=-\dot u_t\) and using \(\tfrac{d}{dt}(\tfrac12\|u_t-w\|^2)=\langle\dot u_t,u_t-w\rangle\) converts the differential inclusion into an equivalent family of purely metric inequalities indexed by all \(w\in D\):
\[
 \frac{d}{dt}\,\frac12\|u_t-w\|^2+\frac{\lambda}{2}\|u_t-w\|^2\le\phi(w)-\phi(u_t).
\]
Because no tangent vectors, gradients or inner products remain, the same inequality defines a gradient flow on any complete geodesic metric space \((X,d)\). Writing \(F_w:=d^2(\cdot,w)/2\) for the half squared distance to an observer \(w\in X\), a continuous curve \(u:[0,\infty)\to X\) that is locally absolutely continuous on \((0,\infty)\) with \(u_t\in D\) for \(t>0\) is an \emph{evolution variational inequality} (\(\EVI_\lambda\)) gradient flow of \(\phi\) if
\[
 D_t^+ F_w(u_t)+\lambda F_w(u_t)\le\phi(w)-\phi(u_t),\qquad w\in D,\quad t>0,
\]
where \(D_t^+\) denotes the upper right time derivative \cite[Definition~3.1]{MS}. Whenever an \(\EVI_\lambda\) flow exists, it automatically enjoys uniqueness, \(\lambda\)-contraction \(d(u_t,v_t)\le e^{-\lambda t}d(u_0,v_0)\), energy dissipation and regularization \cite[Theorem~3.5]{MS}; compare \cite[Theorem~4.0.4]{AGS}.

In a general metric space, the canonical way to construct such a flow is De~Giorgi's \emph{minimizing-movement} (implicit Euler) scheme \cite{DeG}, \cite[Definition~2.0.6]{AGS}: given a time step \(\tau>0\) and an initial point \(x_0\), one iterates proximal minimization steps \(x_0\to x_1\to x_2\to\dots\) by choosing
\[
 x_{n+1}\in\arg\min_{y\in X}\Phi_\tau(x_n;y),
 \qquad
 \Phi_\tau(a;y):=\phi(y)+\frac{F_a(y)}{\tau},
\]
which in Hilbert space reduces to the backward Euler equation \((x_{n+1}-x_n)/\tau\in-\partial\phi(x_{n+1})\) \cite{AGS}. Whether the discrete curves converge as \(\tau\downarrow0\) to an \(\EVI_\lambda\) flow depends delicately on the geometry of \(F_w\). The two classical generation theories succeed under \emph{opposite} curvature assumptions: convexity of the squared distance, namely of \(F_w\) along geodesics, characteristic of nonpositively curved \(\CAT(0)\) spaces \cite{May,Jos}, or of \(F_a\), the half squared distance to the previous point \(a\) of the scheme, along generalized geodesics with base \(a\) in the Wasserstein space over a Hilbert space \cite[Lemma~9.2.1]{AGS}; and semiconcavity of \(F_w\) combined with a local angle condition, characteristic of Alexandrov spaces with curvature bounded below \cite{Sav,MS,LaM22}. This paper explains, by a single geometric condition, why two opposite curvature hypotheses both justify convergence of the implicit Euler scheme to an \(\EVI_\lambda\) flow, and applies the condition on spaces where both classical hypotheses fail on arbitrarily small neighbourhoods.

\begin{figure}[htbp]
\centering
\begin{tikzpicture}[x=1cm,y=1cm,font=\small,line cap=round,line join=round]
\begin{scope}[xshift=0cm]
  \node[font=\small\bfseries] at (3.05,3.38) {Anchor--observer swap};
  \coordinate (a) at (0.55,0.75);
  \coordinate (x) at (2.95,0.75);
  \coordinate (b) at (5.35,0.75);
  \coordinate (w) at (3.55,2.78);
  \coordinate (et) at (3.22,1.66);
  \draw[BrickRed!60,dashed,thick] (a) ++(0:2.40) arc[start angle=0,end angle=40,radius=2.40];
  \node[font=\footnotesize,text=BrickRed!85!black] at (1.35,2.24) {\(F_a=\text{const}\)};
  \draw[MidnightBlue!60,dashed,thick] (w) ++(-142:2.12) arc[start angle=-142,end angle=-64,radius=2.12];
  \node[font=\footnotesize,text=MidnightBlue] at (5.05,1.52) {\(F_w=\text{const}\)};
  \draw[gray!80,thick,-{Stealth[length=5pt]}] (a) -- (x);
  \draw[MidnightBlue,very thick,-{Stealth[length=5pt]}] (x) -- (b);
  \draw[black!60,thin] (et) -- (w);
  \draw[BrickRed,very thick,-{Stealth[length=5pt]}] (x) -- (et);
  \fill[BrickRed] (a) circle (1.8pt) node[below=2pt,text=black] {\(a\)};
  \fill (x) circle (1.9pt) node[below=2pt] {\(x\)};
  \fill[MidnightBlue] (b) circle (1.8pt) node[below=2pt,text=black] {\(b\)};
  \fill (w) circle (1.8pt) node[above=1pt] {\(w\)};
  \fill[BrickRed] (et) circle (1.5pt) node[right=2pt,font=\footnotesize,text=BrickRed] {\(\eta_t\)};
  \node[font=\footnotesize,text=BrickRed] at (3.05,-0.02) {Minimization: vary \(F_a\) toward \(w\)};
  \node[font=\footnotesize,text=MidnightBlue] at (3.05,-0.44) {EVI: vary \(F_w\) along \(a\to x\to b\)};
\end{scope}
\begin{scope}[xshift=7.0cm]
  \node[font=\small\bfseries] at (3.20,3.38) {Local angle condition: outgoing \(\to\) incoming};
  \coordinate (x) at (3.15,0.85);
  \coordinate (a) at (0.75,0.85);
  \coordinate (b) at (5.55,0.98);
  \coordinate (w) at (4.40,2.78);
  \fill[BrickRed!13] (x) -- ++(57.1:0.95) arc[start angle=57.1,end angle=180,radius=0.95] -- cycle;
  \draw[BrickRed!85!black,thin] (x) ++(57.1:0.95) arc[start angle=57.1,end angle=180,radius=0.95];
  \node[font=\footnotesize,text=BrickRed!85!black] at (2.72,1.34) {\(\alpha_{\mathrm{in}}\)};
  \fill[MidnightBlue!13] (x) -- ++(3.1:1.05) arc[start angle=3.1,end angle=57.1,radius=1.05] -- cycle;
  \draw[MidnightBlue,thin] (x) ++(3.1:1.05) arc[start angle=3.1,end angle=57.1,radius=1.05];
  \node[font=\footnotesize,text=MidnightBlue] at (3.84,1.22) {\(\alpha_{\mathrm{out}}\)};
  \draw[BrickRed,thick,-{Stealth[length=5pt]}] (x) -- (a) node[left=1pt,text=black] {\(a\)};
  \draw[MidnightBlue,thick,-{Stealth[length=5pt]}] (x) -- (b) node[right=1pt,text=black] {\(b\)};
  \draw[black!85,thick,-{Stealth[length=5pt]}] (x) -- (w) node[above=1pt,text=black] {\(w\)};
  \fill (x) circle (1.9pt) node[below=2pt] {\(x\)};
  \node[font=\footnotesize,text=BrickRed] at (1.85,0.52) {\(\xi\) (just taken)};
  \node[font=\footnotesize,text=MidnightBlue] at (4.55,0.56) {\(\zeta\) (next step)};
  \node[font=\footnotesize,left=2pt] at (3.96,2.24) {\(\eta\)};
  \node[font=\footnotesize] at (3.20,-0.02) {straight continuation: \(\alpha_{\mathrm{in}}+\alpha_{\mathrm{out}}\le\pi\)};
  \node[font=\footnotesize,text=MidnightBlue] at (3.20,-0.44) {Theorem~\ref{t:split} with \(A_w=0\)};
\end{scope}
\end{tikzpicture}
\caption{Left: proximal minimization at \(x\) tests \(F_a\) along \(\eta_t\) toward the observer \(w\), whereas the EVI requires the increment of \(F_w\) along the chain \(a\to x\to b\). Right: at a straight continuation the local angle condition asks the angles \(\alpha_{\mathrm{in}}=\angle(\xi,\eta)\) and \(\alpha_{\mathrm{out}}=\angle(\zeta,\eta)\) to sum to at most \(\pi\), which is how it lets the pairing \(P(\xi,\eta)\), controlled by minimization on the step just taken, pay for the outgoing step; this is the case \(A_w=0\) of the angle inequality \eqref{e:star} of Theorem~\ref{t:split}.}\label{f:swap-lac}
\end{figure}
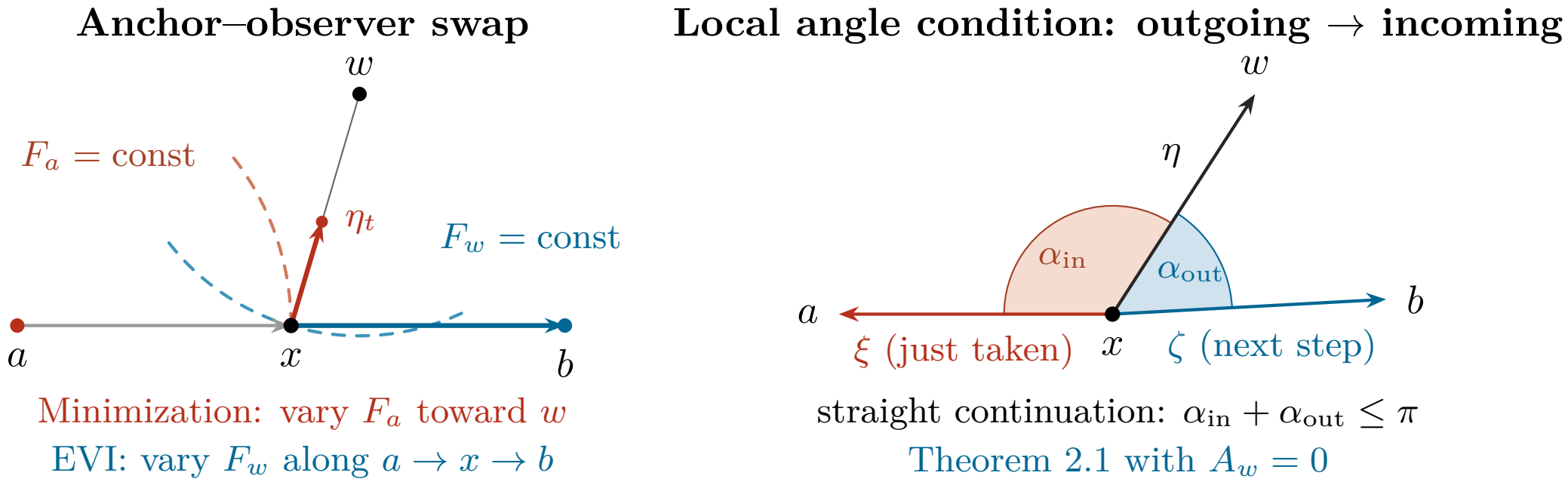

To see the heart of the issue, consider a single exact implicit Euler step \(a\to x\) of size \(\tau>0\) minimizing \(\Phi_\tau(a;\cdot)\). Testing minimality against a constant-speed minimizing geodesic \(\eta:[0,1]\to X\) from \(x\) to an observer \(w\) on which \(\phi\) satisfies the \(\lambda\)-convexity inequality \(\phi(\eta_t)\le(1-t)\phi(x)+t\phi(w)-\tfrac{\lambda}{2}t(1-t)d^2(x,w)\) for \(0\le t\le1\) (an \emph{admissible} geodesic; see \eqref{e:admissible}) controls the variation of \emph{\(F_a\) in the observer direction} \(x\to w\):
\[
 \limsup_{t\downarrow0}\frac{F_a(x)-F_a(\eta_t)}{t}\le \tau\bigl[\phi(w)-\phi(x)-\lambda F_w(x)\bigr]
\]
(and at finite \(t\in(0,1]\), \((F_a(x)-F_a(\eta_t))/t\le\tau[\phi(w)-\phi(x)-\tfrac{\lambda}{2}(1-t)d^2(x,w)]\)). By contrast, \(\EVI_\lambda\) asks to bound the increment of \emph{\(F_w\) along the motion}---either \(F_w(x)-F_w(a)\) on the incoming edge \(a\to x\), or \(F_w(b)-F_w(x)\) on the outgoing edge \(x\to b\)---by that same energy difference. Minimization thus swaps anchor and observer: it varies the distance to the anchor \(a\) toward \(w\), whereas the EVI varies the distance to \(w\) along the chain \(a\to x\to b\) (Figure~\ref{f:swap-lac}, left).

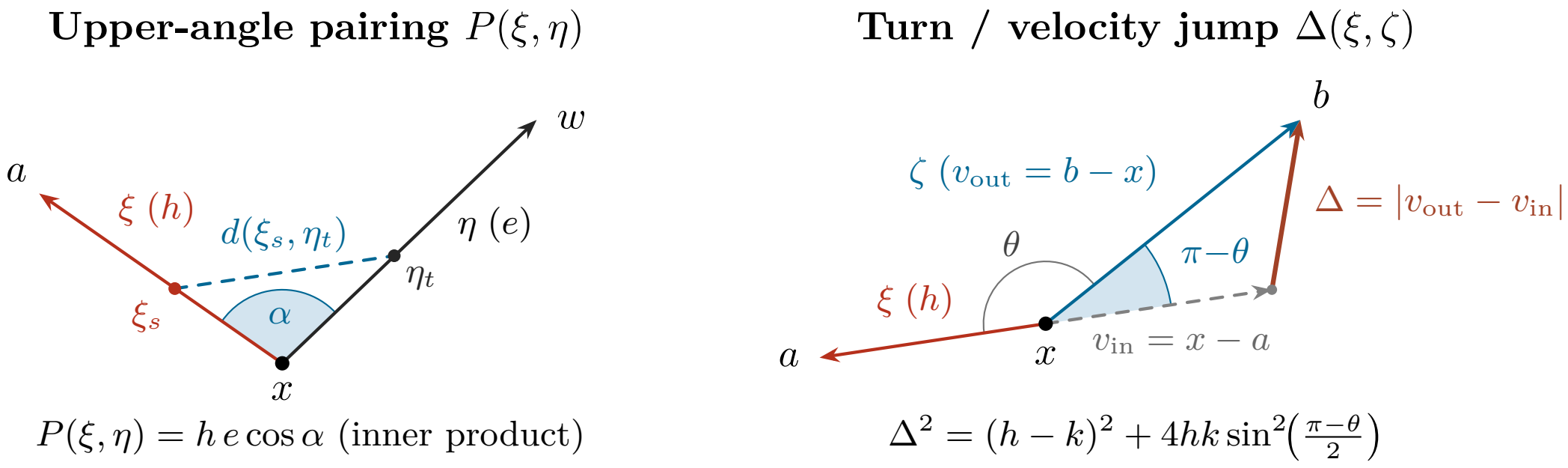
\begin{figure}[htbp]
\centering
\begin{tikzpicture}[x=1cm,y=1cm,font=\small,line cap=round,line join=round]
\begin{scope}[xshift=0cm]
  \node[font=\small\bfseries] at (2.8,3.35) {Upper-angle pairing \(P(\xi,\eta)\)};
  \coordinate (x) at (2.5,0.40);
  \coordinate (a) at (0.35,1.90);
  \coordinate (w) at (4.75,2.55);
  \coordinate (xs) at (1.55,1.06);
  \coordinate (et) at (3.49,1.35);
  \fill[MidnightBlue!12] (x) -- ++(43.7:0.65) arc[start angle=43.7,end angle=145.1,radius=0.65] -- cycle;
  \draw[MidnightBlue,thin] (x) ++(43.7:0.65) arc[start angle=43.7,end angle=145.1,radius=0.65];
  \node[font=\footnotesize,text=MidnightBlue] at (2.48,0.82) {\(\alpha\)};
  \draw[BrickRed,thick,-{Stealth[length=5pt]}] (x) -- (a) node[above left=-1pt,text=black] {\(a\)};
  \draw[black!85,thick,-{Stealth[length=5pt]}] (x) -- (w) node[right=1pt,text=black] {\(w\)};
  \draw[MidnightBlue,dashed,thick] (xs) -- (et) node[midway,above=1pt,font=\footnotesize,text=MidnightBlue] {\(d(\xi_s,\eta_t)\)};
  \fill[BrickRed] (xs) circle (1.6pt) node[below left=-1pt,font=\footnotesize,text=BrickRed] {\(\xi_s\)};
  \fill[black!85] (et) circle (1.6pt) node[below right=-1pt,font=\footnotesize] {\(\eta_t\)};
  \fill (x) circle (1.8pt) node[below=1pt] {\(x\)};
  \node[font=\footnotesize,text=BrickRed,above right=-1pt] at (0.95,1.50) {\(\xi\;(h)\)};
  \node[font=\footnotesize,below right=-1pt] at (3.95,1.88) {\(\eta\;(e)\)};
  \node[font=\footnotesize] at (2.75,-0.25) {\(P(\xi,\eta)=h\,e\cos\alpha\) (inner product)};
\end{scope}
\begin{scope}[xshift=6.8cm]
  \node[font=\small\bfseries] at (3.25,3.35) {Turn / velocity jump \(\Delta(\xi,\zeta)\)};
  \coordinate (x) at (2.45,0.75);
  \coordinate (a) at (0.45,0.45);
  \coordinate (p) at (4.45,1.05);
  \coordinate (b) at (4.70,2.55);
  \draw[black!55,thin] (x) ++(38.7:0.55) arc[start angle=38.7,end angle=188.5,radius=0.55];
  \node[font=\footnotesize,text=black!75] at (2.15,1.46) {\(\theta\)};
  \fill[MidnightBlue!12] (x) -- ++(8.5:1.12) arc[start angle=8.5,end angle=38.7,radius=1.12] -- cycle;
  \draw[MidnightBlue,thin] (x) ++(8.5:1.12) arc[start angle=8.5,end angle=38.7,radius=1.12];
  \node[font=\footnotesize,text=MidnightBlue] at (3.95,1.38) {\(\pi{-}\theta\)};
  \draw[BrickRed,thick,-{Stealth[length=5pt]}] (x) -- (a) node[left=1pt,text=black] {\(a\)};
  \draw[gray,dashed,thick,-{Stealth[length=5pt]}] (x) -- (p);
  \draw[MidnightBlue,thick,-{Stealth[length=5pt]}] (x) -- (b) node[above right=-1pt,text=black] {\(b\)};
  \draw[BrickRed!85!black,very thick,-{Stealth[length=5pt]}] (p) -- (b);
  \fill (x) circle (1.8pt) node[below=2pt] {\(x\)};
  \fill[gray] (p) circle (1.3pt);
  \node[font=\footnotesize,text=BrickRed,above=1pt] at (1.30,0.62) {\(\xi\;(h)\)};
  \node[font=\footnotesize,text=gray!80!black,below=1pt] at (3.65,0.88) {\(v_{\mathrm{in}}=x-a\)};
  \node[font=\footnotesize,text=MidnightBlue,above left=-1pt] at (3.55,1.82) {\(\zeta\;(v_{\mathrm{out}}=b-x)\)};
  \node[font=\footnotesize,text=BrickRed!85!black,right=2pt] at (4.62,1.82) {\(\Delta=|v_{\mathrm{out}}-v_{\mathrm{in}}|\)};
  \node[font=\footnotesize] at (3.25,-0.25) {\(\Delta^2=(h-k)^2+4hk\sin^2\!\bigl(\tfrac{\pi-\theta}{2}\bigr)\)};
\end{scope}
\end{tikzpicture}
\caption{Geometric meaning of the upper-angle pairing \(P(\xi,\eta)\) and the turn \(\Delta(\xi,\zeta)\) at \(x\). Left: comparing small distances \(d(\xi_s,\eta_t)\) recovers the Alexandrov upper angle \(\alpha=\angle_x^{\mathrm{up}}(\xi,\eta)\) and the metric inner product \(P(\xi,\eta)=he\cos\alpha\). Right: continuing the incoming velocity \(v_{\mathrm{in}}=x-a\) straight past \(x\) shows that \(\Delta(\xi,\zeta)\) is the velocity jump to \(v_{\mathrm{out}}=b-x\), combining the speed change \(|h-k|\) and the exterior turning angle \(\pi-\theta\).}\label{f:pairing-turn}
\end{figure}

Our answer is that the two hypotheses are tested at different ends of the same step. Given consecutive points \(a\to x\to b\) and an observer \(w\), let \(\xi,\zeta,\eta:[0,1]\to X\) be constant-speed minimizing geodesics starting at \(x\) and ending at \(a,b,w\), of lengths \(h=d(x,a)\), \(k=d(x,b)\), \(e=d(x,w)\). To play the roles of a \emph{metric inner product} of two initial directions and the \emph{discrete velocity jump} (change in speed and direction) across \(x\), define their \emph{upper-angle pairing} \(P(\xi,\eta)\) and \emph{turn} \(\Delta(\xi,\zeta)\) by
\[
 P(\xi,\eta):=\liminf_{s,t\downarrow0}\frac{s^2h^2+t^2e^2-d^2(\xi_s,\eta_t)}{2st},
 \qquad
 \Delta(\xi,\zeta):=\sqrt{h^2+k^2+2P(\xi,\zeta)}.
\]
Geometrically, in terms of the Alexandrov upper angle \(\alpha=\angle_x^{\mathrm{up}}(\xi,\eta)\in[0,\pi]\), we have \(P(\xi,\eta)=he\cos\alpha\) (when \(h,e>0\)), reducing to the standard inner product \(\langle a-x,w-x\rangle\) in Hilbert space. Likewise, writing \(\theta=\angle_x^{\mathrm{up}}(\xi,\zeta)\) for the angle between the backward and forward arms, the law of cosines gives
\[
 \Delta(\xi,\zeta)^2
 =h^2+k^2+2hk\cos\theta
 =(h-k)^2+4hk\sin^2\!\Big(\frac{\pi-\theta}{2}\Big).
\]
In Hilbert space this is simply \(\Delta(\xi,\zeta)=|(b-x)-(x-a)|=|a+b-2x|\), the Euclidean velocity jump (second difference) across \(x\): it combines the change in step length \(|h-k|\) with the exterior turning angle \(\pi-\theta\) away from straight continuation, and vanishes precisely when the chain passes straight through \(x\) (\(\theta=\pi\)) at constant speed (\(h=k\)); see Figure~\ref{f:pairing-turn} and Section~\ref{s:step}. Minimization at \(x\) controls one quantity: the pairing \(P(\xi,\eta)\) of the backward geodesic \(\xi\) with the observer geodesic \(\eta\) (Lemma~\ref{l:euler-endpoint}). The evolution variational inequality needs instead the increment of \(F_w\) along the chain. In Hilbert space,
\[
 F_w(x)-F_w(a)=P(\xi,\eta)-\tfrac12h^2,\qquad
 F_w(b)-F_w(x)=-P(\zeta,\eta)+\tfrac12k^2,
\]
and \(P(\xi,\eta)+P(\zeta,\eta)=\langle(a-x)+(b-x),w-x\rangle\) is small when the second step continues the first. To extend these bounds beyond Hilbert space, for any real-valued function \(f:X\to\mathbb R\) (which below will be the half squared distance \(F_w\), or either piece \(A_w,G_w\) of its split), introduce its one-sided directional derivatives along the arms out of \(x\):
\[
 D_\xi f:=\lim_{s\downarrow0}\frac{f(\xi_s)-f(x)}{s},\qquad
 D_\zeta f:=\lim_{s\downarrow0}\frac{f(\zeta_s)-f(x)}{s},
\]
which include the arm speeds \(h\) and \(k\) and are used whenever the limits exist; they exist along a geodesic on which \(f\) is semiconvex or semiconcave. Because a \(K_A\)-semiconvex function \(f\) (Section~\ref{s:step}) lies above its tangent at \(x\) (\(f(a)\ge f(x)+D_\xi f-\tfrac12 K_A h^2\)), subtracting gives an upper bound on the \emph{incoming} increment \(f(x)-f(a)\le -D_\xi f+\tfrac12 K_A h^2\) (arrival); symmetrically, a \(K_G\)-semiconcave function \(f\) lies below its tangent at \(x\), directly upper-bounding the \emph{outgoing} increment \(f(b)-f(x)\le D_\zeta f+\tfrac12 K_G k^2\) (departure; Figure~\ref{f:two-ends}). Each classical proof sums one of these two estimates along the chain. Convexity of \(F_w\) gives the incoming bound directly on \(a\to x\). Semiconcavity gives the outgoing bound on \(x\to b\), and when the chain is nearly straight the local angle condition of Savar\'e \cite[Definition~6(3)]{Sav} lets the pairing \(P(\xi,\eta)\) controlled by minimization on the step just taken pay for it (Figure~\ref{f:swap-lac}, right); this outgoing comparison is stated in \cite[Proposition~5.7]{LaM22}.

Away from \emph{kinks} of a function \(f\) along the chain (points where its slope jumps discontinuously), the choice of end costs only Taylor remainders of order \(d(a,x)^2\), which sum to \(O_T(\tau)\) for step size \(\tau\) on \([0,T]\); here and below \(O_T(\cdot)\) denotes a bound whose constant depends on \(T\) and on the data, but not on \(\tau\). Along a straight continuation \(a\to x\to b\) parametrized by \(t\in[-1,1]\) with \(\gamma(-s)=\xi_s\) and \(\gamma(s)=\zeta_s\), the incoming (left) slope at \(x\) is \(-D_\xi f\) and the outgoing (right) slope is \(D_\zeta f\), so the jump in slope across \(x\) is
\[
 D_\zeta f-(-D_\xi f)=D_\xi f+D_\zeta f .
\]
A kink costs a term of order \(d(a,x)\) at one end, and such terms need not sum to zero. When \(x\) lies on the cut locus of \(w\)---where two distinct shortest paths of equal length reach \(w\) from different sides (such as opposite ways around a loop or across two sectors of a cone; see Section~\ref{s:graph})---crossing \(x\) switches which path is shorter, so locally \(F_w=\min\{F_w^{(1)},F_w^{(2)}\}\) is the minimum of two smooth squared distances with different slopes; its slope therefore drops discontinuously, producing a \emph{downward kink} \(D_\xi F_w+D_\zeta F_w<0\) (a concave \(\Lambda\)-corner), which can break the incoming estimate and is permitted by semiconcavity. Conversely, when \(a\to x\to b\) crosses a branching ray into a second sector while \(w\) lies in a third sector, the shortest route to \(w\) must pass through the ray on both sides of \(x\), so the component of the motion normal to the ray increases the distance to \(w\) on both sides of \(x\); the slope jumps upward (from negative to positive when \(x\) is the point of the ray nearest to \(w\)), producing an \emph{upward kink} \(D_\xi F_w+D_\zeta F_w>0\) (a convex \(\mathrm V\)-corner), which can break the outgoing estimate and is permitted by convexity.

We therefore split \(F_w=A_w+G_w\) into a semiconvex part \(A_w\), which may carry upward kinks and is tested on the incoming edge, and a semiconcave part \(G_w\), which may carry downward kinks and is tested on the outgoing edge. Along a chain each interior edge receives its \(A_w\) increment at the node where it arrives and its \(G_w\) increment at the node where it departs. The two add up to its \(F_w\) increment, so the sum telescopes and leaves only the \(G_w\) increments of the first and last edges (Figure~\ref{f:two-ends}). At a node the two supporting-tangent bounds leave the slopes \(-D_\xi A_w\) and \(D_\zeta G_w\), and an angle inequality must bound their sum by the pairing that minimization controls. With \(P\) and \(\Delta\) as above (recalled in Section~\ref{s:step}), Theorem~\ref{t:split} gives the following criterion for a proper lower semicontinuous weakly geodesically \(\lambda\)-convex energy \(\phi\) on a complete geodesic space (weakly geodesically \(\lambda\)-convex means that any two points of the domain are joined by at least one admissible geodesic). The hypotheses are required on bounded patches, uniformly in the observer, and the conclusion is global:
\[
\begin{gathered}
 F_w=A_w+G_w,\qquad A_w\ \text{semiconvex},\quad G_w\ \text{semiconcave},\quad \Lip A_w,\ \Lip G_w\le L,\\
 P(\xi,\eta)+P(\zeta,\eta)+D_\xi A_w+D_\zeta A_w\ge -C\Delta\\[2pt]
 \Longrightarrow\quad \phi\text{ generates a unique global }\EVI_\lambda\text{ flow}.
\end{gathered}
\]
At a straight continuation, \(D_\xi A_w+D_\zeta A_w\) is the upward kink of \(A_w\) at \(x\): the angle inequality asks this kink to pay for the failure of the angle condition at a branch. With \(A_w=0\) the criterion reduces to the lower-curvature endpoint, and with \(A_w=F_w\) to the \(\CAT(0)\) endpoint (Remark~\ref{r:endpoints}).

To build intuition for the decomposition \(F_w=A_w+G_w\), consider first a product \(X_1\times X_2\) of a \(\CAT(0)\) space \(X_1\) and a lower-curvature Alexandrov space \(X_2\): the squared distance to \(w=(w_1,w_2)\) splits natively as \(F_w(x_1,x_2)=\frac12 d_1^2(x_1,w_1)+\frac12 d_2^2(x_2,w_2)\), so \(A_w=\frac12 d_1^2(\cdot,w_1)\) handles arrival on the \(\CAT(0)\) factor while \(G_w=\frac12 d_2^2(\cdot,w_2)\) handles departure on the factor with curvature bounded below (Section~\ref{s:split}). On a non-product singular space such as a branching cone, \(F_w\) does not separate into coordinates; instead \(A_w\) is built explicitly to concentrate the needed upward kinks along the branching rays so that the remainder \(G_w=F_w-A_w\) is semiconcave. In general, \emph{both} parts \(A_w\) and \(G_w\) depend on the observer \(w\)---as their subscripts indicate, because both the branching-ray upward kinks and the cut-locus downward kinks of \(F_w\) depend on where \(w\) lies---while only the patch constants (Lipschitz, semiconvexity/semiconcavity, and angle constants) are required to be uniform in \(w\). In favorable settings one can do even better: on finite two-dimensional Euclidean simplicial complexes a single semiconvex correction \(A_w=\psi\) works for every observer \(w\) (putting all \(w\)-dependence into \(G_w=F_w-\psi\)), which lets us integrate \(\psi\) against probability measures and lift the split to Wasserstein space (Section~\ref{s:compact-complex}), while in Hellinger--Kantorovich space \(A_w\) depends on the observer only through its total mass (Proposition~\ref{p:hk}).

The main example is the tetrahedral soap-film cone \(\Tcone\) of Plateau's laws, one of the singular cones in Taylor's classification \cite{Tay} (metric graphs, their cones, links, girth and branching rays are defined at the start of Section~\ref{s:graph}); it has four branching rays and six flat sectors. With its intrinsic distance it is the cone over the edge graph of a regular tetrahedron. In Section~\ref{s:graph} we construct a piecewise-linear, globally Lipschitz convex energy \(\phi\) on \(\Tcone\). A triangular cycle of the link is divided into two arcs of length \(3l/2\), where \(l=\arccos(-1/3)\) is the length of the edges; on the cone over each arc, developed into a planar sector, \(\phi\) is the same maximum of two linear functions, and on the three sectors at the fourth vertex it is obtained by linear interpolation with a large value on the ray of that vertex. For this energy, and for arbitrarily small \(\tau\), two different sectors contain exact minimizers \(x_1\ne x_2\) of the same proximal problem \(\Phi_\tau(a;\cdot)\). Whenever \(1/\tau+\lambda>0\), the joint comparison \eqref{e:ags} of Ambrosio, Gigli and Savar\'e along any curve between \(x_1\) and \(x_2\) would force a strictly smaller proximal value at its midpoint (Section~\ref{s:step}), contradicting minimality; this rules out the joint comparison. At a branching ray three arms perpendicular to the ray, one in each of the three sectors that meet there, have pairwise angles \(\pi\), which violates the local angle condition. The example shows more: the incoming and outgoing estimates themselves fail. For this energy and each fixed weaker convexity modulus \(-\ell\le0\), every ball about the apex contains an observer \(w\) at small radius \(\rho\) giving a linear excess in both the incoming estimate inside a sector and the outgoing estimate at a branching ray at \(\Delta=0\):
\[
\begin{aligned}
 F_w(x)-F_w(a) &> \tau[\phi(w)-\phi(x)+\ell F_w(x)] + c_1\tau\rho - O(\tau^2),\\
 F_w(b)-F_w(x) &> \tau[\phi(w)-\phi(x)+\ell F_w(x)] + c_2\tau\rho - O(\tau^2)
\end{aligned}
\]
with constants \(c_1,c_2>0\) independent of \(\tau\) and of \(\rho\le\rho_0(\ell)\), for small \(\rho\) followed by \(\tau\downarrow0\). The two lines refer to two different exact steps, both written \(a\to x\): in the first \(x\) lies inside a sector; in the second \(x\) lies on a branching ray and \(b\) is a point on the straight continuation of the step, a geometric test point rather than an Euler successor. A piecewise explicit \(A_w\) nevertheless satisfies the displayed hypothesis of Theorem~\ref{t:split}, and the implicit scheme has first-order distance error for finite initial slope (the descending slope \(\slope\), Section~\ref{s:step}). Theorem~\ref{t:split} gives the flow for every proper lower semicontinuous weakly geodesically \(\lambda\)-convex energy on this cone, including at the branching rays.

The split uses ordinary geodesics, and these are too rigid on Wasserstein spaces over negatively curved bases, such as \(W_2(\mathbb H^2)\), where \(\mathbb H^2\) is the hyperbolic plane (the complete simply connected surface of constant Gaussian curvature \(-1\)). There curves glued over the anchor (Section~\ref{s:transport}), the analogue of the generalized geodesics of Ambrosio, Gigli and Savar\'e, give the flow, while every uniform ordinary-geodesic split fails near Dirac masses. Section~\ref{s:arrival} therefore also allows arrival to be tested along a comparison curve \(\gamma\) from \(x\) to \(w\) that is chosen from the anchor \(a\) and need not be a geodesic, while an edge assignment \(S_{pq}(w)\) (the part of the increment of \(F_w\) on the edge \(p\to q\) that is charged to its departure end; Section~\ref{s:step}), bounded by a multiple of \(d(p,q)\), stays on the ordinary moving geodesics. With a cost \(Q\ge d^2(x,w)\), the initial arrival rate \(B_\gamma(a,x)=\limsup_{s\downarrow0}(F_a(x)-F_a(\gamma(s)))/s\) (the initial-drop credit of Section~\ref{s:step}, with the upper limit in place of the lower one), constants \(C,c_0\ge0\) and a modulus \(\omega\) vanishing at zero, all uniform on bounded patches, Theorem~\ref{t:arrival-generation} states:
\[
\begin{gathered}
 F_w(x)-F_w(a)-S_{ax}(w)+S_{xb}(w)+\tfrac12\big(Q-d^2(x,w)\big)\\
 \le B_\gamma(a,x)+C\Delta(\xi,\zeta)+c_0(h^2+k^2)+h\,\omega(h)+k\,\omega(k),\\
 \phi(\gamma(s))\le(1-s)\phi(x)+s\phi(w)-\tfrac{\lambda}{2}s(1-s)Q\\[2pt]
 \Longrightarrow\quad \phi\text{ generates a unique global }\EVI_\lambda\text{ flow}.
\end{gathered}
\]
The first inequality alone can be satisfied on every geodesic space (Remark~\ref{r:arrival-trivial}); the hypothesis is the pair formed by a family of curves and the convexity of the energy along it. Theorem~\ref{t:split} is the case in which the comparison curves are admissible geodesics. The credit \(B_\gamma\) along an auxiliary curve is the device of Ohta and P\'alfia, who obtain gradient flows from a squared distance that is only semiconvex along geodesics \cite[Lemma~3.1 and \S4, Case~II]{OP}; the dependence of the curve on the anchor is the freedom used by Ambrosio, Gigli and Savar\'e \cite[Assumption~4.0.1]{AGS}. Their joint comparison itself is not contained in Theorem~\ref{t:arrival-generation} (Remark~\ref{r:arrival-relation}).

A second example concerns curves that are not geodesics. Theorem~\ref{t:surface} constructs a smooth complete Riemannian surface \(M^2\) with constant positive curvature on a small ball and curvature \(-1\) outside a larger one, without conjugate points, on which the Hessian of \(\frac12d^2(\cdot,q)\) is at least half the metric for every \(q\). Over a base whose squared distance satisfies the first-order inequality \eqref{e:base-sc} (it follows from the semiconvexity and commutativity conditions of Ohta and P\'alfia along a Borel family of geodesics; Section~\ref{s:w2-arrival}), the curves obtained by gluing two optimal plans over the anchor form an arrival family (Definition~\ref{d:arrival-family}), and Theorem~\ref{t:w2-arrival} gives the \(\EVI_\lambda\) flow and Euler convergence for potential and interaction energies that are finite somewhere and whose data are lower semicontinuous, possibly extended-valued, with negative parts of at most quadratic growth, and \(\lambda_1\)-convex along the base geodesics, respectively \(\lambda_2\)-convex along pairs of them. On \(W_2(M^2)\) the glued curves also give the flow for finite continuous weakly displacement \(\lambda\)-convex energies, that is, energies that are weakly geodesically \(\lambda\)-convex on the Wasserstein space (Proposition~\ref{p:surface-continuous}). The entropy and internal energies are not covered. Flows on \(W_2(M^2)\) for \(C^1\) or continuous potentials and for the entropy were known \cite{WS,Stu18,Erb}, and for lower semicontinuous potentials they follow from the flow on the base (\cite{OP} and Section~\ref{s:w2-arrival}); the comparison is made after Theorem~\ref{t:w2-arrival}.

\paragraph{Results.}
Theorem~\ref{t:split}, through the finite-chain comparison of Theorem~\ref{t:chain-generation}, gives a unique global \(\EVI_\lambda\) semigroup, convergence of every selection of exact steps, and distance error \(O_T(\sqrt\tau)\) from finite initial slope; Theorem~\ref{t:arrival-generation} gives the same conclusions when arrival is tested along comparison curves on which the energy is convex. Section~\ref{s:scalar} asks on \(\Tcone\) whether the split can be replaced by a rule that charges a fraction of the increment of each edge to each end, and excludes several natural classes of such rules. Theorem~\ref{t:taylor} constructs the tetrahedral example and a split on every cone over a finite metric graph. Theorem~\ref{t:firstorder} improves the error to first order when the link has girth greater than \(\pi\); this includes \(\Tcone\) and goes beyond the \(\CAT(0)\) range of girth at least \(2\pi\). Section~\ref{s:transport} carries the method to spaces of measures: diffuse versions of the tetrahedral failures in \(W_2(\Tcone)\), a split of the squared Hellinger--Kantorovich distance by a multiple of the mass radius, valid through the zero measure over a compact convex Euclidean base of diameter less than \(\pi/2\) (Proposition~\ref{p:hk}), and generation on connected finite Euclidean simplicial complexes of dimension at most two and on their Wasserstein spaces (Theorem~\ref{t:compact-complex}). Theorems~\ref{t:surface} and~\ref{t:w2-arrival} apply Theorem~\ref{t:arrival-generation} to Wasserstein spaces over bases satisfying \eqref{e:base-sc}, for potential and interaction energies.

\paragraph{Limits.}
Part~\ref{part:limits} shows where the method on ordinary geodesics stops. On \(W_2(\mathbb H^2)\) no ball about a Dirac mass admits an ordinary-geodesic split with constants uniform in the observer, because one observer can see arbitrarily many downward kinks along one short geodesic (Proposition~\ref{p:hyp-split}), and even the summed hypothesis of Theorem~\ref{t:chain-generation} fails there for every error modulus (Theorem~\ref{t:hyp-chain}); glued curves nevertheless give the flow for every finite continuous weakly displacement \(\lambda\)-convex energy (Theorem~\ref{t:hyp-w2}). On a smooth strictly convex non-Euclidean normed plane the Euler scheme for a nonconstant affine energy converges to a semigroup of isometries, yet every split with the regularity of Theorem~\ref{t:split} violates the angle inequality and no \(\EVI_\lambda\) trajectory exists for any real \(\lambda\) (Proposition~\ref{p:normed}). What happens on Wasserstein spaces over bases that do not satisfy \eqref{e:base-sc}, for instance in the presence of a cut locus, is left open (Section~\ref{s:open}).

\paragraph{Reading guide.}
Part~\ref{part:method} contains the criterion: Section~\ref{s:step} states and proves the one-step Euler inequality and identifies what a chain needs, Section~\ref{s:split} proves Theorems~\ref{t:split} and~\ref{t:chain-generation} and Corollary~\ref{c:near-straight}, and Section~\ref{s:scalar} tests simpler bookkeepings on \(\Tcone\). Part~\ref{part:extensions} contains the example and the split on graph cones (Section~\ref{s:graph}), the first-order rate (Section~\ref{s:rates}), spaces of measures (Section~\ref{s:transport}) and the test along comparison curves other than geodesics, with its application to Wasserstein spaces over bases satisfying \eqref{e:base-sc} (Section~\ref{s:arrival}). Part~\ref{part:limits} contains the two limitations, the comparison along glued curves for continuous energies over the hyperbolic plane and over the surface of Theorem~\ref{t:surface} (Section~\ref{s:hyperbolic}) and for potential and interaction energies over \(\CAT(0)\) bases (Section~\ref{s:cat0-base}), and open questions. The mechanism is contained in Sections~\ref{s:step} and~\ref{s:split} and in the first three subsections of Section~\ref{s:graph}. Section~\ref{s:scalar} and the last subsection of Section~\ref{s:graph} contain negative tests and comparisons with the joint comparison of Ambrosio, Gigli and Savar\'e; no later proof uses them. The proofs of Theorems~\ref{t:chain-generation} and~\ref{t:firstorder} are long and may be skipped at first reading.

\paragraph{Relation to the generation results.}
Each classical route fails on \(\Tcone\) for its own reason. The joint comparison of Ambrosio, Gigli and Savar\'e gives strict convexity of the penalized objective along a suitable curve between minimizers when \(1/\tau+\lambda>0\), forcing uniqueness via the midpoint drop above even when the curve depends on the anchor \cite[Assumption~4.0.1 and Theorem~4.1.2(i)]{AGS}; two distinct minimizers at arbitrarily small mesh therefore rule it out. Savar\'e's announced theorem assumes semiconcavity of the squared distance, the local angle condition and generic solvability of the minimizing-movement scheme \cite[Definitions~3--6 and Theorem~7]{Sav}. Laschos and Mielke state a local version on nested sets \cite[Theorem~5.9]{LaM22} and the outgoing comparison in Savar\'e's approach \cite[Proposition~5.7]{LaM22}. Three arms perpendicular to a branching ray of \(\Tcone\), one in each of the three sectors that meet there, have pairwise angles \(\pi\), so the local angle condition fails there, as in the cross of \cite[Example~5.10]{LaM22}. This also excludes an Alexandrov lower curvature bound, since Alexandrov spaces of curvature bounded below satisfy the local angle condition \cite[examples after Definition~6]{Sav}. Such a bound is a hypothesis of the generation result stated in \cite[\S3.4.2 and Theorem~3.15]{MS}. Lytchak credits Perelman and Petrunin with the result on gradient curves in Alexandrov spaces of curvature bounded below \cite[remark after Theorem~1.7]{Lyt}. For Perelman and Petrunin's construction away from critical points see \cite[\S3.2, Proposition and Lemma~3.2.1]{PP}, and for the gradient parametrization and fixed-observer estimate see \cite[Proposition~2.1.2 and Lemma~2.1.4(i)--(ii)]{Pet}. On a compact Alexandrov base of curvature bounded below, Ohta describes the Wasserstein tangent cones and constructs complete gradient curves from finite-energy data for proper lower semicontinuous energies \(\lambda\)-convex on every geodesic \cite[Theorems~3.6 and~5.11, (4.1)]{Ohta}. Gigli and Ohta prove the EVI, uniqueness and contraction also for a negative lower curvature bound \cite[Proposition~4.1 and Theorem~4.2]{GO}. On the Wasserstein space over a compact metric graph, Erbar, Forkert, Maas and Mugnolo prove by compactness that subsequences of the minimizing movements for the free energy converge to weak solutions of the diffusion equation \cite[Theorem~5.14]{EFMM}. Their theorem gives no mesh error estimate. Krautz characterizes a weak EVI for the entropy of the graph heat flow \cite[Theorems~3.7 and~4.3--4.4]{Kra}.

\paragraph{Lipschitz gradient curves.}
For finite locally Lipschitz energies, part of our conclusions on \(\Tcone\) and on two-dimensional complexes can also be derived from Lytchak's theory of gradient curves of semiconcave functions; we sketch the derivation and then say what remains new. Lytchak proves existence and uniqueness of maximal gradient curves and local Lipschitz continuity of the flow for locally Lipschitz semiconcave functions on appropriate spaces \cite[Theorem~1.7, Definition~8.1 and Proposition~9.1]{Lyt}. A connected finite Euclidean simplicial complex of dimension at most two or a cone over a finite metric graph is locally compact and locally geodesic. Each point has an exact cone chart over its link \cite[Theorems~I.7.16 and~I.7.39]{BH}. For a graph cone, subdivide the link into a simple graph with edges shorter than \(\pi\) and truncate the resulting sectors by straight segments beyond the ball under consideration. This places the ball inside such a finite Euclidean simplicial complex. The chart determines the angles between germs and identifies the cone of germs with every blow-up, as required in Lytchak's definition. For locally Lipschitz semiconcave functions under an Alexandrov lower or upper curvature bound, see also \cite[Chapter~16]{AKP}.

Applied to \(-\phi\), Lytchak's theorem gives the gradient curve of each finite locally Lipschitz energy \(\phi\) that is \(\lambda\)-convex on every geodesic. Global Lipschitz continuity of \(\phi\) gives completeness of the curve. Holding one curve fixed at an observer \(w\) in his uniqueness argument, the first-variation and gradient inequalities \cite[Lemma~8.1 and \S\S9.1--9.2]{Lyt} give
\[
 D^+_t\,\tfrac12 d^2(u_t,w)
 \le \phi(w)-\phi(u_t)-\tfrac{\lambda}{2}d^2(u_t,w).
\]
This inference gives the \(\EVI_\lambda\) on the curve's interval of existence. For complete curves, \cite[Corollary~5.6]{MS} then gives the square-root Euler estimate from finite initial slope, with modulus \(\min(\lambda,0)\) for the estimate. In particular these conclusions already apply to our globally Lipschitz convex energy on the tetrahedral cone. For this energy we exhibit the failure of both classical tests and prove first-order distance error. For the full lower semicontinuous class, including energies with constraints, and for this class on the Wasserstein spaces of branching complexes, the generation result itself is new as far as we know. Theorem \ref{t:compact-complex} gives the EVI, the Euler limit and a mesh estimate also for proper lower semicontinuous energies with constraints on a branching Euclidean simplicial complex of dimension two that has vertices where the total angle (the sum of the angles at that vertex of the triangles that contain it) is less than \(2\pi\) and vertices where it is greater than \(2\pi\).

\paragraph{Upper curvature bounds, mixed criteria and rates.}
As far as we know, the spatial criterion of Theorem~\ref{t:split} is new as a single sufficient condition for both EVI generation and Euler convergence that includes the convex and lower-curvature cases on ordinary geodesics. When all links have girth at least \(2\pi\), the complex is locally \(\CAT(0)\) by Gromov's link condition \cite[Theorem~II.5.2 and Lemma~II.5.6]{BH}. In complete \(\CAT(0)\) spaces, existence and contraction go back to Mayer and Jost \cite[Theorems~1.13 and~2.1]{May}, \cite{Jos}, and the EVI formulation to \cite[Remark~4.0.2 and Theorem~4.0.4]{AGS}. Jost proved uniqueness of the convex resolvent and its resolvent identity \cite[\S1, Lemma~2 and Corollary~1]{Jos95}. See also his treatment of convex minimization \cite[\S3.1]{Jos97}. Ba\v{c}\'ak gives a systematic treatment of the gradient flow semigroup \cite[\S5.1]{Bac}. The corresponding local \(\CAT(\kappa)\) results are collected in \cite[Theorems~3.2--3.3]{GN}.

Ohta and P\'alfia combine a lower semiconvexity
bound for squared distance with commutativity on a common family of
geodesics, under their coercivity assumption
\cite[\S4, Case~II and Theorem~4.8]{OP}; on \(\Tcone\) the squared distance has downward kinks at the cut points inside the sectors, in every ball about the apex (Section~\ref{s:graph}), so it is not semiconvex along geodesics. Section~\ref{s:arrival} uses their first-order estimate along curves glued over the anchor in a Wasserstein space, where the family depends on the anchor and the curves are not geodesics; they point to this possibility \cite[p.~2]{OP}. In earlier work they use a proximal resolvent for upper curvature bounds and a gradient-exponential step for lower bounds \cite[Definitions~4.1 and~4.5]{OP15}. G\'al and P\'alfia treat stability of gradient flows under Mosco convergence on CAT(1) spaces \cite[Theorem~3.15]{GP}. For quantitative estimates on discrete flows of Lipschitz convex functions with a minimizer in proper geodesic Gromov-hyperbolic spaces, see Ohta \cite[Theorems~1.1 and~1.3]{OhtH}.

Mixed criteria have appeared before in other forms. On the boundary of a convex body in Euclidean space, Rataj and Zaj\'{i}\v{c}ek subtract from the squared intrinsic distance one convex function of the graph coordinate, the same for every observer, and are left with a concave function of that coordinate \cite[Proposition~3.3, Theorem~3.4 and the proof of Theorem~3.8]{RZ}. Their test curves are segments in the chart, on a non-branching surface of nonnegative curvature. Here the two parts are compared along ordinary geodesics of the space, including consecutive geodesics through a branching point, and enter an angle inequality there. All bounds, including the Lipschitz bounds, are uniform in the observer on each patch. In the setting of lower Alexandrov curvature bounds, Ambrosio and Bertrand develop a measure-valued Hessian using Perelman's DC structure \cite{Per}, \cite[Definition~5.1 and Theorem~7.4]{AB}. The AGS generalized-geodesic criterion also permits curves chosen separately for each anchor \cite[Lemma~9.2.1, (9.2.7a)--(9.2.7c), Definitions~9.2.2 and~9.2.4, and Lemma~9.2.7]{AGS}. Conger, Hoffmann and Savar\'e use base-dependent barycentric maps to construct flows for dissipative bifunctions \cite[Remark~4.3 and Theorems~5.18--5.19]{CHS}. These lie outside Theorem~\ref{t:split}, which uses ordinary geodesics; Theorem~\ref{t:arrival-generation} admits anchor-dependent curves along which the energy itself is convex.

For graph cones of girth \(g\ge2\pi\), the classical first-order distance bound follows from \cite[Remark~4.0.2, Theorems~4.0.4, 4.0.7, 4.0.9 and~4.0.10, and Corollary~4.4.3]{AGS}. For \(\pi<g<2\pi\), Theorem~\ref{t:firstorder} gives the same order beyond the CAT(0) range. We know of no earlier rate at this order for all the energies covered there. For time-dependent energies with a \(\Gamma\)-converging perturbation, G\"otzmann, Pietschmann and Tribuzio give conditions for minimizing movements to converge to curves of maximal slope of the limit energy \cite[Theorem~5.2]{GPT}.

\paragraph{Lecture and formalization.} A recorded lecture on this paper is available at \url{https://youtu.be/Bor9J7To9CY}; its statement numbers follow a shorter version of the paper, in which Sections~\ref{s:step} and~\ref{s:split} carry the same numbers as here. As part of an ongoing project, the author is building a Lean library for problems in optimal transport, available at \url{https://github.com/artnoage/lean_for_optimal_transport}. It contains formal proofs of most statements of this paper; the statements that involve the surface \(M^2\) of Theorem~\ref{t:surface} are not formalized, and the description of the library lists what is covered. Readers are invited to use the library or to contact the author for assistance in checking their own problems.

\part{The method}\label{part:method}
\section{The two ends of an Euler step}\label{s:step}

This section fixes the standing hypotheses and isolates the two ingredients of every proof below: what minimization gives at one step (Lemma~\ref{l:euler-endpoint}) and what the evolution variational inequality needs along a chain (inequality~\eqref{e:static}). The split of Section~\ref{s:split} is one way to connect them.

Let \((X,d)\) be a complete geodesic space and \(\phi:X\to(-\infty,+\infty]\) a proper (not identically \(+\infty\)) lower semicontinuous function with effective domain \(D=\{\phi<+\infty\}\). Throughout we assume that \(\phi\) is weakly geodesically \(\lambda\)-convex for some \(\lambda\in\mathbb R\). Thus for every \(x,w\in D\) there is a constant-speed minimizing geodesic \(\gamma\) from \(x\) to \(w\) such that
\begin{equation}\label{e:admissible}
 \phi(\gamma_t)\le(1-t)\phi(x)+t\phi(w)-\tfrac{\lambda}{2}t(1-t)d^2(x,w),
 \qquad 0\le t\le1 .
\end{equation}
We call such geodesics admissible. For \(K\ge0\), a function \(f\) is \emph{\(K\)-semiconvex} along a geodesic \(\gamma:[0,1]\to X\) of length \(h\) if \(t\mapsto f(\gamma_t)+Kh^2t^2/2\) is convex, that is, if \(f\) satisfies \eqref{e:admissible} with \(\lambda=-K\) on every subsegment of \(\gamma\); it is \emph{\(K\)-semiconcave} if \(-f\) is \(K\)-semiconvex. It is \emph{\(1\)-convex} along \(\gamma\) if it satisfies \eqref{e:admissible} with \(\lambda=1\) on every subsegment, and \emph{\(1\)-concave} if the reverse inequality holds. Set \(\ell=\max(0,-\lambda)\). The estimates on the scheme use the weaker modulus \(-\ell\le0\), which \(\lambda\)-convexity implies; in the proof of Theorem~\ref{t:chain-generation} the modulus \(\lambda\) is recovered for the limit by shortening the observer geodesic. Recalling \(F_w:=d^2(\cdot,w)/2\) from the introduction, we record for reference the \(\EVI_\lambda\) inequality for a curve \(u:[0,\infty)\to X\) continuous at \(t=0\) and locally absolutely continuous on \((0,\infty)\) with \(u_t\in D\) for \(t>0\):
\begin{equation}\label{e:evi}
 D_t^+ F_w(u_t)+\lambda F_w(u_t)\le\phi(w)-\phi(u_t),\qquad w\in D,\quad t>0 .
\end{equation}
For these curves one can equivalently use the integrated formulation \cite[Theorem~3.3]{MS}. We use the descending slope \(\slope(x)=\limsup_{y\to x}(\phi(x)-\phi(y))^+/d(x,y)\) at points of \(D\), with value zero at isolated points \cite[Definition~1.2.4]{AGS}. We say that \(\phi\) \emph{generates a global \(\EVI_\lambda\) semigroup on \(\overline D\)} if for every \(x_0\in\overline D\) there is a unique curve \(u\) with \(u_0=x_0\) satisfying \eqref{e:evi}; we then write \(\mathsf S_tx_0:=u_t\) and call \(u\) the trajectory, or flow, from \(x_0\). The maps \(\mathsf S_t\) form a semigroup, and \(d(\mathsf S_tx,\mathsf S_ty)\le e^{-\lambda t}d(x,y)\) \cite[Theorem~3.5]{MS}. For a scheme with nodes \(x_j\), uniform step \(\tau\) and interpolant \(U_\tau(t)=x_{\lceil t/\tau\rceil}\), the \emph{distance error} on \([0,T]\) is \(\sup_{0\le t\le T}d(U_\tau(t),\mathsf S_tx_0)\). Throughout, \(O_T(\tau^\alpha)\) denotes a quantity bounded by \(C_T\tau^\alpha\), where \(C_T\) depends on \(T\) and on the data but not on \(\tau\) or on the choice of steps.

Recall the classical curvature comparisons in these symbols; see \cite{BH} and, in four-point form, \cite[Definitions~8.2 and~9.3]{AKP}. For \(\kappa\in\mathbb R\), let \(M^2_\kappa\) be the complete simply connected model surface of constant Gaussian curvature \(\kappa\) (the Euclidean plane \(\mathbb R^2\) for \(\kappa=0\), the sphere of radius \(1/\sqrt{\kappa}\) for \(\kappa>0\), and the hyperbolic plane scaled to curvature \(\kappa\) for \(\kappa<0\)), with diameter \(D_\kappa:=\pi/\sqrt{\kappa}\) for \(\kappa>0\) and \(D_\kappa:=+\infty\) for \(\kappa\le0\). Consider a triangle with vertices \(a,x,w\in X\) of perimeter less than \(2D_\kappa\), a constant-speed minimizing geodesic \(\gamma:[0,1]\to X\) from \(x\) to \(a\) of length \(h=d(x,a)\), and a comparison triangle \(\tilde a,\tilde x,\tilde w\in M^2_\kappa\) with the same side lengths \(d_{M^2_\kappa}(\tilde x,\tilde a)=h\), \(d_{M^2_\kappa}(\tilde x,\tilde w)=d(x,w)\) and \(d_{M^2_\kappa}(\tilde a,\tilde w)=d(a,w)\). A geodesic space \((X,d)\) is a \emph{\(\CAT(\kappa)\) space} (has Alexandrov curvature bounded above by \(\kappa\)) if for all such data the distance to the observer \(w\) satisfies
\[
 d(\gamma_t,w)\le d_{M^2_\kappa}(\tilde\gamma_t,\tilde w),
 \qquad\text{equivalently}\qquad
 F_w(\gamma_t)\le \tfrac12 d_{M^2_\kappa}^2(\tilde\gamma_t,\tilde w),\qquad 0\le t\le 1,
\]
where \(\tilde\gamma:[0,1]\to M^2_\kappa\) is the constant-speed minimizing geodesic from \(\tilde x\) to \(\tilde a\); it is \emph{locally \(\CAT(\kappa)\)} if every point has a neighbourhood satisfying this comparison (with geodesics taken in \((X,d)\)). When \(\kappa=0\), \(M^2_0=\mathbb R^2\) satisfies \(\frac12 d_{\mathbb R^2}^2(\tilde\gamma_t,\tilde w)=(1-t)F_w(x)+tF_w(a)-\frac12 t(1-t)h^2\), so \(\CAT(0)\) means precisely that \(F_w\) is \(1\)-convex along every geodesic. Reversing the comparison inequality to \(F_w(\gamma_t)\ge \frac12 d_{M^2_\kappa}^2(\tilde\gamma_t,\tilde w)\) (locally, in a neighbourhood of each point) defines \emph{Alexandrov curvature bounded below by \(\kappa\)}, which for \(\kappa=0\) means \(1\)-concavity of \(F_w\) along the geodesics of such a neighbourhood, for observers \(w\) in it, and for general \(\kappa\in\mathbb R\) yields local semiconcavity of \(F_w\) on bounded patches \cite[examples after Definition~4]{Sav}. Results quoted below for \emph{Alexandrov spaces} of curvature bounded below carry the further standing assumptions of their sources, typically completeness and finite dimension.

At an exact step \(a\to x\) of size \(\tau\) from the \emph{anchor} \(a\), \(x\) minimizes \(\Phi_\tau(a;\cdot)=\phi+F_a/\tau\). For edges \(a\to x\to b\) and an observer \(w\), write \(h=d(a,x)\), \(k=d(x,b)\) and \(e=d(x,w)\), and let \(\xi,\zeta,\eta:[0,1]\to X\) be constant-speed minimizing geodesics emanating from \(x\) to \(a,b,w\), respectively (referred to below as the backward, forward, and observer arms at \(x\)). For any two constant-speed minimizing geodesics \(\xi,\eta:[0,1]\to X\) with common origin \(x=\xi_0=\eta_0\) and lengths \(h=d(\xi_0,\xi_1)\), \(e=d(\eta_0,\eta_1)\), we record for reference the upper-angle pairing \(P(\xi,\eta)\) and turn \(\Delta(\xi,\zeta)\) introduced above:
\begin{equation}\label{e:pairing-turn}
 P(\xi,\eta):=\liminf_{s,t\downarrow0}
 \frac{s^2h^2+t^2e^2-d^2(\xi_s,\eta_t)}{2st},\qquad
 \Delta(\xi,\zeta):=\sqrt{h^2+k^2+2P(\xi,\zeta)},
\end{equation}
where the two parameters \(s,t\in(0,1]\) tend to zero independently (Figure~\ref{f:pairing-turn}). By the triangle inequality, \(|s h-t e|\le d(\xi_s,\eta_t)\le s h+t e\), so \(|P(\xi,\eta)|\le he\); in particular \(h^2+k^2+2P(\xi,\zeta)\ge(h-k)^2\ge0\), \(P(\xi,\eta)=0\) whenever \(h=0\) or \(e=0\), and a turn at a stationary arm equals the length of the other arm. For \(h,e>0\) the \emph{upper angle} \(\angle_x^{\mathrm{up}}(\xi,\eta)\in[0,\pi]\) of \cite[Definition~5]{Sav} is defined by \(\cos\angle_x^{\mathrm{up}}(\xi,\eta)=\liminf_{s,t\downarrow0}\big(s^2h^2+t^2e^2-d^2(\xi_s,\eta_t)\big)/(2st\,he)\), so that \(P(\xi,\eta)=he\cos\angle_x^{\mathrm{up}}(\xi,\eta)\) by definition; it depends only on the initial parts (the \emph{germs}) of the two geodesics. \(P\) and \(\Delta\) are the quantities of \cite[Definition~5.5, (5.3)--(5.4)]{LaM22}. A space satisfies the \emph{local angle condition} if any three geodesics issuing from a common point have upper angles \(\theta_{12},\theta_{23},\theta_{31}\) with \(\theta_{12}+\theta_{23}+\theta_{31}\le2\pi\); equivalently, \(\sum_{i,j=1}^3\cos(\theta_{ij})\,c_ic_j\ge0\) for all \(c_1,c_2,c_3\ge0\), where \(\theta_{ii}=0\) \cite[Definition~6]{Sav}. When two of the three geodesics continue each other straight, with upper angle \(\pi\), the condition says that their angles with the third sum to at most \(\pi\) (Figure~\ref{f:swap-lac}, right).

\subsection{Which comparison does minimization provide?}
Every argument below starts from one inequality that minimization gives at a single step. It is the discrete Euler inequality of Savar\'e's approach \cite{Sav}, stated, under the hypotheses of that paper, in \cite[Lemma~5.13, (5.13)]{LaM22}. Muratori and Savar\'e identify the slope for approximately convex energies and derive discrete slope and energy estimates for minimizing movements \cite[Proposition~2.16 and Lemma~5.3]{MS}. For the one-step form we combine minimality with convexity on the observer geodesic, as in the proof of \cite[Lemma~3.1]{OP}, and use the first-variation inequality for distance. See \cite[6.7]{AKP} when the angle exists and \cite[Lemmas~2.3--2.4]{FOV} for the upper-angle comparison. The lemma is stated for an arbitrary function because the proof of Theorem~\ref{t:chain-generation} applies it to the perturbed energy of a relaxed step.

\begin{lemma}[One-step Euler inequality]\label{l:euler-endpoint}
Let \(\phi:X\to(-\infty,+\infty]\) be any function with effective domain \(D\). Fix \(a\in X\), \(w\in D\), \(\tau>0\) and \(\ell\ge0\), and let \(x\in D\) minimize \(\phi+F_a/\tau\). Let \(\xi\) be any constant-speed minimizing geodesic from \(x\) to \(a\), and \(\eta\) any constant-speed minimizing geodesic from \(x\) to \(w\). If \eqref{e:admissible} holds on \(\eta\) with modulus \(-\ell\), then
\[
 \frac{1}{\tau}P(\xi,\eta)-\frac{\ell}{2}d^2(x,w)+\phi(x)\le\phi(w).
\]
\end{lemma}
\begin{proof}
Set \(h=d(x,a)\), \(e=d(x,w)\), and let \(Q_{s,t}\) denote the quotient defining \(P(\xi,\eta)\). Minimality at \(\eta_t\) and its endpoint convexity inequality give
\[
 \tau\bigl[\phi(x)-\phi(w)-\tfrac{\ell}{2}(1-t)e^2\bigr]
 \le \frac{F_a(\eta_t)-F_a(x)}{t}\qquad(0<t\le1).
\]
For \(0<s\le1\) set \(\beta_{s,t}=d(\xi_s,\eta_t)\) and \(\upsilon=d(a,\eta_t)-h\).
The triangle inequality gives \(\upsilon\le\beta_{s,t}-sh\) and \(|\upsilon|\le te\). Since \(2sh(\beta_{s,t}-sh)\le\beta_{s,t}^2-s^2h^2\),
\[
 \frac{F_a(\eta_t)-F_a(x)}{t}
 =\frac{h\upsilon+\upsilon^2/2}{t}
 \le -Q_{s,t}+\frac{te^2}{2}\bigl(s^{-1}+1\bigr).
\]
Take \(s=\sqrt t\), so that \(s\to0\) while the remainder \(te^2(s^{-1}+1)/2\) vanishes. It follows that
\(\liminf_{t\downarrow0}Q_{\sqrt t,t}\ge P(\xi,\eta)\), which gives the claim.
\end{proof}

To pass from one-step optimality to the discrete evolution variational inequality, view \(\tau\,[\phi(w)-\phi(x)+\ell F_w(x)]\) as the \emph{EVI budget} made available by the energy difference at node \(x\). Minimization of \(\phi+F_a/\tau\) at \(x\) does not directly compare the distances to \(w\) before and after the step; instead, testing minimality along a comparison curve toward \(w\) yields a purely metric quantity \(B(a,x;w)\) guaranteed to stay below that EVI budget. We call such a quantity \(B=B(a,x;w)\) a \emph{credit} if minimization bounds it at an exact step by
\begin{equation}\label{e:cap}
 B\le \tau\,[\phi(w)-\phi(x)+\ell F_w(x)].
\end{equation}
In Hilbert space, the Euler equation \((x-a)/\tau\in-\partial\phi(x)\) yields \(\langle a-x,w-x\rangle\le\tau[\phi(w)-\phi(x)+\ell F_w(x)]\), so the inner product \(P(\xi,\eta)=\langle a-x,w-x\rangle\) is the prototypical credit. Each of the following three quantities, when available, is a credit.
\begin{enumerate}
\item \emph{Angle credit.} On an ordinary admissible observer geodesic use \(B=P(\xi,\eta)\) by Lemma~\ref{l:euler-endpoint}. Lemma~\ref{l:euler-endpoint} holds for every backward arm, so one may be fixed once for each pair \((x,a)\).
\item \emph{Initial-drop credit.} A continuous curve \(\gamma:x\to w\) satisfying \eqref{e:admissible} with modulus \(-\ell\) supplies the credit \(B=\liminf_{t\downarrow0}(F_a(x)-F_a(\gamma_t))/t\), when finite. The bound \eqref{e:cap} for this credit is the first step in the proof of \cite[Lemma~3.1]{OP}. That step uses only minimality of \(x\) and the convexity inequality along \(\gamma\), so it applies in any metric space.
\item \emph{Joint credit.} With the proximal objective \(\Phi_\tau(a;y)=\phi(y)+F_a(y)/\tau\), the joint comparison of Ambrosio, Gigli and Savar\'e asks for a curve \(\gamma:x\to w\) along which
\begin{equation}\label{e:ags}
 \Phi_\tau(a;\gamma_t)\le(1-t)\Phi_\tau(a;x)+t\Phi_\tau(a;w)
 -\tfrac12(1/\tau+\lambda)t(1-t)d^2(x,w).
\end{equation}
The curve may depend on \(a,x,w\) and is valid over the specified interval of small steps \cite[Assumption~4.0.1]{AGS}. With modulus \(-\ell\), testing at \(t\downarrow0\) gives \eqref{e:cap} with \(B=(h^2+e^2-d^2(a,w))/2\). This last expression equals \(F_w(x)-F_w(a)+h^2/2\) by algebra, so with this credit the arrival test \(S=0\) below holds trivially. The joint comparison is therefore an arrival estimate along curves that may depend on the anchor, and its use as a credit requires such a curve. Sections~\ref{s:arrival} and~\ref{s:limits} use curves chosen from the anchor where ordinary geodesics fail.
\end{enumerate}

If two distinct points \(x_1\ne x_2\) minimize \(\Phi_\tau(a;\cdot)\) and \(1/\tau+\lambda>0\), evaluating \eqref{e:ags} with \(x=x_1\), \(w=x_2\) at the midpoint \(t=1/2\) yields
\[
 \Phi_\tau(a;\gamma_{1/2})\le\tfrac12\Phi_\tau(a;x_1)+\tfrac12\Phi_\tau(a;x_2)-\tfrac18\Big(\frac{1}{\tau}+\lambda\Big)d^2(x_1,x_2)<\Phi_\tau(a;x_1),
\]
contradicting minimality \cite[Theorem~4.1.2(i)]{AGS}; thus two exact minimizers of the same proximal problem exclude \eqref{e:ags} (Section~\ref{s:graph}).

The negative results of Sections~\ref{s:scalar}, \ref{s:graph} and~\ref{s:transport} are stated for each of these credits, so that they apply to every way of using minimization listed here.

\subsection{What sums along a chain}
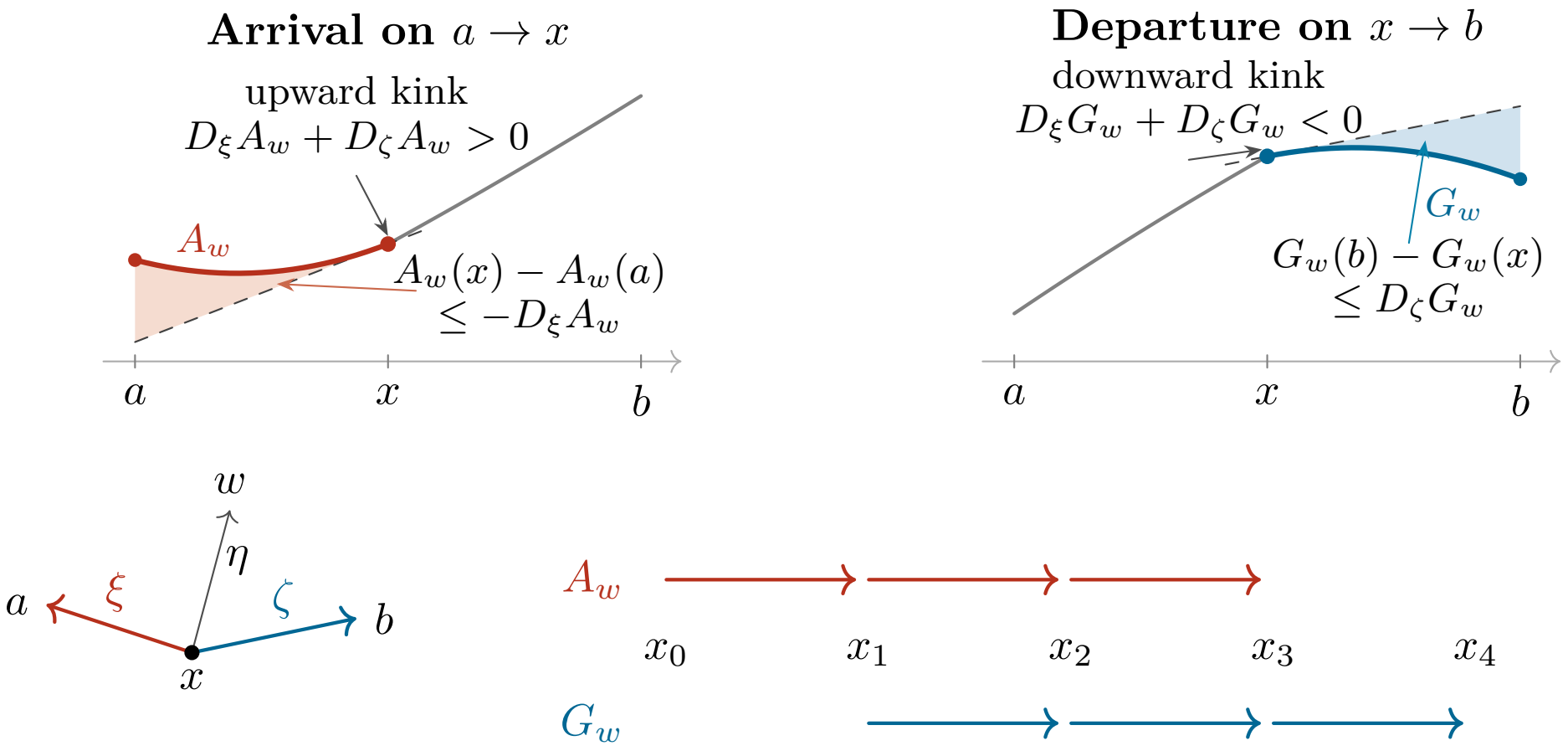
\begin{figure}[htbp]
\centering
\begin{tikzpicture}[x=1cm,y=.9cm,font=\small,line cap=round,line join=round]
\begin{scope}[xshift=.65cm]
  \node[font=\small\bfseries] at (2.3,2.92) {Arrival on \(a\to x\)};
  \fill[BrickRed!13] plot[domain=-2:0,variable=\u,samples=25]
    ({2.3+\u},{1.03+.43*\u+.18*\u*\u}) -- (.3,.17) -- cycle;
  \draw[gray!65,thin,->] (.05,0)--(4.62,0);
  \draw[gray,thick] plot[domain=0:2,variable=\u,samples=20]
    ({2.3+\u},{1.03+.61*\u+.02*\u*\u});
  \draw[black!75,dashed] (.3,.17)--(2.63,1.172);
  \draw[BrickRed,very thick] plot[domain=-2:0,variable=\u,samples=25]
    ({2.3+\u},{1.03+.43*\u+.18*\u*\u});
  \fill[BrickRed] (.3,.89) circle (1.55pt) (2.3,1.03) circle (1.75pt);
  \node[font=\footnotesize,text=BrickRed] at (.85,1.06) {\(A_w\)};
  \node[font=\footnotesize,align=center] (lkink) at (2.05,2.14) {upward kink\\[-1pt]\(D_\xi A_w+D_\zeta A_w>0\)};
  \draw[-{Stealth[length=4pt]},thin,black!70] (lkink.south) -- (2.30,1.10);
  \node[font=\footnotesize,align=center] at (3.42,0.58) {\(A_w(x)-A_w(a)\)\\[-1pt]\(\le -D_\xi A_w\)};
  \draw[-{Stealth[length=4pt]},BrickRed!70,thin] (2.52,0.62) -- (1.42,0.68);
  \foreach \pos/\lab in {.3/a,2.3/x,4.3/b}
    \draw[gray] (\pos,.055)--(\pos,-.055) node[below,black] {\(\lab\)};
\end{scope}
\begin{scope}[xshift=7.6cm]
  \node[font=\small\bfseries] at (2.3,2.92) {Departure on \(x\to b\)};
  \fill[MidnightBlue!13] plot[domain=0:2,variable=\u,samples=25]
    ({2.3+\u},{1.8+.22*\u-.16*\u*\u}) -- (4.3,2.24) -- cycle;
  \draw[gray!65,thin,->] (.05,0)--(4.62,0);
  \draw[gray,thick] plot[domain=-2:0,variable=\u,samples=20]
    ({2.3+\u},{1.8+.63*\u-.03*\u*\u});
  \draw[black!75,dashed] (1.97,1.7274)--(4.3,2.24);
  \draw[MidnightBlue,very thick] plot[domain=0:2,variable=\u,samples=25]
    ({2.3+\u},{1.8+.22*\u-.16*\u*\u});
  \fill[MidnightBlue] (2.3,1.8) circle (1.75pt) (4.3,1.6) circle (1.55pt);
  \node[font=\footnotesize,text=MidnightBlue] at (3.78,1.38) {\(G_w\)};
  \node[font=\footnotesize,align=center] (rkink) at (1.68,2.28) {downward kink\\[-1pt]\(D_\xi G_w+D_\zeta G_w<0\)};
  \draw[-{Stealth[length=4pt]},thin,black!70] (rkink.south) -- (2.26,1.86);
  \node[font=\footnotesize,align=center] at (3.42,0.72) {\(G_w(b)-G_w(x)\)\\[-1pt]\(\le D_\zeta G_w\)};
  \draw[-{Stealth[length=4pt]},MidnightBlue!75,thin] (3.42,1.04) -- (3.55,1.94);
  \foreach \pos/\lab in {.3/a,2.3/x,4.3/b}
    \draw[gray] (\pos,.055)--(\pos,-.055) node[below,black] {\(\lab\)};
\end{scope}
\begin{scope}[yshift=-2.3cm]
  \coordinate (x) at (1.4,0);
  \draw[BrickRed,thick,->] (x)--(.25,.42) node[left,black] {\(a\)};
  \draw[MidnightBlue,thick,->] (x)--(2.7,.3) node[right,black] {\(b\)};
  \draw[black!70,->] (x)--(1.7,1.25) node[above,black] {\(w\)};
  \node[above,BrickRed] at (.80,.21) {\(\xi\)};
  \node[above,MidnightBlue] at (2.12,.15) {\(\zeta\)};
  \node[right] at (1.53,.81) {\(\eta\)};
  \fill (x) circle (1.7pt) node[below] {\(x\)};
  \node[anchor=east,BrickRed] at (4.95,.64) {\(A_w\)};
  \node[anchor=east,MidnightBlue] at (4.95,-.62) {\(G_w\)};
  \foreach \j in {0,1,2,3,4}
    \node at ({5.15+1.6*\j},0) {\(x_{\j}\)};
  \foreach \j in {0,1,2}
    \draw[BrickRed,thick,->] ({5.15+1.6*\j},.64)--({6.75+1.6*\j-.10},.64);
  \foreach \j in {1,2,3}
    \draw[MidnightBlue,thick,->] ({5.15+1.6*\j},-.62)--({6.75+1.6*\j-.10},-.62);
\end{scope}
\end{tikzpicture}
\caption{The dashed tangents bound the incoming increase of a convex profile and the outgoing increase of a concave profile. The shaded gaps show the sign of each comparison before quadratic remainders. The grey continuations show a kink of the permitted sign at \(x\). Below, the arms at \(x\) point toward the preceding node, the next node and the observer. Summing \eqref{e:static} below at \(x_1,x_2,x_3\) places both increments on each interior edge and leaves a \(G_w\) correction on the first and last edges.}\label{f:two-ends}
\end{figure}

Minimization at \(x\) controls the pairing \(P(\xi,\eta)\) of the backward arm \(\xi\) with the observer arm \(\eta\). To translate this into an upper bound on the increase of \(F_w\), recall from the introduction the one-sided directional derivatives \(D_\xi f,D_\zeta f\) along the arms out of \(x\) (which include the arm speeds \(h\) and \(k\)) and the slope jump \(D_\xi f+D_\zeta f\) across a straight continuation. For a split \(F_w=A_w+G_w\) with respective semiconvexity and semiconcavity constants \(K_A,K_G\), the supporting-tangent bounds at \(x\) read
\[
 A_w(x)-A_w(a)\le -D_\xi A_w+\tfrac12 K_A h^2,\qquad
 G_w(b)-G_w(x)\le D_\zeta G_w+\tfrac12 K_G k^2 .
\]
It remains to compare the two slopes on the right with the pairing \(P(\xi,\eta)\) that minimization controls. This is the role of the angle inequality \eqref{e:star} of Theorem~\ref{t:split}: together with the thin-triangle comparison used in its proof (the first-variation estimate for the distance, \cite[Lemmas~2.3--2.4]{FOV}), it bounds \(-D_\xi A_w+D_\zeta G_w\) by \(P(\xi,\eta)+C\Delta\). On a chain, each interior edge receives its \(G_w\) increment at departure and its \(A_w\) increment at arrival, as in Figure~\ref{f:two-ends}.

For fixed \(w\) and any two points \(p,q\in X\), abbreviate \(H_{pq}=F_w(q)-F_w(p)\). If one can assign to every oriented edge \(p\to q\) an amount \(S_{pq}(w)\) satisfying
\begin{equation}\label{e:static}
 H_{ax}-S_{ax}(w)+S_{xb}(w)
   \le B(a,x;w)+C(\Delta+h^2+k^2),\qquad |S_{pq}(w)|\le Ld(p,q),
\end{equation}
then summing \(N\) such tests along a chain leaves only two boundary terms on the right, \(S_{x_0x_1}\) and \(-S_{x_Nx_{N+1}}\). Here \(S_{pq}(w)\) is the part of the increment \(H_{pq}\) charged to the departure node \(p\), and \(H_{pq}-S_{pq}(w)\) is the part charged to the arrival node \(q\): at each node \(x\), \eqref{e:static} bounds the arrival part of the incoming edge \(a\to x\) plus the departure part of the outgoing edge \(x\to b\) by a credit, up to an error. We call \(S=0\) the \emph{arrival test}: it tests the edge just traversed and is the estimate of the convex theory. We call \(S=H\) the \emph{departure test}: it tests the next edge and is the estimate of the lower-curvature theory. These two pure rules are the pure incoming and pure outgoing versions of \eqref{e:static}. The two sums of unweighted increments differ by \(H_{x_Nx_{N+1}}-H_{x_0x_1}\).

Two facts about exact chains are used throughout: from finite initial slope, steps have length \(O(\tau)\), and consecutive steps are nearly straight continuations on average. For the second, the observer is chosen for a different purpose: taking the next node as observer in Lemma~\ref{l:euler-endpoint} bounds the pairing of the two moving arms at a node, independently of the observer later used in the evolution variational inequality. Take \(d_j=d(x_{j-1},x_j)\), and write \(\Delta_j=\Delta(\xi_j,\zeta_j)\) for the turn at \(x_j\) between a backward arm \(\xi_j\) from \(x_j\) to \(x_{j-1}\) and an admissible forward arm \(\zeta_j\) from \(x_j\) to \(x_{j+1}\). From finite initial slope the step bounds give \(d_j\le M_T\tau\) for \(j\tau\le T+2\) and sufficiently small \(\tau\) \cite[Lemma~5.3]{MS}, with a constant \(M_T\) that depends only on \(T\), \(\ell\), \(\slope(x_0)\) and, for relaxed steps, the relaxation bound; its value is given in the proof of Theorem~\ref{t:chain-generation}. With exact steps, apply \eqref{e:cap} to the next admissible geodesic with observer \(x_{j+1}\), and use the sharp descent estimate \(\phi(x_j)-\phi(x_{j+1})\ge(1/\tau-\ell/2)d_{j+1}^2\) there \cite[Lemma~5.3, (5.4b)]{MS}. This gives
\[
 \Delta_j^2\le d_j^2-d_{j+1}^2+2\ell\tau d_{j+1}^2.
\]
Consequently on bounded time intervals
\begin{equation}\label{e:sums}
 \sum d_j^2=O_T(\tau),\qquad
 \sum\Delta_j^2=O_T(\tau^2),\qquad
 \sum\Delta_j=O_T(\sqrt{\tau}).
\end{equation}
The choice of the next node as observer and the resulting telescoping sum follow \cite[Lemma~5.13 and \S5.5]{LaM22}. Specifically, summing \(\Delta_j^2\le d_j^2-d_{j+1}^2+2\ell\tau d_{j+1}^2\) over \(1\le j\le N\le 1+T/\tau\) telescopes \(d_j^2-d_{j+1}^2\) to \(d_1^2-d_{N+1}^2\le M_T^2\tau^2\). This gives \(\sum_{j=1}^N \Delta_j^2\le d_1^2+2\ell\tau\sum_{j=1}^N d_{j+1}^2=O_T(\tau^2)\), and Cauchy--Schwarz over at most \(1+T/\tau\) terms yields \(\sum_{j=1}^N\Delta_j\le\sqrt{N\sum_{j=1}^N\Delta_j^2}=O_T(\sqrt\tau)\). These sums explain the form of the error in \eqref{e:static}. An error of order \(h^2+k^2\) per node sums to \(O_T(\tau)\), and an error of order \(\Delta\) to \(O_T(\sqrt\tau)\), whereas \(\sum d_j\) is only bounded, so an error linear in the step lengths would not vanish. The turn is a first-order quantity whose sum still tends to zero; this is why \eqref{e:static}, and \eqref{e:star} below, may contain \(C\Delta\). The Lipschitz bound on \(S\) makes the two boundary terms of order \(\tau\).

The same count shows when the choice of end matters. A Taylor remainder of either sign and size \(O(d_j^2)\) contributes \(O_T(\tau)\) to the chain sum, whereas a first-order slope jump (kink) of \(F_w\) contributes a term of order \(d_j\), which need not vanish as \(\tau\downarrow0\). Thus the choice of end is decisive precisely at kinks: cut-locus downward kinks (where \(F_w\) switches between competing shortest routes to \(w\)) can break the arrival test, while branching-ray upward kinks (with \(w\) in a third sector) can break the departure test. Convexity rules out the former and semiconcavity the latter, tying each classical theory to one end of the step. Section~\ref{s:split} assigns the two kinds of jump to the two parts of a split, and Theorem~\ref{t:taylor} exhibits both kinds, with failures of both tests, in every ball about the apex of the tetrahedral cone.

\section{A spatial split of the squared distance}\label{s:split}

This section proves the main criterion. A function \(G_w\) on the space defines an edge assignment for \eqref{e:static} by \(S_{pq}(w)=G_w(q)-G_w(p)\) for any two points \(p,q\in X\). Its consistency across adjacent nodes is automatic: at a node \(x\) the estimate concerns \(A_w(x)-A_w(a)+G_w(b)-G_w(x)\), and on the shared edge \(x\to b\) the second summand is completed at the next node by \(A_w(b)-A_w(x)\); after summation only the first and last edges need the Lipschitz bound. Theorem~\ref{t:split} gives conditions on \(F_w=A_w+G_w\) under which this assignment satisfies \eqref{e:static} with the credit of Lemma~\ref{l:euler-endpoint}. The criterion compares the two parts along successive geodesics and tests the residual slopes at their common endpoint. Its angle hypothesis is local: at \(x\) it pays for the two derivatives with the incoming pairing supplied by minimization. Theorem~\ref{t:chain-generation} derives the flow from the summed inequality alone, and Corollary~\ref{c:near-straight} relaxes the angle inequality on nearly straight steps. Decompositions of the squared distance have been used before. Rataj and Zaj\'{i}\v{c}ek obtain such a decomposition in graph coordinates for squared intrinsic distance on convex surfaces, with a convex part that is the same for every observer \cite[Proposition~3.3, Theorem~3.4 and the proof of Theorem~3.8]{RZ}. For Perelman's DC structure \cite{Per} and the calculus on Alexandrov spaces of curvature bounded below see \cite[Theorem~7.4]{AB}.

\begin{theorem}[Spatial split]\label{t:split}
Assume the standing hypotheses of Section~\ref{s:step}. Suppose that every \(x\in D\) is interior to a bounded closed patch \(K\) with the following property. For \(a,x,b,w\in D\cap K\) consider the following ambient geodesics, parametrized on \([0,1]\):
\begin{itemize}
\item Fix one backward geodesic \(\xi:x\to a\) for each pair \((x,a)\).
\item Let the forward arm \(\zeta:x\to b\) range over all admissible geodesics.
\item Let the observer arm \(\eta:x\to w\) range over all admissible geodesics.
\end{itemize}
The moving arms (the backward and forward arms \(\xi,\zeta\)) may be restricted to lengths \(h,k\le r_K\), where \(r_K>0\). All hypotheses along geodesics apply on the full geodesics, including portions outside \(K\).

For every observer \(w\) suppose there are functions \(A_w,G_w\) on \(X\) (called \emph{spatial}, because they depend on the point and not on the edge) and finite nonnegative constants \(L,K_A,K_G,C\), uniform on the patch, satisfying
\begin{align}
 &F_w=A_w+G_w,\qquad \Lip A_w,\ \Lip G_w\le L\quad\text{on }D\cap K\text{ and along each moving geodesic},\nonumber\\
 & A_w\text{ is }K_A\text{-semiconvex and }G_w\text{ is }K_G\text{-semiconcave on the moving geodesics},\tag{H}\label{e:H}\\
 &P(\xi,\eta)+P(\zeta,\eta)+D_\xi A_w+D_\zeta A_w\ge-C\Delta(\xi,\zeta).\tag{*}\label{e:star}
\end{align}
Then \(\phi\) generates a unique global \(\EVI_\lambda\) semigroup on \(\overline D\), with Lipschitz constant at time \(t\) bounded by \(e^{-\lambda t}\). As the uniform step tends to zero, every selection of exact steps, whenever attained, converges uniformly on bounded time intervals from each fixed \(x_0\in D\). This also holds for schemes of bounded relaxation in the sense of \cite[Definition~5.1]{MS}, recalled in the proof of Theorem~\ref{t:chain-generation}, and positive-relaxation steps exist at sufficiently small mesh. From finite initial slope the distance error of the exact schemes is \(O_T(\sqrt\tau)\).
\end{theorem}

In words: on each bounded patch, the half squared distance to every observer is the sum of a semiconvex part, tested on the incoming step, and a semiconcave part, tested on the outgoing step, with constants independent of the observer; and at every node the upward kink of the semiconvex part covers the failure of the angle condition, up to the turn. Note that \emph{both} functions \(A_w\) and \(G_w\) are allowed to depend on the observer \(w\)---and in general must, since both the upward kinks (at branching points seen from \(w\)) and the downward kinks (at cut loci of \(w\)) depend on \(w\); for example, on a product \(X_1\times X_2\) of a \(\CAT(0)\) space and a lower-curvature Alexandrov space one takes \(A_{(w_1,w_2)}(x_1,x_2)=\frac12 d_1^2(x_1,w_1)\) and \(G_{(w_1,w_2)}(x_1,x_2)=\frac12 d_2^2(x_2,w_2)\). (Geodesics of the product are pairs of geodesics; the pairings and \(\Delta^2\) are sums over the two factors because angles exist in both; the \(X_1\)-terms of \eqref{e:star} cancel arm by arm as in Remark~\ref{r:endpoints}(2); the \(X_2\)-terms satisfy the angle condition as in Remark~\ref{r:endpoints}(1); and \(\Delta_{X_2}\le\Delta\).) What must be independent of \(w\) are the quantitative constants \(L,K_A,K_G,C\) on each patch \(K\), because the proof of Theorem~\ref{t:chain-generation} tests one discrete solution against the nodes of another. When \(A_w\) can be chosen independent of \(w\), the split can be integrated against measures (Section~\ref{s:compact-complex}); in Hellinger--Kantorovich space, an explicit \(A_w\) depending on \(w\) only through total mass suffices (Section~\ref{s:hk}).

The three arms are treated differently. The backward arm may be fixed, since Lemma~\ref{l:euler-endpoint} holds for every minimizing geodesic from \(x\) to \(a\). The observer arm must be admissible because Lemma~\ref{l:euler-endpoint} is applied to it. The forward arm must be admissible as well, because the turn is controlled by applying Lemma~\ref{l:euler-endpoint} with the next node as observer, as before \eqref{e:sums}. Only the moving arms are short, because Euler steps are short; the observer is arbitrary in the patch.

Semiconvexity and semiconcavity are those of Section~\ref{s:step}: for a geodesic of length \(h\) parametrized on \([0,1]\), \(A_w(\gamma_t)+K_A h^2t^2/2\) is convex and \(G_w(\gamma_t)-K_Gh^2t^2/2\) is concave. The one-sided derivatives \(D_\xi,D_\zeta\) include the speeds. At zero turn on a geodesic through \(x\), \(D_\xi A_w+D_\zeta A_w\) is the jump of the derivative of \(A_w\) in the common time parametrization. Then \eqref{e:star} says that this upward jump is at least the deficit \(-[P(\xi,\eta)+P(\zeta,\eta)]\) of the angle condition. Where the angle condition holds, \eqref{e:star} allows \(A_w=0\). At a branching ray of a graph cone with the observer in a third sector, the deficit at zero turn is positive and proportional to the step length, so \(A_w\) must jump there (Section~\ref{s:graph}). The upper and lower second-order bounds in \eqref{e:H} apply along the entire steps.

\begin{remark}[Collapse to the two classical endpoints and the excess terms]\label{r:endpoints}
This remark compares the split argument with the two classical proofs. Both hypotheses \eqref{e:H}--\eqref{e:star} and the one-step proof below collapse at the two extremes, and extra terms appear when neither collapse occurs.
\begin{enumerate}
\item \emph{Lower-curvature endpoint (\(A_w\equiv0\), \(G_w=F_w\)).} The whole increment is charged to departure (\(S_{pq}(w)=F_w(q)-F_w(p)\)): condition \eqref{e:H} asks for semiconcavity of \(F_w\), and \eqref{e:star} reduces to the angle condition on the two pairings with the observer. Under the local angle condition of \cite[Definition~6(3)]{Sav}, Savar\'e's outgoing comparison is stated in \cite[Proposition~5.7, passage from (5.6) to (5.7)]{LaM22}. This gives the lower-curvature endpoint of the finite-chain argument.

\item \emph{\(\CAT(0)\) endpoint (\(A_w=F_w\), \(G_w\equiv0\)).} The whole increment is charged to arrival (\(S\equiv0\)). The \(\CAT(0)\) convexity inequality gives \eqref{e:H} with \(K_A=0\). \(\CAT(0)\) angle comparison and the first variation identity give cancellation on each arm in \eqref{e:star}, so \eqref{e:star} holds with \(C=0\) and no turn term \cite[II.3.1 and II.3.5--6]{BH}. The one-step estimate then reduces to the pure arrival test, which sums along the chain with neither boundary corrections nor turn errors. The associated \(\CAT(0)\) flow theory is due to \cite[Theorems~1.13 and~2.1]{May}, \cite{Jos} and \cite[Remark~4.0.2 and Theorem~4.0.4]{AGS}; Jost proved uniqueness of the convex resolvent and its resolvent identity \cite[\S1, Lemma~2 and Corollary~1]{Jos95} (see also \cite[\S3.1]{Jos97}).

\item \emph{The extra terms when there is no collapse (\(A_w\not\equiv0\) and \(G_w\not\equiv0\)).} On spaces such as the tetrahedral cone both pure endpoints fail in every apex ball (Theorem~\ref{t:taylor}), so both parts of \(F_w=A_w+G_w\) must be active. Relative to the \(\CAT(0)\) collapse, three extra terms appear, each with a geometric meaning and a contribution that vanishes in the limit:
\begin{itemize}
\item \emph{The boundary shift} \(S_{x_0x_1}(w)-S_{x_Nx_{N+1}}(w)=[G_w(x_1)-G_w(x_0)]-[G_w(x_{N+1})-G_w(x_N)]\), bounded by \(L(d_1+d_{N+1})\) in \eqref{e:chain}: because arrival sums \(A_w\) over \(x_0\to x_N\) while departure sums \(G_w\) over the one-step-shifted window \(x_1\to x_{N+1}\), the two telescoping windows miss each other by one edge at each end. The uniform Lipschitz bound \(\Lip G_w\le L\) makes this shift \(O(\tau)\).
\item \emph{The upward-kink compensation} \(D_\xi A_w+D_\zeta A_w\) in \eqref{e:star}: absent in the lower-curvature collapse and canceling arm-by-arm in the \(\CAT(0)\) collapse, this positive jump of \(A_w\) across branching points is the extra budget that absorbs the linear failure of the local angle sum \(P(\xi,\eta)+P(\zeta,\eta)\).
\item \emph{The turn error \(C\Delta(\xi,\zeta)\) and quadratic remainders \(\tfrac12(K_Ah^2+K_Gk^2)\)}: absent in \(\CAT(0)\) (where \(C=K_A=K_G=0\)), these record the non-zero curvature bounds of \(A_w,G_w\) and the imperfect angle cancellation away from straight steps. By \eqref{e:sums}, \(\sum(h_j^2+k_j^2)=O_T(\tau)\) and \(\sum\Delta_j=O_T(\sqrt\tau)\), so every excess term vanishes as \(\tau\downarrow0\).
\end{itemize}
\end{enumerate}
\end{remark}

\begin{proof}[Proof of Theorem~\ref{t:split}]
The proof adds two one-sided estimates at \(x\): convexity of \(A_w\) on the incoming arm and concavity of \(G_w\) on the outgoing arm. The thin-triangle comparison on the outgoing arm and then \eqref{e:star} convert the outgoing slope of \(G_w\) to the incoming pairing controlled by minimization.

\emph{The one-step inequality.} The scheme bounds the incoming pairing, while \eqref{e:star} also contains the outgoing pairing. Apply the thin-triangle comparisons of \cite[Lemmas~2.3--2.4, Euclidean comparison]{FOV} (see also \cite[6.7]{AKP} when the hinge angle exists) with the outgoing arm \(\zeta\) as moving path and the observer arm \(\eta\) as fixed path, at observer distance \(e\). Subtracting the derivative of \(A_w\) converts the outgoing term into the mixed estimate below. When \(k=0\) the moving path is constant, and when \(e=0\) the observed half square has zero initial derivative. The derivatives of both summands along moving geodesics exist by \eqref{e:H}. In all cases
\[
 D_\zeta G_w-D_\xi A_w-P(\xi,\eta)\le C\Delta(\xi,\zeta).
\]
The rest of the proof uses \eqref{e:star} only through this mixed inequality. The one-sided geodesic estimates give
\begin{align*}
 A_w(x)-A_w(a)&\le -D_\xi A_w+K_A h^2/2,\\
 G_w(b)-G_w(x)&\le D_\zeta G_w+K_G k^2/2.
\end{align*}
Adding them gives \eqref{e:static} with \(B=P(\xi,\eta)\) and \(S_{pq}(w)=G_w(q)-G_w(p)\). Thus, on every consecutive part of a chain inside the patch,
\begin{equation}\label{e:chain}
 F_w(x_N)-F_w(x_0)\le \sum_{j=1}^N P_j+
 L(d_1+d_{N+1})+
 \sum_{j=1}^N\big[C\Delta_j+(K_A d_j^2+K_Gd_{j+1}^2)/2\big].
\end{equation}
This is the hypothesis of Theorem~\ref{t:chain-generation} with \(\Lambda=L\), \(c=\max\{C,K_A/2,K_G/2\}\), \(\omega=0\) and the same cutoff \(r_K\). That theorem proves the assertions.
\end{proof}

\subsection{Generation from the finite-chain comparison}
Theorem~\ref{t:split} enters the rest of the argument only through the summed inequality \eqref{e:chain}. The following theorem takes such a summed inequality as its hypothesis and draws all conclusions from it. It is applied to the split in Theorem~\ref{t:split}, through its proof to the weakened angle inequality of Corollary~\ref{c:near-straight}, and to a correction independent of the observer in Theorem~\ref{t:compact-complex}. Theorem~\ref{t:arrival-generation} reuses its proof from inequality \eqref{e:block} onwards. It allows a first-order remainder \(d_j\omega(d_j)\) whose coefficient tends to zero: since \(\sum d_j\) is only bounded, an error \(c\,d_j\) per step would not vanish, whereas \(\sum d_j\omega(d_j)=O_T(\omega(M_T\tau))\). The applications in this paper use \(\omega=0\).
\begin{theorem}[Finite-chain comparison]\label{t:chain-generation}
Assume the standing hypotheses of Section~\ref{s:step}. Around each point of \(D\) suppose there is a bounded closed patch \(K\) containing it in its interior. Fix constants \(r_K>0\), \(\Lambda,c\ge0\), and a nondecreasing \(\omega:[0,r_K]\to[0,\infty)\) with \(\omega(h)\to\omega(0)=0\) as \(h\downarrow0\). For every \(N\ge1\), every list \(x_0,\ldots,x_{N+1}\in D\cap K\) and every \(w\in D\cap K\), assume the following inequality whenever \(d_j=d(x_{j-1},x_j)\le r_K\) for \(1\le j\le N+1\). Zero steps are allowed.
\begin{align*}
 F_w(x_N)-F_w(x_0)
 &\le \sum_{j=1}^N P_j+\Lambda(d_1+d_{N+1})\\
 &\quad+\sum_{j=1}^N\big[c(\Delta_j+d_j^2+d_{j+1}^2)+d_j\omega(d_j)\big].
\end{align*}
Here \(P_j=P(\xi_j,\eta_j)\) and \(\Delta_j=\Delta(\xi_j,\zeta_j)\). Fix one backward geodesic \(\xi_j:x_j\to x_{j-1}\) for each ordered pair. The forward geodesic \(\zeta_j:x_j\to x_{j+1}\) and the observer geodesic \(\eta_j:x_j\to w\) range over all admissible geodesics. These geodesics may leave \(K\). The data \(r_K,\Lambda,c,\omega\) depend only on the patch.
Then \(\phi\) generates a unique global \(\EVI_\lambda\) semigroup on \(\overline D\), with Lipschitz constant at most \(e^{-\lambda t}\) at time \(t\). From each fixed \(x_0\in D\), the relaxed schemes of \cite[Definition~5.1]{MS} with relaxation parameter at most a fixed \(\rho\ge0\) converge to the semigroup trajectory uniformly on bounded time intervals as the uniform mesh tends to zero. This includes every selection of exact steps whenever attained. Steps of positive relaxation exist at sufficiently small mesh. For finite initial slope the distance error is \(O_T(\sqrt\tau)\).
\end{theorem}
\begin{proof}

\emph{Plan.} Exact minimizers need not exist without local compactness, so we work with steps of relaxation at most \(\rho\ge0\). Positive-relaxation steps exist at sufficiently small mesh. Exact steps correspond to \(\rho=0\) whenever the minimum is attained. (i) Relaxed steps satisfy Lemma~\ref{l:euler-endpoint} up to a small error and, from finite initial slope, have length \(O(\tau)\) and summable turns. (ii) For one grid and one fixed observer, the summed inequality and Lemma~\ref{l:euler-endpoint} give a discrete integrated EVI \eqref{e:block}: the interior edge terms cancel, the step errors do not depend on the observer, and the two end edges cost \(O(\tau)\). (iii) Testing each of two grids against nodes of the other, with the observer frozen on time blocks of length \(\sqrt\delta\), gives a Cauchy estimate and a local limit satisfying the integrated \(\EVI_{-\ell}\); this is where the error in (ii) must be independent of the observer. (iv) Shortening an admissible geodesic to a distant observer extends the inequality to all observers and recovers the modulus \(\lambda\); contraction identifies local solutions, which are glued into a global semigroup. (v) Once the flow exists, comparing a single scheme with it gives the \(O_T(\sqrt\tau)\) error, sharper than the \(O(\delta^{1/4})\) distance between two grids obtained in (iii).

\emph{Relaxed steps.} If the relaxation of a step \(a\to x\) is bounded by \(\rho\), then \cite[Definition~5.1]{MS} gives
\[
 \Phi_\tau(a;x)\le\Phi_\tau(a;z)+\tfrac{\rho}{2}h\,d(x,z),\qquad
 \Phi_\tau(a;x)\le\phi(a)
\]
for every \(z\in X\), where \(h=d(a,x)\). Exact steps correspond to \(\rho=0\), and increasing \(\rho\) preserves the inequalities.
Complete sublevels and weak convexity give a positive Moreau--Yosida threshold, positive-relaxation steps and density of finite-slope points \cite[Definition~2.9 and Theorems~2.10 and~2.17]{MS}. Start at a point \(x_0\) of finite slope. The displayed relaxed minimality makes \(x\) an exact step for the energy \(z\mapsto\phi(z)+\rho h\,d(x,z)/2\). The added term is affine on each geodesic from \(x\), so Lemma~\ref{l:euler-endpoint} applies on the same admissible observer geodesic. The right side of \eqref{e:cap} gains at most \(\rho\tau h e/2\). For \((\ell+\rho)\tau\le1/2\), the descent and slope estimates of \cite[Lemma~5.3, (5.4b)--(5.4c)]{MS} at modulus \(-\ell\) give
\[
 \phi(x_{j-1})-\phi(x_j)\ge\left(\frac1\tau-\frac{\ell+\rho}{2}\right)d_j^2,\qquad
 (1-(\ell+\rho)\tau)\max\{d_j/\tau,\slope(x_j)\}\le\slope(x_{j-1}).
\]
Iteration of the slope estimate gives \(d_j\le M_T\tau\) for \(j\tau\le T+2\), with \(M_T=e^{2(\ell+\rho)(T+2)}\slope(x_0)\), uniformly in the choice of steps. Taking \(x_{j+1}\) as observer in the relaxed one-step inequality and applying the descent estimate to that next step gives
\[
 \Delta_j^2\le d_j^2-d_{j+1}^2
       +(2\ell+\rho)\tau d_{j+1}^2+\rho\tau d_jd_{j+1}.
\]
All three conclusions of \eqref{e:sums} follow. Fix the forward and backward directions once at each node, so these errors work simultaneously for all observers.

\emph{One grid against a fixed observer.} First localize at \(x_0\). Choose \(r>0\) with \(\overline B(x_0,2r)\subset K\). Choose \(0<t_*\le1\) and \(\delta_0>0\) so small that \(M_1(t_*+2\delta_0)\le r\) and \(M_1\delta_0\le r_K\). For every sufficiently small \(\tau\le\delta_0\), the step bound keeps all nodes through index \(\lceil t_*/\tau\rceil+1\) in \(\overline B(x_0,r)\).
More generally, fix a time horizon \(T\), take \(0<\tau\le1\) with \(M_T\tau\le r_K\), and fix \(w\in D\cap K\). Put \(U_\tau(t)=x_{\lceil t/\tau\rceil}\), with \(U_\tau(0)=x_0\). Given \(0\le t_0<t_1\le T\), set \(m=\lceil t_0/\tau\rceil\), \(n=\lceil t_1/\tau\rceil\), and assume \(x_m,\ldots,x_{n+1}\in K\). If \(m<n\), apply the finite-chain inequality to this list and bound its pairings by the relaxed one-step estimate. With \(D_0=\operatorname{diam}K\) this gives
\begin{align}
 F_w(U_\tau(t_1))-F_w(U_\tau(t_0))
 \le {}&\int_{t_0}^{t_1} [\phi(w)-\phi(U_\tau(t))+\ell F_w(U_\tau(t))]\,dt
 \nonumber\\[-2pt]&+c_w\tau+
 \sum_{\lceil t_0/\tau\rceil<j\le\lceil t_1/\tau\rceil}E_j .\label{e:block}
\end{align}
Here \(E_j=c(\Delta_j+d_j^2+d_{j+1}^2)+d_j\omega(d_j)+\rho\tau d_jD_0/2\) is independent of \(w\). Its sum is \(O_T(\sqrt\tau+\omega(M_T\tau))\) by \eqref{e:sums} and \(\sum d_j\le M_T(T+2)\). In the spatial case take \(E_j=C\Delta_j+(K_A d_j^2+K_Gd_{j+1}^2)/2+\rho\tau d_jD_0/2\).
The end edges cost at most \(2\Lambda M_T\tau\). Rounding the two integration endpoints costs at most twice the mesh times the supremum of the absolute integrand. This also covers \(m=n\), when the distance increment vanishes. We may therefore take
\[
 c_w=2\Lambda M_T+2\sup_{j:\,x_j\in K}\left|\phi(w)-\phi(x_j)+\ell F_w(x_j)\right|.
\]
Descent and \eqref{e:admissible} at the initial point bound the range of node energies in \(K\), for every grid from \(x_0\), by \(\Phi_0=D_0\slope(x_0)+\ell D_0^2/2\). If \(w\) is a node in \(K\) of a second grid from \(x_0\), then \(c_w\le2\Lambda M_T+2\Phi_0+\ell D_0^2\).

\emph{Two independent grids.} We compare grids as in \cite[\S4.1]{AGS} and \cite[\S5.5]{LaM22}, using the finite-chain inequality for each grid.
Take meshes \(\tau,\sigma\) with \(\delta=\max(\tau,\sigma)\le1\) and \(M_T\delta\le r_K\). Set \(\beta=\sqrt\delta\). Partition the interval into blocks of length \(\beta\), with a possibly shorter last block. Within a block the observer is frozen, which costs \(O(\beta)\) in total through the energy drops and the motion of the frozen observer; restarting at each block costs \(O(\delta)\) at its ends, \(O(\delta/\beta)\) in total. The choice \(\beta=\sqrt\delta\) balances the two. On a block \([t_0,t_1]\), test the first grid against \(U_\sigma(t_1)\) and the second against \(U_\tau(t_0)\). The intermediate distance cancels. By descent the energy integrals sum to at most \((t_1-t_0)[\phi(U_\tau(t_0))-\phi(U_\tau(t_1))]\). Each grid moves by at most \(M_T(|s-t|+\delta)\). Writing \(\mathcal Q(t)=d^2(U_\tau(t),U_\sigma(t))/2\), the \(D_0\)-Lipschitz bound for the half square in either entry bounds the sum of the distance integrands by \(2\ell\mathcal Q(t_0)+3\ell D_0M_T(\beta+\delta)\). Consequently
\begin{align*}
 \mathcal Q(t_1)&\le(1+2\ell(t_1-t_0))\mathcal Q(t_0)+e_{t_0,t_1},\\
 \sum_{\rm blocks}e_{t_0,t_1}&\le C_T\big(\sqrt\delta+\omega(M_T\delta)\big).
\end{align*}
The energy drops contribute at most \(\beta\Phi_0\), the two rounding errors are charged once per block, and disjoint index intervals charge each \(E_j\) once. We used \(\beta=\delta/\beta=\sqrt\delta\). Iterating costs at most \(e^{2\ell T}\). Applying the speed bound within each block gives
\[
 \sup_{0\le t\le T}d^2(U_\tau(t),U_\sigma(t))
 \le C_T\big(\sqrt\delta+\omega(M_T\delta)\big)
\]
whenever the nodes of both grids through time \(T\), including one extra successor on each grid, stay in \(K\). The constant depends only on \(T,\ell,\rho,\slope(x_0),D_0,\Lambda,c\). When \(\omega=0\), the distance between the grids on such an interval is \(O(\delta^{1/4})\).
On \([0,t_*]\) the localization above ensures this common patch for every sufficiently fine grid. Completeness and the speed bound give a common Lipschitz limit \(u\) in \(\overline B(x_0,r)\). Fatou's lemma, using the lower energy bound above, passes \eqref{e:block} to the integrated \(\EVI_{-\ell}\) against each \(w\in D\cap K\).

\emph{All observers and all times.} So far both grids have served as observers only inside one patch, and \eqref{e:block} carries the weaker modulus \(-\ell\) because Lemma~\ref{l:euler-endpoint} is used with it. Shortening the observer geodesic, with the trajectory fixed, removes both restrictions. We localize the observer along an admissible geodesic, as in \cite[Proposition~3.11]{MS}. At \(x=u(t)\), \(0\le t<t_*\), take an admissible geodesic to \(w\in D\) and set \(z=\gamma_\vartheta\), with \(0<\vartheta<1\) and \(\vartheta d(x,w)\le r\). Then \(z\in D\cap\overline B(x_0,2r)\subset D\cap K\). The triangle inequality and the scalar quadratic inequality give \(F_w(y)\le F_z(y)/\vartheta+(1-\vartheta)F_w(x)\), with equality at \(y=x\). Divide the local integrated inequality against \(z\) on \([t,t+s]\) by \(s\) and let \(s\downarrow0\). Lower semicontinuity of \(\phi\circ u\) at \(t\) and \eqref{e:admissible} at \(z\) give
\[
 D_t^+ F_w(u(t))\le\phi(w)-\phi(x)-\lambda F_w(x)+(\lambda+\ell)\vartheta F_w(x).
\]
Letting \(\vartheta\downarrow0\) yields \eqref{e:evi}. The proofs of the integral characterization, contraction, slope monotonicity and positive-time regularity in \cite[Theorems~3.3 and~3.5]{MS} apply on each finite interval under consideration. Thus local solutions from the same point agree on overlaps. If a finite maximal time existed, comparison with a positive time translate would bound the speed up to that time. The limit has finite energy by descent and lower semicontinuity, and finite slope by lower semicontinuity of the slope and its bound along the flow \cite[Proposition~2.16 and Theorem~3.5]{MS}. It lies in \(D\) and is interior to a patch. Restarting there and adding the two integral inequalities across the joining time extends the solution. Density and contraction extend the semigroup to \(\overline D\) \cite[Corollary~3.8]{MS}.

\emph{Comparison with the flow.} By \eqref{e:admissible} any two points of \(D\) are joined by an admissible geodesic inside \(D\), so \(D\) is a length space for the restricted distance; and the flow also solves \(\EVI_{-\ell}\). Put \(\varkappa=2\rho+3\ell\) and \(t_\tau=\tau\lceil t/\tau\rceil\). For \(4\varkappa\tau\le1\) and finite initial slope, the comparison with the flow in \cite[Corollary~5.6]{MS} gives
\[
 d(\mathsf S_tx_0,U_\tau(t))\le\big(\sqrt{\tau t_\tau}+t_\tau-t\big)e^{\varkappa t_\tau}\slope(x_0).
\]
This gives the \(O_T(\sqrt\tau)\) distance error. Exact steps satisfy \cite[Definition~5.1]{MS} with relaxation zero. At sufficiently small mesh, an exact finite prefix can be continued with any positive relaxation. When \(12\ell\tau<1\), letting the continuation relaxation decrease to zero gives the exact-step estimate on that prefix. For each fixed \(x_0\in D\), with \(\tau<1\) and \(4(2\rho+3\ell)\tau\le1\), \cite[Theorem~5.9]{MS} gives uniform convergence on bounded time intervals. The Moreau envelope \(\phi_\sigma(x_0)=\inf_{y\in X}\{\phi(y)+d^2(x_0,y)/(2\sigma)\}\) in that estimate tends to \(\phi(x_0)\) as its parameter \(\sigma\) tends to zero, by lower semicontinuity and the quadratic minorant.
\end{proof}

\begin{remark}[Other comparisons of two discrete solutions]
The proof above compares two grids through the finite-chain inequality. Other comparisons of two discrete solutions are known. For general costs, Aubin-Frankowski, Sodini and Stefanelli compare a grid with its dyadic refinements. Under their dissipativity hypothesis (Diss) and their Assumption~3.15 (strong cross-concavity and small-step attainment), their Cauchy estimate uses a decomposition into a nonnegative symmetric cost and a cost satisfying the triangle inequality \cite[Proposition~3.19]{AFSS}. Their EVI limit theorem assumes a lower bound for the energy and continuity of the cost in a compatible topology. It requires either Cauchy compatibility and this decomposition, or sequential compactness of sublevels, in which case a subsequence suffices \cite[Theorem~3.20]{AFSS}.
Cl\'ement tests two resolvents against each other under a discrete variational inequality which forces uniqueness of each minimum \cite[Preface, Remark~4.1, Lemma~4.1, (4.3) and Theorem~4.1]{Cle}. This is the zero-modulus case of his result with Desch \cite{CD}. Conger, Hoffmann and Savar\'e compare discrete solutions for dissipative bifunctions and obtain a square-root mesh bound from finite global slope \cite[Theorems~5.18--5.19]{CHS}.
\end{remark}

The constant \(C\) in \eqref{e:star} allows a deficit linear in the turn. The following corollary shows that this form is not essential: a deficit \(o(s)\) on short, nearly straight pairs of steps suffices, since the total length of the other pairs is controlled by their total turn. Section~\ref{s:limits} shows that the hypotheses of the corollary also fail in both limiting examples: on \(W_2(\mathbb H^2)\) because the corollary retains \eqref{e:H}, and on normed planes because the weakened angle hypothesis itself fails. Those obstructions are therefore not caused by the linear form of \eqref{e:star}.

\begin{corollary}[Nearly straight steps]\label{c:near-straight}
Under the standing hypotheses, retain the patches, geodesics and split \eqref{e:H} of Theorem~\ref{t:split}. Let \(s=h+k\), and let
\[
 R_w=\big[-P(\xi,\eta)-P(\zeta,\eta)-D_\xi A_w-D_\zeta A_w\big]_+ .
\]
In place of \eqref{e:star}, suppose that for each patch and each \(\varepsilon>0\) there exist \(r,\theta>0\) such that \(R_w\le\varepsilon s\) whenever \(0<s\le r\) and \(\Delta\le\theta s\), uniformly over the allowed geodesics and observers. Then all conclusions of Theorem~\ref{t:split} hold.
\end{corollary}
\emph{Idea of the proof.} Split the steps by their relative turn \(\Delta/(h+k)\). On nearly straight steps the assumed deficit is small per unit length. On the other steps the turn pays for the whole length, and the sum of the turns tends to zero. The angular threshold may depend on the prescribed error, which is why \(\tau\) tends to zero before \(\varepsilon\).

\begin{proof}
On each patch \(K\), the pairing and Lipschitz bounds give \(R_w\le B_Ks\), where \(D_0=\operatorname{diam}K\) and \(B_K=D_0+L\), also for stationary steps. The proof of \eqref{e:chain} admits \(R_w\) in place of \(C\Delta\). Fix the moving geodesics and let \(R_j\) be the supremum of this deficit over observers and observer geodesics at step \(j\). For relaxation bounded by \(\rho\), the error in \eqref{e:block} is \(E_j=R_j+(K_A d_j^2+K_Gd_{j+1}^2)/2+\rho\tau d_jD_0/2\). On grids from a finite-slope point with bounded relaxation, put \(s_j=d_j+d_{j+1}\). The estimates preceding \eqref{e:block} give \(\max_j s_j\le 2M_T\tau\), \(\sum_j s_j\le C_T\) and \(\sum_j\Delta_j\le C_T\sqrt\tau\). For \(2M_T\tau\le\min\{r,2r_K\}\),
\[
 \sum_j R_j
 \le \varepsilon\!\!\sum_{\Delta_j\le\theta s_j}\!\!s_j
       +\frac{B_K}{\theta}\!\!\sum_{\Delta_j>\theta s_j}\!\!\Delta_j
 \le C_T\bigl(\varepsilon+B_K\sqrt{\tau}/\theta\bigr).
\]
Let \(\tau\downarrow0\) and then \(\varepsilon\downarrow0\). The error tends to zero uniformly over the grids. Since the time blocks in the proof of Theorem~\ref{t:chain-generation} are disjoint, their total error charges each \(R_j\) at most once per grid. This gives the same Cauchy limit and integrated EVI. The comparison with that flow gives the finite-slope error bound.
\end{proof}

\section{Which scalar rules fail at a kink?}\label{s:scalar}
Section~\ref{s:split} charges to each edge the increment \(S_{pq}(w)=G_w(q)-G_w(p)\) of a function on the space. This section asks whether the second function can be avoided. A scalar rule charges a fraction of the observed increment to departure and the rest to arrival: \(S_{pq}(w)=\alpha_{pq}(w)H_{pq}\) with \(0\le\alpha_{pq}(w)\le1\); \(\alpha=0\) is the pure arrival rule and \(\alpha=1\) the pure departure rule. On the tetrahedral cone we test several natural classes of such rules, and two related bookkeepings, against the kinks of \(F_w\). The classes are constant weights, weights with a limit at the apex, kernels along the edge, rules depending on the midpoint, a rule that marks edges by their terminal direction, averages over curves between two minimizers, and fractional resolvents. In the main tests an observer that sees an upward kink forces the weight towards arrival, and an observer that sees a downward kink forces it towards departure, at the same place. Each class tested fails, in some cases only for a range of parameters; the precise scope is stated at the end of the section, and the classes that remain open are listed in Section~\ref{s:open}, item~\ref{i:scalar-open}. Section~\ref{s:oriented} also isolates a structural difference: the amounts of a scalar rule can depend on the path between two nodes, whereas increments of a function cannot. This section uses the tetrahedral cone and the energy of Theorem~\ref{t:taylor}, which are constructed in Section~\ref{s:graph}; what is needed is recalled in the paragraph on the test geometry below. The computations in this section are given in condensed form, and no later proof uses them.

A rule needs to work only on edges that can occur in a scheme, so a failure is the more convincing the closer its test edges are to Euler steps. We distinguish three tests of \eqref{e:static}. The \emph{static test} permits every admissible outgoing geodesic. The \emph{slope-filtered test} restricts the outgoing edge by \eqref{e:slopefilter}, an a priori estimate satisfied by every exact step (Section~\ref{s:scalar-slope}). In an \emph{exact-chain test} both edges are proximal steps. Each restriction reduces the class of tests; an edge that passes the slope filter need not be a proximal step. The obstructions below concern these inequalities and not the flow itself, which Theorems~\ref{t:taylor} and~\ref{t:split} give for the tetrahedral energy.

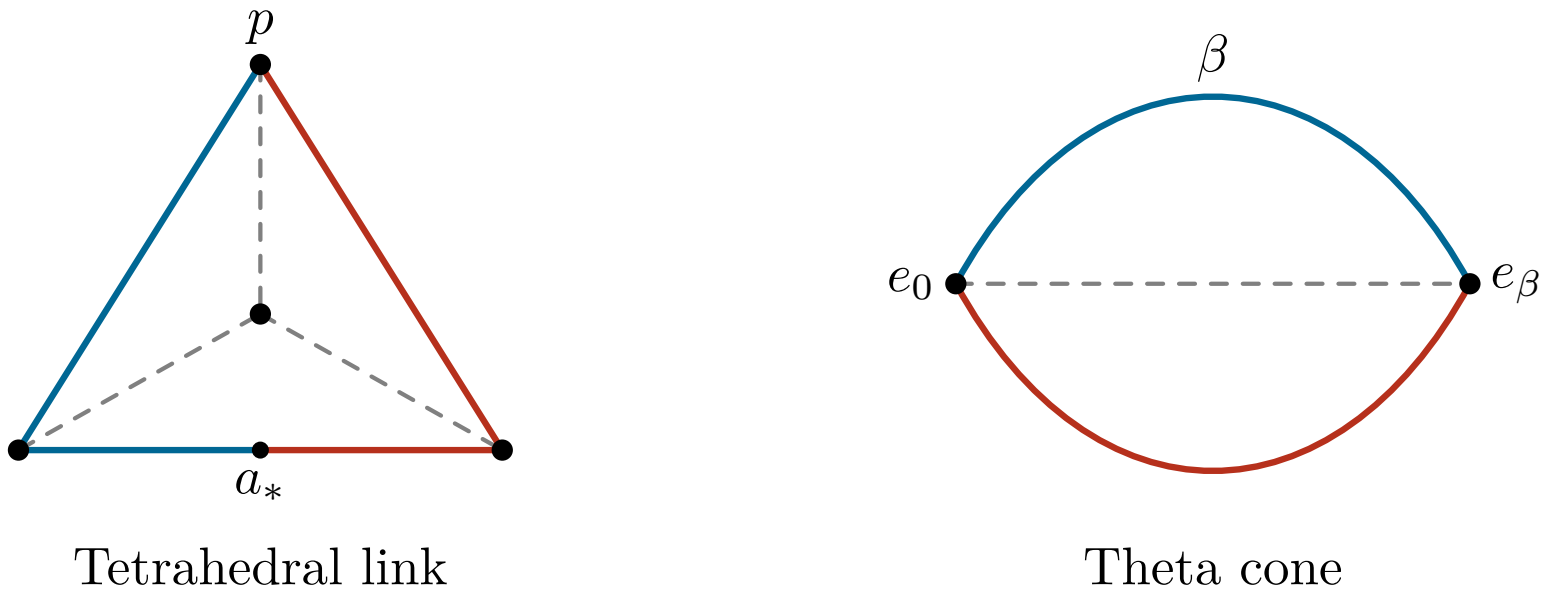
\begin{figure}[htbp]
\centering
\begin{tikzpicture}[x=1cm,y=1cm,font=\small,line cap=round,line join=round]
\begin{scope}[xshift=-3.3cm]
\coordinate (p) at (0,1.9); \coordinate (q) at (-1.6,-.65);
\coordinate (r) at (1.6,-.65); \coordinate (s) at (0,.25);
\draw[gray,dashed,thick] (p)--(s)--(q) (s)--(r);
\draw[MidnightBlue,very thick] (p)--(q)--(0,-.65);
\draw[BrickRed,very thick] (0,-.65)--(r)--(p);
\foreach \x in {p,q,r,s}{\fill (\x) circle (2pt);}
\fill (0,-.65) circle (1.6pt);
\node[above] at (p) {\(p\)}; \node[below] at (0,-.65) {\(a_*\)};
\node[below] at (0,-1.16) {Tetrahedral link};
\end{scope}
\begin{scope}[xshift=3cm]
\coordinate (a) at (-1.7,.45); \coordinate (b) at (1.7,.45);
\draw[MidnightBlue,very thick] (a) .. controls (-.8,2.1) and (.8,2.1) .. (b);
\draw[BrickRed,very thick] (a) .. controls (-.8,-1.2) and (.8,-1.2) .. (b);
\draw[gray,dashed,thick] (a)--(b);
\fill (a) circle (2pt); \fill (b) circle (2pt);
\node[left] at (a) {\(e_0\)}; \node[right] at (b) {\(e_\beta\)};
\node[above] at (0,1.65) {\(\beta\)};
\node[below] at (0,-1.16) {Theta cone};
\end{scope}
\end{tikzpicture}
\caption{The two coloured arcs from \(a_*\) to \(p\) on the triangular cycle have equal length \(3l/2\). Their cones contain the two proximal minimizers. The dashed tetrahedral edges are the added sectors on which the potential is extended. On the theta cone the third edge itself supplies the additional sector. The drawings record intrinsic adjacency.}\label{f:links}
\end{figure}

\paragraph{The test geometry.}
We use the tetrahedral cone and the energy of Theorem~\ref{t:taylor}, constructed in Section~\ref{s:graph}; the definitions are given at the start of that section, and we summarize here what is needed. The tetrahedral cone \(\Tcone\) is obtained by gluing six Euclidean sectors according to the six edges of the complete graph on four vertices. Every edge has length \(l=\arccos(-1/3)\) on the unit link. Choose a triangular cycle, a vertex \(p\) on it, and the midpoint \(a_*\) of the opposite edge. The two arcs from \(a_*\) to \(p\) each develop to a sector of angle \(\beta=3l/2\), with unit boundary vectors \(e_0=(1,0)\) and \(e=e_\beta=(\cos\beta,\sin\beta)\). In each sector the potential is
\[
 \phi(y)=\max\{C e_0\cdot y,-e\cdot y\},\qquad C=-2/\cos\beta.
\]
Prescribe a sufficiently high value \(H\) at unit radius on the fourth ray and extend linearly on the three added sectors, matching the old vertex values. Section~\ref{s:graph} proves convexity and the domination used below. Sending the fourth vertex to \(p\) gives a radius-preserving retraction onto the cone over the cycle, and folding its two sectors onto one planar sector is 1-Lipschitz. The extended potential dominates the folded one. Near the terminal ray \(p\), the two cycle sectors have energy \(-u\) and the extra sector has energy \(-u+ny\) in tangential and inward-normal coordinates \((u,y)\). We take \(H\) large enough for \(n\ge10\); this lets the steep crossings below pass the slope filter (see \eqref{e:cross}). This is the energy used unless a different coefficient is specified. The first test below also uses the theta cone of Figure~\ref{f:links}, in which three or more sectors of equal angle \(\beta\in(\pi/2,\pi)\) are glued directly along their two boundary rays.

The following terms are used throughout this section. The \emph{initial ray} is the ray of \(a_*\) and the \emph{terminal ray} is the ray of \(p\). The \emph{terminal affine region} is the part of a cycle sector near the terminal ray on which \(\phi(y)=-e\cdot y\). A \emph{flat book} is the local model of the cone near a point of positive radius on a branching ray: Euclidean half-planes, one for each incident sector, glued along their common boundary line (Section~\ref{s:graph}). The \emph{representatives} \(w^-\) and \(w^+\) of an observer \(w\) in the second cycle sector are its images when that sector is unfolded into the plane of the first across the initial and the terminal ray, respectively. The \emph{folded lower bound} is the planar bound \(\phi(y)+F_a(y)/t\ge-e\cdot\bar y+|\bar y-a|^2/(2t)\) for the proximal objective, where the anchor \(a\) lies in the first cycle sector and \(\bar y\) is the image of \(y\) under the retraction followed by the fold onto that sector; it holds because this map is \(1\)-Lipschitz and fixes \(a\), and the potential dominates the folded one.

\paragraph{What ordinary angles alone rule out.}
We begin with freely prescribed nodes, which show the mechanism of the later tests. An observer in a third sector sees an upward kink and forces the weights near it towards arrival; an observer with two shortest routes sees a downward kink and forces them towards departure; smooth observers forbid the weight to change between adjacent edges. On the full class of geometric edges an observer-independent rule with access to the whole oriented edge therefore fails if it uses the ordinary angle credit. The argument calibrates the same three edges, placed symmetrically across a branching ray, with four observers.
Because these nodes are prescribed and not produced by proximal steps, minimality gives no upper bounds on the initial-drop and joint credits, and the argument uses only the ordinary angle credit.

Take a point \(z\) at positive distance from the apex on a branching ray. In the tetrahedral link call its vertex \(p\) and fix a three-edge cycle through \(p\), whose edges have length \(l=\arccos(-1/3)\). The unit-speed line \(\gamma(t)\) crosses the ray normally at \(\gamma(0)=z\), from one incident cycle sector to the other. On the theta cone use the two original sectors. A fixed observer \(w_+\) at normal distance \(v>0\) in the third sector, with foot \(z\), gives \(F_{w_+}(\gamma(t))=(v+|t|)^2/2\) for small \(|t|\). The second observer \(w_-\) has radius \(s>0\) and lies on the ray opposite to \(p\): on the tetrahedron the ray of the midpoint of the opposite cycle edge, on the theta cone the ray of the other vertex. From its direction there are two shortest angular routes to \(p\) on the tetrahedron, of length \(\beta=3l/2<\pi\) (a detour through the fourth vertex is longer, since it replaces an edge of length \(l\) by two), and \(m\) such routes on the theta cone. Moving from \(z\) into either selected sector makes the route on that side the unique shortest one. Unfolding gives
\[
 F_{w_-}(\gamma(t))=F_{w_-}(z)-s\sin\beta\,|t|+t^2/2 .
\]
The two observers give opposite changes of slope at the same crossing.

We first show that smooth observers keep the weights of adjacent edges close. Take four nodes at \(t=-3h/2,-h/2,h/2,3h/2\), with consecutive weights \(u_1,u_2,u_3\). At each inner node the short arms are opposite. For either smooth calibrating observer \(\gamma(d)\), \(d=\pm q\) with \(q>0\) fixed and small, the ordinary credit is \(h(t-d)\). The incoming and outgoing increments are \(h(t-d)\mp h^2/2\). Substitution gives \((u_{j+1}-u_j)(t-d)\le O(h)\) for \(j=1,2\). The two choices of \(d\) imply \(|u_1-u_2|+|u_2-u_3|=O(h)\).

The two kinked observers now pull the weights at the two ends of this chain in opposite directions. At \(t=-h/2\), \(w_+\) gives incoming increment \(-vh-h^2\), central increment zero and credit \(-vh-h^2/2\). Hence \(u_1=O(h)\). At \(t=h/2\), \(w_-\) gives central increment zero, outgoing increment \(-s\sin\beta\,h+h^2\) and credit \(-s\sin\beta\,h+h^2/2\). Hence \(1-u_3=O(h)\). This contradicts the preceding bound as \(h\downarrow0\). The two inner nodes have unique observer geodesics in their respective tests. Choose \(z,w_\pm,\gamma(\pm q)\) inside the prescribed apex ball before shrinking \(h\).

\subsection{An exact arrival and a slope-admissible departure}\label{s:scalar-slope}

This subsection bounds the departure weight at the apex from both sides. The upper bound comes from an oblique crossing from a high sector into a low sector, which consists of an exact arrival followed by a slope-admissible departure. The lower bound comes from two exact steps inside a cycle sector. The two bounds, \(2/3\) and \(1\), are incompatible. The departure in the first test satisfies the a priori estimate \eqref{e:slopefilter} of exact steps, but the plane example below shows that the filter also admits edges that are not proximal steps.

For a proper lower semicontinuous weakly geodesically \(\lambda\)-convex energy \(\phi\), allow stationary edges and the oriented geodesics \(x\to b\) satisfying
\begin{equation}\label{e:slopefilter}
 \phi(x)-\phi(b)-\tfrac{\lambda}{2}d(x,b)^2\ \ge\ d(x,b)|\partial\phi|(b).
\end{equation}
Every exact proximal step of duration \(t>0\) satisfies \eqref{e:slopefilter} by \cite[Lemma~5.3, (5.4a--b)]{MS} at relaxation zero. The converse fails: for \(\phi(y)=|y|^2/2\) in the plane, \(x=(r,3r)\), \(b=(r,0)\), \(r>0\), satisfy \eqref{e:slopefilter} at the declared modulus zero, although no \(t>0\) gives \(x=(1+t)b\). At the stronger modulus 1 this pair fails \eqref{e:slopefilter}.

Write \(F_w=d^2(w,\cdot)/2\) and \(H_{pq}=F_w(q)-F_w(p)\). In \eqref{e:static}, the amount \(S_{pq}(w)\) is used at both ends of the same oriented edge. At an exact arrival \(a\to x\) of time \(t\), a necessary inequality for any of the three credits is
\begin{equation}\label{e:filteredtest}
 H_{ax}-S_{ax}(w)+S_{xb}(w)
 \le t[\phi(w)-\phi(x)+\ell F_w(x)]+C_K(\Delta+h^2+k^2).
\end{equation}
Here \(h=d(a,x)\), \(k=d(x,b)\), \(\Delta\) is the norm of the sum of the two outward velocities in a flat development, and the declared modulus is \(\lambda=-\ell\le0\). The three credits are the ordinary angle comparison of Lemma~\ref{l:euler-endpoint}, the energy-compatible initial distance drop~\cite[proof of Lemma~3.1]{OP} and the joint AGS comparison whenever available~\cite[Assumption~4.0.1 and Theorem~4.1.2(ii), (4.1.2)]{AGS}. We test \eqref{e:filteredtest} with an exact arrival and a departure satisfying \eqref{e:slopefilter}. Imposing \eqref{e:slopefilter} also on the arrival keeps every example below.

We begin with the upper bound and use the convex Lipschitz potential of Theorem~\ref{t:taylor}. Its terminal branching ray has three incident planar sectors. In coordinates \((u,y)\) along the ray and inward from it, the two cycle sectors have energy \(-u\) near the ray. The added sector has energy \(-u+ny\), where the choice of the value at the fourth vertex permits \(n\ge10\) (this inward slope is called \(h_p\) in Section~\ref{s:tetra}). Call these sectors low and high, respectively. From the ray itself a departure into a low sector with endpoint slope one must gain its entire length in the \(u\) coordinate to satisfy \eqref{e:slopefilter} at modulus zero. This forces radial descent.

Start instead in the high sector. The fraction \(\sigma\) fixes where the departing geodesic crosses the branching ray; it is chosen so that the slope filter still admits the crossing while the observer sees a first-order change of slope. For \(0<\sigma<1/2\), \(r>0\) and \(t/r\) small, take
\[
 a=(r-t,(1+\sigma)nt)_{\rm high},\qquad
 x=(r,\sigma nt)_{\rm high},\qquad
 b=(r+t,(1-\sigma)nt)_{\rm low\,1}.
\]
The two displacements in the unfolded sectors are \((t,-nt)\), so \(h=k=t\sqrt{1+n^2}\) and \(\Delta=0\). At \(x\) the initial direction is uniquely determined by the arrival and is steepest descent. At fraction \(\sigma\) the path reaches the branching ray and can enter either low sector. Each prescribed endpoint has a unique geodesic from \(a\).

The incoming objective has zero gradient at \(x\) in the high sector. It is convex on the local flat book, and every competitive point is within \(2t\operatorname{Lip}\phi\) of \(a\), inside that book for \(t/r\) small. Thus \(x\) minimizes over all of \(\mathbb T\). For \(\sigma=1/4\) the best low-sector point is \((r,0)\), with value \(-r+t/2+25n^2t/32\), whereas the value at \(x\) is \(-r+t/2+24n^2t/32\).

At \(b\) the slope is 1. At modulus zero, \eqref{e:slopefilter} for the crossing reads
\begin{equation}\label{e:cross}
 t(1+\sigma n^2)\ \ge\ t\sqrt{1+n^2}.
\end{equation}
For \(\sigma=1/4\) this is exactly \(n^2\ge8\). The departure is not itself a proximal step: the true proximal successor from \(x\) at time \(t\) is \((r+t,0)\), by minimizing in each sector. It has the same energy as \(b\) and a smaller penalty by \(n^2t(1-\sigma^2)/2\), and the common-time necessary estimate \(\phi(x)-\phi(b)\ge k^2/t\) fails. The time \(t'=k^2/(\phi(x)-\phi(b))\), at which the drop estimate is sharp, satisfies \(t<t'<t/\sigma\) and \eqref{e:cross} gives \(k/t'\ge|\partial\phi|(b)\). Thus a test requiring both a-priori estimates at a common time for the two edges poses a distinct question.

We now test the crossing against an observer in the second low sector. Fix an observer \(w=(r_w,v)_{\rm low\,2}\) in the terminal affine region, \(v>0\), and use the local abbreviation \(E=t(r-r_w)\). For points close in angle to the ray, the shortest route to \(w\) uses that ray, by the link distance formula. In particular these planar distance formulas are exact at every \(r>0\) when the endpoint angles are sufficiently small. Put \(\sigma=1/4\). Then
\[
 \begin{aligned}
 H_{ax}&=E-tnv-t^2/2-3n^2t^2/4,\\
 H_{xb}&=E+tnv/2+t^2/2+n^2t^2/4,\\
 t[\phi(w)-\phi(x)]&=E-n^2t^2/4 .
 \end{aligned}
\]
Pure departure \(S=H\) violates \eqref{e:filteredtest} to first order. If the two edge weights tend to the same \(\alpha\), the first-order excess over the zero-modulus credit is \(tnv(3\alpha/2-1)+o(t)\). Taking \(r=\sqrt t\) keeps the competitive points in the book and sends both edges to the apex \(o\). A scalar with a limit there must have \(\alpha_w(o)\le2/3\).

The opposite bound uses the same fixed observer on two exact steps. The two cycle sectors have angle \(\beta=3\arccos(-1/3)/2\), with unit boundary vectors \(e_0,e=e_\beta\). Their energy is \(\max(Ce_0\cdot y,-e\cdot y)\), \(C=-2/\cos\beta\). Set \(\epsilon=\sqrt3/2\), \(a'=h\epsilon e_0\), \(x'=a'+he\), \(b'=x'+he\) in sector 1. The folded affine lower bound is attained at both successive steps of time \(h\). Choose \(w\) in sector 2 at radius \(\rho\) and the angle of \(x'\), at angular distance \(\delta\) from the terminal ray. The outward observer representatives switch inside the incoming edge. Writing \(E'=h[\phi(w)-\phi(x')]\), the two increments are \(E'+2h\epsilon\rho\sin\beta\sin\delta-h^2/2\) and \(E'+h^2/2\). For weights with a common limit \(\alpha_w(o)\), \eqref{e:filteredtest} forces \(\alpha_w(o)\ge1\). If the weights lie in \([0,1]\), this forces equality. The lower bound alone contradicts \(2/3\).

At a weaker modulus the same argument works with an order of limits. Here \(v=\rho\sin\delta\), and the additional credit per unit time is \(O(\ell\rho^2)\), so the opposing bounds change by \(O(\ell\rho)\); for fixed \(\ell>0\) one therefore first chooses \(\rho\) small and then shrinks the steps. This excludes all constants, including observer-dependent ones, and all scalar weights with an apex limit for every small observer. It suffices that the rule have a limit for one witness \(w_\rho\) on this prescribed observer ray with sufficiently small \(\rho\). The two tests work on every apex ball.

\subsection{Sampling the edge and choosing its midpoint}\label{s:scalar-kernel}

A rule can also sample the observed increment along part of the edge. The two exact steps force a kernel to be close to one on the first three quarters of the edge, and the oblique crossing bounds its mass after the crossing point by one half; the two regions overlap. A rule depending on the midpoint is treated by matching the midpoint and length of an exact chain with those of a crossing.

A kernel \(0\le k_{h,w}\le1\) may depend on the edge length and the observer, with the same kernel at all positions and in all directions. Its assignment is
\[
 S_{pq}(w)=\int_0^1 k_{h,w}(z)(F_w\circ\gamma_{pq})'(z)\,dz .
\]
An indicator of \([0,\theta]\) samples the distance increment up to fraction \(\theta\) of the edge. Convex averages of such rules are also kernels. We first compute the switch in the two-exact-step example.

\textbf{Arrival.} Set \(\epsilon=\sqrt3/2\), \(q=\epsilon e_0+e\), \(\theta_*=\arg q\) and \(\delta=\beta-\theta_*\). Directly,
\[
 \epsilon\cos\beta=-5/6,\qquad \epsilon\sin\beta=\sqrt2/6,\qquad \tan\delta=\sqrt2.
\]
The point \(x=hq\) in sector 1 is an exact minimizer from \(a=h\epsilon e_0\) at time \(h\). Folding bounds the objective below by the planar objective for the affine function \(-e\cdot y\), which attains equality at \(x\) since \(\epsilon(C+\cos\beta)=29/30<1\). Continue by \(b=x+he\). This is a second exact step of time \(h\) by the same folded lower bound. Along this ray the affine margin increases, since \(-1-C\cos\beta=1\). Choose \(w=\rho e_{\theta_*}\) in sector 2, with \(\rho>0\) small. The nearest representative of \(w\) changes along \(a+zhe\) when its longitude reaches \(\delta\), at
\[
 z_*=\epsilon\sin\delta/\sin(\beta-\delta)=\epsilon^2=3/4 .
\]
Before that point, the representative is \(w^-=\rho e_{-\theta_*}\). Thereafter and on the entire outgoing edge it is \(w^+=\rho e_{\beta+\delta}\). Put \(D_0=e\cdot(w^+-w^-)=2\rho\sin\beta\sin(\beta-\delta)>0\) and in this calculation write \(E=h[\phi(w)-\phi(x)]\). The two derivatives of \(F_w\) along the parametrized edges are respectively \(E+hD_0\mathbf1_{[0,z_*)}+h^2(z-1)\) and \(E+h^2z\). Hence the left side of the test \eqref{e:filteredtest} is
\[
 E+hD_0\int_0^{3/4}(1-k_{h,w})\,dz+O(h^2).
\]
The two exact steps alone force \(\int_0^{3/4}(1-k_{h,w})\,dz=O(h/\rho+\ell\rho)\). Thus \(k_{h,w}\to1\) in \(L^1([0,3/4])\) at modulus zero for this fixed observer. At a fixed weaker modulus the estimate gives the same conclusion along \(\rho\to0,\ h/\rho\to0\) with the corresponding observers. Nonnegativity on the rest of the edge gives the total bound \(\bar k=\int_0^1 k_{h,w}\,dz\ge3/4-O(h/\rho+\ell\rho)\).

A family of longer exact-arrival tests extends the region on which the kernel is forced towards one beyond the first three quarters of the edge. Replace \(C\) by \(C'>-1/\cos\beta\), extend the energy to the other sectors as in Section~\ref{s:graph}, replacing \(C\) by \(C'\) in the conditions on the fourth-vertex height \(H\), and take \(\epsilon<(-1-C'\cos\beta)/(C'+\cos\beta)\). Choose the observer at angle \(\beta-\delta_w\) in the terminal affine region of sector 2. The switch is at \(z_*=\epsilon\sin\delta_w/\sin(\beta-\delta_w)\). As \(C'\to\infty\), one may take \(\epsilon\to-\cos\beta\) and \(\delta_w\uparrow\beta-\pi/2\) while keeping both endpoints and the observer in their prescribed affine regions. Then \(z_*\to\cos^2\beta=25/27\). For each \(c<25/27\) a fixed choice of energy and observer therefore forces convergence in \(L^1([0,c])\) at modulus zero. The choice can depend on \(c\).
These exact chains leave the fractions \(\theta\in[25/27,1]\) open.

To reach a contradiction we combine the exact arrival with the oblique crossing. Recall that the exact arrival forces \(\int_0^{3/4}(1-k_{h,w})\,dz=O(h/\rho+\ell\rho)\), by the switch calculation above. In the crossing the normal contribution to the derivative is \(-tnv\) throughout the incoming edge and up to fraction \(\sigma\) of the outgoing edge, then \(+tnv\). Substituting in \eqref{e:filteredtest} with \(t=h/\sqrt{1+n^2}\) forces \(\int_\sigma^1 k_{h,w}\,dz\le1/2+O(h/\rho+\ell\rho)\). Choose \(\sigma=1/8\), which satisfies \eqref{e:cross} for \(n^2\ge48\), and use the same \(h,w\) in both tests. The overlap \([1/8,3/4]\) has length \(5/8\). The two bounds contradict each other for small \(\rho\) and then small \(h/\rho\). The lower bound uses two exact steps. The outgoing edge in the upper bound satisfies \eqref{e:slopefilter} and differs from the proximal successor.

A midpoint rule has the form \(S_{pq}=u_h(M_{pq})H_{pq}\), \(0\le u_h\le1\), where \(M_{pq}\) is the midpoint of the edge; the field may be discontinuous but is independent of observer and direction. We bound its value from below on an exact chain and from above on a crossing with the same midpoint and length. In the exact arrival use instead
\[
 \epsilon=\frac{18\sqrt3}{35},\qquad
 A=1+\epsilon\cos\beta=\tfrac17,\qquad d_*=\epsilon\sin\beta=\tfrac{6\sqrt2}{35}.
\]
Here \(d_*\) is the normal coordinate of \(x'/h\) in low sector 1. The affine condition is \(\epsilon(C+\cos\beta)=174/175<1\). Choose the observer on the direction of \(x'\) in the other sector, so \(\tan\delta=d_*/A\). Continue by exact translations \(z_j=x'+jhe\), \(j\ge0\), with \(z_{-1}=a'\). At \(z_0\), the incoming and outgoing increments divided by \(h\) are respectively \(-\rho\cos\delta+2d_*\rho\sin\delta+O(h)\) and \(-\rho\cos\delta+O(h)\). Both are negative. The bound \(0\le u_h\le1\) is used at \(z_0\). Since the incoming increment is negative, the smallest incoming contribution uses incoming weight zero, so \eqref{e:filteredtest} forces the outgoing weight to be at least \(2d_*^2/A-O(h/\rho+\ell\rho)\).

Along the chain this lower bound is carried forward with a small loss. At the later nodes the increments equal \(E_j\mp h^2/2\), where \(E_j=h[e\cdot z_j-\rho\cos\delta]\). For \(jh=o(\rho)\), the outgoing weight can decrease by at most \(O(h/\rho+\ell\rho)\) per node. Set \(\rho=h^{1/3}\), \(N=\lfloor h^{-1/6}\rfloor\). On \(z_Nz_{N+1}\) the resulting lower bound is \(144/175-o(1)\). Its midpoint in low sector 1 has height \(d_*h\) and tangential coordinate \((N+A+1/2)h\). The value \(\epsilon=18\sqrt3/35\) keeps \(x'\) in the affine region and raises the lower bound for the outgoing weight from \(2/3\), its value at \(\epsilon=\sqrt3/2\), to \(144/175\), above the bound \(0.68\) from the crossing below. The scales \(\rho=h^{1/3}\) and \(N=\lfloor h^{-1/6}\rfloor\) keep the accumulated loss \(N(h/\rho+\ell\rho)\) small and \(Nh=o(\rho)\), while \(h/r\to0\) at the matched midpoint.

Match this midpoint by taking the high-to-low crossing of length \(h=t\sqrt{1+n^2}\) with
\[
 \sigma=\tfrac12-d_*\sqrt{1+n^2}/n,\qquad r=(N+A+1/2)h-t/2.
\]
Then \(1/4<\sigma<0.26\) and \eqref{e:cross} holds for \(n\ge10\). At time \(1/2\) the height is \((1/2-\sigma)nt=d_*h\). Let \(u_i,u_o\) be the weights of the incoming and outgoing crossing edges. Use the two ray observers at tangential coordinates \(r\pm q\) and then a low-sector-2 observer \((r,v)\), with \(q,v\) small fixed fractions of \(r\). For the ray observers both increments are \(\mp tq+O(h^2)\), as is the zero-modulus cap. Hence \(|u_i-u_o|=O(h/q+\ell q)\). For the normal observer the increments are \(-tnv+O(h^2)\) and \((1-2\sigma)tnv+O(h^2)\), with cap \(O(h^2+\ell tv^2)\). Thus \(u_i+(1-2\sigma)u_o\le1+O(h/v+\ell v)\). Since \(h/r\to0\), this gives \(u_o\le1/(2-2\sigma)+o(1)<0.68+o(1)\), contradicting the lower bound on the same midpoint and length.
The lower bound again uses exact steps only, while the upper bound uses a slope-filtered crossing.

\subsection{An oriented terminal direction}\label{s:oriented}

A rule that uses the terminal direction of an edge escapes the preceding midpoint comparison: it can separate the arrivals that need departure weight from those that need arrival weight. The following marking does so for the tests above. It is not the increment of a function, since its amounts depend on the path between two nodes, and it violates \eqref{e:filteredtest} at a ridge inside a sector, away from all branching.

Consider the observer-independent rule that marks an edge ending in a low affine sector when its forward terminal velocity is parallel to \(+e\). Set \(S_{pq}=H_{pq}\) on marked edges and zero elsewhere. The rule uses only the space, the energy and the oriented geodesic. At a low interior point, the slope is 1. The descending slope is at least 1 everywhere by convexity along geodesics to \(Re\), where \(\phi(Re)=-R\), and by letting \(R\to\infty\). Thus \eqref{e:slopefilter} at modulus zero forces every departure from a low interior point to attain unit drop along its entire length. It starts along \(+e\). The marking distinguishes the double-exact arrival above from the oblique high-to-low crossing.

Two paths of edges satisfying \eqref{e:slopefilter} give different sums for this marking. In the terminal flat book put \(y_1=(r,y)_{\rm high}\), \(y_2=(r,y)_{\rm low}\) and \(y_3=(r+d,y)_{\rm low}\), \(0<y,d\ll r\). The drops \(ny\), \(ny+d\) on the two high-to-low edges cover their lengths \(2y,\sqrt{4y^2+d^2}\). Both edges are unmarked. The axial \(y_2\to y_3\) passes at equality and is marked. For observer \(y_2\), the direct path \(y_1\to y_3\) carries zero, while \(y_1\to y_2\to y_3\) carries \(d^2/2\). A spatial potential difference \(G_w(q)-G_w(p)\) would give equal sums, so this marking cannot represent the \(G_w\) part of a spatial split on the filtered edges. Its amounts still cancel at adjacent nodes of a single chain because both nodes use the same oriented edge. The ridge test below establishes failure of \eqref{e:filteredtest}.

The marking fails at the interior ridge between the two affine pieces in a cycle sector. This also applies if a ridge endpoint is marked precisely when its forward terminal velocity is the steepest-descent direction there. Choose a nonapical ridge point \(x\) in a planar sector. Such points exist because the vector \(D=Ce_0+e\) (the letter \(D\) has this meaning in this paragraph only) has opposite signs of its pairing with the two rays bordering the terminal cycle sector. The ridge is the line \(D\cdot x=0\) there. With \(0<\delta<1\), set \(g_\delta=-e+\delta D\), \(a=x+tg_\delta\), \(b=x+te\). The subgradients at \(x\) form the segment from \(-e\) to \(Ce_0\); its unique vector of least norm is \(-e\), since \((-e)\cdot D=1\). Each step is exact at time \(t\). Indeed \(g_\delta\in\partial\phi(x)\) and \(-e\in\partial\phi(b)\), and the Lipschitz bound confines competitors to this planar chart. The incoming velocity is oblique and the outgoing velocity is axial.

Choose a nearby ridge observer \(w\) with \(q=-e\cdot(w-x)>0\), possible since \(D,e\) are linearly independent. Then
\[
 H_{ax}=tq-\tfrac12t^2|g_\delta|^2,\quad H_{xb}=tq+\tfrac12t^2,\quad
 t[\phi(w)-\phi(x)]=tq,\quad \Delta=t\delta |D|.
\]
The marking counts both increments in \eqref{e:filteredtest}. Fix the proposed constant \(C_K\) first. Take \(|w-x|\) small enough that \(\ell|w-x|^2/2<q/2\), then choose \(0<\delta<1\) so \(C_K\delta|D|<q/4\). The excess after the modulus and turn allowances is at least \(tq/4-O(t^2)\), which violates \eqref{e:filteredtest} for sufficiently small \(t\). Thus this specific oriented rule fails even with a common time and two exact steps. An arbitrary oriented weight could assign values close to one to the slightly oblique arrivals.

\subsection{Averaging curves between two minimizers}\label{s:averaging}
The joint comparison needs one curve between the two minimizers along which \eqref{e:ags} holds, and two minimizers exclude it. One might hope that a random family of curves, as for generalized geodesics in Wasserstein space, satisfies the comparison on average. The barrier below measures the convexity that any such family loses, in terms of its mean action.

For the parameters \(\epsilon=\sqrt3/2\), \(C=-2/\cos\beta\), use the same arrival step \(a\to x\) at time \(h\) and let \(x_+,x_-\) be its two minimizing choices, one in each cycle sector. Set \(Q(y)=\phi(y)+F_a(y)/h\), \(Q_*=\min Q\), \(D=d(x_+,x_-)=2h\epsilon\sin\beta\), and \(d_*=D/2\); in the rest of this subsection \(D\) denotes this distance. Every continuous curve joining the two minimizers reaches a point with \(Q-Q_*\ge D^2/(8h)\).

Indeed, on the cycle cone give the distance to the union of the initial and terminal rays opposite signs on the two open sectors. Compose this function with the retraction of \(\mathbb T\) to the cycle to obtain \(U\). This function is 1-Lipschitz since a path changing sectors crosses their boundary. Its endpoint values are \(\pm d_*\). Completing the square in the folded planar lower bound for \(Q\), and using the Lipschitz bound for distance to the sector boundary, gives
\[
 2h(Q(y)-Q_*)\ge(d_*-|U(y)|)_+^2 .
\]
A continuous path crosses \(U=0\), so every connecting curve rises above \(Q_*\) by at least \(D^2/(8h)\) somewhere. By contrast, at any interior interpolation time AGS \eqref{e:ags} with \(1/h+\lambda>0\) would force a value strictly below \(Q_*\)~\cite[Assumption~4.0.1, (4.0.10)]{AGS}. The ordinary geodesic \(\sigma\) attains the stated barrier. It crosses the terminal ray normally and \(\phi\) is constant along it. In fact
\[
 Q(\sigma_t)-Q_*=\frac{D^2}{2h}\min(t,1-t)^2 .
\]

We now measure how far a random family of connecting curves must stay from the joint comparison. Consider a probability law of absolutely continuous paths from \(x_+\) to \(x_-\). The action of a path is \(\int_0^1|\dot\gamma_t|^2\,dt\). Suppose its mean is at most \(\kappa D^2\). The endpoint distance forces \(\kappa\ge1\). Require
\[
 \mathbb E Q(\gamma_t)-Q_*\le \eta\,t(1-t)\frac{D^2}{2h}\qquad(0\le t\le1).
\]
Even zero defect is impossible at finite action. More precisely, \(\eta\ge3/(8\kappa)\). For each path the variation of a primitive of \((d_*-|u|)_+\) gives
\[
 \int_0^1(d_*-|U(\gamma_t)|)_+|\dot\gamma_t|\,dt
 \ge \int_{-d_*}^{d_*}(d_*-|u|)\,du=d_*^2 .
\]
Cauchy--Schwarz in time and probability gives \(\int_0^1\mathbb E(Q-Q_*)\,dt\ge D^2/(32\kappa h)\). Integrating the required upper bound proves the claim. At \(\kappa=1\), equality in the endpoint action bound forces \(U\circ\gamma\) to traverse the whole signed interval at constant speed almost surely. All paths cross \(U=0\) at time \(1/2\). The ordinary geodesic then shows that the least \(\eta\) equals 1.

For \(\kappa\ge4\), let each particle wait a time uniform on \([1/4,1/2]\), traverse \(\sigma\) in time \(1/\kappa\), then wait at its endpoint. The action is \(\kappa D^2\), and \(\phi\) stays constant on each realization. The mean excess, in units of \(D^2/(2h)\), is at most \((4/\kappa)\int_0^1\min(t,1-t)^2\,dt=1/(3\kappa)\), supported in \([1/4,3/4]\). Thus \(\eta=16/(9\kappa)\) suffices. The optimal defect for \(1<\kappa<4\) and the sharp constant between \(3/(8\kappa)\) and \(16/(9\kappa)\) for \(\kappa\ge4\) are open. Since \(D\) is proportional to \(h\), the barrier in \(hQ\) is of order \(h^2\). Whether an action bound can be part of a sufficient EVI criterion combining the two endpoint mechanisms remains open.

\paragraph{Fractional time steps.}
Another bookkeeping compares resolvents at a fraction \(\theta\) of the step instead of splitting the edge. It fails for all fractions below an explicit threshold. Write \(J_\tau(y)\) for a selected minimizer of \(\phi+F_y/\tau\). For two exact steps of the same size \(h\) and a fixed selection, the proposed test is
\[
 F_w(J_{\theta h}(x))-F_w(J_{\theta h}(a))\le B(a,x;w)+C_K(\Delta+h^2).
\]
Its left side telescopes along the chain. Use the energy of the longer arrival tests (write \(C\) for the adjustable coefficient \(C'\)). Take \(C>-1/\cos\beta\) and \(0<\epsilon<\epsilon_{\max}=(-1-C\cos\beta)/(C+\cos\beta)\). Choose the observer in the terminal affine region of sector 2 at longitude \(\beta-\delta_w\), with \(0<\delta_w<\beta-\pi/2\), so the second sample sees \(w^+\). For \(0<\theta<\epsilon/C\), completing squares in the folded affine lower bounds gives
\[
 J_{\theta h}(a)=(\epsilon-C\theta)h e_0,\qquad J_{\theta h}(x)=x+\theta h e .
\]
The lower bounds are attained where their respective affine pieces are active; for the second point use the sector containing \(x\), on which equality in the distance lower bound is attained. The two samples see the representatives \(w^-,w^+\) respectively. With \(w\) at angle \(\beta-\delta_w\) in the opposite low sector, the excess over the zero-modulus energy cap, divided by \(h\rho\), equals
\[
 2\sin\beta\,(\epsilon-C\theta)\sin\delta_w+
 \theta\big[(-C\cos\beta-1)\cos\delta_w+C\sin\beta\sin\delta_w\big]+O(h/\rho).
\]
Both displayed contributions are positive. At a fixed weaker modulus the cap changes by \(O(\ell\rho)\) in these units. Choosing \(\epsilon>C\theta\) shows failure for each \(\theta<\epsilon_{\max}/C\), with larger fractions unresolved by this construction.

\paragraph{Scope of the tests.}
On every apex ball, each choice of a fixed weaker modulus is covered, for each of the three credits when available. The slope-filtered tests exclude pure departure, every constant scalar weight, and weights having an apex limit for a sufficiently small witnessing observer on the specified ray. They also exclude kernels depending only on length and observer, and observer-independent weights depending only on midpoint and length.
On exact chains, pure arrival fails. Across the family of potentials with adjustable \(C'\), every sampling fraction \(\theta<25/27\) fails for some fixed member. For each coefficient \(C\) above the fractional resolvent fails for \(\theta<\epsilon_{\max}/C\). Tied minimizers obstruct convexity of the penalized objective, and two exact steps of common duration exclude the stated terminal-direction marking. The remaining classes are listed in Section~\ref{s:open}, item~\ref{i:scalar-open}.

\part{Extensions}\label{part:extensions}
\section{The tetrahedral cone and the geometry of graph links}\label{s:graph}

This section constructs the example that motivates the paper and the split on every graph cone. On the tetrahedral cone the arrival test, the departure test and the joint comparison all fail near the apex (Sections~\ref{s:theta} and~\ref{s:tetra}). Nevertheless every cone over a finite metric graph admits the split (Section~\ref{s:graph-formula}), so Theorem~\ref{t:split} applies to all such cones. Section~\ref{s:link} records which classical comparisons survive for a given link; no later proof uses it.

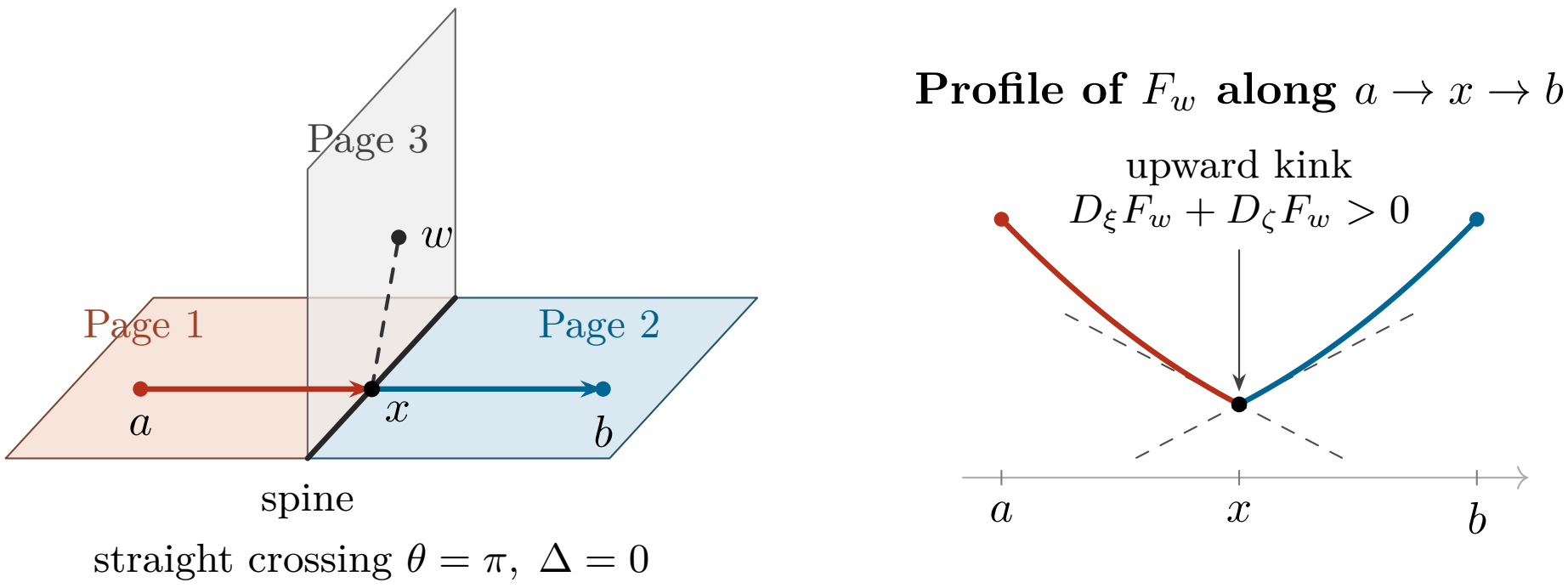
\begin{figure}[htbp]
\centering
\begin{tikzpicture}[x=1cm,y=1cm,font=\small,line cap=round,line join=round]
\begin{scope}[xshift=0cm]
  \coordinate (S0) at (2.85,0.30);
  \coordinate (S1) at (4.00,1.55);
  \coordinate (P1a) at (0.50,0.30);
  \coordinate (P1b) at (1.65,1.55);
  \coordinate (P2a) at (5.20,0.30);
  \coordinate (P2b) at (6.35,1.55);
  \coordinate (P3a) at (2.85,2.55);
  \coordinate (P3b) at (4.00,3.80);
  \coordinate (x) at (3.35,0.84);
  \coordinate (a) at (1.55,0.84);
  \coordinate (b) at (5.15,0.84);
  \coordinate (w) at (3.56,2.02);

  \fill[BrickRed!10] (S0) -- (S1) -- (P1b) -- (P1a) -- cycle;
  \draw[BrickRed!55!black,thin] (S0) -- (P1a) -- (P1b) -- (S1);
  \fill[MidnightBlue!10] (S0) -- (S1) -- (P2b) -- (P2a) -- cycle;
  \draw[MidnightBlue!55!black,thin] (S0) -- (P2a) -- (P2b) -- (S1);

  \fill[gray!15,fill opacity=0.72] (S0) -- (S1) -- (P3b) -- (P3a) -- cycle;
  \draw[black!60,thin] (S0) -- (P3a) -- (P3b) -- (S1);

  \draw[black!85,very thick] (S0) -- (S1);
  \node[font=\footnotesize,anchor=north] at (2.85,0.23) {spine};

  \draw[BrickRed,very thick,-{Stealth[length=5pt]}] (a) -- (x);
  \draw[MidnightBlue,very thick,-{Stealth[length=5pt]}] (x) -- (b);
  \draw[black!80,dashed,thick] (x) -- (w);
  \fill[BrickRed] (a) circle (1.7pt) node[below=2pt,text=black] {\(a\)};
  \fill (x) circle (1.8pt) node[below right=-1pt,text=black] {\(x\)};
  \fill[MidnightBlue] (b) circle (1.7pt) node[below=2pt,text=black] {\(b\)};
  \fill[black!85] (w) circle (1.7pt) node[right=1pt,text=black] {\(w\)};

  \node[font=\footnotesize,text=BrickRed!80!black] at (1.58,1.32) {Page 1};
  \node[font=\footnotesize,text=MidnightBlue!85!black] at (5.12,1.32) {Page 2};
  \node[font=\footnotesize,text=black!75] at (3.32,2.76) {Page 3};
  \node[font=\footnotesize] at (3.35,-0.50) {straight crossing \(\theta=\pi,\;\Delta=0\)};
\end{scope}
\begin{scope}[xshift=7.8cm]
  \node[font=\small\bfseries] at (2.30,3.15) {Profile of \(F_w\) along \(a\to x\to b\)};
  \draw[gray!65,thin,->] (0.15,0.15) -- (4.55,0.15);
  \draw[black!70,dashed] (0.95,1.422) -- (3.10,0.304);
  \draw[black!70,dashed] (1.50,0.304) -- (3.65,1.422);
  \draw[BrickRed,very thick] plot[domain=-1.85:0,variable=\u,samples=25]
    ({2.30+\u},{0.72+0.52*abs(\u)+0.14*\u*\u});
  \draw[MidnightBlue,very thick] plot[domain=0:1.85,variable=\u,samples=25]
    ({2.30+\u},{0.72+0.52*abs(\u)+0.14*\u*\u});
  \fill[BrickRed] (0.45,2.161) circle (1.65pt);
  \fill (2.30,0.72) circle (1.75pt);
  \fill[MidnightBlue] (4.15,2.161) circle (1.65pt);
  \foreach \pos/\lab in {0.45/a,2.30/x,4.15/b}
    \draw[gray] (\pos,0.205) -- (\pos,0.095) node[below,black] {\(\lab\)};
  \node[font=\footnotesize,align=center] (kink) at (2.30,2.38) {upward kink\\[-1pt]\(D_\xi F_w+D_\zeta F_w>0\)};
  \draw[-{Stealth[length=4pt]},black!75,thin] (kink.south) -- (2.30,0.82);
\end{scope}
\end{tikzpicture}
\caption{Three-page open book near a positive-radius point of a branching ray (the spine). Left: a straight constant-speed crossing \(a\to x\to b\) moves from Page~1 across the spine \(x\) into Page~2 while the observer \(w\) sits in Page~3. Right: along \(a\to x\to b\), distance to \(w\) increases on leaving the spine into either Page~1 or Page~2, creating an upward kink in \(F_w\) at \(x\).}\label{f:open-book}
\end{figure}

A \emph{finite connected metric graph} \(\Gamma\) is a finite connected one-dimensional cell complex whose edges \(e\) are isometric to compact intervals \([0,|e|]\) of positive length \(|e|>0\), equipped with its shortest-path length metric \(d_\Gamma\); its \emph{girth} \(g(\Gamma)\) is the length of a shortest embedded closed cycle in \(\Gamma\) (with \(g(\Gamma)=+\infty\) if \(\Gamma\) is a tree). The \emph{Euclidean cone} over \(\Gamma\) is the quotient space \(C(\Gamma):=([0,\infty)\times\Gamma)/(\{0\}\times\Gamma)\), whose collapsed vertex \(o:=[\{0\}\times\Gamma]\) is the \emph{apex}, equipped with the cone metric \cite[\S11C]{AKP}
\[
 d^2((r,\theta),(s,\alpha))=r^2+s^2-2rs\cos\bigl(\min\{\pi,d_\Gamma(\theta,\alpha)\}\bigr).
\]
We call \(\Gamma\) the \emph{link} of \(C(\Gamma)\) at \(o\), and \(g(\Gamma)\) its \emph{link girth}. A shortest angular route of length less than \(\pi\) develops the joining cone geodesic as a straight segment of a planar sector. For angular distance at least \(\pi\) the joining geodesic passes through \(o\) \cite[Proposition~I.5.10]{BH}. A \emph{vertex ray} (or \emph{branching ray} when vertex degree is at least three) is the cone \([0,\infty)\times\{v\}\) over a vertex \(v\in\Gamma\). Near any positive-radius point on a branching ray of degree \(m\ge 3\), the cone is locally isometric to an \emph{open book} (or \emph{flat book}): \(m\) flat Euclidean half-planes (the \emph{pages}) glued isometrically along their common boundary line (the \emph{spine}, formed by the branching ray; Figure~\ref{f:open-book}). The cone over an edge of \(\Gamma\) is called a \emph{sector}; near a branching ray the incident sectors are the pages of the local book. Two concrete graph cones appear throughout: the \emph{tetrahedral soap-film cone} \(\Tcone\) is \(C(\Gamma)\) where \(\Gamma=K_4\) is the complete graph on four vertices with all six edges of length \(l=\arccos(-1/3)\) (the central angle between vertices of a regular tetrahedron in \(\mathbb R^3\), giving four branching rays and six flat sectors meeting at \(120^\circ\)); and the \emph{theta cone} is \(C(\Gamma)\) where \(\Gamma\) has two vertices joined by \(m\ge3\) parallel edges of common length \(\beta\in(\pi/2,\pi)\).

\begin{theorem}\label{t:taylor}
On the tetrahedral soap-film cone of Plateau's laws and on the theta cone (the cone over \(m\ge3\) parallel edges of common length \(\pi/2<\beta<\pi\)), there is an everywhere-finite Lipschitz convex energy with the following properties. For every \(\ell\ge0\) and every ball about the apex there are an observer \(w\) in the ball, a constant \(c>0\) and, for all sufficiently small \(\tau>0\), two configurations inside the ball, both at zero turn:
\begin{enumerate}
\item[(a)] \emph{(arrival)} an exact step \(a\to x\) with \(F_w(x)-F_w(a)\ge\tau[\phi(w)-\phi(x)+\ell F_w(x)]+c\tau\). Hence \eqref{e:static} with \(S\equiv0\) fails, for every constant \(C\), for every quantity \(B\) obeying \eqref{e:cap}, in particular for the angle credit and the initial-drop credit, and the joint comparison \eqref{e:ags} with modulus \(-\ell\) holds along no curve from \(x\) to \(w\);
\item[(b)] \emph{(departure)} an exact step \(a_0\to x_0\) onto a branching ray and a point \(b_0\) on its straight continuation with \(F_w(b_0)-F_w(x_0)\ge\tau[\phi(w)-\phi(x_0)+\ell F_w(x_0)]+c\tau\). Hence \eqref{e:static} with \(S_{pq}=H_{pq}\) fails, for every constant \(C\), for each of the three credits of Section~\ref{s:step}. The point \(b_0\) is a geometric test point and not an Euler successor (it violates the slope filter \eqref{e:slopefilter}, and Section~\ref{s:scalar} constructs an outgoing edge that passes that filter); \eqref{e:static}, like \eqref{e:star}, is required for every admissible outgoing geodesic.
\end{enumerate}
For arbitrarily small \(\tau\) there is an anchor whose proximal problem has two distinct exact minimizers, which excludes \eqref{e:ags} (Section~\ref{s:step}). Every finite metric-graph cone has spatial decompositions satisfying the Lipschitz bound, \eqref{e:H} and \eqref{e:star}, with constants uniform on each bounded apex ball.
\end{theorem}

In words: near the apex of \(\Tcone\) neither the arrival test nor the departure test holds, with any credit that minimization provides, and the joint comparison is excluded by two exact minimizers; yet the split of Theorem~\ref{t:split} exists, so the flow and the convergence of the scheme hold. The failures are found in every ball about the apex because the split criterion and the lower-curvature theory need their hypotheses only near each point. They persist at any weaker modulus \(-\ell<0\): such a modulus raises the bound \eqref{e:cap} on each credit by \(\tau\ell F_w(x)\), of order \(\tau\ell\rho^2\) for an observer at distance \(\rho\), while the excesses we exhibit are of order \(\tau\rho\). Hence the observer is placed close to the apex first and the step is shrunk afterwards.

The proof occupies the next three subsections. Section~\ref{s:theta} proves the failures and the two minimizers on the theta cone and constructs its split, Section~\ref{s:tetra} transfers the energy and the failures to \(\Tcone\), and Section~\ref{s:graph-formula} constructs the split on every graph cone.

\subsection{Two shortest routes and a third sector}\label{s:theta}

In this subsection \(X\) is the cone over \(m\ge3\) parallel edges of length \(\beta\in(\pi/2,\pi)\). Number its planar sectors. We construct two functions on the same sectors: an observer correction \(A_w\), chosen by its inward slopes, which works for every energy, and an energy, chosen by its proximal minimizers, which witnesses the failure of both pure tests. The correction \(A_w\) is linear on each sector, takes equal values on the two boundary rays and has inward derivative at least the observer radius \(s\) at both rays. That size is what the angle inequality needs, since the normal component of an observer arm at a ray is at most \(s\). Distance to the boundary rays has the right sign at the rays, but a downward corner at the bisector of each sector, so no positive multiple of it is semiconvex. For the energy, sectors 1 and 2 carry the same convex function, which gives two exact minimizers of one proximal problem, one in each sector, and an observer that the anchor and the node of a step see through different rays. This is a change of route, a downward kink of \(F_w\), and the arrival test fails. A third sector carries a different linear function, with positive inward derivative at the terminal ray. It produces an exact step ending on that branching ray; continuing into sector 1 with the observer in sector 2 crosses an upward kink, and the departure test fails. The construction preserves the competing shortest routes between the first two sectors.

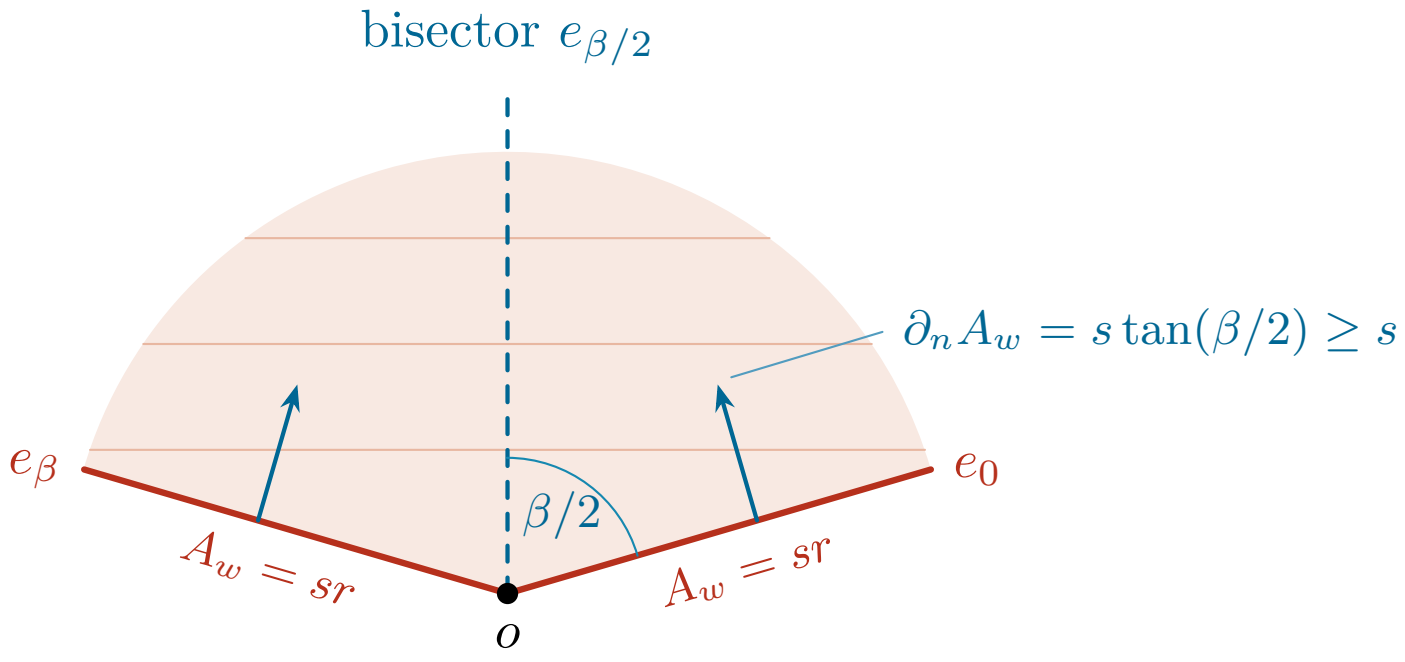
\begin{figure}[htbp]
\centering
\begin{tikzpicture}[x=1cm,y=1cm,font=\small,line cap=round,line join=round]
  \coordinate (o) at (0,0);
  \coordinate (e0) at (2.8,0.82);
  \coordinate (eb) at (-2.8,0.82);
  \coordinate (mid) at (0,3.35);

  \fill[BrickRed!8] (o) -- (e0) arc[start angle=16.3, end angle=163.7, radius=2.92] -- cycle;

  \foreach \y in {0.95,1.65,2.35}{
    \draw[BrickRed!30,thin] ({-sqrt(2.92*2.92-\y*\y)}, \y) -- ({sqrt(2.92*2.92-\y*\y)}, \y);
  }

  \draw[BrickRed,very thick] (o) -- (e0) node[right,text=BrickRed] {$e_0$};
  \draw[BrickRed,very thick] (o) -- (eb) node[left,text=BrickRed] {$e_\beta$};
  \draw[MidnightBlue,dashed,thick] (o) -- (mid) node[above,text=MidnightBlue] {bisector $e_{\beta/2}$};

  \draw[MidnightBlue!70,thin] (0.86,0.25) arc[start angle=16.3, end angle=90, radius=0.90];
  \node[font=\footnotesize,text=MidnightBlue] at (0.36,0.52) {$\beta/2$};

  \draw[-{Stealth[length=5pt]},MidnightBlue,thick] (1.65,0.483) -- ++(-0.26,0.90);
  \draw[MidnightBlue!55,thin] (1.48,1.43) -- (2.48,1.73);
  \node[anchor=west,font=\footnotesize,text=MidnightBlue] at (2.48,1.73) {$\partial_n A_w=s\tan(\beta/2)\ge s$};
  \draw[-{Stealth[length=5pt]},MidnightBlue,thick] (-1.65,0.483) -- ++(0.26,0.90);

  \node[font=\footnotesize,text=BrickRed,rotate=16.3] at (1.58,0.16) {$A_w=sr$};
  \node[font=\footnotesize,text=BrickRed,rotate=-16.3] at (-1.58,0.16) {$A_w=sr$};

  \fill (o) circle (2pt) node[below=2pt] {$o$};
\end{tikzpicture}
\caption{On a flat sector of angle \(\beta\in(\pi/2,\pi)\), the horizontal segments are level sets of \(A_w\). Its boundary values \(sr\) agree when the sectors are glued. Its inward normal derivative \(s\tan(\beta/2)\) on each ray produces an upward derivative jump at a crossing.}
\label{f:theta-page}
\end{figure}

Write \(v=r e_\theta,\ e_\theta=(\cos\theta,\sin\theta),\ 0\le\theta\le\beta\) in each sector. All initial rays are identified, as are all terminal rays. The angular distance between different sectors is \(\min(\theta+\alpha,2\beta-\theta-\alpha)\), and on the same sector it is \(|\theta-\alpha|\). It is always at most \(\beta<\pi\). Cone geodesics develop into straight segments along the shortest angular routes. None passes through the apex in its interior. Fix an observer \(w\) of radius \(s\) and set
\[
 F_w=\tfrac12 d^2(w,\cdot),\qquad
 A_w(v)=s\,\frac{v\cdot e_{\beta/2}}{\cos(\beta/2)},\qquad G_w=F_w-A_w .
\]
The condition \(\beta>\pi/2\) gives \(\tan(\beta/2)>1\), so the inward derivative \(s\tan(\beta/2)\) is at least \(s\); the condition \(\beta<\pi\) keeps geodesics between nonapical points in different sectors away from the apex.
Figure~\ref{f:theta-page} shows the level sets of this function on one sector.

The two boundary values of \(A_w\) are \(sr\), and the inward unit normal derivative on both boundaries is \(s\tan(\beta/2)\ge s\). Its continuity and the upward jumps across the rays give convexity. Inside each sector \(F_w\) is a quadratic of Hessian identity, or the minimum of two such quadratics obtained by unfolding through the two rays. For the latter formula the two raw angles add to \(2\beta<2\pi\), so the shorter angular route has the larger cosine even when the longer raw angle exceeds \(\pi\). Thus \(G_w\) is 1-semiconcave within each sector. At a shared ray the tangential derivatives of \(F_w\) agree and every inward normal derivative has magnitude at most \(s\), by the cone cosine law~\cite[\S11C]{AKP}. Subtracting \(A_w\) gives a nonpositive derivative jump on every crossing. Both functions are uniformly Lipschitz for observers and nodes in a bounded ball. These are the two second-order bounds in \eqref{e:H}.

For the angle test let \(\xi,\zeta,\eta\) be the arms to predecessor, successor and observer, parametrized on \([0,1]\). Write \(P(\gamma_1,\gamma_2)=|\gamma_1||\gamma_2|\cos\angle(\gamma_1,\gamma_2)\) and \(\Delta^2=|\xi|^2+|\zeta|^2+2P(\xi,\zeta)\). At a regular point, that is, a point off the vertex rays, the sum
\[
 P(\xi,\eta)+P(\zeta,\eta)+D_\xi A_w+D_\zeta A_w
\]
is bounded below by \(-\bigl(|\eta|+\operatorname{Lip}A_w\bigr)\Delta\) by the Euclidean inner product. On either shared ray away from the apex, write each velocity \(\gamma\in\{\xi,\zeta,\eta\}\) as \((t_\gamma,n_\gamma)\) with \(t_\gamma\) tangential and \(n_\gamma\ge0\) inward in its sector. Then \(P(\gamma,\eta)=t_\gamma t_\eta\pm n_\gamma n_\eta\) for \(\gamma\in\{\xi,\zeta\}\), with plus for the same sector, and \(|t_\xi+t_\zeta|\le\Delta\). The normal component \(n_\eta\le s\) by unfolding the chosen observer geodesic. Since \(A_w=sr\) on the ray, \(D_\gamma A_w=t_\gamma s+n_\gamma s\tan(\beta/2)\ge t_\gamma s+n_\gamma s\), and \(n_\gamma(s\pm n_\eta)\ge0\) for both moving arms. The inward derivatives of \(A_w\) therefore cover the two normal contributions, and what remains is the tangential contribution \((t_\xi+t_\zeta)(t_\eta+s)\ge-(|\eta|+s)\Delta\). At the apex \(D_\gamma A_w\ge s|\gamma|\) and \(|\eta|=s\), so each corrected pairing is nonnegative. This proves \eqref{e:star} for every choice of arms.

\paragraph{The energy.}
On sectors 1 and 2 the energy should equal \(-e_\beta\cdot v\) near the terminal ray, where the arrival test takes place. By itself this function has inward derivative \(-\sin\beta<0\) at the initial ray, so it is not convex across that ray. Taking the maximum with \(Ce_0\cdot v\) repairs this: the first entry is active near the initial ray, with zero inward derivative there, and \(C\cos\beta=-2<-1\) keeps the second entry active near the terminal ray. On the other sectors a linear function with positive inward derivatives at both rays keeps every crossing convex and supplies the third sector of the departure test.

Put \(C=-2/\cos\beta>0\). On sectors 1 and 2 take
\[
 \phi(v)=\max\{C e_0\cdot v,-e_\beta\cdot v\}.
\]
On every other sector take the linear functional \(L\) with \(L(e_0)=C,\ L(e_\beta)=-1\). This agrees with the first formula on both rays. The linear differences show \(L\) dominates both entries on the whole sector, since it does at the generating rays. Near the initial and terminal rays the maximum selects the first and second entries respectively, with zero inward normal derivative there. The inward derivatives of \(L\) are \((-1-C\cos\beta)/\sin\beta>0\) at the initial ray and \(n=(C+\cos\beta)/\sin\beta>0\) at the terminal ray. Thus every crossing has a nonnegative derivative jump. The resulting energy is globally Lipschitz and convex on every geodesic.

In the arrival test the anchor lies on the initial ray, its two minimizers are mirror images in sectors 1 and 2, and the observer in sector 2 is seen from the anchor through the initial ray and from the node through the terminal ray.

\textbf{Arrival.} Choose \(\epsilon>0\) so that \(\epsilon(C+\cos\beta)<1\) and \(q=\epsilon e_0+e_\beta\) has angular coordinate \(\theta_*=\beta-\delta\) with \(\delta<\beta/2\). We subsequently take \(0<\tau<4\epsilon\rho\sin\beta\sin\delta\) once the observer radius \(\rho\) is fixed. Here \(\delta>0\), and \(q\) belongs to the interior of the region where \(\phi(v)=-e_\beta\cdot v\) on the first two sectors, since \(C\cos\beta=-2<-1\). From \(a=\tau\epsilon e_0\), the points \(x=\tau q\) on sectors 1 and 2 both minimize \(\phi+d^2(a,\cdot)/(2\tau)\) exactly. In every sector the objective is bounded below by \(-e_\beta\cdot v+|v-a|^2/(2\tau)\), whose unique planar minimizer is \(\tau q\). Both indicated points attain the bound. These two minimizers already violate the joint comparison \eqref{e:ags} at every fixed modulus for sufficiently small \(\tau\)~\cite[Assumption~4.0.1 and Theorem~4.1.2(i)]{AGS}.

Use \(x\) on sector 1 and \(b=x+\tau e_\beta\) on that sector. Both short arms have length \(\tau\), are unique, and have zero turn. Put \(w=\rho e_{\theta_*}\) on sector 2 for a small fixed \(\rho>0\). Developed into sector 1, its nearest representative from \(a\) is \(w^-=\rho e_{-\theta_*}\) and from \(x\) is \(w^+=\rho e_{\beta+\delta}\). The inequality \(\delta<\beta/2\) makes the latter route strictly shorter at \(x\). The energies of \(w,x\) are given by \(-e_\beta\) in the terminal-ray development. Expanding the planar squares gives
\[
 F_w(x)-F_w(a)+\tfrac12\tau^2-\tau[\phi(w)-\phi(x)]
 =a\cdot(w^--w^+)=2\tau\epsilon\rho\sin\beta\sin\delta>0 .
\]
Here the ordinary credit is \((a-x)\cdot(w^+-x)=\tau[\phi(w)-\phi(x)]\) in \eqref{e:cap}, by Lemma~\ref{l:euler-endpoint}. The same quantity bounds the initial-drop credit from above at this exact step with modulus zero~\cite[proof of Lemma~3.1]{OP}.

The displayed positive excess violates the necessary endpoint growth from \eqref{e:ags}, so the joint AGS comparison is unavailable for \((a,x,w)\)~\cite[Assumption~4.0.1 and Theorem~4.1.2(ii), (4.1.2)]{AGS}. For \(0<\tau<4\epsilon\rho\sin\beta\sin\delta\), the bare arrival increment already exceeds the ordinary and initial-drop credits. With \(\epsilon,\rho\) fixed, its excess is linear in \(\tau\), whereas the allowance \(O(\Delta+h^2+k^2)\) is quadratic.

The departure test uses a different chain: an exact step from sector 3 onto the terminal ray, continued straight into sector 1, with the same observer in sector 2, which is the third sector for this crossing.

\textbf{Departure.} Use the same \(w\). Its perpendicular foot \(x_0\) on the terminal ray has radius \(\rho\cos\delta\), and its normal distance is \(v_0=\rho\sin\delta\). Both points have energy \(-\rho\cos\delta\). At \(x_0\) use tangential and inward normal coordinates and take \(a_0=x_0+\tau(-1,n)\) in sector 3 and \(b_0=x_0+\tau(1,n)\) in sector 1. The unfolding makes the arms straight and opposite with lengths \(\tau\sqrt{1+n^2}\).

The step \(a_0\to x_0\) is exact. Locally the objective is convex in the flat book. Its derivative at \(x_0\) is zero towards sector 3, since \(L\) has gradient \((-1,n)\) there. In the other sectors the anchor normal changes sign, so the derivative is nonnegative in every direction. A competitor \(y\) with objective at most that at \(x_0\) satisfies \(d(a_0,y)\le d(a_0,x_0)+2\tau\operatorname{Lip}\phi\), by minimal-value comparison and the triangle inequality. Hence all such competitors lie in the same chart for small \(\tau\). The ordinary credit and the joint endpoint expression both equal \(-\tau n v_0\). The initial-drop credit has upper bound \(\tau[\phi(w)-\phi(x_0)]=0\). Unfolding \(b_0\) and \(w\) through the terminal ray gives
\[
 F_w(b_0)-F_w(x_0)=\tau n v_0+\tfrac12\tau^2(1+n^2).
\]
This rules out pure departure with zero turn. Varying \(\rho\) places \(x_0\) at every positive radius on the terminal ray. At any fixed weaker convexity modulus the extra credit at either exact step is \(O(\ell\tau\rho^2)\) as \(\tau\downarrow0\). Choose \(\rho\) small before \(\tau\) to retain both positive linear excesses.
The successor \(b_0\) is a freely chosen geometric test point. It violates the slope filter \eqref{e:slopefilter}. Section~\ref{s:scalar} constructs an outgoing edge that passes that filter.

\subsection{The tetrahedral cone}\label{s:tetra}

This subsection transfers the energy and the failures of Section~\ref{s:theta} to the tetrahedral cone. Figure~\ref{f:links} shows how to realize the same energy test on the cone over the six edges of \(K_4\), each of length \(l\in(\pi/2,2\pi/3)\). At \(l=\arccos(-1/3)\) this is the classical tetrahedral soap-film cone \(\mathbb T\) with its intrinsic path metric. Taylor defines its intersection with the unit ball in \cite[I(11) and Figure~2]{Tay}. Caselli and Lihn characterize tetrahedral points near this cone and classify entire reduced two-dimensional Almgren-minimizing sets in \(\mathbb R^3\) \cite[Theorems~1.1--1.2 and Corollary~1.3]{CL}. The full cone has six planar sectors spanning pairs of rays through vertices of a regular tetrahedron \cite[Definition~1.4 and Figure~1.2]{Lem}. Two distinct unit vertex directions have scalar product \(-1/3\), giving the stated edge length. The flow considered here is that of a scalar convex energy on this fixed metric space.

In outline, on a triangular cycle of the tetrahedral link the midpoint \(a_*\) of one edge and the opposite vertex \(p\) are joined by two arcs of length \(\beta=3l/2\in(\pi/2,\pi)\). Their cones play the roles of sectors 1 and 2, and the fourth vertex supplies the third sector at \(p\). The energy is extended to the added sectors by a high value \(H\) at the fourth vertex. \(H\) is chosen so that the extension is convex across all seams and through the apex, and dominates the theta energy after a \(1\)-Lipschitz retraction onto the cycle; domination keeps the exact minimizers.

Fix a three-edge cycle, call one vertex \(p\), and divide the opposite edge at its midpoint \(a_*\). The two arcs from \(a_*\) to \(p\) both have length \(\beta=3l/2\in(\pi/2,\pi)\). Give their cone the energy \(f\) from sectors 1 and 2 above. Its unit-radius profile is bounded in absolute value and Lipschitz in arclength by \(C=-2/\cos\beta\). Retract the graph onto the cycle by sending the fourth vertex to \(p\), collapsing its edge to \(p\), and mapping each other new edge to the corresponding cycle edge. This map, and its radius-preserving cone lift \(P\), are 1-Lipschitz and fix the cycle.

Assign a high unit-radius value \(H\) at the fourth vertex and interpolate linearly on each new planar sector. For each original vertex \(v\) of value \(g_v\), the new unit-radius profile is \(g_v\cos\theta+h_v\sin\theta\), with \(h_v=(H-g_v\cos l)/\sin l\) and \(\theta\) the distance from \(v\) along the added edge. Put \(\vartheta_0=(\pi-\beta)/3\). Take \(H\) large enough for
\[
 H|\cos l|\ge C,\qquad h_v\ge
 \max\{2Cl/\sin l,\ 2C/\min(\sin\vartheta_0,\sin l)\}\quad\text{for all three vertices }v.
\]
Then the extended energy dominates \(f\circ P\). Indeed, \(f(P(e_\theta))\le g_v+C\theta\), while \(\sin\theta\ge\theta\sin l/l\) and \(1-\cos\theta\le\theta\). At each original vertex \(v\) the new inward derivative \(h_v\) covers either old one, of magnitude at most \(C\). At the fourth vertex every inward derivative \((g_v-H\cos l)/\sin l\) is nonnegative. For apex crossings, two directions separated by at least \(\pi\) cannot both be within added-edge distance \(\vartheta_0\) of the cycle, since \(\beta+2\vartheta_0<\pi\). An added direction at distance at least \(\vartheta_0\) has value at least \(C\), and the other has value at least \(-C\) by domination. This verifies convexity on every geodesic and the finite linear pieces give a global Lipschitz bound.

The retraction and energy domination preserve the two exact minimizers from the anchor on the ray of \(a_*\). The incoming and continuing short geodesics in the cycle are unique: a detour via the fourth vertex between two distinct cycle vertices costs \(2l\) in place of \(l\). Thus the arrival excess is unchanged. For departure use the extra sector incident at \(p\), whose inward derivative \(n=h_p>0\). The original sectors have zero inward derivative there and all three have tangential derivative \(-1\). Near the foot, competitors stay in these three sectors. A shortest angular route from the nearby predecessor to the cycle passes through \(p\), since the retraction fixes the cycle and sends the fourth vertex to \(p\). The same local proof gives exactness and the positive linear term \(\tau n v_0\) for the arrival observer.

Away from the apex a branching ray has a neighbourhood isometric to a tripod times a line, a product of two one-dimensional spaces. One might hope to explain the example by such a product, with the two one-sided mechanisms on different factors. The next proposition shows that the apex has no product neighbourhood.

\begin{proposition}
No neighbourhood of the apex of this tetrahedral cone splits as a nontrivial metric product.
\end{proposition}
\begin{proof}
A product neighbourhood would give a product of the tangent cones and a spherical join of their nonempty direction sets \cite[\S11D, Exercise~11.9]{AKP}. A one-dimensional spherical join consists of the arcs of length \(\pi/2\) joining the two zero-dimensional factors, with every pair of vertices from opposite factors joined. Distinct branch vertices therefore have distance \(\pi/2\) or \(\pi\). The four degree-three vertices of this link have pairwise distance \(l\in(\pi/2,2\pi/3)\).
\end{proof}

\subsection{A formula for an arbitrary graph}\label{s:graph-formula}

Two effects determine the formula below. At a vertex ray the inward derivative of \(A_w\) must dominate the normal component of the observer arm, at most \(s\), on every incident sector; this is the construction of Section~\ref{s:theta}, applied edge by edge. When the angular distance to the observer reaches \(\pi\), the cone distance instead contains the radial term, \(F_w=(r+s)^2/2\). We provide for these separately: the multiple \(M\) makes the inward derivative \(M\tan(l/2)\) of \(MB\) at least one on every edge, and the radial term \(sr\) handles directions at angular distance at least \(\pi\) and geodesics through the apex.

If the graph consists of one vertex, the cone is a ray and the \(\CAT(0)\) split applies. Now let \(\Gamma\) be any finite connected metric graph with positive edge lengths and at least one edge. Subdivide so each edge \(e\) is a shortest path of length \(0<l_e<\pi\). On a fixed edge write \(l=l_e\) and \(\theta\in[0,l]\), and define
\[
 B(r,\theta)=r\,\frac{\cos(\theta-l/2)}{\cos(l/2)},\qquad
 M=\max_{e}\cot(l_e/2),\qquad A_w=s(r+M B).
\]
The linear pieces of \(B\) take the common value \(r\) on every vertex ray and have inward unit derivatives \(\tan(l/2)\). The additional radial term \(sr\) covers directions at angular distance at least \(\pi\) from the observer, where \(F_w=(r+s)^2/2\).

Indeed, write \(\delta_0,\delta_l\) for the graph distances from the observer's angular coordinate to the two endpoints \(\theta=0\) and \(\theta=l\) of the edge. On this fixed sector the possible angular routes to the observer go first to either endpoint, or directly to the observer if it lies in the edge (say at angle \(\theta_w\in[0,l]\)); their lengths have the form \(\delta(\theta)=\delta_0+\theta\), \(\delta(\theta)=\delta_l+l-\theta\), or \(\delta(\theta)=|\theta-\theta_w|\), respectively. The minimum of the applicable lengths is the graph distance to the observer's direction. Subtracting \((r^2+s^2)/2\) from \(F_w-sr\) gives the minimum of
\[
 -sr\,[1+\cos(\min\{\pi,\delta(\theta)\})]
\]
over these routes. Because \(l<\pi\), the planar sector is convex. For each endpoint route, where \(\delta(\theta)<\pi\) this candidate is \(-sr\) minus a linear function, where \(\delta(\theta)>\pi\) it vanishes, and both sides meet with matching zero gradients along the ray \(\delta(\theta)=\pi\) (since \(1+\cos\pi=\sin\pi=0\)), making it \(C^1\) and hence globally concave across the convex sector; for the direct route \(\delta(\theta)=|\theta-\theta_w|\le l<\pi\), so \(\min\{\pi,\delta(\theta)\}=|\theta-\theta_w|\) produces a single smooth concave term \(-sr-sr\cos(\theta-\theta_w)\) with no angular corner. The minimum of concave functions is concave, and the remaining term \(sMB\) is linear in the sector. This gives \(1\)-semiconcavity of \(G_w=F_w-A_w\) there.

At any nonapical vertex ray the inward derivatives of \(F_w\) have absolute value at most \(s\), whereas those of \(A_w\) are at least \(s\). The radial derivatives on the incident sectors agree for each function. The bound \(n_\eta\le s\) also holds when the observer geodesic passes through the apex. Since \(A_w=s(1+M)r\) on the ray, the tangential contribution is \((t_\xi+t_\zeta)(t_\eta+s(1+M))\). In the ball of radius \(R\), \(|t_\eta|\le2R\) and \(|t_\xi+t_\zeta|\le\Delta\), so this contribution is at least \(-R(3+M)\Delta\). A geodesic passing through the apex has outgoing derivatives of \(F_w\) at most \(s\) per unit speed, and those of \(A_w\) at least \(s\). Thus the derivative jump is nonpositive for \(G_w\) and nonnegative for \(A_w\). This proves \eqref{e:H} on every geodesic. At the apex the same lower derivative bound pays each negative angle pairing separately, proving \eqref{e:star}. In a sector interior \(\Lip A_w\le s(1+MK)\) with \(K=\max_e 1/\cos(l_e/2)\). Thus \(C=R(3+MK)\) works throughout the ball.

Connectedness of \(\Gamma\) was not used. For a finite metric graph with several components, possibly with isolated points, give \(C(\Gamma)\) the cone distance, in which directions in different components are at angular distance \(+\infty\), take \(M\) and \(K\) over all edges, and put \(B=r\) on the ray over an isolated point (and \(A_w=sr\) if \(\Gamma\) has no edge). The same argument applies: for an observer over another component the route candidates vanish, \(F_w=(r+s)^2/2\) and \(G_w=\tfrac12r^2+\tfrac12s^2-sMB\); the observer arm is radial, and \eqref{e:star} holds with the same constant.

It remains to check that exact steps exist, so that the convergence statement of Theorem~\ref{t:split} applies to every selection. The closed ball of radius \(R\) about \(o\) is the continuous image of the compact set \([0,R]\times\Gamma\). Such balls exhaust the cone. Theorem~\ref{t:split} therefore applies to every proper lower semicontinuous weakly geodesically \(\lambda\)-convex energy. Fix \(x\in D\). By \cite[Theorem~2.17]{MS}, \(\phi(y)\ge-\alpha_0-\beta_0d^2(x,y)\) for some \(\alpha_0,\beta_0\ge0\). Since \(d^2(x,y)\le2d^2(a,x)+2d^2(a,y)\), the quadratic coefficient \(2\beta_0\) works at every anchor \(a\). For \(0<\tau\le(4\beta_0+2)^{-1}\), the proximal objective is bounded below by \(d^2(a,y)-\alpha_0-2\beta_0d^2(a,x)\). Its finite sublevels are compact, so it attains its minimum with the same step threshold for every anchor.

\subsection{What the link decides}\label{s:link}
The link determines which classical estimate survives. Write \(g\) for the length of the shortest simple cycle, with \(g=\infty\) for a tree. The following table concerns ordinary comparisons on every apex ball. Arrival uses the ordinary angle. Departure uses the outgoing increment with the angle credit. These tests are independent of the energy. A failure occurs in every apex ball, and a positive entry holds on the whole cone. The tetrahedral cone is in the first row. The joint comparison is treated below.
\begin{center}\small
\begin{tabularx}{\linewidth}{@{}Xll@{}}\toprule
Link & Arrival & Departure\\ \midrule
A branching graph with \(g<2\pi\) & fails & fails\\
A branching graph with \(g\ge2\pi\) & holds & fails\\
A circle of length \(L\) & \(L\ge2\pi\) & \(L\le2\pi\)\\
An interval of length \(L\) & holds & \(L\le\pi\)\\
A point & holds & holds\\ \bottomrule
\end{tabularx}
\end{center}

\paragraph{Ordinary tests.} A graph of girth at least \(2\pi\) has only tree triangles (triangles whose three sides span a tree) of perimeter less than \(2\pi\). Berestovskii's cone theorem and the link condition give CAT(0) \cite[Theorems~11.7(a) and~12.2]{AKP}. For \(g<2\pi\) take a shortest cycle. Its shorter arcs of length \(<g/2\) are uniquely minimizing in the whole graph. Cross a ray of this cycle that is not a vertex ray normally at positive radius and put a radius-\(s\) observer on the opposite cycle ray. The observed half squared distance along the crossing is \(F(0)-s\sin(g/2)|t|+t^2/2\) for small \(t\). On the triple at \(-h/2,h/2,3h/2\) the arrival increment is zero and the ordinary credit is \(-hs\sin(g/2)+O(h^2)\). At a branch a straight normal crossing with the observer in a third sector gives a departure excess \(2hv+O(h^2)\), where \(v\) is the observer's normal distance from the ray. All these tests fit into any apex ball. For an interval longer than \(\pi\), use its endpoints as opposite arms at the apex and its midpoint as observer direction. Both observer angles exceed \(\pi/2\). On a circle longer than \(2\pi\), use an arc of length \(\pi\) for the arms and the midpoint of the complementary arc for the observer. Circles of length at most \(2\pi\) and convex planar sectors satisfy the lower-curvature comparison \cite[Theorem~11.6(a)]{AKP}. The point link gives a half-line and both tests hold.

\paragraph{The joint comparison.}
The joint comparison is a third route, with curves that may depend on the anchor. On \(\Tcone\) it fails because one energy has two exact minimizers. The next three results show that this obstruction depends on the link and on the class of energies, not on short cycles or branching alone. On links of diameter at most \(\pi/2\) every energy under the standing hypotheses satisfies the joint comparison. On the doubled square every everywhere-finite energy does, because short two-edge circles force the shifted energy to attain its minimum at the apex, while an energy with infinite values does not. These results are not used later.

\begin{proposition}[The acute diameter bound]
Let \(\Gamma\) be a finite connected metric graph with positive edge lengths and \(\operatorname{diam}\Gamma\le\pi/2\). For any proper lower semicontinuous weakly geodesically \(\lambda\)-convex energy on its cone and any \(a,x,w\in D(\phi)\), one curve from \(x\) to \(w\) satisfies \eqref{e:ags} for all \(\tau>0\) with \(1/\tau+\lambda>0\).
\end{proposition}
The idea is to replace the geodesic downstairs by a model geodesic in the cone over a covering tree. The diameter bound keeps the two lifted endpoints at angular separation at most \(\pi\) as seen from the lifted anchor; we join them within that sector, straighten the lifted path in the epigraph by the local-to-global argument of Tietze and Nakajima, and project, treating separation exactly \(\pi\) by shortening the spokes.

\begin{proof}
Write \(r\) for distance from the apex. On every cone geodesic \(r^2/2\) satisfies the exact Euclidean quadratic identity, including geodesics through the apex. Thus \(\psi=\phi-\lambda r^2/2\) is weakly convex. Take energy-admissible spokes from the anchor \(a\) to \(x,w\). An apical anchor uses any admissible \(xw\) geodesic. An apical endpoint uses the unique radial geodesic, along which every anchor penalty has second derivative equal to squared speed.

For three positive radii, lift the spokes from one representative of \(a\) to the graph's universal covering tree. Their angular paths span a finite subtree \(T\). The map \(C(T)\to X\) preserves radius, decreases distances, and preserves both anchor-to-endpoint distances. Each lifted endpoint is at angular distance at most \(\operatorname{diam}\Gamma\le\pi/2\) from the root, so their angular separation is at most \(\pi\). When it is strictly less, their angular path develops into a convex planar sector. The portions of the spokes from the endpoints to their last common angular ray, together with a radial segment there, give a positive-radius path between the endpoints in that sector. It lifts into the epigraph of \(\psi\) by linear interpolation of heights on the spokes and on the connecting ray. This compact path lies in a closed half-plane \(e\cdot v\ge\varepsilon>0\), with \(e\) the sector bisector. The epigraph of the lifted function, that is, of \(\psi\) composed with the map \(C(T)\to X\), over this half-plane is closed. It is locally convex because points sufficiently close in the sector have a unique short downstairs geodesic in a planar or flat-book chart which lifts to the sector geodesic. A shortest epigraph path between the lifted endpoints exists because closed bounded subsets of Euclidean space are compact. Local convexity makes it straight, the local-to-global argument of Tietze and Nakajima \cite[Theorem~1]{BKar}. Thus the model geodesic satisfies the convexity bound for \(\psi\). Coincident angular directions use the radial geodesic directly.

At separation exactly \(\pi\) both root distances are \(\pi/2\). Cut the original epigraph path a fraction \(s>0\) inwards along each spoke, keeping its interpolated heights \((1-s)\psi(x)+s\psi(a)\) and \((1-s)\psi(w)+s\psi(a)\). The cut path lies in a sector of angle strictly less than \(\pi\), so its model geodesic satisfies the convexity bound at these heights. As \(s\downarrow0\) the heights converge to \(\psi(x),\psi(w)\), and the geodesics converge in \(C(T)\) to the radial path \(x\to o\to w\), of length \(r_x+r_w\). Its projection passes through the apex even though the endpoint directions downstairs are at distance at most \(\pi/2\), so the projected curve need not minimize length. Lower semicontinuity passes the estimate to this path after projection. Restoring \(\lambda r^2/2\) gives the energy bound with the \textbf{model} squared endpoint distance. Adding the model CAT(0) penalty inequality, then projecting, gives AGS \eqref{e:ags} for every \(1/\tau+\lambda>0\), on the same curve~\cite[Assumption~4.0.1 and Theorem~4.1.2]{AGS}.
\end{proof}

In particular, \(K_6\) with all edges of length \(\pi/5\) has diameter exactly \(2\pi/5\). The nearest endpoints of any two edges are at most one edge apart, and midpoints of disjoint edges attain the bound. Its six-edge cycle has length \(6\pi/5\) and branches at every vertex, yet \textbf{every} energy in the stated class satisfies AGS. The extra edges shorten distances across that cycle. An isometrically embedded \emph{obtuse circle}, that is, a circle of length in \((\pi,2\pi)\), gives the opposite conclusion by extending its two-minimizer convex energy by \(+\infty\) off the circle cone. The isometry preserves its admissible geodesics and its exact minima.

For a circle of length \(L\) this gives the joint test for \(L\le\pi\). CAT(0) gives it for \(L\ge2\pi\). For \(\pi<L<2\pi\) the two-sector construction with \(\beta=L/2\) gives two exact minimizers and rules it out. The same extension by \(+\infty\) works for any isometric copy of this circle in a larger graph. Finiteness of the energy on the entire cone changes the problem, as the following example shows.

\paragraph{The doubled square.} Start from a square whose edges have angular length \(l=3\pi/8\), and double each edge in parallel. Choosing one copy of each gives an isometric circle of length \(3\pi/2\), since folding the parallel edges is a length-nonincreasing retraction. All four vertices have degree four. Every direction, including each vertex direction, also lies on a two-edge circle of length \(2l=3\pi/4\). Make a compact complex by taking one Euclidean isosceles triangle per link edge, with apex angle \(l\) and radial sides of length one. This truncation is the convex cone sublevel \(r\cos(\theta-l/2)/\cos(l/2)\le1\). On each sector the defining function is linear. It has positive inward slopes at the seams, and its values on unit directions are positive at apex crossings. The same holds in the covering tree cone.

\begin{proposition}[The doubled square]
On this compact triangular complex every everywhere-finite lower semicontinuous weakly geodesically \(\lambda\)-convex energy satisfies \eqref{e:ags} at \(\lambda\). There is also a proper lower semicontinuous weakly convex energy supported on the cone over the isometric circle for which two exact minimizers at arbitrarily small step sizes rule out \eqref{e:ags} at every fixed modulus.
\end{proposition}
The same complex is used twice. An energy constrained to the embedded circle keeps the competing minima there. A finite energy can be tested on every short two-edge circle, which forces its shifted value at the apex to be minimal.

\begin{proof}

Let \(\phi\) be \textbf{everywhere finite}, lower semicontinuous and weakly geodesically \(\lambda\)-convex on this complex. The exact radial-square identity makes \(\psi=\phi-\lambda r^2/2\) weakly convex. Write \(\pi_T\) for the projection from the cone over the universal covering tree. Each small subsegment of a model geodesic avoiding the apex projects to the unique short downstairs geodesic. Thus \(\psi\circ\pi_T\) is locally convex and hence convex on the geodesic. Start at \(y\) of positive radius, unwrap one full turn around its two-edge circle and join the two lifts of \(y\). Their geodesic has midpoint of radius \(r(y)\cos l\), in the opposite direction on the same circle. Its projected midpoint has shifted energy at most \(\psi(y)\). Repeating from each midpoint gives radii \(r(y)(\cos l)^k\to0\) with shifted energy at most \(\psi(y)\). Lower semicontinuity gives \(\psi(o)\le\psi(y)\).

On each closed radial segment \(\psi\) is convex with minimum at \(o\). Radial convexity bounds the upper limit at zero by \(\psi(o)\). Lower semicontinuity gives the reverse bound for the lower limit. The two radial pieces of a model geodesic through the apex therefore meet continuously, with incoming slope at most zero and outgoing slope at least zero. The lift is convex on these geodesics as well.

Fix an anchor \(a\) and endpoints \(x_0,x_1\) in \(D(\phi)\). Lift \(a\) and choose endpoint lifts nearest to it, so both anchor distances agree with their downstairs values. Projection decreases distances, so the model endpoint distance \(D\) satisfies \(D\ge d(x_0,x_1)\). Let \(\gamma\) be the projection of the geodesic between the lifts and put \(\Phi_\tau(a;x)=\phi(x)+d(a,x)^2/(2\tau)\). Restoring \(\lambda r^2/2\) in the energy and adding the CAT(0) squared-distance inequality for the lifted anchor gives
\[
 \Phi_\tau(a;\gamma_t)\le(1-t)\Phi_\tau(a;x_0)+t\Phi_\tau(a;x_1)
 -\tfrac12(1/\tau+\lambda)t(1-t)D^2 .
\]
For every \(\tau>0\) with \(1/\tau+\lambda>0\), replacing \(D\) by \(d(x_0,x_1)\) gives \eqref{e:ags} on this same curve. Thus every everywhere-finite energy in this class satisfies the AGS joint comparison at \(\lambda\) on the compact complex~\cite[Assumption~4.0.1 and Theorem~4.1.2]{AGS}. In the proof, everywhere-finiteness ensures that the positive-radius geodesics used in the two-edge circles and the endpoint comparisons project into \(D(\phi)\). The same proof applies to a proper extended-valued energy of the stated regularity if its domain contains these projected geodesics whenever their endpoints have finite energy. For the energy supported on the cone over the isometric circle, the geodesic around a two-edge circle leaves the domain, and the two proximal minimizers persist. Whether an obtuse isometric link circle and branching alone force a \textbf{single} extended-valued energy to defeat both pure rules remains open here.
\end{proof}

\begin{corollary}[An apex minimum]
On any finite connected metric-graph cone with positive edge lengths, an everywhere-finite lower semicontinuous weakly \(\lambda\)-convex energy for which \(\phi-\lambda r^2/2\) attains its minimum at \(o\) satisfies the AGS comparison \eqref{e:ags} at \(\lambda\).
\end{corollary}
\begin{proof}
The two-edge circles were used only to establish \(\psi(o)\le\psi\). Away from \(o\) each lifted model geodesic is locally the unique geodesic downstairs, so its shifted energy is convex. On a geodesic through \(o\), radial convexity, continuity at \(o\), and the minimum there order the one-sided slopes. Nearest lifts of the endpoints and the CAT(0) penalty give the claimed comparison.
\end{proof}

\section{Distance error and the girth of the link}\label{s:rates}

This section shows that on a graph cone whose link has girth greater than \(\pi\) the distance error from finite initial slope is of first order (Theorem~\ref{t:firstorder}). For the general split the comparison of two discrete grids establishes existence. Once the flow exists, comparison of a single scheme with that flow gives a sharper bound, of square-root order, which we recall first. In this section the time step is denoted \(h\), and the step lengths, called \(h,k\) in Sections~\ref{s:step} and~\ref{s:split}, are denoted \(a_j\). For \(\lambda=0\), exact steps of size \(h\) and finite initial slope \(L\), the estimate at \(t_n=nh\) is \(d(x_n,u(t_n))\le L\sqrt{t_n h}\). Between nodes the flow moves at most \(Lh\). Thus for the right-endpoint interpolant the uniform error on \([0,T]\) is at most \(L(\sqrt{(T+h)h}+h)\). For arbitrary \(\lambda\), reduction to \(-\ell\) and the exponential factors in the same comparison give \(O_T(\sqrt h)\) \cite[Corollary~5.6]{MS}.

\begin{theorem}\label{t:firstorder}
Let \(X=C(\Gamma)\), where \(\Gamma\) is a finite connected metric graph with positive edge lengths. Its girth \(g\) is the length of a shortest simple cycle, with \(g=\infty\) for a tree. Assume \(g>\pi\). For any proper lower semicontinuous weakly geodesically \(\lambda\)-convex energy, start the uniform exact scheme and the \(\EVI_\lambda\) flow at the same finite-energy point with \(L=\slope(x_0)<\infty\). For the right-endpoint interpolant \(U_h\),
\[
 \begin{aligned}
 \lambda\ge0:\qquad &d(U_h(t),u(t))\le317 Lh &&(h>0,\ t\ge0),\\
 \lambda<0:\qquad &\sup_{0\le t\le T}d(U_h(t),u(t))\le C(\ell,T)Lh
       &&\bigl(0<h\le\min(1/2,1/(4\ell))\bigr).
 \end{aligned}
\]
The constant is uniform in the graph and in the choice of minimizers. In particular the result applies to \(\Tcone\), whose link has girth \(3\arccos(-1/3)\).
\end{theorem}

The constants are explicit and not optimized; for \(\lambda<0\) the bound obtained in the proof contains a geometric sum with ratio \(384\) and \(\lceil20000\ell T\rceil\) terms. They do not depend on the graph because the bounds of Lemmas~\ref{l:confine} and~\ref{l:radial} below involve no graph data.

\emph{Idea of the proof.} The flow exists by Theorems~\ref{t:taylor} and~\ref{t:split}; we compare the scheme with it directly, as in the convex theory. At each step we use the arrival estimate with the previous node as anchor and the flow point as observer. Where the comparison geodesic has nonpositive defect, as when the half squared distance to the anchor is \(1\)-convex along it, the classical argument applies; on a run of such steps the decrease of the squared slope controls the combined error \eqref{e:good}. Lemma~\ref{l:confine} shows that a positive defect occurs only where the geodesic crosses the cut locus of the anchor, a downward kink in the sense of Section~\ref{s:step}, and that for girth greater than \(\pi\) this places the anchor, the node and the flow point near the apex, at the scale of the step plus the current error. A later failure gives a second piece of information: by \eqref{e:hull} and descent, one of the two energies is still at least about \(\phi(o)\). Testing at the apex, Lemma~\ref{l:radial} then controls both radii across the intervening time, however many failures occurred there. For \(\lambda\ge0\) the error therefore stays \(O(Lh)\) on every bad cell, independently of their number; for \(\lambda<0\) each time block of length about \(1/(20000\ell)\) multiplies the incoming error by at most \(384\), which is the origin of the geometric sum in \(C(\ell,T)\). This is why the estimate counts time blocks rather than defective cells.

First-order Euler bounds are classical in Hilbert space. Rulla and Nochetto, Savar\'e and Verdi obtained first-order Euler bounds for convex subgradient flows \cite{Rul}, \cite[Theorem~6, (3.39)]{NSV}. Under the one-sided geometric hypotheses of \cite[Theorem~7, (7)]{Sav} and \cite[Corollary~4.5]{OP}, the corresponding distance estimates are of square-root order, from finite initial slope in the first and from finite initial energy in the second. Craig obtains an exponential formula and a square-root bound under generalized-geodesic convexity in Euclidean Wasserstein space \cite[Theorem~2.7, (28)]{Cra}. For the CAT(1) estimate and stability under Mosco convergence with converging resolvents, see G\'al and P\'alfia \cite[Theorems~3.13 and~3.15]{GP}. Here the girth bound controls the steps at which squared distance loses convexity.

We now fix the notation of the proof. Write \(r(y)=d(o,y)\) for the distance to the apex. Weak convexity gives a linear minus quadratic lower bound on \(\phi\) with quadratic coefficient \(-\ell/2\) at a finite-slope point \cite[Proposition~2.16]{MS}, hence the exact objective is coercive for \(1/h>\ell\). Since closed balls of \(C(\Gamma)\) are compact, lower semicontinuity then gives minimizers. Write \(t_j=jh,\ a_j=d(x_{j-1},x_j),\ s_j=\slope(x_j)\). From \cite[Theorem~3.5 and Lemma~5.3]{MS}, for \(\ell h\le1/2\) and \(h\le2\), with \(M=e^{2\ell(T+2)}L\), up to \(t_{\lceil T/h\rceil}\) we have
\[
\begin{gathered}
 s_j\le a_j/h\le M,\qquad |u'|\le M,\qquad
 \phi(x_{j-1})-\phi(x_j)\ge (1/h-\ell/2)a_j^2,\\
 -(\phi\circ u)'=|u'|^2=\slope(u)^2\quad\text{a.e.}
\end{gathered}
\]
Here \(|u'|\) is the metric derivative of \(u\) \cite[Theorem~1.1.2]{AGS}. The dissipation identity is \cite[Theorem~3.5, (3.17)]{MS} for EVI solutions. In the setting of \cite[Theorem~4.0.4(ii)]{AGS} it is the maximal-slope identity \cite[Remark~1.3.3, (1.3.14)]{AGS}. When \(\ell=0\) these bounds hold with \(M=L\) on every time interval and for every \(h>0\). If \(L=0\) both trajectories are stationary.

\subsection{Where a positive defect can occur}
For an ordinary admissible geodesic \(\sigma:x\to w\) write \(b=d(x,w)\), \(a_0=d(a,x)\), and let
\[
 D(a,x,w;\sigma)=
 \limsup_{s\downarrow0}\frac{F_a(\sigma_s)-F_a(x)}s
    -\bigl[F_a(w)-F_a(x)-b^2/2\bigr].
\]
The defect compares the initial slope of \(F_a\) along \(\sigma\) with its secant slope corrected by the quadratic term. If \(F_a\) is \(1\)-convex along \(\sigma\), as in a \(\CAT(0)\) space, then \(F_a(\sigma_s)-b^2s^2/2\) is convex and \(D\le0\); thus \(D>0\) detects a failure of the arrival estimate of the convex theory along \(\sigma\). In this section \(D\) always denotes this defect and not the effective domain of \(\phi\), and the letters \(a_0,b,L,M,K\) have the meanings given in this section.
The cone cut locus of \(a\ne o\) here means the rays reached by at least two shortest angular paths from \(\hat a\) of length strictly less than \(\pi\). Hats denote link directions.

\begin{lemma}\label{l:confine}
Let \(\Gamma\) and \(\phi\) be as in Theorem~\ref{t:firstorder} and let \(\sigma\) be admissible for \(\phi\). If \(D>0\), then \(a\ne o\) and the geodesic crosses a downward derivative jump of \(F_a\) at an interior point \(z\) on the cut locus of \(a\). Moreover
\begin{align}
 \max(r(a),r(z))&\le a_0+b,\qquad
 \max(r(a),r(x),r(w))\le2(a_0+b),\label{e:confine}\\
 \phi(o)&\le\max(\phi(a),\phi(x),\phi(w))+2\ell(a_0+b)^2. \label{e:hull}
\end{align}
\end{lemma}

\begin{figure}[htbp]
\centering
\begin{tikzpicture}[x=1cm,y=1cm,font=\small,line cap=round,line join=round]
  \begin{scope}[xshift=-4.7cm,yshift=1.15cm]
    \node[font=\small\bfseries] at (3.45,1.85) {Distance error bounds by girth};
    \fill[BrickRed!12] (0,0.06) rectangle (1.75,1.04);
    \fill[MidnightBlue!14] (1.75,0.06) rectangle (4.75,1.04);
    \fill[black!7] (4.75,0.06) rectangle (6.75,1.04);

    \draw[-{Stealth[length=5pt]},thick] (0,0) -- (7.1,0) node[right] {$g$};
    \draw[thick] (0,-0.12) -- (0,1.10) node[above] {$0$};
    \draw[MidnightBlue,very thick] (1.75,-0.14) -- (1.75,1.14) node[above,text=MidnightBlue] {$\pi$};
    \draw[thick] (4.75,-0.14) -- (4.75,1.14) node[above] {$2\pi$};

    \node[font=\footnotesize,text=BrickRed,align=center] at (0.875,0.55) {$g\le\pi$\\$O_T(\sqrt h)$};
    \node[font=\footnotesize\bfseries,text=MidnightBlue,align=center] at (3.25,0.55) {$\pi<g<2\pi$\\$O_T(h)$};
    \node[font=\footnotesize,align=center] at (5.75,0.55) {$g\ge2\pi$\\$O_T(h)$};

    \fill[MidnightBlue] (4.21,0) circle (2pt);
    \draw[MidnightBlue,thin] (4.21,-0.06) -- (4.21,-0.45)
      node[below,font=\footnotesize,text=MidnightBlue] {$\Tcone\;(g\approx1.82\pi)$};
  \end{scope}

  \begin{scope}[xshift=3.2cm,yshift=0cm]
    \node[font=\small\bfseries] at (2.1,3.35) {Cut-locus confinement ($g>\pi$)};
    \coordinate (o) at (2.1,0.45);
    \coordinate (a) at (0.35,1.72);
    \coordinate (z) at (3.85,1.72);
    \coordinate (x) at (3.20,0.82);
    \coordinate (w) at (4.50,2.62);

    \fill[MidnightBlue!10] (o) -- (1.42,0.94) arc[start angle=144, end angle=36, radius=0.84] -- cycle;
    \draw[MidnightBlue,thick] (1.42,0.94) arc[start angle=144, end angle=36, radius=0.84];
    \node[font=\footnotesize,text=MidnightBlue] at (2.1,1.42) {$\ge g/2>\pi/2$};

    \draw[BrickRed,thick] (o) -- (a) node[midway,below left=1pt,font=\footnotesize,text=BrickRed] {$r(a)$};
    \draw[BrickRed,thick] (o) -- (z);
    \node[font=\footnotesize,text=BrickRed] at (2.78,.51) {$r(z)$};
    \draw[MidnightBlue,very thick] (x) -- (w);
    \node[font=\footnotesize,text=MidnightBlue,right=2pt] at (4.20,2.22) {$\sigma$};
    \draw[black!65,dashed,thick] (a) -- (z) node[midway,above,font=\footnotesize] {$d(a,z)\le a_0+b$};

    \fill (o) circle (2pt) node[below=2pt] {$o$};
    \fill[BrickRed] (a) circle (2.2pt) node[left=2pt,text=BrickRed] {$a$};
    \fill[BrickRed] (z) circle (2.2pt) node[above left=1pt,text=BrickRed] {$z$};
    \fill[MidnightBlue] (x) circle (2pt) node[below right=1pt,text=MidnightBlue] {$x$};
    \fill[MidnightBlue] (w) circle (2pt) node[above=2pt,text=MidnightBlue] {$w$};
  \end{scope}
\end{tikzpicture}
\caption{Distance error of exact steps from finite initial slope on graph cones. For \(g\le\pi\) the general bound is \(O_T(\sqrt h)\). Whether first order holds throughout this range is open. Theorem~\ref{t:firstorder} gives first-order error for \(g>\pi\), including the tetrahedral cone. For \(g\ge2\pi\) the cone is \(\CAT(0)\). In the right panel the geodesic \(x\to w\) crosses the cut locus of \(a\) at \(z\). Two shortest angular paths to \(\hat z\) force the apex angle to be at least \(g/2\), giving the radius bound in Lemma~\ref{l:confine}.}
\label{f:girth-confinement}
\end{figure}
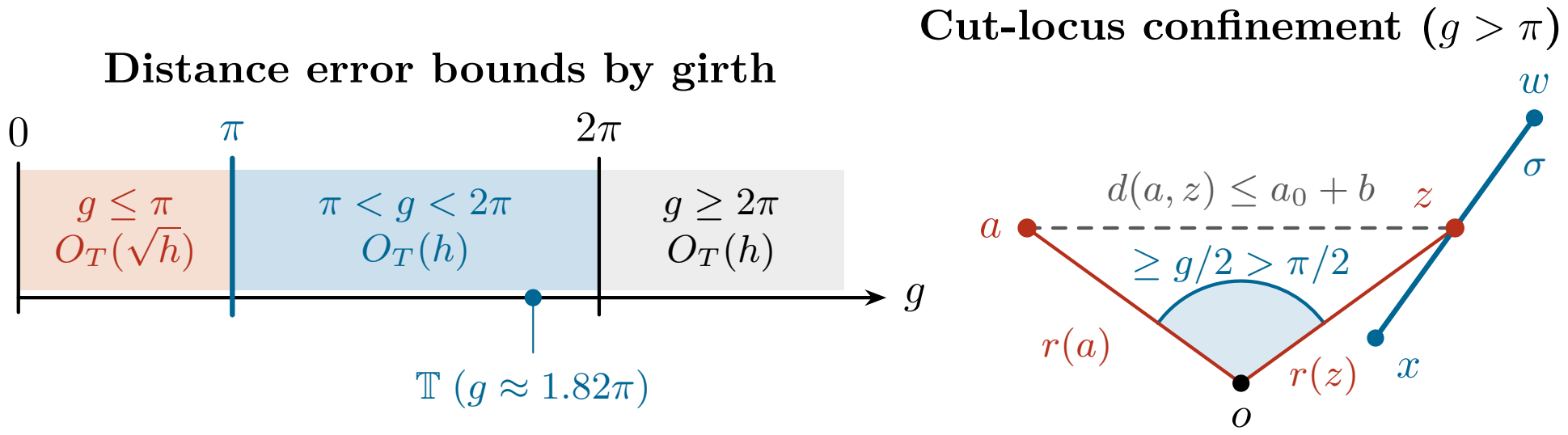

In words: a positive defect can only come from a change of shortest route to the anchor along the geodesic, and for \(g>\pi\) such a change happens only near the apex. Girth greater than \(\pi\) enters because two shortest angular paths to a cut point enclose a cycle, so each has length at least \(g/2>\pi/2\); an angle above \(\pi/2\) at the apex makes both radii at most the distance between the two points (Figure~\ref{f:girth-confinement}). We need both conclusions: the radius bound locates the first failure, and the energy bound makes the apex available as an observer at later failures, even for an energy with a restricted domain.

\begin{proof}
On a smooth piece with angular separation below \(\pi\), the squared distance unfolds to a planar quadratic with \(F_a''=b^2\) along \(\sigma\). Beyond \(\pi\) it equals \((r+r(a))^2/2\). Here \(r''=(b^2-(r')^2)/r\ge0\), so \(F_a''=(r')^2+(r+r(a))r''\ge(r')^2+rr''=b^2\). The derivatives agree at saturation since \(\sin\pi=0\). At a non-cut vertex ray the shortest approach to \(a\) is unique when its angle is in \((0,\pi)\). Finiteness of the simple link paths gives a strict gap to every competing approach, so this route persists for nearby directions on the incident sectors. If that approach belongs to a traversed sector the unfolding is smooth. Otherwise the angular separation increases on both outgoing sides and the jump is upward. At angles \(0,\pi\) the angular derivative contributes zero. At an apex passage the two truncated angles to \(a\) sum to at least \(\pi\), hence the sum of their cosines is nonpositive and the derivative jump of \(F_a\) is nonnegative. For an apical anchor or an apical endpoint the radial quadratic identity gives \(D=0\). There are finitely many pieces because the graph has finitely many simple paths and the geodesic follows a shortest angular arc. In the absence of a downward jump, \(F_a(\sigma_s)-b^2s^2/2\) is convex and gives \(D\le0\). Thus \(D>0\) forces the asserted downward jump. Two shortest angular paths to \(z\) enclose a cycle. Their common length is at least \(g/2>\pi/2\). The cosine law gives \(r(z),r(a)\le d(a,z)\le a_0+b\), and the other bounds in \eqref{e:confine} follow by the triangle inequality.

The proof of \eqref{e:hull} is by contradiction: if the apex lay outside a suitable sublevel set \(K\) of the shifted energy, all directions of \(K\) would lie in an open \(\pi/2\)-ball of the link, and the two shortest paths at the cut point would produce a cycle of length at most \(\pi\).

For \eqref{e:hull} we may assume all three energies finite. The shifted energy \(\psi=\phi+\ell r^2/2\) is weakly convex since the radial square obeys the Euclidean quadratic identity along every cone geodesic. Its closed sublevel \(K\) at \(\max(\psi(a),\psi(x),\psi(w))\) is weakly geodesically convex and contains \(\sigma\) by its admissibility. If it misses \(o\), its minimum radius \(r_*>0\) is attained at \(v_*\). For each \(v\in K\) follow a geodesic in \(K\) from \(v_*\) to \(v\). It avoids \(o\notin K\), so \(d_\Gamma(\hat v_*,\hat v)<\pi\). The initial derivative of \(r^2/2\) on it is \(r_*(r(v)\cos d_\Gamma(\hat v_*,\hat v)-r_*)\ge0\). Consequently \(\hat K\) lies in the open \(\pi/2\)-ball about \(\hat v_*\).

Take points of \(\sigma\) tending to \(z\) from either side. Join \(a\) to each point by a geodesic in \(K\). These geodesics avoid \(o\), so their angular paths are shortest paths in \(\Gamma\) inside \(\hat K\). Pass to limits of those angular paths. These limiting shortest paths have different terminal half-edges. Indeed the link distance to \(\hat a\) has slopes \(+c,-c\) at the downward jump, where \(c>0\) is the common angular speed of the developed geodesic. In an open edge the increasing and decreasing pieces arrive from opposite directions. At a vertex traversed from edge \(e_1\) to \(e_2\), the same slope signs force the two limiting paths to arrive along \(e_1,e_2\) respectively. Finiteness of the graph permits passage to a subsequence with fixed combinatorial paths. Their union contains a cycle in the closed \(\pi/2\)-ball. On such a cycle choose a point at maximal graph distance \(m\) from the centre. The two incident half-edges of the cycle decrease distance at slope one there, giving two distinct shortest paths of length \(m\) to that point. Their union contains a simple cycle of length at most \(2m\le\pi\), a contradiction. Thus \(o\in K\). Using \eqref{e:confine} to remove the radial correction proves \eqref{e:hull}.
\end{proof}

\subsection{Comparison with the apex}
Where a positive defect occurs, the arrival estimate of the convex theory is not available, and we compare both trajectories with the apex instead. Whenever \(A=\phi(o)<\infty\), set \(Y_j=r(x_j)^2/2\), \(Y_u=r(u)^2/2\). The unique geodesic from \(x_j\) to \(o\) has zero defect, so the exact step inequality on that radial geodesic and the EVI at \(o\) yield
\begin{equation}\label{e:radial}
 Y_j-Y_{j-1}-\ell hY_j+a_j^2/2\le h(A-\phi(x_j)),\qquad
 Y_u'-\ell Y_u\le A-\phi(u).
\end{equation}

\begin{lemma}\label{l:radial}
Assume \(A=\phi(o)<\infty\) and consider \(m\ge2\) steps from \(t_i\) to \(t_{i+m}\) of total duration \(\delta=mh\), with \(\ell\delta\le1/32\) (hence \(\ell h\le1/64\)). Suppose \(r(x_i),r(u(t_i))\le r_0\) and \(\max\{\phi(x_{i+m}),\phi(u(t_{i+m}))\}\ge A-\varepsilon\), \(\varepsilon\ge0\). Then
\[
 r(x_{i+m})+r(u(t_{i+m}))\le24 B,\qquad B^2=r_0^2+2\delta\varepsilon .
\]
\end{lemma}

This lemma prevents error from accumulating over bad steps. Follow first the trajectory whose final energy is at least \(A-\varepsilon\): descent keeps that inequality along the whole block, and \eqref{e:radial} controls its radius. Comparison with the other final point then bounds how far the second trajectory can be from the apex, independently of the number of steps.
\begin{proof}
Call the trajectory with final energy at least \(A-\varepsilon\) the reference. Its energy stays above \(A-\varepsilon\) by descent. Iteration or integration of \eqref{e:radial} gives \(Y\le e^{2\ell\delta}B^2/2\le B^2\) along the reference, using \((1-\ell h)^{-1}\le e^{2\ell h}\) on the grid. Let \(z\) be the other final point, \(R=r(z)\), \(G=(A-\phi(z))^+\), and \(\eta=\ell\delta\). Applied to the other trajectory with deficit bounded by \(G\), the same estimate gives \(R^2\le 2r_0^2+4\delta G\).

If the grid is the reference, sum \eqref{e:radial} to the node at \(\delta_1=\lfloor m/2\rfloor h\in[\delta/3,\delta/2]\) after the start. At that node \(\delta_1(\phi-A)\le B^2\), so the remaining energy drop is at most \(7B^2/(2\delta)\). Averaging \(hs_j^2/2\le\phi(x_{j-1})-\phi(x_j)\) over the remaining steps gives a node \(v=x_j\) with \(\slope(v)\le4B/\delta\) and \(r(v)\le2B\). The slope inequality from \(v\) to \(z\), with \(d(v,z)\le2B+R\), gives
\[
 \delta G\le\delta\varepsilon+4B(2B+R)+\eta(2B+R)^2 .
\]

If the flow is the reference, test the exponential EVI \cite[Theorem~3.3]{MS} at \(z\) between \(t_i\) and \(t_{i+m}\) (from \(t_i=0\) by continuity). Write \(b_-=d(u(t_i),z)\), \(b_+=d(u(t_{i+m}),z)\), and \(E=\int_0^\delta e^{\ell s}\,ds\). Then
\[
 E\bigl(\phi(u(t_{i+m}))-\phi(z)\bigr)\le (e^\eta b_-^2-b_+^2)/2 .
\]
Here \(E\ge\delta\), \(e^\eta-1\le2\eta\), \(b_-\le B+R\), \(b_--b_+\le3B\) and \(b_-+b_+\le3B+2R\). If \(G>\varepsilon\), the left side is at least \(\delta(G-\varepsilon)\), so the same bound on \(\delta G\) follows. If \(G\le\varepsilon\), it holds directly.

Combining the two bounds and using \(2r_0^2+4\delta\varepsilon=2B^2\) and \(\eta\le1/32\) gives
\[
 \tfrac78 R^2\le\tfrac{69}{2}B^2+\tfrac{33}{2}BR .
\]
Thus \(R\le22B\), also when \(B=0\). The reference radius is at most \(2B\), as required.
\end{proof}

\subsection{Runs of steps and the uniform bound}
The proof combines the two lemmas: on runs of steps without positive defect the argument of the convex theory applies, and across steps with positive defect Lemma~\ref{l:radial} bounds the error through the apex.
\begin{proof}[Proof of Theorem~\ref{t:firstorder}]
Call a step good if for every \(t\in(t_{j-1},t_j)\) some admissible geodesic from \(x_j\) to \(u(t)\) has nonpositive defect with anchor \(x_{j-1}\), and bad otherwise. At a bad time every admissible geodesic from \(x_j\) to \(u(t)\) has positive defect. Good steps are those at which the arrival estimate of the convex theory holds along some geodesic; by Lemma~\ref{l:confine} bad steps occur only near the apex.

Consider a run of good cells from \(t_i\) to \(t_k\). Put \(d_j=d(x_j,u(t_j))\), \(d_{\rm in}=d_i\), \(d_*=\max_{i\le j\le k}d_j\), \(Q=Mh\), and \(\rho=d_*+Q\). Both endpoint observers of each cell stay within distance \(\rho\) of the flow on that cell. At an interior time \(t\) of the \(j\)-th cell, minimality of \(x_j\) along a good geodesic, its admissibility and the nonpositive defect give
\[
 F_{x_j}(u(t))-F_{x_{j-1}}(u(t))+a_j^2/2-\ell h F_{x_j}(u(t))
 \le h\bigl(\phi(u(t))-\phi(x_j)\bigr).
\]
Test the integrated EVI on \([t_{j-1},t]\) at \(x_{j-1}\) and on \([t,t_j]\) at \(x_j\). The first interval may start at zero by continuity of the squared observer distance and integrability of the nonincreasing energy from the finite-energy initial point. Adding these two inequalities to the arrival inequality cancels the intermediate terms \(F_{x_{j-1}}(u(t))\) and \(F_{x_j}(u(t))\) and, bounding the curvature terms in total by \(\ell h\rho^2\), gives
\[
 \begin{aligned}
 \tfrac12(d_j^2-d_{j-1}^2)+a_j^2/2
 &\le (t-t_{j-1})\phi(x_{j-1})+(t_j-t)\phi(x_j)-h\phi(x_j)\\
 &\quad +h\phi(u(t))-\int_{t_{j-1}}^{t_j}\phi(u(s))\,ds+\ell h\rho^2 .
 \end{aligned}
\]
With \(q_j=\phi(x_{j-1})-\phi(x_j)\) the first three terms on the right equal \((t-t_{j-1})q_j\). Averaging over \(t\) in the cell turns this into \(hq_j/2\) and makes \(h\phi(u(t))\) cancel the integral. This gives
\[
 \tfrac12(d_j^2-d_{j-1}^2)\le (hq_j-a_j^2)/2+\ell h\rho^2 .
\]
The full-cell residual is half the integral of the residual in \cite[(4.1.9a), cf.~Theorem~4.1.4]{AGS}. From \(q_j\le s_{j-1}a_j+\ell a_j^2/2\), \(hs_j\le a_j\) and \(2hs_{j-1}a_j\le h^2s_{j-1}^2+a_j^2\) we obtain
\[
 (hq_j-a_j^2)/2\le h^2(s_{j-1}^2-s_j^2)/4+\ell h a_j^2/4 .
\]
Sum to a node attaining \(d_*\) and use \(a_j\le Q\) and \(s_i\le M\). Then
\[
 d_*^2/2\le d_{\rm in}^2/2+Q^2/4+
       \ell(t_k-t_i)\bigl(Q^2/4+(d_*+Q)^2\bigr).
\]
For \(\ell=0\) this gives \(d_*\le d_{\rm in}+Q\) with \(Q=Lh\). For \(\ell>0\) and \(t_k-t_i\le1/(10000\ell)\), use \((d_*+Q)^2\le2d_*^2+2Q^2\) and absorb the \(d_*^2\) term to obtain \(d_*\le2d_{\rm in}+2Q\). Between nodes the flow moves at most \(Q\) from the right endpoint. Hence
\begin{equation}\label{e:good}
 \sup_{\rm run}d(U_h,u)\le
 \begin{cases}d_{\rm in}+3Lh,&\ell=0,\\2d_{\rm in}+5Mh,&\ell>0\ \text{on the stated interval}.\end{cases}
\end{equation}

Suppose first \(\ell=0\). Just before the first bad step, say at \(t_i\), the error is at most \(3Lh\). At its bad time the distance from the new node to \(u\) is at most \(5Lh\). By \eqref{e:confine} and the speed bound both radii at \(t_i\) are at most \(13Lh\). At any later bad step \(j\), \eqref{e:hull} and descent show that at least one of the two energies at \(t_{j-1}\) is at least \(A\). If \(j-1-i\ge2\), Lemma~\ref{l:radial} gives a radius sum at most \(312Lh\) there. With fewer intervening steps the speed bound gives the distance bound \(30Lh\) throughout the cell. Hence on each bad cell the distance error is at most \(314Lh\), independently of how many there are. Every subsequent good run starts within that bound and \eqref{e:good} gives \(317Lh\). The case of no bad step is already covered by \eqref{e:good}.

For \(\ell>0\) put \(p=1/(20000\ell)\). This block length does not depend on the mesh, so each bounded time interval contains a bounded number of blocks. A block has duration at most \(2p=1/(10000\ell)\), the length allowed in \eqref{e:good}, which also gives \(\ell\delta\le1/32\) and \(24\sqrt{4\ell\delta}<1/2\) in the application of Lemma~\ref{l:radial} below. If \(h>p/2\), the speed bound gives \(d(U_h,u)\le2M(T+1)\le80000\ell(T+1)Mh\). Otherwise consider a block of whole cells of duration at most \(2p\), entering with error \(d_{\rm in}\). At the first bad time the distance is at most \(2d_{\rm in}+7Mh\) by \eqref{e:good} and the speeds. At the grid point \(t_i\) just before that step both radii are at most \(r_0=4d_{\rm in}+17Mh\) by \eqref{e:confine}. For any bad step \(j\) in the block let \(b=d(x_j,u(t))\) at a bad time \(t\), and take \(\varepsilon=2\ell(a_j+b)^2\) in \eqref{e:hull}. If \(\delta=t_{j-1}-t_i\ge2h\), Lemma~\ref{l:radial} and \(24\sqrt{4\ell\delta}<1/2\) give
\[
 b\le24r_0+(a_j+b)/2+2Mh\le24r_0+b/2+5Mh/2 .
\]
For \(\delta<2h\) the direct speed bound is \(b\le2r_0+4Mh\). In either case every bad cell ends with error at most \(192d_{\rm in}+822Mh\). Applying \eqref{e:good} after such a cell bounds the entire block by \(384d_{\rm in}+1651Mh\). Divide \([0,T]\) at multiples of \(p\), rounding internal breakpoints down to grid times and the last one up. Each block has duration at most \(p+2h\le2p\). Iteration proves the assertion, for example with
\[
 C(\ell,T)=e^{2\ell(T+2)}\max\left(80000\ell(T+1),\
       1651\sum_{q=0}^{\lceil T/p\rceil-1}384^q\right).
\]
\end{proof}

\section{Extensions to transport spaces}\label{s:transport}

This section carries the construction to spaces of measures by three different routes. Section~\ref{s:diffuse} shows that the tetrahedral obstruction is not caused by atoms: in \(W_2(\Tcone)\) the failing tests use nonatomic laws, the minimizers form a continuum, and the flow of the chosen energy is built directly. Section~\ref{s:hk} finds the split in Hellinger--Kantorovich space, where the correction is a multiple of the mass radius and the split holds through the zero measure. Section~\ref{s:compact-complex} builds one correction for all observers on a two-dimensional Euclidean complex, which integrates against measures and gives the flow on its Wasserstein space.

\paragraph{Quadratic Wasserstein space.}
This paragraph fixes the notation for measures used here and in Sections~\ref{s:arrival} and~\ref{s:limits}. For any complete separable metric space \((Y,d)\), let \(\mathcal P_2(Y)\) denote the set of Borel probability measures \(\mu\) on \(Y\) with finite second moment \(\int_Y d^2(y_0,y)\,d\mu(y)<\infty\) (for some, hence every, \(y_0\in Y\)). Given \(\mu,\nu\in\mathcal P_2(Y)\), let \(\Gamma(\mu,\nu)\) be the set of couplings \(\pi\in\mathcal P(Y\times Y)\) with marginals \((\mathrm{pr}_1)_\#\pi=\mu\) and \((\mathrm{pr}_2)_\#\pi=\nu\). Here and below, \(\psi_\#\mu:=\mu\circ\psi^{-1}\) denotes the push-forward (image) of a measure \(\mu\) under a Borel map \(\psi\) \cite[Section~5.2]{AGS}; when \(\psi\) is written as an expression in the variables, as in \((\gamma_{pq}(s))_\#\pi\), it stands for the map \((p,q)\mapsto\gamma_{pq}(s)\). The \emph{quadratic Wasserstein space} \(W_2(Y):=(\mathcal P_2(Y),W_2)\) is endowed with the metric
\[
 W_2^2(\mu,\nu):=\inf_{\pi\in\Gamma(\mu,\nu)}\int_{Y\times Y} d^2(y,z)\,d\pi(y,z),
\]
whose attaining couplings form the nonempty set \(\Gamma_o(\mu,\nu)\) \cite[Section~7.1]{AGS}. A sequence \((\mu_n)\) of Borel probability measures on \(Y\) converges \emph{narrowly} to \(\mu\) if \(\int g\,d\mu_n\to\int g\,d\mu\) for every bounded continuous \(g:Y\to\mathbb R\), and \emph{narrow lower semicontinuity} is lower semicontinuity along narrowly convergent sequences \cite[Section~5.1]{AGS}. A functional \(\Phi\) on \(W_2(Y)\) is \emph{displacement \(\lambda\)-convex} if \eqref{e:admissible} holds for \(\Phi\) along every constant-speed \(W_2\)-geodesic between two points of \(D(\Phi)\), and \emph{weakly displacement \(\lambda\)-convex} if for any two points of \(D(\Phi)\) it holds along at least one; the latter is weak geodesic \(\lambda\)-convexity on \((\mathcal P_2(Y),W_2)\), and we use the two names as synonyms. Given \(a,\mu_0,\mu_1\in\mathcal P_2(Y)\), glue plans \(\pi_0\in\Gamma_o(a,\mu_0)\) and \(\pi_1\in\Gamma_o(a,\mu_1)\) along their common first marginal \cite[Lemma~5.3.2]{AGS} into the law of a triple \((Z,X_0,X_1)\). Then move \(X_0\) to \(X_1\) along a measurable choice of geodesics of \(Y\). The resulting curve of laws, with cost \(Q=\mathbb E\,d^2(X_0,X_1)\ge W_2^2(\mu_0,\mu_1)\), is called a \emph{curve glued over the anchor} \(a\), or \emph{glued curve}. Over a Hilbert space with linear interpolation these are the generalized geodesics of \cite[Definition~9.2.2]{AGS}. When \((Y,d)\) is a compact geodesic space, let \(\mathrm{Geo}(Y)\) be the space of constant-speed minimizing geodesics \(\gamma:[0,1]\to Y\) equipped with the supremum metric, and write \(e_t(\gamma):=\gamma(t)\) for evaluation at \(t\in[0,1]\). Every constant-speed \(W_2\)-geodesic \(\mu:[0,1]\to\mathcal P_2(Y)\) is represented by an optimal dynamic plan \(\boldsymbol\pi\in\mathcal P(\mathrm{Geo}(Y))\) satisfying \((e_t)_\#\boldsymbol\pi=\mu_t\) for all \(t\in[0,1]\) and \((e_0,e_1)_\#\boldsymbol\pi\in\Gamma_o(\mu_0,\mu_1)\) \cite[Proposition~2.10]{LV}.

\subsection{Diffuse minimizers over the tetrahedral cone}\label{s:diffuse}
In \(W_2(\Tcone)\) the endpoints of a failing comparison can all be nonatomic, and the observer can have a density. For a potential energy \(\int\phi\,d\mu\) every proximal problem splits into independent problems for particles. To show that the failures do not depend on this linearity, we compose with a strictly convex function \(f\). The supporting line of \(f\) at the step still reduces each proximal problem to particles, with a change of time, and \(1/2<f'<3/2\) keeps that change of time under control. The flow of this energy can be constructed on the entire space. Proposition~\ref{p:diffuse} is the measure-valued form of the failures in Theorem~\ref{t:taylor}.

\begin{proposition}[Diffuse tetrahedral failures]\label{p:diffuse}
Let \(\phi\) be the tetrahedral potential of Theorem~\ref{t:taylor} and \(f(z)=z+(\sqrt{1+z^2}-1)/2\). The energy \(\mathcal E(\mu)=f(\int\phi\,d\mu)\) is finite, Lipschitz and convex along every \(W_2\) geodesic. In every neighbourhood of \(\delta_o\), each sufficiently small \(\tau>0\) admits a nonatomic initial law having a continuum of distinct nonatomic exact proximal minimizers of \(\mathcal E\). For each fixed weaker convexity modulus \(-\ell\le0\), that is, for every \(\ell\ge0\) in the budget of \eqref{e:cap}, there is an observer with density on a planar rectangle that defeats both the pure arrival and the pure departure tests for \(\mathcal E\) with any available credit. In both tests the incoming step is exact and the turn is zero.
\end{proposition}
\begin{proof}
We first recall the potential and reduce proximal problems for \(\mathcal E\) to particles, then construct the two minimizers and the observer for both tests, and finally build the flow.

Let \(e=e_\beta\) be the terminal ray of the two cycle sectors, \(e_0\) their initial ray and \(N=(\sin\beta,-\cos\beta)\) the inward unit normal at \(e\) in each sector's development.

Use the convex Lipschitz potential \(\phi\) from Theorem~\ref{t:taylor}. On the sectors it is \(\max\{C e_0\cdot y,-e\cdot y\}\), where \(C=-2/\cos\beta\). Its extension to the other sectors is linear on each, with a sufficiently high common value at unit radius on the fourth ray. The extension dominates the sector potential after the 1-Lipschitz retraction onto the cycle and the fold identifying its two sectors. At \(p\) the third sector has tangential derivative \(-1\) and inward normal derivative \(n>0\). The two cycle sectors have inward derivative zero there.

Put \(m(\mu)=\int\phi\,d\mu\) and
\[
 f(z)=z+\tfrac12(\sqrt{1+z^2}-1),\qquad \mathcal E(\mu)=f(m(\mu)).
\]
Here \(1/2<f'<3/2\) and \(0<f''\le1/2\). The Lipschitz bound on \(\phi\) gives finiteness and \(W_2\)-Lipschitz continuity. For any Wasserstein geodesic, glue optimal couplings on its two sides at time \(t\in(0,1)\)~\cite[Lemma~5.3.2]{AGS}. Equality in the metric and \(L^2\) triangle inequalities puts the intermediate point at fraction \(t\) of a minimizing particle geodesic almost surely. Convexity of \(\phi\) along every such geodesic gives convexity of \(m\). Convexity on all base geodesics handles every choice among the Wasserstein geodesics. Composition with the increasing convex \(f\) gives displacement convexity of \(\mathcal E\).

For a measure \(A\), let a measurable kernel assign to each particle \(a\) a distribution on its minimizers of \(\phi(y)+d(a,y)^2/(2s)\); in the cases used below the minimizers are given by explicit formulas, so no selection theorem is needed. If \(X_1\) is the resulting marginal, then \(X_1\) minimizes \(m+W_2^2(A,\cdot)/(2s)\) against every measure in \(W_2(\Tcone)\). Indeed every coupling integrates at least the particle minimum, and the chosen coupling attains it. The supporting line to \(f\) at \(m(X_1)\) now gives an exact step for \(\mathcal E\) from \(A\) to \(X_1\) at time
\[
 \tau=s/f'(m(X_1)).
\]

\textbf{Two minimizers and their mixtures.} Let \(E\) have a uniform law on a compact interval \([e_-,e_+]\) in \(0<\epsilon<1/(C+\cos\beta)\). Choose the interval sufficiently close to zero that the directions of \(q_\epsilon=\epsilon e_0+e\) lie close to the terminal ray. Use \(A=\operatorname{Law}(s E e_0)\). For each \(\epsilon\), the points \(s q_\epsilon\) in the two different sectors both attain the particle minimum. Folding gives the planar lower bound \(-e\cdot y+|y-s\epsilon e_0|^2/(2s)\), with equality at each indicated point. The strict upper bound on \(\epsilon\) makes \(-e\cdot y\) active there. Every choice of the fraction sent into either sector, including a fraction depending on \(\epsilon\), gives the same mean \(m(X_1)=-s(1+\cos\beta\,\mathbb E E)\) and thus the same physical time \(\tau\). The function \(s\mapsto s/f'(m(X_1))\) is continuous and tends to zero as \(s\downarrow0\), so its image contains every sufficiently small positive time step. All these image measures have no atoms, and varying even a constant fraction gives distinct minimizers. For any fixed modulus and sufficiently small \(\tau\), \eqref{e:ags} would give a strictly lower proximal value between two of them~\cite[Assumption~4.0.1 and Theorem~4.1.2(i)]{AGS}.

\textbf{One observer for both tests.} First fix \(e_-,e_+\) as above, with \(e_+\le1\), and a sufficiently small \(0<\eta\le1/4\). Next choose the observer scale \(\rho\), and only then decrease \(s\). Choose \((U,V)\) uniformly on \([\rho,(1+\eta)\rho]\times[\eta\rho,2\eta\rho]\), and let \(\nu\) be the law of \(Ue+VN\) in sector 2. Choose \(\eta\) small enough that the rectangle lies in the terminal linear region and the local three-page book about its foot gives the ambient distances used below. Write \(F_\nu(\mu)=W_2^2(\mu,\nu)/2\) and \(H_{\mu_1\mu_2}=F_\nu(\mu_2)-F_\nu(\mu_1)\). The tests are \eqref{e:static} on \(W_2(\Tcone)\), with \(S=0\) for arrival and \(S=H\) for departure. At an exact step the three allowed credits, whenever available, obey
\[
 B\le \tau[\mathcal E(\nu)-\mathcal E(X_1)+\ell F_\nu(X_1)]
\]
for the proposed modulus \(-\ell\le0\), by the ordinary angle estimate of Lemma~\ref{l:euler-endpoint}, the initial-drop estimate~\cite[proof of Lemma~3.1]{OP} or the joint comparison. In the last case the credit equals \(F_\nu(X_1)-F_\nu(A)+W_2^2(A,X_1)/2\)~\cite[Assumption~4.0.1 and Theorem~4.1.2(ii), (4.1.2)]{AGS}.

For \textbf{arrival}, take all \(x_\epsilon=s q_\epsilon\) in sector 1 and continue to \(b_\epsilon=x_\epsilon+s e\). Because all paired supports in \(A,X_1,B_1\) lie inside sector 1 (of opening angle \(\beta<\pi\)), and the alternative cycle arc is longer while detours via the fourth vertex cost more, the cone distance on their supports agrees with the planar Euclidean distance of sector 1. In a flat chart Jensen's inequality bounds the transport cost below by the squared distance of the barycenters, with equality only for translation couplings. Thus this barycenter bound is attained by matching the same \(\epsilon\), forcing the translation couplings, with unique matched particle geodesics, \(W_2(A,X_1)=W_2(X_1,B_1)=s\), and \(W_2(A,B_1)=2s\). Hence the two Wasserstein arms are straight and opposite with zero turn \(\Delta=0\).

For any \(w=ue+vN\) in the observer rectangle, unfold it into sector 1 through the initial ray at \(a=s\epsilon e_0\) and through the terminal ray at \(x=x_\epsilon\). The two representatives \(w^-,w^+\) satisfy \(e_0\cdot(w^--w^+)=2v\sin\beta\), \(e\cdot w^+=u\). Expansion gives
\[
 \tfrac12\big[|x-w^+|^2-|a-w^-|^2\big]
 =s[\phi(w)-\phi(x)]-s^2/2+2s\epsilon v\sin\beta .
\]
Since \(d(x,w)=|x-w^+|\) and \(d(a,w)\le|a-w^-|\), the right side is a lower bound for \([d(x,w)^2-d(a,w)^2]/2\). The two transport problems have the same set of couplings of the parameter \(\epsilon\) with \((u,v)\). Integrating this inequality and then taking infima gives
\[
 F_\nu(X_1)-F_\nu(A)\ge
 s[m(\nu)-m(X_1)]-s^2/2+2s e_-\,\eta\rho\sin\beta .
\]
This lower bound allows the optimal coupling to change. Taylor's inequality for \(f\) bounds \(\tau[\mathcal E(\nu)-\mathcal E(X_1)]-s[m(\nu)-m(X_1)]\) from above by \(s|m(\nu)-m(X_1)|^2/2\). For \(s\le\rho\), \(m(\nu)=-\mathbb E U\) and \(-s\le m(X_1)\le0\), so \(|m(\nu)-m(X_1)|\le(1+\eta)\rho\). The support radii of \(X_1,\nu\) are at most \(2\rho\) each, giving \(F_\nu(X_1)\le8\rho^2\). As \(\tau\le2s\), a sufficient scale condition is
\[
 \bigl((1+\eta)^2/2+16\ell\bigr)\rho< e_-\eta\sin\beta .
\]
Then the linear excess is at least \(s e_-\eta\rho\sin\beta-s^2/2\) and exceeds every uniform quadratic step remainder for small \(s\). The observer scale is chosen first because the convex Taylor correction grows quadratically with \(\rho\).

For \textbf{departure}, use the same \(\nu\) and the law of the same tangential coordinate \(U\). At a given \(u\) take the node \(x_0=ue\), predecessor \(a_0=(u-s)e+snN\) on the third sector and successor \(b_0=(u+s)e+snN\) in sector 1, using the inward normal of each sector. Take \(s\ll\rho/n^2\) with the fixed \(n\) of the construction. Then \(x_0\) is an exact particle minimizer. This is the flat-book calculation at \(p\) for the stated normal slope \(n\), uniformly for these \(u\). Competitors with objective at most its value at the anchor lie within \(2s\operatorname{Lip}\phi\) of that anchor, hence within the chart. The node law \(X_0\) and the observer have the same mean \(m(X_0)=m(\nu)=-\mathbb E U\). Thus the departure test uses physical time \(\tau_0=s/f'(m(X_0))\), while the separate arrival test uses \(\tau_1=s/f'(m(X_1))\).

Across each pair of these sectors the cost is the sum of the tangential and normal squares in the unfolding. The tangential law of \(\nu\) equals that of \(U\), so matching identical labels gives zero tangential cost at the node and minimizes the shifted tangential square by the barycenter bound. The normal term in each observer comparison depends only on \(V\). In particular the moving arms are unique translations giving zero turn, and for their laws \(X_0,B_0\),
\[
 F_\nu(B_0)-F_\nu(X_0)=s n\,\mathbb E V+\tfrac12s^2(1+n^2).
\]
The credit is at most \(\tau_0\ell F_\nu(X_0)\le4\ell s\eta^2\rho^2\). Choose \(\rho\) also to satisfy \(4\ell\eta\rho<n/2\). The linear term \(sn\mathbb E V\ge sn\eta\rho\) then exceeds the credit and every uniform quadratic step allowance for small \(s\). Both tests fit in the prescribed apex ball. As on the base, the oblique outgoing edge into the low sector (the sectors called low and high in Section~\ref{s:scalar-slope}) is a free geodesic after the exact incoming step: each particle performs the base test, integration gives the transported inequalities, and the supporting line and the change of time carry the failures over to an energy that is nonlinear in the measure.

\textbf{The flow on the full space.} Since \(\Tcone\) is not compact, Theorem~\ref{t:compact-complex} does not apply to \(W_2(\Tcone)\). For this energy we build the flow directly: the linear part is moved by pushing measures along the base flow, and \(f\) becomes a change of clock. Theorems~\ref{t:split} and~\ref{t:taylor} give the base \(\mathrm{EVI}_0\) semigroup \(\mathsf S_s\) of \(\phi\). Sturm obtains the flow of an integrated potential by pushing measures along its base flow in the RCD setting \cite[Appendix~1, Corollary~3, (12)]{Stu18}. On \(W_2(\mathbb T)\) we use the same coupling argument. For every initial \(\mu_0\in W_2(\mathbb T)\), the curve \(v_s=(\mathsf S_s)_\#\mu_0\) satisfies \(\mathrm{EVI}_0\) for \(m\). Indeed, fix \(\sigma\in W_2(\mathbb T)\) and an optimal coupling of \(v_s,\sigma\). Integrate the base EVI over the coupling from time 0 to time \(h\), moving only its first coordinate. The resulting coupling of \(v_{s+h},\sigma\) gives
\[
 F_\sigma(v_{s+h})-F_\sigma(v_s)
 \le\int_0^h [m(\sigma)-m(v_{s+u})]\,du .
\]
The base speed is bounded by \(\operatorname{Lip}\phi\), so these measures retain finite second moments and \(v_s\) is Lipschitz in \(W_2\). Define \(t(s)=\int_0^s 1/f'(m(v_u))\,du\) and invert this strictly increasing clock. The upper time derivative of \(F_\sigma(v_{s(t)})\) is bounded by \(f'(m(v_{s(t)}))[m(\sigma)-m(v_{s(t)})]\le\mathcal E(\sigma)-\mathcal E(v_{s(t)})\). Thus the time change gives the unique \(\mathrm{EVI}_0\) flow of this nonlinear energy on the whole Wasserstein space~\cite[Theorems~3.3 and~3.5 and Corollary~3.8]{MS}.

Exact steps exist for every \(A\) and \(\tau>0\). The Lipschitz bound on \(\mathcal E\) and the quadratic penalty bound the second moments of any minimizing sequence. Closed bounded subsets of \(\mathbb T\) are compact, which gives tightness \cite[Theorem~5.1.3]{AGS}. Along a narrowly converging subsequence the uniform second-moment bound gives uniform integrability of the first moment, so the integral of the continuous, at-most-linear \(\phi\) converges. Lower semicontinuity of the quadratic transport cost \cite[Proposition~7.1.3]{AGS} gives a minimizer. The energy has full geodesic domain and bounded slope. Given existence of the flow, the EVI error estimate of \cite[Corollary~5.6]{MS} for an exact uniform-step scheme \(U_\tau\) with the same initial measure yields
\[
 \sup_{0\le t\le T}W_2(\mu_t,U_\tau(t))
 \le \bigl(\sqrt{\tau(T+\tau)}+\tau\bigr)\,\tfrac32\operatorname{Lip}\phi .
\]
Here \(t_\tau\le t+\tau\), and the initial descending slope is bounded by the Lipschitz constant of \(\mathcal E\). The estimate is uniform over initial measures and choices of minimizers.
\end{proof}

\subsection{The mass radius in Hellinger--Kantorovich space}\label{s:hk}
We recall the Hellinger--Kantorovich distance, split its square by a multiple of the mass radius (Proposition~\ref{p:hk}), give a second route along glued curves for any base diameter, and then explain why some correction is needed near the zero measure.

Let \(\Omega\subset\mathbb R^d\) be nonempty, compact and convex, and let \(\mathcal M_+(\Omega)\) denote the space of finite nonnegative Borel measures on \(\Omega\). Introduce the metric cone \(\mathfrak C(\Omega):=(\Omega\times[0,\infty))/(\Omega\times\{0\})\) with cone distance
\[
 d_{\mathfrak C}^2([p,s],[q,u]):=s^2+u^2-2su\cos\bigl(\min\{|p-q|,\pi/2\}\bigr).
\]
A finite nonnegative Borel measure \(\Lambda\) on \(\mathfrak C(\Omega)\times\mathfrak C(\Omega)\) has \emph{homogeneous marginals} \((\mu,\nu)\) if \(\int s^2\varphi(p)\,d\Lambda=\int_\Omega\varphi\,d\mu\) and \(\int u^2\psi(q)\,d\Lambda=\int_\Omega\psi\,d\nu\) for all bounded Borel \(\varphi,\psi:\Omega\to\mathbb R\). The \emph{Hellinger--Kantorovich distance} \(\mathsf{HK}\) on \(\mathcal M_+(\Omega)\) \cite{LMS16,LMS} (developed independently in \cite{CPSV,KMV}) is defined by
\[
 \mathsf{HK}^2(\mu,\nu):=\inf_{\Lambda}\int_{\mathfrak C(\Omega)\times\mathfrak C(\Omega)} d_{\mathfrak C}^2([p,s],[q,u])\,d\Lambda,
\]
where the infimum runs over all \(\Lambda\) with homogeneous marginals \((\mu,\nu)\) \cite[Theorem~7.20]{LMS}. In particular, the distance to the zero measure is the \emph{mass radius} \(r(\mu):=\mathsf{HK}(\mu,0)=\sqrt{\mu(\Omega)}\).

The zero measure plays the role of an apex: mass scaling acts as dilation, and \(r(\mu)\) is the distance to it. Near the zero measure neither classical route applies: on a planar base with nonempty interior and diameter less than \(\pi/2\), no ball about it carries a uniform semiconcavity bound for the squared distance or any upper curvature bound (see the two tests at the end of this subsection). On graph cones the incoming part of the split contains the radial term \(sr\), the observer radius times the radius (Section~\ref{s:graph-formula}). Proposition~\ref{p:hk} shows that the analogous term, with the factor \(c^{-2}\), where \(c=\cos(\operatorname{diam}\Omega)\), splits the squared Hellinger--Kantorovich distance on the whole space when the base has diameter less than \(\pi/2\). The correction depends on the observer only through its mass.

\begin{proposition}\label{p:hk}
If \(\delta_\Omega:=\operatorname{diam}\Omega<\pi/2\), put \(c=\cos\delta_\Omega,\ R=r(\nu)\). On the entire space, including at the zero measure, a spatial split is
\[
 A_\nu(\mu)=c^{-2}R\,r(\mu),\qquad G_\nu(\mu)=\mathsf{HK}^2(\mu,\nu)/2-A_\nu(\mu).
\]
Here \(A_\nu\) is convex and \(G_\nu\) is \(1\)-semiconcave on every ordinary geodesic. Every proper lower semicontinuous weakly geodesically \(\lambda\)-convex energy has the flow and convergence of Theorem~\ref{t:split}. Exact steps exist for all sufficiently small meshes.
\end{proposition}
On compact convex domains with nonempty interior and arbitrary diameter, Laschos and Mielke state EVI existence for finite-energy data and scheme convergence from densities bounded above and away from zero for the internal energies of their Assumption~A \cite[Theorems~5.9, 6.1 and~6.6]{LaM22}. Proposition~\ref{p:hk} gives a split valid through zero mass for every proper lower semicontinuous weakly geodesically \(\lambda\)-convex energy when \(\delta_\Omega<\pi/2\).

The idea of the proof is to bound the second derivative of \(F_\nu\) along a geodesic of speed \(L\). The radial part already has second derivative equal to the squared speed. The extra positive curvature comes from the motion of particle positions relative to the observer, weighted by the ratio of observer radius to particle radius. By duality this ratio is at most \(R/(c^2r)\), which is where \(\delta_\Omega<\pi/2\) enters, through \(c=\cos\delta_\Omega>0\). The ratio can be large near the zero measure, but for particles of radius \(s\) at positions \(p\), the mass radius satisfies \(rr''\ge\mathbb E s^2|\dot p|^2\), so the extra curvature is at most \(c^{-2}Rr''\). Subtracting the convex function \(c^{-2}Rr\) therefore leaves a \(1\)-semiconcave function. The proof has three steps: (i) the dual problem gives the ratio bound \eqref{e:ratio} on every optimal plan; (ii) freezing an optimal observer plan at a contact time gives an upper support of \(F_\nu\) along the geodesic with second derivative at most \(L^2+c^{-2}Rr''\); (iii) the angle inequality follows from the local angle condition of this space, applied once to the observer geodesic and once to a radial geodesic.

\begin{proof}
\emph{Step (i): the ratio bound.} Write \(k(p,q)=\cos|p-q|\), \(r=r(\mu)\), and let \(I=(r^2+R^2-\mathsf{HK}^2(\mu,\nu))/2\) be the \emph{affinity} of \(\mu\) and \(\nu\). The cone and dual formulas are
\[
 I=\max_\Lambda\int su\,k(p,q)\,d\Lambda
   =\inf_{a(p)b(q)\ge k(p,q)^2}\tfrac12\left(\int a\,d\mu+\int b\,d\nu\right).
\]
Here \(a,b>0\), and \(\Lambda\) has homogeneous marginals \(\mu,\nu\), meaning that the particle masses use the squared radii \(s^2,u^2\) \cite[Theorems~6.3(a) and~7.20, Problem~7.4]{LMS}. The second formula follows from the product constraint in the entropy-transport dual by writing the two factors as \(a,b\) and subtracting the dual objective from \((r^2+R^2)/2\). Assume first \(rR>0\); we show that the dual problem has a minimizing pair. Replacing a factor by the supremum of \(k^2\) divided by the other factor improves feasibility-preserving competitors, and after both transforms each factor has supremum/infimum ratio at most \(c^{-2}\). Reciprocal rescaling equalizes the two integrals, and their limit lies in \([crR,rR]\) by a product plan and Cauchy--Schwarz. The transformed factors are uniformly bounded above and away from zero, and the transforms are equicontinuous by uniform continuity of \(k^2\) (the first transform can be repeated after the second with the same value). Hence a minimizing pair exists, and its two integrals equal \(I\). Integration of \(ab\ge c^2\) gives \(b(q)\ge c^2r^2/I\). Equality in \(2su k\le as^2+bu^2\) on an optimal plan implies \(u/s=k/b(q)\) on nonzero pairs and excludes pairs with just one zero radius. Thus
\begin{equation}\label{e:ratio}
 u/s\le R/(c^2r)
\end{equation}
on every optimal plan.

\emph{Step (ii): an upper support along a geodesic.} Let \(\mu_t\) be a geodesic of speed \(L\). Lift it to random cone particles \((s(t),p(t))\) of constant particle speed \(l\), with \(\mathbb E l^2=L^2\) \cite[Theorem~8.6]{LMS}. A geodesic is straight in the polar development over its base segment. Hence \((s^2/2)''=l^2,\ s''=s|\dot p|^2,\ (s^2\dot p)'=0\) at positive radius. The quadratic mass law is \cite[Proposition~5.1]{LMS16}. Integrating gives convexity of \(r(t)\) and, when \(r(t)>0\),
\[
 rr''=L^2-(r')^2,\qquad
 \mathbb E s^2|\dot p|^2\le L^2-(r')^2.
\]
At an interior contact time \(t_0\) glue an optimal observer to the particles. More precisely, weight the optimal observer plan by the current squared radius and disintegrate over the current site \(p\). Sample \((q,u/s)\) conditionally at \(p(t_0)\), and take the fixed observer radius \(u=s(t_0)(u/s)\). This preserves its homogeneous marginal. At interior time zero-radius particles are identically zero by \(\delta_\Omega<\pi/2\). The function
\[
 H(t)=\tfrac12\mathbb E\big[s(t)^2+u^2-2u s(t)\cos|p(t)-q|\big]
\]
touches \(F_\nu(\mu_t)\) from above. For \(k_q(p)=\cos|p-q|\), the radial and transverse eigenvalues of \(\nabla^2k_q+k_q I_d\) are respectively \(0\) and \(\cos z-\sin z/z\ge-1\), where \(z=|p-q|\). The particle identities give \((s k_q(p))''=s(\nabla^2k_q+k_q I_d)(\dot p,\dot p)\). Thus \eqref{e:ratio} gives
\[
 H''(t_0)\le L^2+c^{-2}R\,r''(t_0).
\]
Differentiation under the integral holds locally: \(s(t)\ge c\min(t,1-t)(s(0)+s(1))\), \(l\le s(0)+s(1)\), and \(u/s(t)\) is locally uniformly bounded by \eqref{e:ratio} at contact. Second derivatives are dominated by a constant times \(l^2\). Subtract \(c^{-2}Rr(t)+(L^2+\varepsilon)t^2/2\) from \(H(t)\). A strict dip below an affine secant would give an interior minimum with an upper support of strictly negative second derivative. Taking \(\varepsilon\downarrow0\) proves the claimed semiconcavity. Continuity supplies the endpoints. For the zero observer use \(F_0=r^2/2\) directly. Both summands are uniformly Lipschitz on bounded patches.

\emph{Step (iii): the angle inequality.} We use the local angle condition on this HK space \cite[Theorem~4.2]{LaM}\cite[Definition~6]{Sav}. It remains to express the derivatives of the correction through the same angle condition as the observer. At \(x\ne0\) the radial geodesic from \(x\) to \(4x\) has length \(r(x)\), since multiplying a measure by four doubles its mass radius, and it has pairing \(r(x)D_\alpha r\) with any moving arm \(\alpha\), by the cone cosine law and the quadratic formula for \(r(t)^2\). Apply the local angle condition once with the observer geodesic and once with this radial geodesic (compare the passage from (5.6) to (5.7) in \cite[Proposition~5.7]{LaM22}). The two bounds add to \eqref{e:star} with coefficient \(\mathsf{HK}(x,\nu)+c^{-2}R\), which is bounded on bounded patches. At \(x=0\), scaling radii gives \(D_\xi r=h\ge0\) and \(D_\zeta r=k\ge0\), while homogeneity of \(\mathsf{HK}\) and the product-plan bound \(I\ge crR\ge0\) give \(P(\xi,\eta),P(\zeta,\eta)\ge0\) directly (since \(\cos|p-q|\ge c>0\) everywhere on \(\Omega\times\Omega\)); hence \eqref{e:star} holds at \(x=0\) with all terms nonnegative. Apply Theorem~\ref{t:split}. Closed HK balls over compact \(\Omega\) are compact \cite[Corollary~7.16]{LMS}, so the quadratic minorant ensures proximal attainment.
\end{proof}
Away from the zero measure the same upper support bounds the semiconcavity of the squared distance itself. For endpoints of mass at least \(m>0\), the affinity bound gives \(r(t)^2\ge c((1-t)r(0)+tr(1))^2\ge cm\). Inserting \(rr''=L^2-(r')^2\le L^2\) and \(r\ge\sqrt{cm}\) in the upper-support estimate of the proof shows that \(F_\nu\) itself is \((1+c^{-5/2}\sqrt{\nu(\Omega)/m})\)-semiconcave on each such geodesic. Earlier semiconcavity estimates impose upper and lower density bounds \cite[Theorem~4.8]{LaM} and \cite[Theorem~6.1]{LaM22}.

\paragraph{Comparison along glued curves for an energy class.}
The diameter restriction entered through the observer ratio \eqref{e:ratio}. For particular energies a different route works on any base diameter: along projected glued curves chosen from the anchor, the squared distance to the anchor satisfies the convex estimate, so the whole increment can be charged to arrival, and the joint comparison holds for the energy classes below, with first-order error. This is the counterpart of Section~\ref{s:cat0-base}. We first construct the curves and their comparison inequality, and then list the energies that can be tested on them.

Allow \(\Omega\) of arbitrary diameter. Let \(\mathfrak C_\pi\) denote the same cone \(\Omega\times[0,\infty)/(\Omega\times\{0\})\) equipped with the \(\pi\)-truncated cone distance \(d_\pi^2([p,s],[q,u]):=s^2+u^2-2su\cos(\min\{|p-q|,\pi\})\). It is \(\CAT(0)\), because the convex Euclidean base is \(\CAT(1)\) and the metric cone theorem applies \cite[Proposition~9.18 and Theorem~11.7(a)]{AKP}. Note that \(d_{\mathfrak C}\le d_\pi\) everywhere, with equality whenever either radius vanishes or \(|p-q|\le\pi/2\). The homogeneous projection \(\mathfrak h\) sends a cone law to its squared-radius-weighted base measure. Given an anchor \(a\) and endpoints \(\mu_0,\mu_1\), in any optimal \(\mathsf{HK}\)-plan for \((a,\mu_i)\) every pair with \(|p-q|\ge\pi/2\) has squared cost \(s^2+u^2\). Splitting such pairs through the apex into \(([p,s],0)\) and \((0,[q,u])\) therefore preserves the homogeneous marginals and the optimal \(\mathsf{HK}\)-cost, and it ensures \(d_\pi=d_{\mathfrak C}\) almost surely under each plan. Gluing via a bounded-radius common lift produces \((Z,X_0,X_1)\) on \(\mathfrak C_\pi\) with both \((Z,X_i)\) optimal for \(\mathsf{HK}(a,\mu_i)\) and satisfying \(d_\pi(Z,X_i)=d_{\mathfrak C}(Z,X_i)\) almost surely \cite[Lemmas~7.10--7.11 and Remark~7.12]{LMS}. Let \(X_t\) be the point at fraction \(t\) of the \(d_\pi\)-cone geodesic between \(X_0\) and \(X_1\). This map depends continuously on the endpoints \cite[Proposition~II.2.2]{BH}, so \(X_t\) is measurable. Set \(\mu_t=\mathfrak h(\operatorname{Law}X_t)\) and \(Q=\mathbb E d_\pi^2(X_0,X_1)\ge\mathbb E d_{\mathfrak C}^2(X_0,X_1)\ge\mathsf{HK}^2(\mu_0,\mu_1)\). Projection contracts with respect to \(d_{\mathfrak C}\le d_\pi\) \cite[Corollary~7.7]{LMS}, so integrated \(\CAT(0)\) comparison in \(\mathfrak C_\pi\) yields
\[
 F_a(\mu_t)\le\tfrac12\mathbb E d_\pi^2(Z,X_t)\le(1-t)F_a(\mu_0)+tF_a(\mu_1)-t(1-t)Q/2,\qquad
 Q\ge\mathsf{HK}^2(\mu_0,\mu_1).
\]
L\'eger, Todeschi and Vialard obtain projected interpolations from lifted segments on cones with nonnegative cross-curvature \cite[Theorem~4.20 and discussion after Example~4.22]{LTV}. The glued law and its integrated squared particle cost are the cone counterparts of the Hilbert-base construction in \cite[Lemma~9.2.1, (9.2.7a)--(9.2.7c), Definitions~9.2.2 and~9.2.4, and Lemma~9.2.7]{AGS}. Here the comparison uses the \(\CAT(0)\) inequality on the cone. The ordinary-geodesic convexity criteria for HK integral functionals in \cite[Theorem~7.2]{LMSfine} concern a different choice of curve. The following energies can be tested on this projected glued curve.
\begin{itemize}
\item For a lower semicontinuous \(V:\Omega\to(-\infty,+\infty]\) whose lift \(s^2V(p)\) (zero at the vertex) is \(\lambda\)-convex along the geodesics of \(\mathfrak C_\pi\), integrate the particle inequality to obtain \eqref{e:admissible} for \(\int V\,d\mu_t\) with cost \(Q\). For continuous \(V\), the equivalence on HK geodesics with convexity of \(s^2V(p)\) is \cite[Proposition~5.2]{LMS16}. Conversely, if \(\delta_\Omega<\pi/2\), weak geodesic \(\lambda\)-convexity of this linear energy on the Hellinger--Kantorovich space also implies the lifted condition for lower semicontinuous \(V\). This converse is not used below, and we only sketch the reason: positive Diracs have a unique HK geodesic given by the single cone geodesic: \eqref{e:ratio} in both directions and equality in the dual bound fix the ratio on optimal pairs, and the lift characterization \cite[Theorem~8.6]{LMS} determines the interpolants. A zero endpoint gives the unique radial geodesic. For the zero endpoint and the unique geodesic between positive Diracs strictly below the cutoff, see \cite[discussion after Proposition~5.2 and \S5.2]{LMS16}.
\item If \(g:\Omega\to[0,\infty)\) is lower semicontinuous and \(s g(p)\) is convex along the geodesics of \(\mathfrak C_\pi\), the energy \((\int g^2\,d\mu)^{1/2}\) is convex on the projected curve by the \(L^2\) triangle inequality.
\item A proper lower semicontinuous convex nondecreasing function of mass, or of its square root, gives a convex energy on this curve. Indeed \(r_t^2=(1-t)r_0^2+tr_1^2-t(1-t)Q\) and \(Q\ge(r_0-r_1)^2\) give the convexity bounds for both quantities.
\end{itemize}
It remains to verify the joint comparison for these energies. For proper energies of these forms, compactness of the base gives lower semicontinuity and a lower bound on bounded balls. For \(V\), subtract its finite lower bound before applying lower semicontinuity of the integral. Add the energy and penalty bounds before replacing \(Q\) by the squared endpoint distance, using \(1/\tau+\lambda>0\). This proves \eqref{e:ags}, including for proper sums with summed moduli. The AGS theorem gives unique proximal steps, EVI generation and first-order distance error from finite initial slope \cite[Theorems~4.1.2(i), 4.0.4, 4.0.7, 4.0.9 and~4.0.10, Corollary~4.4.3]{AGS}.

\paragraph{Two curvature tests near zero mass.}
The following tests show why a correction is needed near the zero measure; they concern the geometry of the space, not the energy.
Sturm combines mass scaling with his curvature formulas to exclude both Alexandrov curvature bounds for HK over Euclidean space and over flat tori in dimension at least two \cite[Remark~5.17, Theorem~5.18 and Corollary~6.16]{Stu26}. His nonnegative-curvature criterion uses \cite[Theorem~8.8]{LMS}. The tests here exhibit both failures in every ball about zero on a planar convex base of diameter less than \(\pi/2\). For such a base with nonempty interior, positive Diracs form the metric cone with smooth interior metric \(dr^2+r^2|dp|^2\). Its tangential planes have sectional curvature \(-1/r^2\), by the warped-product curvature formula \cite[Lemma~4.13]{Stu26}. One can see the effect on semiconcavity from two Diracs of radius \(r\) at \(0,\theta e_1\) and an observer of radius \(R\) at \(\theta e_1/2+y e_2\). The midpoint has radius \(r\cos(\theta/2)\). The cosine law requires a semiconcavity constant at least
\[
 1+\frac{2R}{r}\,
 \frac{\cos(\theta/2)\cos y-\cos\sqrt{\theta^2/4+y^2}}{\sin^2(\theta/2)} .
\]
For \(y=\theta/2>0\) sufficiently small the numerator is positive by Taylor expansion (the term of degree four is \((\theta/2)^4/6\)). Choose the triangle inside the base by translation. Then fixed \(R>0\) and \(r\downarrow0\) exclude a uniform uncorrected departure bound in every zero-centred ball. The unbounded negative tangential curvature is responsible for this failure. The base sites in the example of \cite[\S5.6]{LMS16} reach the cutoff distance \(\pi/2\). The present test fits inside \(\delta_\Omega<\pi/2\).

The nonunique optimal plans in \cite[Example~3.10(i)]{LMS16} and \cite[Example~3.8]{LMS} already illustrate the obstruction to an upper curvature bound. In a sufficiently small disk, equal masses at \(\pm a e_1\) and at \(\pm a e_2\) have a common positive cross affinity. Both permutations with unit radii are optimal by Cauchy--Schwarz and give distinct midpoint supports. Mass scaling brings the two geodesics arbitrarily close to zero. The following quadrilateral detects the upper-bound failure with diffuse laws. Choose an interior disk and let \(\rho_\delta\) be uniform probability on its concentric disk of radius \(\delta\), in coordinates centred at zero. Put \(A=\operatorname{diag}(1,-1)\), \(B=\left(\begin{smallmatrix}0&1\\1&0\end{smallmatrix}\right)\), fix \(0<s\le1/2\), and use the four probabilities \((I\pm sA)_\#\rho_\delta,(I\pm sB)_\#\rho_\delta\) in alternating cyclic order. A common mass factor \(r_0^2\) scales squared distances by \(r_0^2\). For unit mass each adjacent squared HK edge is at most \(\delta^2(s^2-(\sqrt{1+s^4}-1))\). Indeed, for adjacent matrices \(U,V\), couple \(Ux\) with \(VOx\) at radius one using the orthogonal polar factor maximizing \(\operatorname{tr}(UVO)\). The covariance is \(\delta^2I/4\), \(2(1-\cos d)\le d^2\), and the sum of the singular values of \(UV\) is \(2\sqrt{1+s^4}\).

To bound the diagonals from below, take for a diagonal \(H=A\) or \(B\), \(U=I+sH,\ V=I-sH,\ T=VU^{-1}>0\). The quadratic potentials \(\varphi(y)=y^\top(I-T)y/2,\ \psi(z)=z^\top(I-T^{-1})z/2\) obey \(\varphi(y)+\psi(z)\le|y-z|^2/2\) by completing the square. Since \(\cos^2d\le e^{-d^2}\) on the base, \(e^{-2\varphi},e^{-2\psi}\) are feasible in the affinity dual. Their exponents on the pushing disk are \(\mp2s x^\top Hx-2s^2|x|^2\). Symmetry and \(\mathbb E|x|^2=\delta^2/2\) give \(I_{\rm diag}\le1-s^2\delta^2+O_s(\delta^4)\) by Taylor's formula uniformly on the disk. Each squared diagonal is therefore at least \(2s^2\delta^2-O_s(\delta^4)\). The sum of the squared diagonals exceeds the sum of the squared edges by at least \(4(\sqrt{1+s^4}-1)\delta^2-O_s(\delta^4)>0\) for small \(\delta\). This excess is incompatible with nonpositive curvature. In a CAT(0) space, apply point-on-side comparison at the midpoint \(m\) of the first diagonal \([x_1,x_3]\) from both other vertices \cite[Theorem~9.14(b)]{AKP}. Adding and using \(d^2(x_2,x_4)\le2d^2(x_2,m)+2d^2(x_4,m)\) bounds the sum of the two squared diagonals by the sum of the four squared edges. The displayed excess violates that bound. If a ball about zero were CAT\((\kappa)\), homogeneity would give expanding balls with upper curvature bound tending to zero. The balls are geodesically convex by the mass identity. Passing midpoint comparison to the limit would give CAT(0) midpoint comparison for this fixed quadrilateral. Thus no ball about zero has any finite Alexandrov upper curvature bound.

\subsection{Finite Euclidean simplicial complexes of dimension at most two and their Wasserstein spaces}
\label{s:compact-complex}
This subsection gives the third route to measures: on a compact two-dimensional Euclidean complex one correction serves every observer, so the split can be integrated against measures (Theorem~\ref{t:compact-complex}).

A \emph{connected finite Euclidean simplicial complex of dimension at most two} is a finite connected simplicial complex \(Y\) of dimension at most two whose \(1\)- and \(2\)-simplices carry nondegenerate Euclidean segment and triangle metrics agreeing isometrically along shared faces, equipped with the induced intrinsic length metric \(d_Y\) \cite[Chapter~I.7]{BH}. At every point \(p\in Y\), the unit directions form a finite metric graph \(\operatorname{Lk}(p)\) (the \emph{link} of \(p\)), and a small ball around \(p\) is isometric to a ball about the apex in the Euclidean cone \(C(\operatorname{Lk}(p))\). The \emph{total angle} at a vertex is the sum of the angles at that vertex of the triangles that contain it, that is, the total length of its link.

\begin{theorem}\label{t:compact-complex}
Let \(Y\) be a connected finite simplicial complex of dimension at most two,
with compatible nondegenerate Euclidean metrics on its simplices and the
intrinsic length metric. On both \(Y\) and \((\mathcal P_2(Y),W_2)\), every
proper lower semicontinuous weakly geodesically \(\lambda\)-convex energy
generates a unique global \(\EVI_\lambda\) flow on the closure of its domain.
All exact schemes from a finite-energy initial point converge locally
uniformly in time. From finite initial slope the distance error is
\(O_T(\sqrt\tau)\).
\end{theorem}
\begin{proof}
The singleton is immediate. Write \(d_0=\operatorname{diam}Y>0\). We construct
a \emph{single} Lipschitz function \(B\) for which all base geodesics obey
\begin{equation}\label{e:compact-transfer}
 F_w(b)-F_w(x)-[B(a)+B(b)-2B(x)]
 \le P(\xi,\eta)+C(\Delta+h^2+k^2).
\end{equation}
The same potential for every observer will allow integration on \(\mathcal P_2(Y)\).

\emph{Plan.} Inequality \eqref{e:compact-transfer} is \eqref{e:static} for the split \(A_w=B\), \(G_w=F_w-B\), in which the semiconvex part is the same for every observer. It must be the same so that \(\mathcal B(\mu)=\int B\,d\mu\) is a single function on measures and \eqref{e:compact-transfer} can be integrated particle by particle. On each chart it must also dominate the local correction even for a distant observer moved into the chart, which explains its large coefficients. The construction rests on one observation: adding a Lipschitz semiconvex function to \(A_w\) and subtracting it from \(G_w\) changes \eqref{e:static} only by an admissible error, since its second differences at a node are at least \(-L\Delta-\tfrac K2(h^2+k^2)\) (shown below). On each cone chart we may therefore replace the observer-dependent graph correction \(sV_i\) of Section~\ref{s:graph} by a fixed multiple that dominates it for all observers of bounded radius, and patch the charts with cutoffs. We first prove \eqref{e:compact-transfer} on the base, then integrate it and apply Theorem~\ref{t:chain-generation}.

A correction that does not depend on the observer already appears on convex surfaces: in each graph chart Rataj and Zaj\'{i}\v{c}ek subtract one convex function from the squared intrinsic distance to every point and obtain a concave function of the chart coordinate \cite[Proposition~3.3 and the proof of Theorem~3.8]{RZ}. Here \(B\) controls the second difference on successive intrinsic geodesics, at branching points as well. For the measure-valued Hessian in Perelman's DC structure \cite{Per} see \cite[Definition~5.1 and Theorem~7.4]{AB}.

\emph{Local corrections.} Every point has a Euclidean cone chart on its finite link
\cite[Theorem~I.7.16 and I.7.38--39]{BH}. Take a finite cover by \(B(o_i,r_i)\) such
that each \(B(o_i,12r_i)\) is isometric to the \(12r_i\)-ball about the cone point, with \(o_i\) at the cone point. The
\(4r_i\)-ball contains every geodesic between its points. Indeed a point on
such a geodesic lies within \(8r_i\) of the centre by using the nearer
endpoint, and the radial square is convex along the geodesic in the chart.
The same reasoning applies to the \(2r_i\)-ball. On each chart take the
one-homogeneous convex Lipschitz function \(V_i\) in
Section~\ref{s:graph} for which the incoming potential of an observer at
radius \(s\) is \(sV_i\). Explicitly it is \(r+M B_{\rm link}\), where
\(B_{\rm link}\) is the edgewise linear function called \(B\) there. For a
disconnected link, and for links with isolated points, use the paragraph on disconnected graphs in Section~\ref{s:graph-formula}. The mixed one-step inequality
proved in Sections~\ref{s:split} and~\ref{s:graph} therefore gives
\eqref{e:compact-transfer} in the chart with \(B=sV_i\) and a uniform local
constant for observers of bounded radius.

\emph{Cutoffs.} Choose a nonnegative smooth cutoff \(\chi_i\) of the squared radius, equal to
one up to radius \(2r_i\) and zero from radius \(3r_i\). The inner ball retains the cone calculation; the collar allows extension by zero with a uniform lower bound on second derivatives. Extend
\(V_i^*=\chi_iV_i\) by zero. It is Lipschitz and semiconvex globally. Along
a unit-speed geodesic segment with endpoints in the \(4r_i\)-ball the squared radius has second derivative two,
and its first derivative is bounded there. The distributional product rule
for \(\chi_i V_i\) gives a uniform lower bound on the second derivative. The term \(\chi_i V_i''\) is nonnegative, and the other terms are bounded.
The zero collar gives the same local bound across the chart boundary.
Adding a common quadratic on each segment turns this local bound into a
global one.

\emph{The global correction.} Set \(\delta=\min_i r_i/4\), \(T=\max(1,d_0/\delta)\), \(R_i=4r_i\), and
\(B=\sum_i T R_i V_i^*\). Here \(T\) bounds the length ratio by which a distant observer geodesic is shortened, and \(R_i\) bounds the chart radius of the shortened observer, so \(TR_i\) leaves a nonnegative multiple of \(V_i\) after the contribution \(tsV_i\) required by the local estimate is subtracted. For \(h,k\le\delta\) choose a chart whose
\(r_i\)-ball contains \(x\). Shorten the chosen observer geodesic at distance
\(\min(d(x,w),\delta)\) to \(z\), with length ratio \(t\le T\)
(\(t=1\) if \(w=x\)). As in the shortening step of the proof of Theorem~\ref{t:chain-generation},
\(F_w(b)-F_w(x)\le t[F_z(b)-F_z(x)]\), and reparametrization gives
\(tP(\xi,\eta_z)=P(\xi,\eta)\). On the \(2r_i\)-ball, with \(s=d(o_i,z)\),
the remainder
\[
 H=B-tsV_i=(T R_i-ts)V_i+\sum_{j\ne i}T R_j V_j^*
\]
is uniformly Lipschitz and semiconvex, since \(t\le T\) and \(s\le R_i\).
Let \(L\) be a common Lipschitz bound and \(-K\) a common semiconvexity modulus for these remainders. Since \(a,x,b\) need not lie on one geodesic, we apply semiconvexity of \(H\) along the geodesic joining the points \(\xi_\epsilon,\zeta_\epsilon\) of the two arms, whose midpoint lies within \(\epsilon\Delta/2\) of \(x\). For small \(\epsilon>0\), the chart centred at \(x\) gives a midpoint \(m\) of \(\xi_\epsilon,\zeta_\epsilon\) with \(d(x,m)=\epsilon\Delta/2\), by the cone law and the radial-square identity. Fix one such \(\epsilon\le1\). Lipschitz continuity at \(m\) and semiconvexity along the joining geodesic give
\[
 2H(x)-\epsilon L\Delta\le 2H(m)
 \le H(\xi_\epsilon)+H(\zeta_\epsilon)
       +\tfrac K4 d(\xi_\epsilon,\zeta_\epsilon)^2 .
\]
Use semiconvexity on the full arms \(x\to a,x\to b\) (giving \(H(\xi_\epsilon)+H(\zeta_\epsilon)\le2(1-\epsilon)H(x)+\epsilon[H(a)+H(b)]+\tfrac K2\epsilon(1-\epsilon)(h^2+k^2)\)) and \(d(\xi_\epsilon,\zeta_\epsilon)^2\le2\epsilon^2(h^2+k^2)\). Since \(\epsilon(1-\epsilon)+\epsilon^2=\epsilon\), dividing by \(\epsilon\) yields
\(H(a)+H(b)-2H(x)\ge-L\Delta-\tfrac K2(h^2+k^2)\).
Combining this with the local estimate for \(sV_i\) multiplied by \(t\)
proves \eqref{e:compact-transfer} for short steps. If
\(\max(h,k)>\delta\), all the increments and \(P\) are bounded by
compactness and \(h^2+k^2\ge\delta^2\). Increasing \(C\) proves the
estimate for all lengths.

For comparison, Savar\'e observed that semiconcavity of squared distance and the local angle condition pass from a base to its Wasserstein space \cite[examples after Definitions~4 and~6]{Sav}. Ohta proves the corresponding transfer of uniform smoothness in \cite[Proposition~3.1]{Ohta}.

\emph{Measures.} We now lift \eqref{e:compact-transfer} from \(Y\) to \((\mathcal P_2(Y),W_2)\). Define the integrated potential \(\mathcal B(\mu):=\int_Y B\,d\mu\) on \(\mathcal P_2(Y)\). For any \(\mu_1,\mu_2\in\mathcal P_2(Y)\) and any optimal coupling \(\pi\in\Gamma_o(\mu_1,\mu_2)\), Cauchy--Schwarz gives
\begin{align*}
 |\mathcal B(\mu_1)-\mathcal B(\mu_2)|
 &\le\int_{Y\times Y}|B(y)-B(z)|\,d\pi(y,z)\\
 &\le\Lip(B)\int_{Y\times Y}d(y,z)\,d\pi(y,z)
 \le\Lip(B)\,W_2(\mu_1,\mu_2),
\end{align*}
so \(\Lip(\mathcal B)\le\Lip(B)\).

Now fix \(\alpha,\mu,\beta,\nu\in\mathcal P_2(Y)\) and three constant-speed \(W_2\)-geodesics \(\Xi,\mathcal Z,\mathcal H:[0,1]\to\mathcal P_2(Y)\) emanating from \(\mu=\Xi_0=\mathcal Z_0=\mathcal H_0\) to \(\alpha=\Xi_1\), \(\beta=\mathcal Z_1\), and \(\nu=\mathcal H_1\), of lengths \(h=W_2(\mu,\alpha)\), \(k=W_2(\mu,\beta)\), and \(e=W_2(\mu,\nu)\). Since \(Y\) is a compact geodesic space, \cite[Proposition~2.10]{LV} supplies optimal dynamic plans \(\boldsymbol\pi_\Xi,\boldsymbol\pi_{\mathcal Z},\boldsymbol\pi_{\mathcal H}\in\mathcal P(\mathrm{Geo}(Y))\) such that \((e_t)_\#\boldsymbol\pi_\Xi=\Xi_t\), \((e_t)_\#\boldsymbol\pi_{\mathcal Z}=\mathcal Z_t\), and \((e_t)_\#\boldsymbol\pi_{\mathcal H}=\mathcal H_t\) for all \(t\in[0,1]\), with \((e_0,e_1)_\#\boldsymbol\pi_\Xi\in\Gamma_o(\mu,\alpha)\) and analogously for \(\mathcal Z,\mathcal H\). All three dynamic plans share the same initial marginal \((e_0)_\#\boldsymbol\pi_\Xi=(e_0)_\#\boldsymbol\pi_{\mathcal Z}=(e_0)_\#\boldsymbol\pi_{\mathcal H}=\mu\) on the Polish space \(Y\). We therefore apply the gluing lemma \cite[Lemma~5.3.2]{AGS} twice: first we glue \(\boldsymbol\pi_\Xi\) and \(\boldsymbol\pi_{\mathcal Z}\) over \(e_0\), and then we glue the resulting law on \(\mathrm{Geo}(Y)^2\) with \(\boldsymbol\pi_{\mathcal H}\) over \(e_0\). This yields a probability measure \(\boldsymbol\Pi\in\mathcal P(\mathrm{Geo}(Y)^3)\) supported on the closed subset \(\{(\xi',\zeta',\eta')\in\mathrm{Geo}(Y)^3:\xi'_0=\zeta'_0=\eta'_0\}\) whose marginals are \(\boldsymbol\pi_\Xi,\boldsymbol\pi_{\mathcal Z},\boldsymbol\pi_{\mathcal H}\). For a \(\boldsymbol\Pi\)-distributed triple \((\xi',\zeta',\eta')\), write \(x'=\xi'_0=\zeta'_0=\eta'_0\), \(a'=\xi'_1\), \(b'=\zeta'_1\), \(w'=\eta'_1\), and \(h'=d(x',a')\), \(k'=d(x',b')\), \(e'=d(x',w')\).

By optimality of the three endpoint marginals of \(\boldsymbol\Pi\),
\[
 \int (h')^2\,d\boldsymbol\Pi=h^2,\qquad
 \int (k')^2\,d\boldsymbol\Pi=k^2,\qquad
 \int (e')^2\,d\boldsymbol\Pi=e^2,
\]
and in particular \(F_\nu(\mu)=\frac12 W_2^2(\mu,\nu)=\frac12\int d^2(x',w')\,d\boldsymbol\Pi=\int F_{w'}(x')\,d\boldsymbol\Pi\). On the other hand, \((e_1\circ\mathrm{pr}_2,e_1\circ\mathrm{pr}_3)_\#\boldsymbol\Pi\in\Gamma(\beta,\nu)\) is an admissible coupling of \(\beta\) and \(\nu\), whence
\[
 F_\nu(\beta)=\frac12 W_2^2(\beta,\nu)\le\frac12\int d^2(b',w')\,d\boldsymbol\Pi=\int F_{w'}(b')\,d\boldsymbol\Pi.
\]
Subtracting gives \(F_\nu(\beta)-F_\nu(\mu)\le\int[F_{w'}(b')-F_{w'}(x')]\,d\boldsymbol\Pi\), while the marginal identities \((e_1\circ\mathrm{pr}_1)_\#\boldsymbol\Pi=\alpha\), \((e_0\circ\mathrm{pr}_1)_\#\boldsymbol\Pi=\mu\), and \((e_1\circ\mathrm{pr}_2)_\#\boldsymbol\Pi=\beta\) give the exact equality
\[
 \mathcal B(\alpha)+\mathcal B(\beta)-2\mathcal B(\mu)
 =\int\big[B(a')+B(b')-2B(x')\big]\,d\boldsymbol\Pi.
\]

Next we compare the Wasserstein and particle pairings and turns. For \(s,t\in(0,1]\), abbreviate the cosine quotients by
\[
 Q_{s,t}(\Xi,\mathcal H):=\frac{s^2h^2+t^2e^2-W_2^2(\Xi_s,\mathcal H_t)}{2st},\qquad
 Q_{s,t}(\xi',\eta'):=\frac{s^2(h')^2+t^2(e')^2-d^2(\xi'_s,\eta'_t)}{2st}.
\]
For every \((s,t)\in(0,1]^2\), the pushforward \((e_s\circ\mathrm{pr}_1,e_t\circ\mathrm{pr}_3)_\#\boldsymbol\Pi\) belongs to \(\Gamma(\Xi_s,\mathcal H_t)\), so \(W_2^2(\Xi_s,\mathcal H_t)\le\int d^2(\xi'_s,\eta'_t)\,d\boldsymbol\Pi\). Since \(\int(h')^2\,d\boldsymbol\Pi=h^2\) and \(\int(e')^2\,d\boldsymbol\Pi=e^2\), the minus sign in front of the squared distance reverses the inequality to
\[
 Q_{s,t}(\Xi,\mathcal H)\ge\int Q_{s,t}(\xi',\eta')\,d\boldsymbol\Pi.
\]
By the triangle inequality, \(|Q_{s,t}(\xi',\eta')|\le h'e'\le d_0^2\) everywhere on \(\mathrm{Geo}(Y)^3\) uniformly in \((s,t)\in(0,1]^2\), so the shifted integrands \(Q_{s,t}(\xi',\eta')+d_0^2\ge0\) are nonnegative and continuous on \(\mathrm{Geo}(Y)^3\). Because \((s,t)\mapsto Q_{s,t}(\xi',\eta')\) is continuous on \((0,1]^2\) for each fixed \((\xi',\eta')\),
\[
 P(\xi',\eta')=\liminf_{s,t\downarrow0}Q_{s,t}(\xi',\eta')
 =\sup_{n\in\mathbb N}\,\inf_{s,t\in\mathbb Q\cap(0,1/n]}Q_{s,t}(\xi',\eta')
\]
is Borel measurable on \(\mathrm{Geo}(Y)^3\). Pick a sequence \((s_m,t_m)\in(0,1]^2\) tending to \((0,0)\) that realizes \(P(\Xi,\mathcal H)=\lim_{m\to\infty}Q_{s_m,t_m}(\Xi,\mathcal H)\). Applying Fatou's lemma to the nonnegative functions \(Q_{s_m,t_m}(\xi',\eta')+d_0^2\) yields
\begin{align*}
 P(\Xi,\mathcal H)+d_0^2
 &=\lim_{m\to\infty}\big(Q_{s_m,t_m}(\Xi,\mathcal H)+d_0^2\big)
 \ge\liminf_{m\to\infty}\int\big(Q_{s_m,t_m}(\xi',\eta')+d_0^2\big)\,d\boldsymbol\Pi\\
 &\ge\int\Big(\liminf_{m\to\infty}Q_{s_m,t_m}(\xi',\eta')+d_0^2\Big)\,d\boldsymbol\Pi
 \ge\int\big(P(\xi',\eta')+d_0^2\big)\,d\boldsymbol\Pi,
\end{align*}
and subtracting \(d_0^2\) gives \(\int P(\xi',\eta')\,d\boldsymbol\Pi\le P(\Xi,\mathcal H)\). The identical argument applied to \((\Xi,\mathcal Z)\) yields \(\int P(\xi',\zeta')\,d\boldsymbol\Pi\le P(\Xi,\mathcal Z)\), whence
\[
 \int(\Delta')^2\,d\boldsymbol\Pi
 =\int\big((h')^2+(k')^2+2P(\xi',\zeta')\big)\,d\boldsymbol\Pi
 \le h^2+k^2+2P(\Xi,\mathcal Z)=\Delta(\Xi,\mathcal Z)^2,
\]
and Cauchy--Schwarz gives \(\int\Delta'\,d\boldsymbol\Pi\le\big(\int(\Delta')^2\,d\boldsymbol\Pi\big)^{1/2}\le\Delta(\Xi,\mathcal Z)\). Integrating the base inequality \eqref{e:compact-transfer} against \(\boldsymbol\Pi\) and substituting the estimates above establishes
\begin{align*}
 F_\nu(\beta)-F_\nu(\mu)-[\mathcal B(\alpha)+\mathcal B(\beta)-2\mathcal B(\mu)]
 &\le\int\big(P(\xi',\eta')+C(\Delta'+(h')^2+(k')^2)\big)\,d\boldsymbol\Pi\\
 &\le P(\Xi,\mathcal H)+C\big(\Delta(\Xi,\mathcal Z)+h^2+k^2\big).
\end{align*}

\emph{Conclusion.} On either space (\(Y\) or \(\mathcal P_2(Y)\)) use \(S_{pq}(w)=(F_w-B)(q)-(F_w-B)(p)\), with \(\mathcal B\) in place of \(B\) for measures. The inequality just proved is exactly \eqref{e:static}, with uniform Lipschitz control \(|S_{pq}(w)|\le(d_0+\Lip B)\,d(p,q)\). The boundary terms telescope as in Section~\ref{s:step}, and Theorem~\ref{t:chain-generation} applies with \(K\) equal to the entire space, \(\Lambda=d_0+\Lip B\), \(c=C\) and \(\omega=0\). On \(\mathcal P_2(Y)\) we use \(\Lip\mathcal B\le\Lip B\) and \(W_2\le d_0\). Both spaces are compact, the latter by \cite[Proposition~7.1.5]{AGS}, so all proximal minima are attained. The space \(Y\) is a compact length space and hence geodesic \cite[Corollary~2.14]{AKP}. Displacement interpolation makes \((\mathcal P_2(Y),W_2)\) geodesic by \cite[Lemma~2.4, (2.5), Proposition~2.6 and Corollary~2.7]{LV}.
\end{proof}
The conclusion of Theorem~\ref{t:compact-complex} includes constraints represented by infinite energy off
their domains. On \(Y\) itself, for finite locally Lipschitz energies convex with a modulus on every geodesic, the EVI already follows from Lytchak's inequalities and the square-root estimate from \cite[Corollary~5.6]{MS}, as explained in the introduction. As far as we know, EVI generation for this entire class is new on the Wasserstein spaces of branching complexes that have both vertices where the total angle is less than \(2\pi\) and vertices where it is greater than \(2\pi\). The entropy that produces diffusion on a branching metric
graph falls outside the convexity hypothesis, as the three-arm calculation
in \cite[Example~4.1 and Lemma~4.2]{EFMM} demonstrates. For entropy on a compact metric graph, Krautz relates a weak EVI for the heat flow to a gradient estimate \cite[Theorems~3.7 and~4.3--4.4]{Kra}. Burger, Humpert and Pietschmann study a network transport action with separate costs for flow on the edges and exchange at the vertices \cite[Definition~3.5]{BHP}. Theorem
\ref{t:compact-complex} concerns the energies that do satisfy it.

\section{Comparison curves other than geodesics}\label{s:arrival}

Theorem~\ref{t:split} tests arrival and departure on ordinary geodesics, and its credit is the pairing of Lemma~\ref{l:euler-endpoint} on an admissible observer geodesic. On Wasserstein spaces over negatively curved bases this is too rigid. Over the hyperbolic plane the hypotheses of Theorem~\ref{t:split} fail on every patch that contains a ball about a Dirac mass on which the energy is finite. Over the surface constructed below the same holds for the Dirac masses at distance greater than \(R_1=\frac15\) from the centre \(o\) of the surface, where the curvature is \(-1\) (Proposition~\ref{p:hyp-split} and Remark~\ref{r:surface-split-fails}). The remedy is the second credit listed in Section~\ref{s:step}: the initial drop of \(F_a\) along any curve from \(x\) to \(w\) on which the energy is convex. This section uses that credit inside the bookkeeping of \eqref{e:static}. The edge assignment stays on the ordinary moving geodesics, while arrival is tested along a comparison curve that may depend on the anchor and need not be a geodesic.

Section~\ref{s:arrival-family} states the resulting generation theorem; its hypothesis is a family of comparison curves together with convexity of the energy along them. Section~\ref{s:surface} constructs a smooth surface with curvature of both signs whose squared distance is uniformly convex, and Section~\ref{s:w2-arrival} applies the theorem to potential and interaction energies on Wasserstein spaces over bases satisfying the first-order inequality \eqref{e:base-sc}, of which that surface is an example. The arrival credit along an auxiliary curve is the device of Ohta and P\'alfia \cite[Lemma~3.1 and \S4, Case~II]{OP}, and the freedom to let the comparison curve depend on the anchor is that of Ambrosio, Gigli and Savar\'e \cite[Assumption~4.0.1 and the paragraph preceding it]{AGS}; the relation to both is made precise in Remark~\ref{r:arrival-relation} and after Theorem~\ref{t:w2-arrival}.

\subsection{Arrival families and the generation theorem}\label{s:arrival-family}

This subsection defines the data of the test and proves that they generate the flow. Let \(\gamma:[0,1]\to X\) be a map with \(\gamma(0)=x\); continuity is not needed. Its upper initial speed and, for an anchor \(a\in X\), its initial arrival rate toward \(a\) are
\[
 v_+(\gamma):=\limsup_{s\downarrow0}\frac{d(x,\gamma(s))}{s}\in[0,+\infty],\qquad
 B_\gamma(a,x):=\limsup_{s\downarrow0}\frac{F_a(x)-F_a(\gamma(s))}{s}.
\]
If \(v_+(\gamma)<\infty\), the triangle inequality gives \(|B_\gamma(a,x)|\le d(a,x)\,v_+(\gamma)\). The quantity \(B_\gamma(a,x)\) is the second credit of Section~\ref{s:step}, with the upper limit in place of the lower one. For an edge assignment \(S_{pq}(w)\in\mathbb R\) write the assigned increment at a node as
\[
 \mathcal I_S(a,x,b;w):=F_w(x)-F_w(a)-S_{ax}(w)+S_{xb}(w),
\]
which is the left side of \eqref{e:static}. For \(S_{pq}(w)=G_w(q)-G_w(p)\) and \(F_w=A_w+G_w\) it equals \(A_w(x)-A_w(a)+G_w(b)-G_w(x)\).

\begin{definition}[Arrival family]\label{d:arrival-family}
Assume the standing hypotheses of Section~\ref{s:step} and let \(K\subset X\) be a bounded closed patch. Fix \(r_K>0\), constants \(L,C,c_0,V\ge0\) and a nondecreasing \(\omega:[0,r_K]\to[0,\infty)\) with \(\omega(h)\to\omega(0)=0\) as \(h\downarrow0\). An \emph{arrival family} for \(\phi\) on \(K\) with these constants consists of the following data.
\begin{enumerate}
\item One backward minimizing geodesic \(\xi_{xa}\) from \(x\) to \(a\) for each \(x,a\in D\cap K\) with \(d(x,a)\le r_K\).
\item An edge assignment \(S_{pq}(w)\in\mathbb R\) for \(p,q,w\in D\cap K\) with \(d(p,q)\le r_K\), satisfying \(|S_{pq}(w)|\le L\,d(p,q)\).
\item For all \(a,x,b,w\in D\cap K\) with \(h=d(a,x)\le r_K\) and \(k=d(x,b)\le r_K\), and every admissible forward geodesic \(\zeta\) from \(x\) to \(b\), a comparison curve \(\gamma:[0,1]\to X\) with \(\gamma(0)=x\), \(\gamma(1)=w\) and \(v_+(\gamma)\le V\), a cost \(Q\ge d^2(x,w)\), and a credit \(B\). The credit is \(B=B_\gamma(a,x)\); if \(\gamma\) is a constant-speed minimizing geodesic and \(Q=d^2(x,w)\), it may instead be the pairing \(B=P(\xi_{xa},\gamma)\).
\end{enumerate}
These data are required to satisfy the \emph{arrival inequality}
\begin{equation}\label{e:arrival}
 \mathcal I_S(a,x,b;w)+\frac{Q-d^2(x,w)}{2}
 \le B+C\Delta(\xi_{xa},\zeta)+c_0(h^2+k^2)+h\,\omega(h)+k\,\omega(k).
\end{equation}
The energy \(\phi\) is \emph{convex along the family} if every comparison curve of item~3, with its cost, satisfies
\begin{equation}\label{e:arrival-conv}
 \phi(\gamma(s))\le(1-s)\phi(x)+s\phi(w)-\frac{\lambda}{2}s(1-s)Q\qquad\text{for all }s\in[0,1].
\end{equation}
\end{definition}

The points and the forward geodesics are those of Theorem~\ref{t:split}: points of \(D\cap K\) and admissible forward arms. For a minimizing geodesic with \(Q=d^2(x,w)\), \eqref{e:arrival-conv} is \eqref{e:admissible}. The term \((Q-d^2(x,w))/2\ge0\) charges a comparison curve for being longer than a geodesic; it reappears with the opposite sign in the credit bound \eqref{e:arrival-credit} below. Figure~\ref{f:arrival} shows the data at one node.

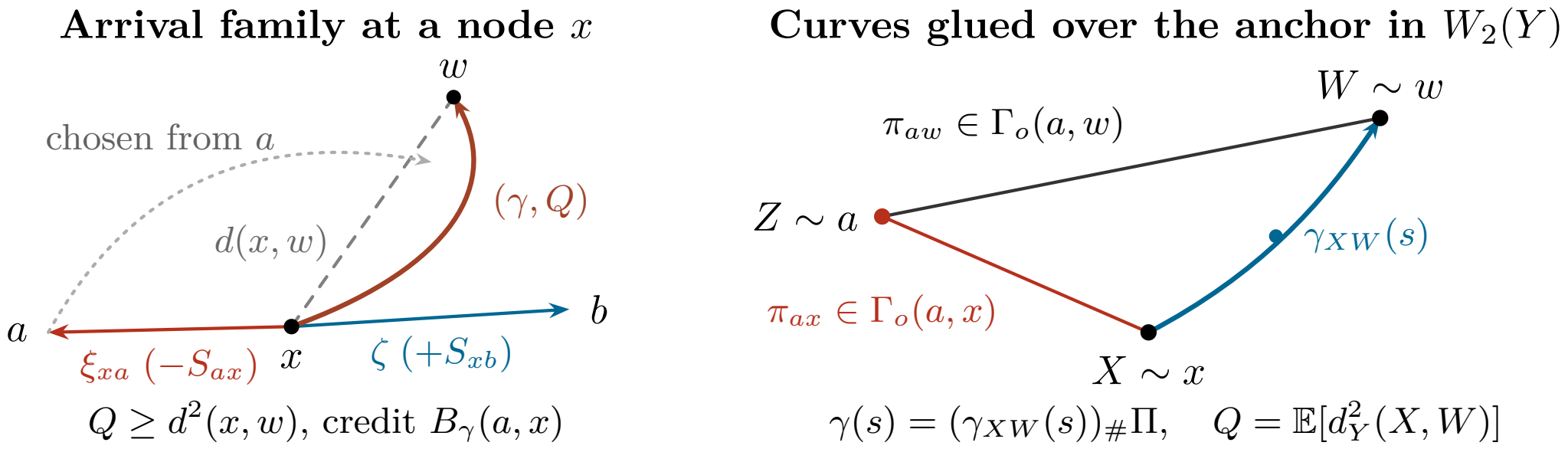
\begin{figure}[htbp]
\centering
\begin{tikzpicture}[x=1cm,y=1cm,font=\small,line cap=round,line join=round]
\begin{scope}[xshift=0cm]
  \node[font=\small\bfseries] at (2.85,3.38) {Arrival family at a node \(x\)};
  \coordinate (a) at (0.45,0.75);
  \coordinate (x) at (2.55,0.80);
  \coordinate (b) at (4.95,0.95);
  \coordinate (w) at (3.95,2.78);
  \draw[BrickRed,thick,-{Stealth[length=5pt]}] (x) -- (a) node[left=1pt,text=black] {\(a\)};
  \draw[MidnightBlue,thick,-{Stealth[length=5pt]}] (x) -- (b) node[right=1pt,text=black] {\(b\)};
  \node[font=\footnotesize,text=BrickRed] at (1.50,0.46) {\(\xi_{xa}\;(-S_{ax})\)};
  \node[font=\footnotesize,text=MidnightBlue] at (3.85,0.56) {\(\zeta\;(+S_{xb})\)};
  \draw[gray,dashed,thick] (x) -- (w);
  \node[font=\footnotesize,text=gray!80!black,left=2pt] at (3.08,1.52) {\(d(x,w)\)};
  \draw[BrickRed!85!black,very thick,-{Stealth[length=5pt]}]
    (x) .. controls (3.80,1.25) and (4.40,1.95) .. (w);
  \node[font=\footnotesize,text=BrickRed!85!black,right=2pt] at (4.08,1.88) {\((\gamma,Q)\)};
  \draw[gray!65,dotted,thick,-{Stealth[length=4pt]}] (a) .. controls (1.15,2.00) and (2.20,2.50) .. (3.76,2.22);
  \node[font=\footnotesize,text=gray!75!black] at (1.42,2.44) {chosen from \(a\)};
  \fill (x) circle (1.9pt) node[below=2pt] {\(x\)};
  \fill (w) circle (1.8pt) node[above=1pt] {\(w\)};
  \node[font=\footnotesize] at (2.85,-0.02) {\(Q\ge d^2(x,w)\), credit \(B_\gamma(a,x)\)};
\end{scope}
\begin{scope}[xshift=7.0cm]
  \node[font=\small\bfseries] at (3.10,3.38) {Curves glued over the anchor in \(W_2(Y)\)};
  \coordinate (Z) at (0.65,1.75);
  \coordinate (X) at (2.95,0.75);
  \coordinate (W) at (4.95,2.60);
  \coordinate (M) at (4.05,1.58);
  \draw[BrickRed,thick] (Z) -- (X);
  \draw[black!80,thick] (Z) -- (W);
  \node[font=\footnotesize,text=BrickRed,below left=-1pt] at (1.75,1.18) {\(\pi_{ax}\in\Gamma_o(a,x)\)};
  \node[font=\footnotesize,above left=-1pt] at (2.85,2.28) {\(\pi_{aw}\in\Gamma_o(a,w)\)};
  \draw[MidnightBlue,very thick,-{Stealth[length=5pt]}]
    (X) .. controls (3.90,1.25) and (4.45,1.85) .. (W);
  \fill[MidnightBlue] (M) circle (1.7pt) node[right=3pt,font=\footnotesize,text=MidnightBlue] {\(\gamma_{XW}(s)\)};
  \fill[BrickRed] (Z) circle (2.0pt) node[left=2pt,text=black] {\(Z\sim a\)};
  \fill (X) circle (2.0pt) node[below=2pt] {\(X\sim x\)};
  \fill (W) circle (2.0pt) node[above=1pt] {\(W\sim w\)};
  \node[font=\footnotesize] at (3.10,-0.02) {\(\gamma(s)=(\gamma_{XW}(s))_\#\Pi,\quad Q=\mathbb E[d_Y^2(X,W)]\)};
\end{scope}
\end{tikzpicture}
\caption{Left: the data of Definition~\ref{d:arrival-family} at a node. The ordinary moving geodesics \(\xi_{xa}\) and \(\zeta\) carry the edge assignment and the turn; arrival is tested along a comparison curve \(\gamma\) from \(x\) to \(w\), which may depend on the anchor \(a\) and has cost \(Q\ge d^2(x,w)\). Right: the comparison curves of Theorem~\ref{t:w2-arrival}, in the notation of Section~\ref{s:w2-arrival}. Two optimal plans from the anchor are glued, and each particle moves along a base geodesic from its position under \(x\) to its position under \(w\).}\label{f:arrival}
\end{figure}

\begin{remark}[The arrival inequality alone is not a condition on the space]\label{r:arrival-trivial}
On every geodesic space, and for every \(a,x,w\), there is a curve satisfying \eqref{e:arrival} with \(S\equiv0\) and \(C=c_0=0\), \(\omega\equiv0\). Put \(\alpha=d(x,a)\) and \(\beta=d(a,w)\), let \(\gamma\) run from \(x\) to \(a\) along a geodesic and then from \(a\) to \(w\) along a geodesic, at constant speed \(\alpha+\beta\), and put \(Q=(\alpha+\beta)^2\ge d^2(x,w)\). Then \(v_+(\gamma)\le\alpha+\beta\). If \(\alpha>0\), then \(d(a,\gamma(s))=\alpha-s(\alpha+\beta)\) for small \(s\), so \(B_\gamma(a,x)=\alpha(\alpha+\beta)\), while the left side of \eqref{e:arrival} is \(\frac12Q-\frac12\beta^2=\frac12\alpha^2+\alpha\beta\). If \(\alpha=0\), both sides vanish. Such curves exist even on spaces where an energy has no \(\EVI_\lambda\) flow, for instance on the normed planes of Section~\ref{s:normed}. The hypothesis of Theorem~\ref{t:arrival-generation} below is therefore the pair formed by a family and the convexity \eqref{e:arrival-conv} of the energy along it, and never a property of the space alone. A family is useful when one can name a class of energies that are convex along it, as for the curves of Theorem~\ref{t:w2-arrival}. For the curves through the anchor themselves, \eqref{e:arrival-conv} with \(w=x\) gives \(|\phi(a)-\phi(x)|\le\frac{\ell}{2}d^2(a,x)\) for nearby points of \(D\), so only energies that are constant on their domain are convex along them.
\end{remark}

\begin{theorem}[Generation from an arrival family]\label{t:arrival-generation}
Assume the standing hypotheses of Section~\ref{s:step}: \((X,d)\) is a complete geodesic space and \(\phi:X\to(-\infty,+\infty]\) is proper, lower semicontinuous and weakly geodesically \(\lambda\)-convex. Suppose that every point of \(D\) is interior to a bounded closed patch \(K\) which carries an arrival family for \(\phi\) in the sense of Definition~\ref{d:arrival-family}, and that \(\phi\) is convex along it. Then \(\phi\) generates a unique global \(\EVI_\lambda\) semigroup on \(\overline D\), with Lipschitz constant at most \(e^{-\lambda t}\) at time \(t\). From each fixed \(x_0\in D\), the relaxed schemes of \cite[Definition~5.1]{MS} with relaxation parameter at most a fixed \(\rho\ge0\) converge to the semigroup trajectory uniformly on bounded time intervals as the uniform mesh tends to zero; this includes every selection of exact steps whenever attained. Steps of positive relaxation exist at sufficiently small mesh. For finite initial slope the distance error is \(O_T(\sqrt\tau)\).
\end{theorem}

\begin{proof}
The proof has two steps. The first bounds the credit of each comparison curve by the budget of \eqref{e:cap}. The second adds this bound to \eqref{e:arrival} and sums along a relaxed chain, which gives inequality \eqref{e:block} of the proof of Theorem~\ref{t:chain-generation}. The rest of that proof is then used as it stands. Write \(\ell=\max(0,-\lambda)\).

\emph{Step 1 (credit bound).} Let \(x\) be a step of size \(\tau\) from \(a\in D\) with relaxation at most \(\rho\), where \(\ell\tau\le1\), and put \(h=d(a,x)\). By \cite[Definition~5.1]{MS}, as in the proof of Theorem~\ref{t:chain-generation}, \(x\in D\) and
\[
 \phi(x)+\frac{F_a(x)}{\tau}\le\phi(z)+\frac{F_a(z)}{\tau}+\frac{\rho}{2}\,h\,d(x,z)\qquad\text{for every }z\in X.
\]
Let \(w\in D\) and let \((\gamma,Q,B)\) be as in item~3 of Definition~\ref{d:arrival-family}, with \eqref{e:arrival-conv}. We claim that
\begin{equation}\label{e:arrival-credit}
 B-\frac{Q-d^2(x,w)}{2}
 \le\tau\Big(\phi(w)-\phi(x)+\ell F_w(x)+\frac{\rho}{2}\,hV\Big).
\end{equation}
Suppose first that \(B=B_\gamma(a,x)\). Since \(\lambda\ge-\ell\) and \(Q\ge0\), \eqref{e:arrival-conv} holds with \(-\ell\) in place of \(\lambda\). Take \(z=\gamma(s)\) with \(0<s<1\) in the relaxed minimality, insert \eqref{e:arrival-conv} and divide by \(s\):
\[
 \frac{F_a(x)-F_a(\gamma(s))}{\tau s}
 \le\phi(w)-\phi(x)+\frac{\ell}{2}(1-s)Q+\frac{\rho}{2}\,h\,\frac{d(x,\gamma(s))}{s}.
\]
Taking the upper limit as \(s\downarrow0\) gives \(B_\gamma(a,x)\le\tau\big(\phi(w)-\phi(x)+\frac{\ell}{2}Q+\frac{\rho}{2}hV\big)\). Subtract \((Q-d^2(x,w))/2\) from both sides. Since
\[
 \frac{\tau\ell}{2}Q-\frac{Q-d^2(x,w)}{2}=\tau\ell F_w(x)-(1-\ell\tau)\frac{Q-d^2(x,w)}{2}\le\tau\ell F_w(x),
\]
this is \eqref{e:arrival-credit}. This computation is the first step of the proof of \cite[Lemma~3.1]{OP}, with a cost \(Q\) and a relaxed step. Suppose now that \(\gamma\) is a minimizing geodesic, \(Q=d^2(x,w)\) and \(B=P(\xi_{xa},\gamma)\). Then \(\gamma\) is admissible by \eqref{e:arrival-conv}, and \eqref{e:arrival-credit} is the relaxed form of Lemma~\ref{l:euler-endpoint} established in the proof of Theorem~\ref{t:chain-generation}, because \(d(x,w)=v_+(\gamma)\le V\).

\emph{Step 2 (summation).} Let \(x_0\in D\) have finite slope and consider a scheme from \(x_0\) with uniform step \(\tau\) and relaxation at most \(\rho\), with \((\ell+\rho)\tau\le\frac12\). The paragraph on relaxed steps in the proof of Theorem~\ref{t:chain-generation} does not use the hypothesis of that theorem. It gives \(d_j=d(x_{j-1},x_j)\le M_T\tau\) for \(j\tau\le T+2\), and, for the backward geodesics \(\xi_j=\xi_{x_jx_{j-1}}\) of the family and admissible forward geodesics \(\zeta_j\) from \(x_j\) to \(x_{j+1}\), the turn estimate
\[
 \Delta_j^2\le d_j^2-d_{j+1}^2+(2\ell+\rho)\tau d_{j+1}^2+\rho\tau d_jd_{j+1},\qquad\Delta_j=\Delta(\xi_j,\zeta_j).
\]
Suppose that \(M_T\tau\le r_K\), that the nodes \(x_m,\dots,x_{n+1}\) lie in \(K\), and let \(w\in D\cap K\). For \(m<j\le n\) take the triple \((\gamma_j,Q_j,B_j)\) of the family at \((x_{j-1},x_j,x_{j+1},w)\) and \(\zeta_j\). Adding \eqref{e:arrival} and \eqref{e:arrival-credit} cancels \(B_j\) and \((Q_j-d^2(x_j,w))/2\):
\[
 \mathcal I_S(x_{j-1},x_j,x_{j+1};w)
 \le\tau\big(\phi(w)-\phi(x_j)+\ell F_w(x_j)\big)+E_j,
\]
where
\[
 E_j=C\Delta_j+c_0(d_j^2+d_{j+1}^2)+d_j\omega(d_j)+d_{j+1}\omega(d_{j+1})+\frac{\rho}{2}\tau V d_j
\]
does not depend on \(w\). The edge assignment telescopes,
\[
 \sum_{j=m+1}^n \mathcal I_S(x_{j-1},x_j,x_{j+1};w)
 =F_w(x_n)-F_w(x_m)-S_{x_mx_{m+1}}(w)+S_{x_nx_{n+1}}(w),
\]
and the two remaining terms are at most \(L(d_{m+1}+d_{n+1})\le2LM_T\tau\). Hence
\[
 F_w(x_n)-F_w(x_m)\le\tau\sum_{j=m+1}^n\big(\phi(w)-\phi(x_j)+\ell F_w(x_j)\big)+2LM_T\tau+\sum_{j=m+1}^nE_j .
\]
With \(U_\tau(t)=x_{\lceil t/\tau\rceil}\) the first sum is the integral of \(\phi(w)-\phi(U_\tau(t))+\ell F_w(U_\tau(t))\) over \([m\tau,n\tau]\). After the rounding of the integration endpoints described after \eqref{e:block}, this is inequality \eqref{e:block}, with \(\Lambda=L\) in the constant \(c_w\) and with the present \(E_j\). On a range of at most \(2T/\tau\) consecutive indices, the turn estimate, the Cauchy--Schwarz inequality and \(d_j\le M_T\tau\) give
\[
 \sum_jE_j
 \le CM_T\sqrt{2T\tau}\,\sqrt{1+4(\ell+\rho)T}
 +2T\Big(\big(2c_0M_T^2+\tfrac12\rho M_TV\big)\tau+2M_T\,\omega(M_T\tau)\Big),
\]
which tends to zero with \(\tau\) and is independent of the observer.

\emph{Conclusion.} The proof of Theorem~\ref{t:chain-generation} uses its hypothesis only to obtain \eqref{e:block} with errors \(E_j\) that are independent of the observer and whose sum over a bounded time interval tends to zero uniformly over the grids. Both have just been shown. The localization at \(x_0\), the comparison of two grids, the passage to all observers and all times, and the comparison of a scheme with the flow in that proof use only \eqref{e:block}, the estimates on relaxed steps and the results of \cite{MS} quoted there; they apply without change and give all assertions.
\end{proof}

\begin{remark}[Relation to Theorem~\ref{t:split} and to the joint comparison]\label{r:arrival-relation}
\begin{enumerate}
\item \emph{Theorem~\ref{t:split} is a special case.} Under its hypotheses on a patch \(K\), take its backward geodesics, the assignment \(S_{pq}(w)=G_w(q)-G_w(p)\), and at each \((a,x,b,w)\) and \(\zeta\) an admissible observer geodesic \(\eta\) with \(Q=d^2(x,w)\) and credit \(P(\xi,\eta)\). The proof of Theorem~\ref{t:split} establishes \eqref{e:static} for these data, which is \eqref{e:arrival} with \(c_0=\max\{K_A,K_G\}/2\), \(\omega\equiv0\) and \(V=\operatorname{diam}K\), and \eqref{e:arrival-conv} is admissibility of \(\eta\). No other credit is involved, so the two theorems coincide on such families.
\item \emph{Separately convex curves.} Suppose that for \(a,x,w\) a curve \(\gamma\) from \(x\) to \(w\) and a cost \(Q\ge d^2(x,w)\) satisfy \(v_+(\gamma)\le V\), \eqref{e:arrival-conv} and
\[
 F_a(\gamma(s))\le(1-s)F_a(x)+sF_a(w)-\tfrac12s(1-s)Q,\qquad 0\le s\le1 .
\]
Dividing by \(s\) and letting \(s\downarrow0\) gives \(B_\gamma(a,x)\ge F_a(x)-F_a(w)+Q/2\). Since \(F_w(x)-F_w(a)+(Q-d^2(x,w))/2=Q/2-F_a(w)\) and \(F_a(x)\ge0\), \eqref{e:arrival} holds with \(S\equiv0\) and \(C=c_0=0\), \(\omega\equiv0\). This is the situation of generalized geodesics over a Hilbert space \cite[Lemma~9.2.1 and Definition~9.2.2]{AGS} and of the glued curves over a \(\CAT(0)\) base (Section~\ref{s:cat0-base}). In it the two inequalities add up to the joint comparison \eqref{e:ags}, so the theorem of Ambrosio, Gigli and Savar\'e applies directly; it needs no convexity along geodesics and gives a first-order error \cite[Assumption~4.0.1 and Theorems~4.0.4, 4.0.7, 4.0.9 and~4.0.10]{AGS}, under their condition (4.0.1) on the energy. Theorem~\ref{t:arrival-generation} adds nothing there.
\item \emph{What is not recovered.} Assumption~4.0.1 of \cite{AGS} is a condition on the sum \(\phi+F_a/\tau\) along a curve that may depend on the energy. Theorem~\ref{t:arrival-generation} does not contain it: it asks for convexity of \(\phi\) itself along the comparison curve and along some geodesic, and its error is \(O_T(\sqrt\tau)\).
\item \emph{What is gained.} In \eqref{e:arrival} the squared distance to the anchor enters only through its initial rate \(B_\gamma(a,x)\) and an error \(c_0(h^2+k^2)\). Convexity of \(F_a\) along the comparison curve is not needed; a first-order inequality with a quadratic error suffices. This is how Ohta and P\'alfia use a squared distance that is only semiconvex along geodesics \cite[Lemma~3.1 and \S4, Case~II]{OP}; they note that other families of curves may be used, as in the Wasserstein theory of \cite{AGS} \cite[p.~2]{OP}. Theorem~\ref{t:w2-arrival} carries this out for curves glued over the anchor.
\end{enumerate}
\end{remark}

\subsection{A surface with a cap of positive curvature}\label{s:surface}

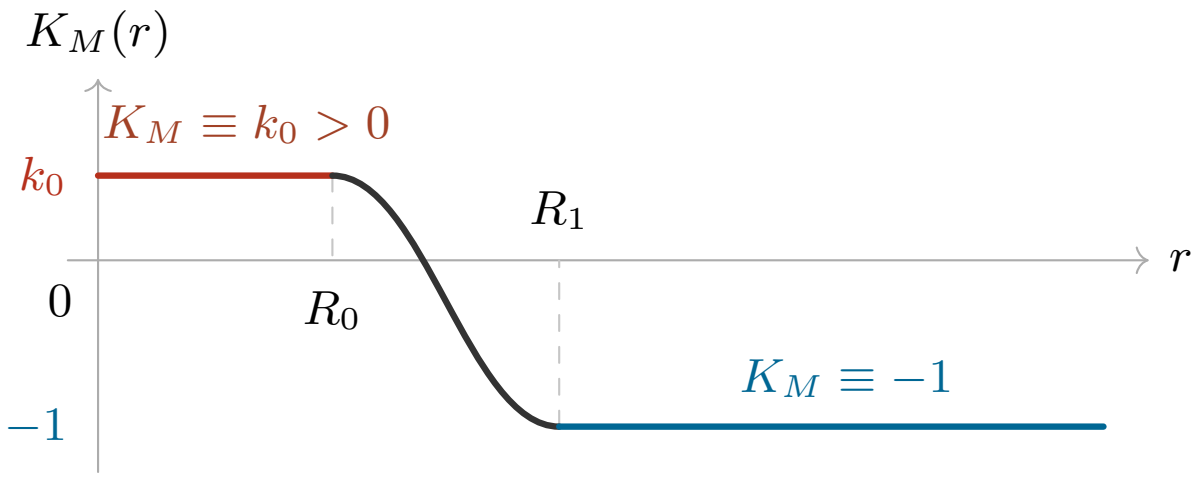
\begin{figure}[htbp]
\centering
\begin{tikzpicture}[x=1cm,y=1cm,font=\small,line cap=round,line join=round]
  \draw[gray!65,thin,->] (-0.2,0) -- (6.95,0) node[right,font=\footnotesize,text=black] {\(r\)};
  \draw[gray!65,thin,->] (0,-1.40) -- (0,1.20) node[above,font=\footnotesize,text=black] {\(K_M(r)\)};
  \draw[gray!45,dashed,thin] (1.55,0.56) -- (1.55,0);
  \draw[gray!45,dashed,thin] (3.05,-1.10) -- (3.05,0);
  \draw[BrickRed,very thick] (0,0.56) -- (1.55,0.56);
  \draw[black!80,very thick] (1.55,0.56) .. controls (2.15,0.56) and (2.45,-1.10) .. (3.05,-1.10);
  \draw[MidnightBlue,very thick] (3.05,-1.10) -- (6.65,-1.10);
  \node[left=2pt,font=\footnotesize,text=BrickRed] at (0,0.56) {\(k_0\)};
  \node[left=2pt,font=\footnotesize,text=MidnightBlue] at (0,-1.10) {\(-1\)};
  \node[below left=1pt,font=\footnotesize] at (0,0) {\(0\)};
  \node[below=2pt,font=\footnotesize] at (1.55,0) {\(R_0\)};
  \node[above=2pt,font=\footnotesize] at (3.05,0) {\(R_1\)};
  \node[font=\footnotesize,text=BrickRed!85!black,above] at (0.98,0.64) {\(K_M\equiv k_0>0\)};
  \node[font=\footnotesize,text=MidnightBlue,above] at (4.95,-1.04) {\(K_M\equiv -1\)};
\end{tikzpicture}
\caption{The curvature profile of the surface \(M^2\) of Theorem~\ref{t:surface}: constant positive curvature \(k_0\le\frac1{100}\) on the ball of radius \(R_0=\frac1{10}\) about \(o\), and curvature \(-1\) outside the ball of radius \(R_1=\frac15\). The region \(\{r>R_1\}\) is locally isometric to the hyperbolic plane.}\label{f:curvature-profile}
\end{figure}

This subsection provides the example for Section~\ref{s:w2-arrival}: a complete surface with curvature of both signs on which \(\frac12d^2(\cdot,q)\) is uniformly convex for every \(q\) and geodesic interpolation is globally Lipschitz. A smooth function \(K_M:[0,\infty)\to\mathbb R\) that is constant near \(0\) defines a rotationally symmetric metric \(g=dr^2+f(r)^2\,d\theta^2\) on \(\mathbb R^2\), in polar coordinates \((r,\theta)\) about a point \(o\), where \(f\) solves \(f''+K_Mf=0\), \(f(0)=0\), \(f'(0)=1\), provided \(f>0\) on \((0,\infty)\). The Gaussian curvature at distance \(r\) from \(o\) is \(K_M(r)\), and the surface is complete. For \(K_M\equiv-1\) one has \(f=\sinh\) and the surface is the hyperbolic plane. Figure~\ref{f:curvature-profile} shows the profile used below. In this subsection geodesics are Riemannian geodesics and are not assumed to be minimizing. The proof uses standard facts on Jacobi fields: Clairaut's relation \cite[Corollary~4.13]{Bis}, Sturm and Riccati comparison \cite[Theorems~9.8 and~9.9]{Bis}, minimality of Jacobi fields for the index form in the absence of conjugate points \cite[Theorem~7.4]{Bis}, the theorem of Hadamard and Cartan for a point without conjugate points \cite[Theorem~9.2]{Bis}, and the expression of the Hessian of the distance from a point through Jacobi fields \cite[Chapter~11]{Lee}.

\begin{theorem}[A surface of mixed curvature with uniformly convex squared distance]\label{t:surface}
Let \(k_0\in(0,\frac{1}{100}]\), \(R_0=\frac{1}{10}\), \(R_1=\frac{1}{5}\), and let \(K_M:[0,\infty)\to[-1,k_0]\) be smooth, with \(K_M\equiv k_0\) on \([0,R_0]\) and \(K_M\equiv-1\) on \([R_1,\infty)\). Then \(f>0\) on \((0,\infty)\); let \((M^2,g)\) be the resulting surface, \(d_M\) its distance and \(f_q=\frac12d_M^2(\cdot,q)\).
\begin{enumerate}
\item Every geodesic of \(M^2\) meets the closed ball \(\overline B_{R_1}(o)\) in at most one interval, of length less than \(0.41\).
\item \(M^2\) has no conjugate points. For every \(q\in M^2\) the exponential map \(\exp_q\) is a diffeomorphism of \(T_qM^2\) onto \(M^2\). Any two points are joined by exactly one geodesic, every geodesic is minimizing, \(f_q\) is smooth, and
\begin{equation}\label{e:hess-half}
 \operatorname{Hess} f_q(p)\ge\tfrac12\,g_p\qquad\text{for all }p,q\in M^2.
\end{equation}
\item For \(s\in[0,1]\) let \(I_s(p,q)\) be the point at fraction \(s\) on the geodesic from \(p\) to \(q\). Then \(I_s:M^2\times M^2\to M^2\) is Lipschitz with constant at most \(8\) for the squared-sum product distance \(\sqrt{d_M^2(p,p')+d_M^2(q,q')}\) between \((p,q)\) and \((p',q')\), uniformly in \(s\).
\end{enumerate}
\end{theorem}

The curvature equals \(k_0>0\) on \(B_{R_0}(o)\), so \(M^2\) is not a \(\CAT(0)\) space; Remark~\ref{r:w2-limits} exhibits the failing triangles. For manifolds without conjugate points whose curvature changes sign, obtained by modifying a metric of negative curvature on a ball, see Gulliver \cite{Gul} and the account in \cite[Theorem~3.1]{Dib}; the surface \(M^2\) is of this type. Step~2 of the proof shows that every nontrivial Jacobi field vanishing at one point has strictly increasing length afterwards, which characterizes manifolds without focal points, that is, manifolds in which no geodesic, regarded as a submanifold, has a focal point along a geodesic orthogonal to it \cite[Proposition~4(ii)]{OSu74}. For the geometry of such manifolds see \cite{OSu}. The theorem makes no claim beyond this classical setting except for the explicit constant in \eqref{e:hess-half} and the global Lipschitz bound in item~3, both obtained by elementary comparison. On the surface \(M^2\) itself, as opposed to its Wasserstein space, gradient flows of proper lower semicontinuous \(\lambda\)-convex functions are within the theory of Ohta and P\'alfia: by \eqref{e:hess-half} the squared distance \(d_M^2(q,\cdot)\) is \(K\)-convex with \(K=1\) along the unique geodesics, and their commutativity condition holds by the first variation formula, so \(M^2\) belongs to their Case~II with \(K>0\), in which the coercivity assumption is redundant \cite[\S4, Case~II and the remarks following it, Theorems~4.4, 4.7 and~4.8]{OP}.

\begin{proof}
\emph{The profile.} Since \(K_M\le k_0\), Sturm comparison with the solution \(\sin(\sqrt{k_0}r)/\sqrt{k_0}\) for constant curvature \(k_0\) gives, for \(0<r<\pi/\sqrt{k_0}\),
\[
 f(r)\ge\frac{\sin(\sqrt{k_0}\,r)}{\sqrt{k_0}},\qquad \frac{f'(r)}{f(r)}\ge\sqrt{k_0}\cot(\sqrt{k_0}\,r),
\]
and \(K_M\ge-1\) gives \(f\le\sinh\). Hence \(f'(r)\ge\cos(\sqrt{k_0}\,r)\ge\cos\frac1{50}>\frac{99}{100}\) on \([0,R_1]\). On \([R_1,\infty)\) we have \(f''=f>0\), so \(f'\) increases. Thus \(f'>0\) and \(f>0\) on \((0,\infty)\).

\emph{Step 1 (one transit).} Let \(c(t)=(r(t),\theta(t))\) be a unit-speed geodesic. Clairaut's relation says that \(m=f(r)^2\dot\theta\) is constant. If \(m=0\) the geodesic is radial, \(r(t)=|t-t_0|\), and it spends length at most \(2R_1=\frac25\) in \(\overline B_{R_1}(o)\). If \(m\ne0\), then \(\dot r^2=1-m^2/f(r)^2\) and \(\ddot r=m^2f'(r)/f(r)^3>0\). So \(r\) is strictly convex along \(c\), with a minimum value \(r_{\min}\) where \(f(r_{\min})=|m|\), and \(c\) meets \(\overline B_{R_1}(o)\) in at most one interval. With the substitution \(y=f(r)\), \(dy=f'(r)\,dr\ge\frac{99}{100}dr\), its length is
\[
 2\int_{r_{\min}}^{R_1}\frac{f(r)\,dr}{\sqrt{f(r)^2-m^2}}
 \le\frac{200}{99}\int_{|m|}^{f(R_1)}\frac{y\,dy}{\sqrt{y^2-m^2}}
 \le\frac{200}{99}\,f(R_1)\le\frac{200}{99}\sinh\tfrac15<0.41 .
\]
This proves (1). Below we only use that the transit length is at most \(1\).

\emph{Step 2 (no conjugate points and the Hessian bound).} Let \(c:[0,\infty)\to M^2\) be a unit-speed geodesic from \(q\) and let \(J\) solve the Jacobi equation \(J''+K_M(r(t))J=0\) with \(J(0)=0\), \(J'(0)=1\). As long as \(J>0\), the ratio \(\sigma=J'/J\) solves the Riccati equation \(\sigma'=-K_M-\sigma^2\). We show that \(J>0\) on \((0,\infty)\) and
\begin{equation}\label{e:riccati-half}
 t\,\sigma(t)\ge\tfrac12\qquad\text{for all }t>0 .
\end{equation}
Let \([t_1,t_2]\) be the set of \(t\ge0\) with \(c(t)\in\overline B_{R_1}(o)\); by Step~1 it is empty or an interval of length at most \(1\). If it is empty or reduced to the point \(t=0\), then \(K_M(r(t))=-1\) for all \(t>0\), so \(J=\sinh\) and \(t\sigma(t)=t\coth t\ge1\). The same holds for \(t<t_1\) in general.

\emph{Inside the ball, \(t_1=0<t_2\).} Sturm comparison on \([0,t_2]\), with \(t_2\le1\), gives \(J>0\) and \(t\sigma(t)\ge\sqrt{k_0}\,t\cot(\sqrt{k_0}\,t)\ge\frac1{10}\cot\frac1{10}>0.99\).

\emph{Inside the ball, \(t_1>0\).} Here \(\sigma(t_1)=\coth t_1>\max\{1,1/t_1\}\). Let \(\Delta_t=t-t_1\in[0,1]\) and let \(\bar\sigma\) solve \(\bar\sigma'=-k_0-\bar\sigma^2\) with \(\bar\sigma(t_1)=\sigma_1\). Then
\[
 \bar\sigma(t)=\frac{\sigma_1\cos(\sqrt{k_0}\Delta_t)-\sqrt{k_0}\sin(\sqrt{k_0}\Delta_t)}{\cos(\sqrt{k_0}\Delta_t)+\sigma_1\sin(\sqrt{k_0}\Delta_t)/\sqrt{k_0}},
\]
which is positive for \(\sigma_1\ge\frac12\), increasing in \(\sigma_1\), and decreasing in \(\Delta_t\) and in \(k_0\). Since \(K_M\le k_0\), Riccati comparison gives \(J>0\) and \(\sigma\ge\bar\sigma\) on \([t_1,t_2]\) for every \(\sigma_1\le\sigma(t_1)\). With \(\sigma_1=1\), \(k_0=\frac1{100}\) and \(\Delta_t=1\) we get
\[
 \sigma(t)\ge\frac{\cos0.1-0.1\sin0.1}{\cos0.1+10\sin0.1}>0.49,
\]
so \(t\sigma(t)>0.98\) if \(t_1>2\). If \(t_1\le2\), take \(\sigma_1=1/t_1\) and write \(\varsigma=\sin(\sqrt{k_0}\Delta_t)/\sqrt{k_0}\le\Delta_t\):
\[
 t\,\sigma(t)
 \ge\frac{(t_1+\Delta_t)\big(\cos(\sqrt{k_0}\Delta_t)-k_0t_1\varsigma\big)}{t_1\cos(\sqrt{k_0}\Delta_t)+\varsigma}
 \ge\cos0.1-\frac{2}{100}>0.97,
\]
because the denominator is at most \(t_1+\Delta_t\) and \(k_0t_1\varsigma\le\frac{2}{100}\). In all cases \(t\sigma(t)>0.97\) on \([t_1,t_2]\).

\emph{After the ball, \(t>t_2\).} Here \(\sigma'=1-\sigma^2\) and \(t_2\sigma(t_2)>0.97\). If \(\sigma(t_2)<1\), then \(\sigma\) increases and \(t\sigma(t)\ge t_2\sigma(t_2)\). If \(\sigma(t_2)\ge1\), then \(\sigma\ge1\) on \([t_2,\infty)\), so \(t\sigma(t)\ge\frac12\) for \(t\ge\frac12\). It remains to treat \(t_2<t<\frac12\) in the second case. Then \(u=1/\sigma(t_2)<t_2/0.97<0.52\), and \(\sigma(t)=\coth(t-t_2+a_0)\) with \(a_0=\operatorname{artanh}u\le u/(1-u^2)<1.6\,t_2\). Since \(\coth y>1/y\),
\[
 t\,\sigma(t)>\frac{t}{t-t_2+a_0}\ge\frac{t}{t+0.6\,t_2}\ge\frac1{1.6}.
\]
In each case \(\sigma>0\) persists, so \(J>0\) on \((0,\infty)\), and \eqref{e:riccati-half} is proved.

Thus no geodesic carries conjugate points. On a complete manifold this makes \(\exp_q\) a covering map, hence a diffeomorphism since \(M^2\) is simply connected \cite[Theorem~9.2]{Bis}\cite[Theorem~1]{OSu74}. Therefore two points are joined by exactly one geodesic, which is minimizing, and \(f_q=\frac12|\exp_q^{-1}|^2\) is smooth. At \(p=c(l)\), \(l>0\), the Hessian of \(f_q\) has eigenvalue \(1\) in the direction of \(\dot c(l)\) and eigenvalue \(l\sigma(l)\) in the orthogonal direction, and \(\operatorname{Hess}f_q(q)=g_q\). With \eqref{e:riccati-half} this is \eqref{e:hess-half} and proves (2).

\emph{Step 3 (the Lipschitz bound).} The map \((p,q,s)\mapsto I_s(p,q)=\exp_p(s\exp_p^{-1}q)\) is smooth by Step~2. Fix \(p\ne q\), let \(l=d_M(p,q)\) and let \(c:[0,l]\to M^2\) be the unit-speed geodesic from \(p\) to \(q\). For \(u\in T_pM^2\) and \(v\in T_qM^2\), the differential of \(I_s\) at \((p,q)\) sends \((u,v)\) to \(Y(sl)\), where \(Y\) is the Jacobi field along \(c\) with \(Y(0)=u\) and \(Y(l)=v\). Its tangential part is affine in \(t\), so its length at \(sl\) is at most \((1-s)|u_\parallel|+s|v_\parallel|\). Its normal part has the scalar coefficient \(y_0+y_1\), where \(y_0''+K_My_0=0\), \(y_0(0)=u_\perp\), \(y_0(l)=0\), and \(y_1\) vanishes at \(0\) and equals \(v_\perp\) at \(l\). We show \(\|y_0\|_\infty\le4|u_\perp|\); by symmetry \(\|y_1\|_\infty\le4|v_\perp|\). We may assume \(u_\perp>0\). Then \(y_0>0\) on \([0,l)\) because there are no conjugate points. For the same reason \(y_0\) minimizes the index form \(\mathcal J(y)=\int_0^l(y'^2-K_My^2)\,dt\) among piecewise \(C^1\) functions with the same boundary values.

\emph{Case \(l\ge1\).} The competitor \(u_\perp\sinh(l-t)/\sinh l\) and \(-K_M\le1\) give \(\mathcal J(y_0)\le u_\perp^2\coth l\le2u_\perp^2\). Let \([t_1,t_2]\subset[0,l]\) be the set of times at which \(c\) lies in \(\overline B_{R_1}(o)\), of length at most \(1\), and put
\[
 \mathcal E=\int_0^ly_0'^2\,dt+\int_{[0,l]\setminus[t_1,t_2]}y_0^2\,dt
 =\mathcal J(y_0)+\int_{t_1}^{t_2}K_My_0^2\,dt\le2u_\perp^2+k_0\|y_0\|_\infty^2 .
\]
Outside \([t_1,t_2]\) we have \(y_0''=y_0>0\), so \(y_0\) is convex there and its maximum over \([0,l]\) is attained at \(0\) or in \([t_1,t_2]\). Since \(y_0(l)=0\),
\[
 y_0(t_2)^2=-\int_{t_2}^l2y_0y_0'\,dt\le\int_{t_2}^l(y_0'^2+y_0^2)\,dt\le\mathcal E,
\]
and for \(t\in[t_1,t_2]\) the Cauchy--Schwarz inequality gives \(y_0(t)\le y_0(t_2)+\sqrt{t_2-t}\,\|y_0'\|_{L^2}\le2\sqrt{\mathcal E}\). Hence \(\|y_0\|_\infty^2\le\max\{u_\perp^2,4\mathcal E\}\le8u_\perp^2+4k_0\|y_0\|_\infty^2\), and \(4k_0\le\frac1{25}\) gives \(\|y_0\|_\infty\le3u_\perp\). If \(c\) does not meet the ball, the same argument applies with \(\mathcal E=\mathcal J(y_0)\) and the maximum at \(0\).

\emph{Case \(0<l<1\).} The affine competitor gives \(\mathcal J(y_0)\le u_\perp^2(1/l+l/3)<2u_\perp^2/l\), so \(\int_0^ly_0'^2\,dt\le2u_\perp^2/l+k_0l\|y_0\|_\infty^2\). Since \(y_0(l)=0\), \(y_0(t)^2\le l\int_0^ly_0'^2\,dt\le2u_\perp^2+k_0\|y_0\|_\infty^2\) for every \(t\), whence \(\|y_0\|_\infty\le2u_\perp\).

Consequently \(|Y(sl)|^2\le(|u_\parallel|+|v_\parallel|)^2+16(|u_\perp|+|v_\perp|)^2\le32(|u|^2+|v|^2)\). At \(p=q\) the differential is \((u,v)\mapsto(1-s)u+sv\). So the differential of \(I_s\) has norm at most \(\sqrt{32}<8\) everywhere, for the product Riemannian metric on \(M^2\times M^2\), whose distance is the squared-sum product distance, and integrating along geodesics of the product gives (3).
\end{proof}

\subsection{Wasserstein spaces over a base with semiconvex squared distance and commutativity}\label{s:w2-arrival}

This subsection applies Theorem~\ref{t:arrival-generation} to Wasserstein spaces. Over a \(\CAT(0)\) base, the curves glued over the anchor make \(F_a\) convex, and the joint comparison follows (Section~\ref{s:cat0-base}). Here the base is only assumed to satisfy a first-order semiconvexity inequality for its squared distance. Then \(F_a\) need not be convex along the glued curves, but they still form an arrival family, and potential and interaction energies are convex along them. The gluing is that of \cite[Lemmas~5.3.2 and~9.2.1 and Definition~9.2.2]{AGS}; over non-Hilbert bases it is used in \cite[Lemma~2.27 and Definition~3.2]{LTV} and in Section~\ref{s:cat0-base}. Hypothesis \eqref{e:base-sc} below follows from the two conditions of Ohta and P\'alfia on the base, semiconvexity of the squared distance and commutativity \cite[\S4, Case~II]{OP}, when these hold along a Borel family of geodesics; the derivation is given after the statement of Theorem~\ref{t:w2-arrival}. Semiconvexity of the squared distance alone does not give commutativity: in a normed space the squared distance is convex along segments, whereas on a Finsler manifold, in particular for a smooth strongly convex norm, the commutativity of Ohta and P\'alfia, an equality of two one-sided derivatives of squared distances, holds only if the metric is Riemannian \cite[Remark~3.2(b)]{OP}, in accordance with Proposition~\ref{p:normed}.

Notation is as in Section~\ref{s:transport}: \(W_2(Y)=(\mathcal P_2(Y),W_2)\), \(\Gamma(\mu,\nu)\) is the set of couplings and \(\Gamma_o(\mu,\nu)\) the set of optimal ones. In this subsection the letters \(a,x,w\) denote measures, and random variables \(Z,X,W\) with these laws take values in \(Y\).

\begin{theorem}[Curves glued over the anchor]\label{t:w2-arrival}
Let \((Y,d_Y)\) be a complete separable metric space with a Borel map \((p,q,s)\mapsto\gamma_{pq}(s)\) such that each \(\gamma_{pq}\) is a constant-speed minimizing geodesic from \(p\) to \(q\). Let \(F_q=\frac12d_Y^2(\cdot,q)\). Assume that there are \(c_0\ge0\) and a Borel function \(B_Y:Y^3\to\mathbb R\) with \(|B_Y(z,p,q)|\le d_Y(z,p)\,d_Y(p,q)\) such that, for all \(z,p,q\in Y\),
\begin{equation}\label{e:base-sc}
 F_q(p)-F_q(z)\le B_Y(z,p,q)+c_0\,d_Y^2(p,z),\qquad
 B_Y(z,p,q)\le\liminf_{s\downarrow0}\frac{F_z(p)-F_z(\gamma_{pq}(s))}{s}.
\end{equation}
Then \(W_2(Y)\) is a complete geodesic space, and the following hold.
\begin{enumerate}
\item \emph{Arrival inequality.} Let \(a,x,w\in\mathcal P_2(Y)\), let \(\pi_{ax}\in\Gamma_o(a,x)\) and \(\pi_{aw}\in\Gamma_o(a,w)\), and let \(\Pi\) be a law of \((Z,X,W)\) on \(Y^3\) such that \((Z,X)\) has law \(\pi_{ax}\) and \((Z,W)\) has law \(\pi_{aw}\). Define the glued curve and its cost by
\[
 \gamma(s)=(\gamma_{XW}(s))_\#\Pi,\qquad Q=\mathbb E\,d_Y^2(X,W).
\]
Then \(\gamma(0)=x\), \(\gamma(1)=w\), \(Q\ge W_2^2(x,w)\), \(v_+(\gamma)\le\sqrt Q\le W_2(a,x)+W_2(a,w)\), and
\[
 F_w(x)-F_w(a)+\frac{Q-W_2^2(x,w)}{2}\le B_\gamma(a,x)+c_0W_2^2(a,x).
\]
Thus on every bounded closed \(K\subset W_2(Y)\) the glued curves satisfy the arrival inequality \eqref{e:arrival} with \(S\equiv0\), \(L=C=0\), \(\omega\equiv0\), the constant \(c_0\), \(V=2\operatorname{diam}K\) and any \(r_K\).
\item \emph{Generation.} Let \(\Phi:W_2(Y)\to(-\infty,+\infty]\) be proper and lower semicontinuous. Suppose that for all \(a,x,w\in D(\Phi)\) the plans and \(\Pi\) in \textup{(1)} can be chosen so that
\begin{equation}\label{e:glued-conv}
 \Phi(\gamma(s))\le(1-s)\Phi(x)+s\Phi(w)-\frac{\lambda}{2}s(1-s)Q,\qquad0\le s\le1 .
\end{equation}
Then \(\Phi\) is weakly geodesically \(\lambda\)-convex and all conclusions of Theorem~\ref{t:arrival-generation} hold for \(\Phi\): it generates a unique global \(\EVI_\lambda\) semigroup on \(\overline{D(\Phi)}\), the relaxed and exact Euler schemes converge to it, and the distance error from finite initial slope is \(O_T(\sqrt\tau)\).
\item \emph{Potential and interaction energies.} Let \(U_1:Y\to(-\infty,+\infty]\) and \(U_2:Y^2\to(-\infty,+\infty]\) be lower semicontinuous, with negative parts bounded by \(c(1+d_Y^2(o,y))\) and \(c(1+d_Y^2(o,y)+d_Y^2(o,y'))\) for some \(o\in Y\) and \(c<\infty\). Suppose that \(U_1\) is \(\lambda_1\)-convex along every \(\gamma_{pq}\) and that \(U_2\) is \(\lambda_2\)-convex along every curve \(s\mapsto(\gamma_{pq}(s),\gamma_{p'q'}(s))\), with squared length \(d_Y^2(p,q)+d_Y^2(p',q')\). If
\[
 \Phi(\mu)=\int U_1\,d\mu+\frac12\iint U_2\,d\mu\,d\mu
\]
is finite somewhere, then \(\Phi\) satisfies the hypotheses of \textup{(2)} with \(\lambda=\lambda_1+\lambda_2\), for every choice of the plans and of \(\Pi\).
\item \emph{The surface of Theorem~\ref{t:surface}.} Take for \(Y\) the surface \(M^2\) and \(\gamma_{pq}(s)=I_s(p,q)\). Then \eqref{e:base-sc} holds with \(c_0=0\) and \[B_Y(z,p,q)=\langle\exp_p^{-1}z,\exp_p^{-1}q\rangle_p,\] so \textup{(1)--(3)} apply on \(W_2(M^2)\).
\end{enumerate}
\end{theorem}

\emph{Relation to the conditions of Ohta and P\'alfia.} Let \((Y,d_Y)\) and \((p,q,s)\mapsto\gamma_{pq}(s)\) be as in the first sentence of Theorem~\ref{t:w2-arrival}, and let \(K\in\mathbb R\). Suppose that for all \(z,p,q\in Y\) the function \(d_Y^2(\cdot,q)\) is \(K\)-convex along \(\gamma_{pz}\) in the sense of \cite{OP}, that is,
\[
 d_Y^2(\gamma_{pz}(t),q)\le(1-t)\,d_Y^2(p,q)+t\,d_Y^2(z,q)-\tfrac K2\,t(1-t)\,d_Y^2(p,z),\qquad0\le t\le1,
\]
and that the commutativity \cite[(1.2) and (3.1)]{OP} holds along the same geodesics: both limits below exist and
\[
 \lim_{s\downarrow0}\frac{d_Y^2(\gamma_{pq}(s),z)-d_Y^2(p,z)}{s}
 =\lim_{t\downarrow0}\frac{d_Y^2(\gamma_{pz}(t),q)-d_Y^2(p,q)}{t}.
\]
Then \eqref{e:base-sc} holds with \(c_0=\max\{0,-K\}/4\) and \(B_Y(z,p,q)=\lim_{s\downarrow0}\big(F_z(p)-F_z(\gamma_{pq}(s))\big)/s\). Indeed, subtract \(d_Y^2(p,q)\) from both sides of the convexity inequality, divide by \(t\) and let \(t\downarrow0\):
\[
 \lim_{t\downarrow0}\frac{d_Y^2(\gamma_{pz}(t),q)-d_Y^2(p,q)}{t}\le d_Y^2(z,q)-d_Y^2(p,q)-\tfrac K2\,d_Y^2(p,z).
\]
By commutativity the left side equals \(-2B_Y(z,p,q)\), and division by \(2\) gives \(F_q(p)-F_q(z)\le B_Y(z,p,q)-\frac K4d_Y^2(p,z)\), which implies the first inequality in \eqref{e:base-sc}. The second holds with equality. The function \(B_Y\) is Borel, being the limit along \(s=1/n\) of Borel functions, and \(|B_Y(z,p,q)|\le d_Y(z,p)\,d_Y(p,q)\) because \(|d_Y(z,p)-d_Y(z,\gamma_{pq}(s))|\le s\,d_Y(p,q)\). So Theorem~\ref{t:w2-arrival} applies to every complete separable base on which the two conditions of \cite[\S4, Case~II]{OP} hold along a Borel family of geodesics; the coercivity assumed in that case is a condition on the energy and is not used here. Hypothesis \eqref{e:base-sc} asks for less than the two conditions: one inequality in place of the equality, and a lower limit in place of the limit.

\emph{The energy classes.} Item~(2) is stated for proper lower semicontinuous, possibly extended-valued energies that are convex along glued curves. We verify this convexity in two cases only: for potential and interaction energies with lower semicontinuous, possibly extended-valued \(U_1,U_2\) over any base satisfying \eqref{e:base-sc}, and for finite \(W_2\)-continuous weakly displacement convex energies over the surface \(M^2\); the second case is Proposition~\ref{p:surface-continuous} in Section~\ref{s:hyperbolic}, because its proof follows that of Theorem~\ref{t:hyp-w2}. The relative entropy and the internal energies are not covered: they are not continuous, and we do not know whether they are convex along the glued curves over \(M^2\).

\begin{proof}
The space \(W_2(Y)\) is complete \cite[Proposition~7.1.5]{AGS}. For \(\pi\in\Gamma_o(x,w)\) the curve \(s\mapsto(\gamma_{pq}(s))_\#\pi\) is a constant-speed minimizing geodesic from \(x\) to \(w\): the plan \((\gamma_{pq}(s),\gamma_{pq}(t))_\#\pi\) gives \(W_2\le|s-t|W_2(x,w)\) between its points, and the triangle inequality gives equality. So \(W_2(Y)\) is geodesic.

\emph{Proof of \textup{(1)}.} A law \(\Pi\) with the two prescribed marginals exists by the gluing lemma \cite[Lemma~5.3.2]{AGS}. The pair \((X,W)\) has a law in \(\Gamma(x,w)\), so \(Q\ge W_2^2(x,w)\). The pair \((X,\gamma_{XW}(s))\) couples \(x\) with \(\gamma(s)\) and \(d_Y(X,\gamma_{XW}(s))=s\,d_Y(X,W)\), so \(W_2(x,\gamma(s))\le s\sqrt Q\). Minkowski's inequality gives \(\sqrt Q\le\|d_Y(Z,X)\|_{L^2}+\|d_Y(Z,W)\|_{L^2}=W_2(a,x)+W_2(a,w)\). Since \((Z,X)\) and \((Z,W)\) are optimal,
\begin{align*}
 F_w(x)-F_w(a)+\frac{Q-W_2^2(x,w)}{2}
 &=\frac{Q}{2}-F_w(a)
 =\mathbb E\big[F_W(X)-F_W(Z)\big]\\
 &\le\mathbb E\big[B_Y(Z,X,W)\big]+c_0W_2^2(a,x),
\end{align*}
by the first inequality in \eqref{e:base-sc}. The expectation is finite, since \(B_Y(Z,X,W)\) is bounded in absolute value by \(d_Y(Z,X)\,d_Y(X,W)\). For the arrival rate, \((Z,\gamma_{XW}(s))\) couples \(a\) with \(\gamma(s)\), so \(F_a(\gamma(s))\le\mathbb E[F_Z(\gamma_{XW}(s))]\), while \(F_a(x)=\mathbb E[F_Z(X)]\). Hence
\[
 \frac{F_a(x)-F_a(\gamma(s))}{s}\ge\mathbb E\big[g_s(Z,X,W)\big],\qquad
 g_s(z,p,q)=\frac{F_z(p)-F_z(\gamma_{pq}(s))}{s}.
\]
The triangle inequality and \(d_Y(p,\gamma_{pq}(s))=s\,d_Y(p,q)\) give, for \(0<s\le1\),
\[
 |g_s(z,p,q)|\le d_Y(z,p)\,d_Y(p,q)+\frac s2d_Y^2(p,q)\le d_Y^2(z,p)+d_Y^2(p,q),
\]
and the right side is \(\Pi\)-integrable. The functions \(g_s\) are continuous in \(s\), so their lower limit as \(s\downarrow0\) is measurable. Fatou's lemma and the second inequality in \eqref{e:base-sc} give
\[
 B_\gamma(a,x)\ge\liminf_{s\downarrow0}\mathbb E\big[g_s(Z,X,W)\big]\ge\mathbb E\big[\liminf_{s\downarrow0}g_s(Z,X,W)\big]\ge\mathbb E\big[B_Y(Z,X,W)\big].
\]
The two estimates prove the displayed inequality. The last sentence of \textup{(1)} follows from \(W_2(a,x)=h\) and \(W_2(a,x)+W_2(a,w)\le2\operatorname{diam}K\).

\emph{Proof of \textup{(2)}.} Take \(a=x\) in \eqref{e:glued-conv}. Then \(\pi_{ax}\) is the diagonal plan, \(Z=X\), the pair \((X,W)\) is optimal, \(Q=W_2^2(x,w)\), and \(\gamma\) is a constant-speed minimizing geodesic by the first paragraph. So \eqref{e:glued-conv} is \eqref{e:admissible} on this geodesic, and \(\Phi\) is weakly geodesically \(\lambda\)-convex. Every point of \(D(\Phi)\) is interior to a closed ball \(K\). On \(K\), the trivial edge assignment, any choice of backward geodesics, and at each \((a,x,b,w)\) the glued curve for which \eqref{e:glued-conv} holds, with credit \(B_\gamma(a,x)\), form an arrival family by \textup{(1)}, and \(\Phi\) is convex along it. Theorem~\ref{t:arrival-generation} applies.

\emph{Proof of \textup{(3)}.} The bounds on the negative parts make both integrals well defined with values in \((-\infty,+\infty]\) on \(\mathcal P_2(Y)\). Let \(x,w\in D(\Phi)\) and let \(\Pi\) be as in \textup{(1)}. Integrating the convexity of \(U_1\) along \(\gamma_{XW}\) gives the inequality for the potential part with modulus \(\lambda_1\) and cost \(Q\). For the interaction part let \((X',W')\) be an independent copy of \((X,W)\). The curve \(s\mapsto(\gamma_{XW}(s),\gamma_{X'W'}(s))\) has squared length \(d_Y^2(X,W)+d_Y^2(X',W')\), with expectation \(2Q\), and the factor \(\frac12\) in \(\Phi\) turns this into the cost \(Q\) with modulus \(\lambda_2\). Adding the two gives \eqref{e:glued-conv} with \(\lambda=\lambda_1+\lambda_2\). For lower semicontinuity let \(\mu_n\to\mu\) in \(W_2(Y)\). Then \(\mu_n\to\mu\) and \(\mu_n\otimes\mu_n\to\mu\otimes\mu\) narrowly, and the second moments converge \cite[Proposition~7.1.5]{AGS}. Apply narrow lower semicontinuity to the nonnegative lower semicontinuous integrands \(U_1(y)+c(1+d_Y^2(o,y))\) and \(U_2(y,y')+c(1+d_Y^2(o,y)+d_Y^2(o,y'))\) \cite[Lemma~5.1.7]{AGS} and subtract the convergent moments.

\emph{Proof of \textup{(4)}.} By Theorem~\ref{t:surface}\textup{(2)} the maps \(\exp_p^{-1}\) and \(I_s\) are defined and smooth, and \(\nabla f_q(p)=-\exp_p^{-1}q\). Along the geodesic from \(p\) to \(z\), \eqref{e:hess-half} gives
\[
 F_q(z)\ge F_q(p)-\langle\exp_p^{-1}z,\exp_p^{-1}q\rangle_p+\tfrac14d_M^2(p,z),
\]
which implies the first inequality in \eqref{e:base-sc} with \(c_0=0\); only \(\operatorname{Hess}f_q\ge0\) is used. The second holds with equality, because \(F_z\) is differentiable at \(p\) with gradient \(-\exp_p^{-1}z\) and \(\gamma_{pq}\) has initial velocity \(\exp_p^{-1}q\).
\end{proof}

\begin{remark}[The squared distance is not convex along the glued curves]\label{r:w2-limits}
Let \(\alpha\ne p\) be points of \(B_{R_0}(o)\) at distance \(l\), and let \(c\) be a unit-speed geodesic with \(c(0)=p\), orthogonal there to the geodesic from \(\alpha\). The geodesic from \(\alpha\) to \(p\) stays in \(B_{R_0}(o)\), because \(r\) is convex along geodesics, so by Step~2 of the proof of Theorem~\ref{t:surface} the function \(\theta(t)=f_\alpha(c(t))\) has \(\theta''(0)=\sqrt{k_0}\,l\cot(\sqrt{k_0}\,l)<1\). Hence \(\theta(t)-t^2/2\) is strictly concave near \(0\), and for small \(\varepsilon>0\)
\[
 \theta(0)>\tfrac12\theta(-\varepsilon)+\tfrac12\theta(\varepsilon)-\tfrac12\varepsilon^2 .
\]
For the Dirac masses \(a=\delta_\alpha\), \(x=\delta_{c(-\varepsilon)}\), \(w=\delta_{c(\varepsilon)}\) the glued curve is \(\gamma(s)=\delta_{c((2s-1)\varepsilon)}\) with \(Q=4\varepsilon^2\), and the display says that \(F_a(\gamma(\frac12))>\frac12F_a(x)+\frac12F_a(w)-\frac18Q\). So the inequality for \(F_a\) in Remark~\ref{r:arrival-relation}(2) fails on these curves, in every ball of \(W_2(M^2)\) containing such Dirac masses, and the triangle \(\alpha,c(-\varepsilon),c(\varepsilon)\) violates the \(\CAT(0)\) inequality in \(M^2\). Only the weaker inequality of Theorem~\ref{t:w2-arrival}(1) holds. We do not claim that Assumption~4.0.1 of \cite{AGS} fails for the energies of Theorem~\ref{t:w2-arrival}: that assumption allows any curve. Remark~\ref{r:surface-split-fails} shows that the hypotheses of Theorem~\ref{t:split} are not available either near the Dirac masses at distance greater than \(R_1=\frac15\) from the centre \(o\) of the surface, where the curvature is \(-1\).
\end{remark}

\paragraph{Relation to existing results on \(W_2(M^2)\).}
Theorem~\ref{t:w2-arrival} does not say that gradient flows on \(W_2(M^2)\) were unavailable. In polar coordinates the proof of Theorem~\ref{t:surface} gives \(f(r)\ge\frac{99}{100}r\) for all \(r\), so \(g\) dominates a multiple of the Euclidean metric, and \(M^2\) is complete, hence geodesically convex; these are hypotheses (M1)--(M2) of Wu and Slep\v{c}ev, who obtain existence, contraction and the EVI for \(C^1\) potentials and coordinate-difference interaction kernels under their hypotheses (NL1)--(NL7), with narrow convergence of a subsequence of the scheme \cite[Theorems~1.3--1.4 and Proposition~4.3]{WS}. With its Riemannian volume, \(M^2\) is a complete surface with curvature at least \(-1\), hence a locally compact metric measure space with Riemannian Ricci curvature bounded below by \(-1\), an \(\mathrm{RCD}(-1,\infty)\) space in the terminology of \cite{Stu18}: its entropy is weakly \((-1)\)-convex on \(W_2(M^2)\) \cite[Theorem~4.9]{Stu06} and its Cheeger energy is the Dirichlet energy, which is quadratic \cite[Section~1]{AGSrcd}. Sturm gives the \(\EVI_\lambda\) flow of \(\mu\mapsto\int U_1\,d\mu\) for every weakly \(\lambda\)-convex \(U_1:M^2\to(-\infty,+\infty]\) that is continuous for the topology of the extended line and has a quadratic lower bound \cite[Lemma~2]{Stu18}. Erbar gives the entropy flow \cite[Theorems~1--2]{Erb}, which our hypotheses do not cover. Whenever an \(\EVI_\lambda\) flow exists, the square-root Euler estimate from finite initial slope follows from \cite[Corollary~5.6]{MS}. For measures supported in a fixed closed ball of \(M^2\), which is compact and convex by \eqref{e:hess-half}, the theorems of Ohta and of Gigli and Ohta for compact Alexandrov spaces give EVI flows of all proper lower semicontinuous energies that are \(\lambda\)-convex on every geodesic \cite[Theorem~5.11]{Ohta}\cite[Proposition~4.1 and Theorem~4.2]{GO}. Savar\'e's semiconcavity constant under a negative lower curvature bound requires finite diameter \cite[examples after Definition~4]{Sav}, so that route does not apply directly on the whole of \(W_2(M^2)\), whose base has infinite diameter. For a pure potential energy the flow on \(W_2(M^2)\) is the image of the initial law under the flow of \(U_1\) on \(M^2\) (compare \cite[Appendix~1, Corollary~3]{Stu18}), and the latter exists for proper lower semicontinuous \(\lambda\)-convex \(U_1\) by the theory of Ohta and P\'alfia quoted after Theorem~\ref{t:surface}. Indeed, write \(\Phi(\mu)=\int U_1\,d\mu\), let \(S_t\) be the flow of \(U_1\) and \(\mu_t=(S_t)_\#\mu_0\). For \(\nu\in D(\Phi)\) and \(\pi_t\in\Gamma_o(\mu_t,\nu)\) the plan \((S_s\times\mathrm{id})_\#\pi_t\) couples \(\mu_{t+s}\) with \(\nu\), so integrating the integrated form of the evolution variational inequality of \(S\) \cite[Theorem~3.3]{MS} against \(\pi_t\) gives
\[
 \tfrac12W_2^2(\mu_{t+s},\nu)-\tfrac12W_2^2(\mu_t,\nu)
 +\tfrac\lambda2\int_0^s\!\!\int d_M^2(S_ry,z)\,d\pi_t(y,z)\,dr
 \le s\,\Phi(\nu)-\int_0^s\Phi(\mu_{t+r})\,dr .
\]
Divide by \(s\) and let \(s\downarrow0\): \(r\mapsto\Phi(\mu_{t+r})\) is nonincreasing and \(\Phi\) is lower semicontinuous, and the second moments and \(\Phi(\mu_t)\), \(t>0\), are finite by the contraction and regularization estimates \cite[Theorem~3.5]{MS}. As far as we know, what Theorem~\ref{t:w2-arrival} adds on \(W_2(M^2)\) is the interaction term: energies of item~(3) with a lower semicontinuous, possibly extended-valued kernel \(U_2\), alone or together with a potential, over a non-compact base that is not \(\CAT(0)\), and the convergence of the Euler scheme for them with its \(O_T(\sqrt\tau)\) rate. For \(C^1\) or continuous potentials the hypothesis \eqref{e:base-sc} plays no role in the cited results.

\part{Limitations}\label{part:limits}
\section{Limits of the ordinary-geodesic method}\label{s:limits}
The method has two hypotheses beyond the energy, both on ordinary geodesics: the split \eqref{e:H} with its Lipschitz bounds, uniform in the observer, and the angle inequality \eqref{e:star}. This section shows one limitation for each. On \(W_2(\mathbb H^2)\) the split fails near every Dirac mass, because the semiconcave part can absorb only a bounded total of downward kinks along a geodesic, while one observer can see arbitrarily many (Section~\ref{s:hyp-obstruction}); even the summed hypothesis of Theorem~\ref{t:chain-generation} fails there (Theorem~\ref{t:hyp-chain}). Yet curves of a different family, chosen from the anchor, still give the evolution variational inequality for every finite continuous weakly displacement \(\lambda\)-convex energy (Section~\ref{s:hyperbolic}). Along them the squared distance to the anchor inherits the convex estimate of the \(\CAT(0)\) base, so the whole increment can be charged to arrival; Section~\ref{s:cat0-base} uses the same curves for potential and interaction energies over any complete separable \(\CAT(0)\) base. On a smooth strictly convex non-Euclidean normed plane the angle inequality fails for every split, and here the conclusion fails too: the Euler scheme for an affine energy has a unique, distance-preserving limit, but no trajectory satisfies the evolution variational inequality (Section~\ref{s:normed}). Section~\ref{s:open} closes the paper with open questions.

\subsection{Failure of the ordinary-geodesic split on hyperbolic Wasserstein space}\label{s:hyp-obstruction}
This subsection proves the first limitation. On \(W_2(\mathbb H^2)\), no ball about a Dirac mass carries a space-level ordinary-geodesic split satisfying both the Lipschitz bound and \eqref{e:H} of Theorem~\ref{t:split} uniformly in the observer (Proposition~\ref{p:hyp-split}), and even the summed hypothesis of Theorem~\ref{t:chain-generation} fails there (Theorem~\ref{t:hyp-chain}).

The curvature of Wasserstein spaces is well studied. For a complete separable length space \(M\) with more than one point, Sturm shows that the optimal global Alexandrov lower curvature bound of \(W_2(M)\) is \(0\) when \(M\) has nonnegative curvature and \(-\infty\) otherwise \cite[Proposition~2.10(iv)]{Stu06}. In particular \(W_2(\mathbb H^2)\) has no global lower curvature bound. Bauer, M\'emoli, Needham and Nishino give a new proof of the nonnegative case through submetries, extend the dichotomy to nonlinear Lebesgue and Gromov--Wasserstein spaces, and exclude lower bounds for \(p\ne2\) \cite[Theorem~3(1)--(3) and Remark~5.2]{BMNN}. On a smooth connected closed Riemannian base, Lott computes Wasserstein sectional curvature at smooth strictly positive densities \cite[Theorem~1 and Corollary~1]{Lot}. Villani discusses the behaviour near Dirac masses \cite[p.~911]{Vil}. In the bounded-diameter setting the semiconcavity constant given by Savar\'e grows asymptotically linearly with the diameter at fixed negative curvature \cite[examples after Definition~4]{Sav}. These results concern the curvature of the Wasserstein space. Our obstruction concerns the split itself: it also excludes uniformly controlled semiconvex corrections, and it comes from repeated changes in the optimal assignment to one distant observer site.

Let \(\mathbb H^2\) denote the hyperbolic plane, the complete simply connected two-dimensional Riemannian manifold of constant Gaussian curvature \(-1\), and let \(W_2(\mathbb H^2)=(\mathcal P_2(\mathbb H^2),W_2)\) be its quadratic Wasserstein space (Section~\ref{s:transport}). The obstruction holds for every energy that satisfies the standing hypotheses of Section~\ref{s:step} and is finite on the ball.

\begin{proposition}[No observer-uniform split near Dirac masses]\label{p:hyp-split}
Let \(z\in\mathbb H^2\) and \(\rho>0\). Let \(\phi\) satisfy the standing hypotheses of Section~\ref{s:step} on \(W_2(\mathbb H^2)\) and be finite on the ball \(B_\rho(\delta_z)\); for instance \(\phi\equiv0\). Let \(K\supset B_\rho(\delta_z)\) be a bounded closed patch. Then for no choice of the backward geodesics, of \(r_K>0\) and of constants \(L,K_A,K_G\ge0\) are there functions \(A_w,G_w\), \(w\in D\cap K\), with \(F_w=A_w+G_w\), that satisfy the Lipschitz bound and \eqref{e:H} of Theorem~\ref{t:split} on \(K\).
\end{proposition}

\emph{Idea.} Along a geodesic of length \(l\), an \(L\)-Lipschitz \(K_G\)-semiconcave function can lower its slope by a total of at most \(2L+K_Gl\), and the semiconvex part can only raise its slope. Every downward kink of \(F_w\) must therefore be absorbed by \(G_w\). We construct, inside the ball, a geodesic of length at most \(\rho/24\) along which the half squared distance to one observer has \(N-1\) downward kinks of total size at least of order \(\rho\sqrt N\). Each kink is a change in the optimal assignment of a distant observer atom among \(N\) moving atoms. Small moving mass keeps all the laws in the given ball, and the distance of the observer site magnifies the cost of each switch.

\begin{proof}
Suppose that such functions exist, with constants \(r_K,L,K_A,K_G\). On a geodesic through \(z\) choose a point at distance \(Z=10N\), then a far observer site a further distance \(E\) along the same line, with \(N\ge4\). On the perpendicular line at the first point use arclength \(u\). Put \(\sqrt m=\min(1/4,\rho/[4(Z+2N)])\), \(E=\rho\sqrt{N/m}/2\). The moving measure holds mass \(1-m\) at \(z\) and mass \(m/N\) at each \(u=t-2i\), \(1\le i\le N,\ 2\le t\le2N\). The observer has mass \(m/N\) at the far site and the rest at \(z\). These laws are in the ball \(B_\rho(\delta_z)\), and hence in \(D\cap K\), since the maximal moving distance to \(z\) is \(Z+2N\) and \(\sqrt{m/N}(Z+E)<\rho\). Transport between moving laws fixes the atom at \(z\): exchanging two cross assignments costs at least \(2Z^2\) per unit while matching on the line costs at most \((4N)^2\). The perpendicular line is isometric to \(\mathbb R\), and on it Jensen's inequality bounds the transport cost below by the squared difference of the means, with equality only for the translation; so the line translation is the unique optimal coupling, between any two of the moving laws. Every geodesic of \(W_2(\mathbb H^2)\) is the law of interpolating optimal pairs \cite[Corollary~7.22]{Vil}\cite[Proposition~2.9]{BK}, so the resulting geodesic is the only geodesic between any two of its points; it has speed \(\sqrt m\) and length at most \(\rho/24\).

Figure~\ref{f:moving-atoms} shows the moving atoms and the fixed observer.

\begin{figure}[htbp]
\centering
\begin{tikzpicture}[x=1cm,y=1cm,font=\small,line cap=round,line join=round]
  \coordinate (z) at (0,0);
  \coordinate (foot) at (3.9,0);
  \coordinate (far) at (8.7,0);

  \draw[black!60,thick] (-0.4,0) -- (far);

  \draw[MidnightBlue,very thick] (3.9,-1.80) -- (3.9,2.05)
    node[right=3pt,text=MidnightBlue] {perpendicular geodesic ($u$)};

  \draw[<->,black!65,thin] (0.12,-0.34) -- (3.78,-0.34)
    node[midway,below=2pt,font=\footnotesize] {$Z=10N$};
  \draw[<->,BrickRed!80,thin] (4.02,-0.34) -- (8.58,-0.34)
    node[midway,below=2pt,font=\footnotesize,text=BrickRed] {far distance $E$};

  \draw[black!55,thin] (3.9,0.22) -- (4.12,0.22) -- (4.12,0);

  \foreach \y in {-1.20,-0.60,0.00,0.60,1.20}{
    \fill[MidnightBlue] (3.9,\y) circle (2.5pt);
  }
  \draw[-{Stealth[length=5pt]},MidnightBlue,thick] (3.38,-1.05) -- (3.38,1.15);
  \node[font=\footnotesize,text=MidnightBlue,align=right] at (1.92,1.02) {$N$-atom train\\(mass $m/N$ each)};

  \draw[BrickRed,dashed,thick] (3.9,0.00) -- (far);
  \draw[BrickRed!55,dotted,thick] (3.9,0.60) -- (far);
  \node[font=\footnotesize,text=BrickRed,align=center] at (6.15,1.24) {optimal match\\switches $N-1$ times};

  \fill (z) circle (2.5pt) node[above=5pt,align=center] {$z$\\[-2pt]\footnotesize(mass $1-m$)};
  \fill[BrickRed] (far) circle (2.5pt) node[right=6pt,align=left,text=BrickRed] {far site\\[-2pt]\footnotesize(observer mass $m/N$)};
\end{tikzpicture}
\caption{Distances are drawn schematically and use different scales. The moving measure fixes mass \(1-m\) at \(z\) and translates \(N\) atoms of mass \(m/N\) along the perpendicular geodesic. The observer places mass \(m/N\) at the far site and the rest at \(z\). During the translation the optimal match to the far site switches \(N-1\) times. Each switch gives a downward derivative jump of the observed half squared distance.}
\label{f:moving-atoms}
\end{figure}
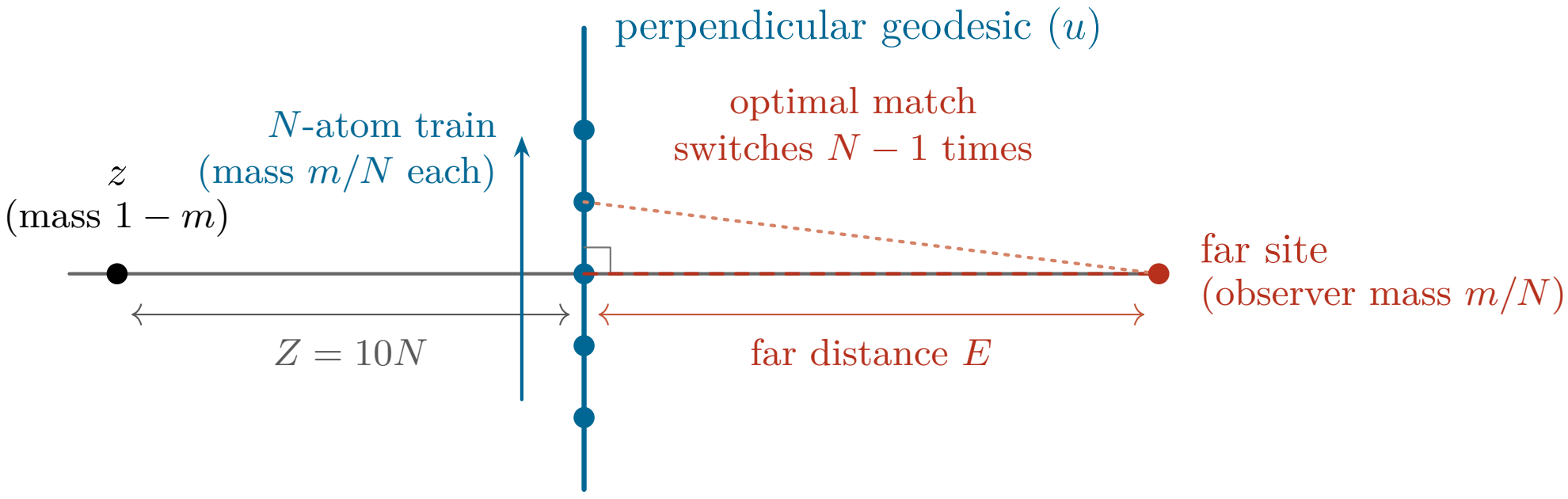

Let \(d_B(u)\) be the distance from the perpendicular-line point \(u\) to a point on the axis through \(z\) at distance \(B\) from the foot. For \(f_B=d_B^2/2\), hyperbolic Pythagoras gives \(\cosh d_B(u)=\cosh B\cosh u\), hence
\(f'_B(u)=\tanh(u)d_B(u)\coth d_B(u)\).
The extra cost \(g=f_E-f_Z\) of sending a line particle to the far site is even and increases with \(|u|\) since \(v\coth v\) increases. In the Euclidean plane \(d_B^2(u)=B^2+u^2\) would make \(g\) constant, and no switches would occur; the coupling of the two directions in hyperbolic Pythagoras produces them. A particle with \(|u|\le1\) always costs less extra than sending the mass from \(z\), since \((E+1)^2<(E+Z)^2\). The observed half square therefore equals
\[
 (m/N)\sum_i f_Z(t-2i)+(m/N)\min_i g(t-2i).
\]
At the \(N-1\) switches its total downward derivative jump per unit arclength is \(2(N-1)\sqrt m\,g'(1)/N\). Since \(v\le v\coth v\le v+1\), \(d_Z(1)\le Z+1\) and \(E\ge 4(Z+2)\), this total is at least \(\rho\sqrt N\,(N-1)\tanh(1)/(2N)\).

Let \(w\) be the observer just described. Every subsegment of the moving geodesic of length at most \(r_K\) is the only geodesic between its endpoints. It is therefore the chosen backward geodesic between them and, by weak convexity of \(\phi\), an admissible forward geodesic, so the Lipschitz bound and \eqref{e:H} apply to \(A_w\) and \(G_w\) on it. Convexity and concavity of a function of one variable are local properties, so \(A_w\) is \(K_A\)-semiconvex and \(G_w\) is \(K_G\)-semiconcave along the whole moving geodesic; this is why the length cutoff \(r_K\) does not matter. Every downward jump must be absorbed by \(G_w\) because \(A_w\) is semiconvex. On an arclength interval of length \(l\) a \(K_G\)-semiconcave, \(L\)-Lipschitz function has total downward jumps at most \(2L+K_Gl\), by monotonicity of the derivative after subtraction of \(K_Gt^2/2\). Here \(l\le\rho/24\) and \(L,K_G\) do not depend on \(N\), whereas the lower bound diverges with \(N\). This is a contradiction for large \(N\).
\end{proof}

The angle inequality \eqref{e:star} plays no part in this proof, so the same obstruction applies to Corollary~\ref{c:near-straight}, which retains \eqref{e:H}. In the construction the far atom has mass of order \(N^{-3}\) and distance of order \(N^{3/2}\), so the third moments of the observers diverge; open question~\ref{i:hyp-open} asks what changes under a uniform third-moment bound. The obstruction concerns the split, not the flow: every energy of Theorem~\ref{t:hyp-w2} nevertheless generates its \(\EVI_\lambda\) flow by the comparison along glued curves.

Proposition~\ref{p:hyp-split} excludes the split \eqref{e:H} with constants uniform in the observer. The same moving atoms exclude more: the summed inequality that Theorem~\ref{t:chain-generation} takes as its hypothesis fails as well, for every choice of its constants and every error modulus. For this the number of atoms is kept fixed and the moving mass tends to zero.

\begin{theorem}[No finite-chain comparison near Dirac masses]\label{t:hyp-chain}
Let \(z\in\mathbb H^2\) and \(\rho>0\). Let \(\phi\) satisfy the standing hypotheses of Section~\ref{s:step} on \(W_2(\mathbb H^2)\) and be finite on the ball \(B_\rho(\delta_z)\); for instance \(\phi\equiv0\). Let \(K\supset B_\rho(\delta_z)\). Then the hypothesis of Theorem~\ref{t:chain-generation} fails on \(K\): for no choice of backward geodesics, of \(r_K>0\), \(\Lambda,c\ge0\) and of a nondecreasing \(\omega:[0,r_K]\to[0,\infty)\) with \(\omega(h)\to\omega(0)=0\) does the inequality assumed there hold for all lists in \(D\cap K\). In particular, for no such \(r_K,c,\omega\) and no \(L\ge0\) is there an edge assignment with \(|S_{pq}(w)|\le L\,d(p,q)\) and
\[
 F_w(x)-F_w(a)-S_{ax}(w)+S_{xb}(w)\le P(\xi_{xa},\eta)+c\big(\Delta(\xi_{xa},\zeta)+h^2+k^2\big)+h\,\omega(h)
\]
for all \(a,x,b,w\in D\cap K\) with \(h=d(a,x)\le r_K\), \(k=d(x,b)\le r_K\) and all admissible \(\zeta\) from \(x\) to \(b\) and \(\eta\) from \(x\) to \(w\).
\end{theorem}

\begin{proof}
The second assertion follows from the first: summing the displayed inequality over the interior nodes of a list telescopes the edge assignment and gives the inequality of Theorem~\ref{t:chain-generation} with \(\Lambda=L\). Suppose then that that inequality holds with some \(r_K,\Lambda,c,\omega\).

\emph{The configuration.} The left side of
\begin{equation}\label{e:chain-n}
 \frac{n-2}{\sqrt{n+1}}\cdot\frac{\rho}{4}\tanh(1)\ge 4\Lambda+2
\end{equation}
grows like \(\sqrt n\); fix \(n\ge4\) for which it holds, and put \(N_0=n-2\) and \(Z=10(n+1)\). For \(\epsilon\in(0,1)\) use the construction in the proof of Proposition~\ref{p:hyp-split} with \(n+1\) moving atoms and moving mass \(\epsilon^2\): the law \(\mu(t)\), \(0\le t\le2n\), has mass \(1-\epsilon^2\) at \(z\) and mass \(m_\epsilon=\epsilon^2/(n+1)\) at each point \(u=t-2i\), \(0\le i\le n\), of the perpendicular line, and the observer \(\nu\) has mass \(m_\epsilon\) at the far site, at distance \(E=\rho\sqrt{n+1}/(2\epsilon)\) beyond the foot, and the rest at \(z\). The facts established in that proof do not depend on the value of the moving mass: \(t\mapsto\mu(t)\) is a constant-speed minimizing geodesic of speed \(\epsilon\), it is the only geodesic between any two of its points, and
\[
 F_\nu(\mu(t))=m_\epsilon\Big(\beta(t)+\min_{0\le i\le n}g(t-2i)\Big),\qquad\beta(t)=\sum_{i=0}^nf_Z(t-2i),\quad g=f_E-f_Z .
\]
Choose \(\epsilon\) so small that
\[
 2\epsilon\le r_K,\quad \epsilon(Z+2n)<\rho,\quad E\ge4(Z+2),\quad 4\epsilon(Z+2n+1)\le\tfrac14,\quad 8cN_0\epsilon\le\tfrac14,\quad \omega(2\epsilon)<\frac{1}{8N_0}.
\]
In particular \(\epsilon\le\frac12\). Since \(d_Z(u)\le Z+|u|\), we get \(W_2(\delta_z,\mu(t))\le\epsilon(Z+2n)<\rho\), and \(W_2(\delta_z,\nu)=\sqrt{m_\epsilon}(Z+E)\le\epsilon Z/\sqrt5+\rho/2<\rho\). So all these laws lie in \(B_\rho(\delta_z)\subset D\cap K\). As in that proof, and since \(E\ge4(Z+2)\), \(g'(1)\ge\tanh(1)(E-Z-2)\ge\frac12\tanh(1)E\). Choose \(\delta\in(0,\frac14)\) with \(g'(1-\delta)>\frac12g'(1)\), so that \(g'(1-\delta)>\frac14\tanh(1)E\).

\emph{The chain.} Let \(t_j=2j+1+\delta\) and \(x_j=\mu(t_j)\) for \(0\le j\le N_0+1\). Consecutive points are at distance \(2\epsilon\le r_K\). The backward geodesic \(\xi_j\) from \(x_j\) to \(x_{j-1}\) and the forward geodesic \(\zeta_j\) from \(x_j\) to \(x_{j+1}\) are unique and are opposite parts of the geodesic \(\mu\), so \(P(\xi_j,\zeta_j)=-4\epsilon^2\) and the turns vanish, \(\Delta_j=0\). The atom nearest to the foot at time \(t_j\) is the one with \(i=j+1\), at \(u=\delta-1\). Since \(g\) is even and increases with \(|u|\), the minimum in the formula for \(F_\nu\) equals \(g(1-\delta)\) at every \(t_j\), and
\[
 F_\nu(x_{N_0})-F_\nu(x_0)=m_\epsilon\big(\beta(t_{N_0})-\beta(t_0)\big).
\]
For \(1\le j\le N_0\) and \(0\le s<\delta/2\) the point \(\xi_j(s)=\mu(t_j-2s)\) has its nearest atom at \(|u|=1-\delta+2s\), so \(F_\nu(\xi_j(s))=m_\epsilon(\beta(t_j-2s)+g(1-\delta+2s))\), with right derivative \(-2m_\epsilon(\beta'(t_j)-g'(1-\delta))\) at \(s=0\). Let \(\eta_j\) be any geodesic from \(x_j\) to the observer \(\nu\), and write \(p_j=2m_\epsilon\big(\beta'(t_j)-g'(1-\delta)\big)\) for minus the right derivative just computed. The thin-triangle comparison of \cite[Lemmas~2.3--2.4]{FOV}, applied as in the proof of Theorem~\ref{t:split} with \(\xi_j\) as the moving path and \(\eta_j\) as the fixed path, compares \(p_j\) with the pairing of \(\xi_j\) with \(\eta_j\), exactly as there.

\emph{The baseline.} The function \(f_Z\) is convex, being half the squared distance to a point along a geodesic of a \(\CAT(0)\) space. By the mean value theorem \(f_Z(y+2)-f_Z(y)\ge2f_Z'(y)\), so \(f_Z(y+2)-f_Z(y)-2f_Z'(y+2)\ge2(f_Z'(y)-f_Z'(y+2))\). With \(y=t_{j-1}-2i\) the right side telescopes over \(1\le j\le N_0\), and \(|f_Z'(u)|\le d_Z(u)+1\le Z+2n+1\) for \(|u|\le2n\). Summing over the \(n+1\) atoms,
\[
 \beta(t_{N_0})-\beta(t_0)-\sum_{j=1}^{N_0}2\beta'(t_j)\ge-4(n+1)(Z+2n+1).
\]

\emph{Contradiction.} Insert the list \(x_0,\dots,x_{N_0+1}\) and the observer \(\nu\) into the inequality of Theorem~\ref{t:chain-generation}; the forward geodesics are admissible because they are unique, and an admissible \(\eta_j\) exists by weak convexity. With \(d_j=2\epsilon\), \(\Delta_j=0\), \(m_\epsilon(n+1)=\epsilon^2\), the two displays above and the comparison above of \(p_j\) with the pairings, it gives
\[
 \frac{2\epsilon^2N_0}{n+1}\,g'(1-\delta)-4\epsilon^2(Z+2n+1)\le4\Lambda\epsilon+8cN_0\epsilon^2+2N_0\epsilon\,\omega(2\epsilon).
\]
By the choice of \(\delta\) and of \(E\) the first term is at least \(\epsilon\,\frac{N_0}{\sqrt{n+1}}\frac\rho4\tanh(1)\). Dividing by \(\epsilon\) and using the smallness conditions,
\[
 \frac{n-2}{\sqrt{n+1}}\cdot\frac{\rho}{4}\tanh(1)\le4\Lambda+\tfrac34,
\]
which contradicts \eqref{e:chain-n}.
\end{proof}

Theorem~\ref{t:hyp-chain} concerns arbitrary lists of points, the credit \(P\) and ordinary geodesics. It does not say that a flow fails to exist: for \(\phi\equiv0\) and for every energy of Theorem~\ref{t:hyp-w2} the \(\EVI_\lambda\) flow exists by the comparison along glued curves. The hypothesis of Theorem~\ref{t:chain-generation} is therefore sufficient but not necessary for its conclusion. Whether the inequality can hold for the Euler chains of a fixed energy, as opposed to all lists, is part of open question~\ref{i:hyp-open} of Section~\ref{s:open}. The construction takes place in a hyperbolic half-plane, so it transfers to surfaces that contain one, as the next remark shows.

\begin{remark}[Surfaces containing a hyperbolic half-plane]\label{r:hyp-chain-halfplane}
Let \(M\) be a complete Riemannian surface in which any two points are joined by exactly one geodesic, and let \(H\subset M\) be a subset which, with the distance of \(M\), is isometric to a closed half-plane of \(\mathbb H^2\). Then the statement of Theorem~\ref{t:hyp-chain} holds on \(W_2(M)\) for every \(z\in H\) and \(\rho>0\). Indeed, the image in \(H\) of a hyperbolic segment has length equal to the distance of its endpoints in \(M\), so it is the geodesic of \(M\) between them. Place the construction in \(H\) with its axis through \(z\) orthogonal to the boundary of \(H\) and directed away from it. The perpendicular line carrying the moving atoms and the boundary of \(H\) have a common perpendicular, so they do not meet, and all atoms and the far site lie in \(H\). The proof of Theorem~\ref{t:hyp-chain} uses the distances between these points, the Wasserstein distances between laws supported on them, and the geodesics of the Wasserstein space between such laws. The distances agree with those in \(\mathbb H^2\). By the gluing argument in the proof of Theorem~\ref{t:hyp-w2}, which uses only uniqueness of geodesics in the base, every geodesic of \(W_2(M)\) is the law of interpolating optimal pairs, so the geodesics between these laws are also the same. The thin-triangle comparison used in the proof holds in every metric space. Remark~\ref{r:surface-split-fails} applies this to the surface of Theorem~\ref{t:surface}.
\end{remark}

\begin{remark}[The split fails on \(W_2(M^2)\) near Dirac masses in the hyperbolic region]\label{r:surface-split-fails}
Let \(M^2\) be the surface of Theorem~\ref{t:surface}, with the notation of that theorem and of its proof; the hypotheses of Theorem~\ref{t:split} fail on \(W_2(M^2)\) near the Dirac masses at distance greater than \(R_1=\frac15\) from the centre \(o\) of the surface, where the curvature is \(-1\), in the following sense. Let \(z\in M^2\) with \(r(z)>R_1\) and choose \(r'\in(R_1,r(z))\). Let \(\sigma\) be the unit-speed geodesic through the point \(p'\) at distance \(r'\) from \(o\) on the radial ray through \(z\), orthogonal to that ray at \(\sigma(0)=p'\). By Step~1 of the proof of Theorem~\ref{t:surface}, \(r\) is strictly convex along \(\sigma\) with minimum \(r'\), and the unit normal \(N\) of \(\sigma\) with \(N(0)=\nabla r\) satisfies \(\langle N,\nabla r\rangle>0\) along \(\sigma\). Along each geodesic \(v\mapsto\exp_{\sigma(u)}(vN(u))\), \(v\ge0\), the function \(r\) is convex with positive initial derivative, so \(r\ge r'\). The map \(\mathcal F(u,v)=\exp_{\sigma(u)}(vN(u))\) on \(\mathbb R\times[0,\infty)\) therefore takes values in the region of curvature \(-1\). There \(\partial_v\mathcal F\) is a unit vector and \(\partial_u\mathcal F\) is a Jacobi field orthogonal to it with initial length \(1\) and initial derivative \(0\), so \(\mathcal F^*g=dv^2+\cosh^2v\,du^2\). This is the metric of a closed half-plane of \(\mathbb H^2\) in coordinates along and orthogonal to its boundary geodesic, and \(\mathcal F\) is a local isometry of it into \(M^2\). It maps hyperbolic segments to geodesics of \(M^2\), which are minimizing by Theorem~\ref{t:surface}(2). So \(\mathcal F\) preserves distances, and its image \(H\) is a subset of \(M^2\) isometric to a closed hyperbolic half-plane, with \(z=\mathcal F(0,r(z)-r')\in H\). By Remark~\ref{r:hyp-chain-halfplane}, for every \(\rho>0\) and every energy that satisfies the standing hypotheses and is finite on \(B_\rho(\delta_z)\subset W_2(M^2)\), the hypothesis of Theorem~\ref{t:chain-generation} fails on every patch containing that ball. By the proof of Theorem~\ref{t:split} its hypotheses fail there as well. The flows of Theorem~\ref{t:w2-arrival} are thus obtained where the ordinary-geodesic split is not available.
\end{remark}

\subsection{Continuous displacement convex energies over the hyperbolic plane}
\label{s:hyperbolic}

This subsection shows that the obstruction of Section~\ref{s:hyp-obstruction} concerns the curves, not the flow. Along curves glued over the anchor, finite continuous weakly displacement convex energies on \(W_2(\mathbb H^2)\) satisfy the joint comparison and generate their flows (Theorem~\ref{t:hyp-w2}), and the argument carries over to the surface of Theorem~\ref{t:surface} (Proposition~\ref{p:surface-continuous}).

Let \(M=\mathbb H^2\) have curvature \(-1\), let \(X=(\mathcal P_2(M),W_2)\),
and write \(I_t(x,y)\) for the point at fraction \(t\) on the minimizing segment
from \(x\) to \(y\). Recall from Section~\ref{s:transport} that a functional is weakly displacement \(\lambda\)-convex if
each pair of laws in its domain admits a constant-speed Wasserstein geodesic on which
\eqref{e:admissible} holds.

\begin{theorem}\label{t:hyp-w2}
Let \(\lambda\in\mathbb R\) and let \(\phi:X\to\mathbb R\) be finite on all of
\(X\), \(W_2\)-continuous and weakly displacement \(\lambda\)-convex. For any
coupling \(\pi\) of any two laws \(\mu_0,\mu_1\) and any \(0\le t\le1\),
\begin{equation}\label{e:hyp-couplings}
 \phi((I_t)_\#\pi)\le(1-t)\phi(\mu_0)+t\phi(\mu_1)
           -\frac{\lambda}{2}t(1-t)\int d^2(x,y)\,d\pi(x,y).
\end{equation}
In particular, \(\phi\) satisfies the joint comparison of
Ambrosio--Gigli--Savar\'e, Assumption~4.0.1. From every initial law its
implicit Euler scheme converges to the unique global \(\EVI_\lambda\) flow.
\end{theorem}

The finiteness and \(W_2\)-continuity hypotheses include continuous displacement convex potential and interaction energies of at most quadratic growth. They exclude the relative entropy with respect to the volume and the usual superlinear internal energies (for these functionals see \cite[\S\S9.3--9.4]{AGS}), which are infinite on Dirac masses.

The mechanism is the following. For these energies, weak displacement convexity along optimal geodesics passes to every interpolation induced by a coupling. On couplings glued over the anchor, the squared distance to the anchor satisfies the convex estimate of the \(\CAT(0)\) base, so the whole increment can be charged to arrival, as with the joint credit of Section~\ref{s:step}.

\begin{proof}

\emph{Plan.} (i) For empirical couplings whose particles never collide, the particle interpolation is locally the unique Wasserstein geodesic, so weak convexity applies to it. (ii) Small isometries of the hyperbolic plane, depending on two parameters, remove collisions, and continuity passes to the limit. (iii) Approximation by empirical couplings, Busemann convexity and continuity extend \eqref{e:hyp-couplings} to all couplings. (iv) The coupling glued at the anchor and the \(\CAT(0)\) inequality of the base give the joint comparison.

\emph{Collision-free empirical couplings.} Write \(Q=\int d^2(x,y)\,d\pi\). First let \(\pi\) be an equal-weight empirical
law on pairs \((x_i,y_i)\), \(1\le i\le n\). Put \(c_i(t)=I_t(x_i,y_i)\) and
\(\mu_t=n^{-1}\sum_i\delta_{c_i(t)}\). Suppose the particles occupy distinct
positions at every time. For \(n\ge2\) their minimum separation
\(\delta=\min_{i\ne j,\,t}d(c_i(t),c_j(t))\) is strictly positive.
Set \(L=\max_i d(x_i,y_i)\). If \(L=0\) the inequality is an equality.
Whenever \(L|u-s|<\delta/2\), the label match \(c_i(s)\mapsto c_i(u)\) is
the unique least-cost choice in its row. Its distance is less than
\(\delta/2\), while every other choice is farther than \(\delta/2\) by the
triangle inequality. The label coupling realizes every row minimum. It is
therefore the unique optimal coupling, with cost \((u-s)^2Q\). For \(n=1\)
the same assertion holds on the whole interval.

On each such subinterval the Wasserstein geodesic is unique as well. To see
this, glue optimal couplings through the law at fraction \(r\in(0,1)\) of
any candidate geodesic \cite[Lemma~5.3.2]{AGS}. In the resulting law on triples let
\(A=d(x,z)\), \(B=d(z,y)\), and let \(D=W_2(\mu_s,\mu_u)\). Then
\[
 D\le\|d(x,y)\|_2\le\|A+B\|_2\le\|A\|_2+\|B\|_2=rD+(1-r)D=D.
\]
If \(D>0\), equality forces the endpoint coupling to be optimal,
\(d(x,y)=A+B\) almost surely and \(A:B=r:(1-r)\) wherever \(A+B>0\).
Uniqueness of base segments determines \(z=I_r(x,y)\), including on
\(\{A+B=0\}\). For \(D=0\) the geodesic is constant. Thus the geodesic supplied
by weak convexity agrees with the particle interpolation. It follows that
\(t\mapsto\phi(\mu_t)-\lambda Qt^2/2\) is locally convex on the interval,
and hence convex. This proves \eqref{e:hyp-couplings} for collision-free
empirical couplings.

\emph{Removing collisions.} In the upper half-plane model the maps \(g_{a,b}(z)=az+b\),
\(a>0,\ b\in\mathbb R\), are isometries. For fixed paths \(c_i,c_j\),
a synchronized collision \(g_{a,b}c_i(t)=c_j(t)\) requires
\[
 a=\frac{\operatorname{Im} c_j(t)}{\operatorname{Im} c_i(t)},\qquad
 b=\operatorname{Re} c_j(t)-a\,\operatorname{Re} c_i(t).
\]
As \(t\) runs through \([0,1]\), these parameters trace a smooth compact
curve of planar measure zero. Perturb each pair \((x_i,y_i)\) in turn by an isometry \(g_{a_i,b_i}\) chosen arbitrarily close to the identity outside the finite union of collision curves against previously perturbed paths; each step yields the exact transported path \(g_{a_i,b_i}c_i\), and these perturbations preserve \(Q\).
The label coupling gives \(W_2\) convergence at each time as the perturbations
tend to the identity. Continuity of \(\phi\) proves \eqref{e:hyp-couplings}
for every equal-weight empirical coupling.

\emph{General couplings.} Finally approximate any \(\pi\) in \(\mathcal P_2(M\times M)\) by equal-weight empirical measures;
here \(M\times M\) carries the squared-sum product distance, which is
\(\sqrt{d^2(x,x')+d^2(y,y')}\) between \((x,y)\) and \((x',y')\). To obtain
this approximation one may truncate to compact balls, quantize there and
approximate the finite weights by rational weights with a common denominator.
The map \((x,y)\mapsto d(x,y)\) is Lipschitz, so its \(L^2\) norms converge
under these approximations. Busemann convexity \cite[Proposition~II.2.2]{BH} gives
\[
 d(I_t(x,y),I_t(x',y'))\le(1-t)d(x,x')+t d(y,y').
\]
Both endpoint laws and the interpolated law therefore converge in \(W_2\).
Continuity gives \eqref{e:hyp-couplings} for general \(\pi\).

\emph{The joint comparison.} Given an anchor \(a\) and endpoint laws \(\mu_0,\mu_1\), glue optimal
couplings from \(a\) to each endpoint. In the Hilbert-base construction, these are the two optimal marginals of the glued three-plan \cite[Lemma~9.2.1, (9.2.7a)--(9.2.7c), Definitions~9.2.2 and~9.2.4, and Lemma~9.2.7]{AGS}. Apply \eqref{e:hyp-couplings} to the
resulting endpoint marginal \(\pi\) and put \(\mu_t=(I_t)_\#\pi\).
The \(\CAT(0)\) comparison for the squared base distance, integrated against
the triple law, gives
\[
 F_a(\mu_t)\le(1-t)F_a(\mu_0)+tF_a(\mu_1)-\tfrac12t(1-t)Q .
\]
Add this inequality divided by \(\tau\) to \eqref{e:hyp-couplings}. For
\(1/\tau+\lambda>0\), the sum gives \eqref{e:ags} because
\(Q\ge W_2^2(\mu_0,\mu_1)\). The same curve works for every such \(\tau\).
The space \(X\) is complete. Continuity at any one law bounds \(\phi\) below on a ball, giving the coercivity condition \cite[(2.4.10)]{AGS}. The conclusion follows from \cite[(4.0.1) and Theorem~4.0.4(i),(iii)]{AGS}.
\end{proof}

Finiteness on the whole space supplies energies for all perturbed and empirical laws, and endpoint continuity permits passage to their limits. The two independent perturbation parameters are used to avoid collisions; in one dimension the all-coupling implication can fail, by Parker's example \cite[Example~3.9]{Par}, also discussed in \cite[Remark~9.3]{CSS}. In particular, taking an optimal coupling in \eqref{e:hyp-couplings} gives \(\lambda\)-convexity on every Wasserstein geodesic, since such geodesics on this base are laws of interpolating optimal pairs \cite[Corollary~7.22]{Vil}\cite[Proposition~2.9]{BK}. Examples at modulus zero include finite maxima of continuous convex potential and interaction energies.

As far as we know, the passage from weak displacement convexity to
\eqref{e:hyp-couplings} and hence to the joint AGS comparison is new
for finite continuous weakly displacement convex energies on \(W_2(\mathbb H^2)\).
For comparison, Cavagnari, Savar\'e and Sodini prove total convexity on a
Hilbert base of dimension at least two. Their Theorem~5.6 includes proper
lower semicontinuous energies whose domains contain all finitely supported
laws in a nonempty open convex set, provided those laws are dense in energy.
We adapt their collision-avoidance argument to hyperbolic isometries
\cite[Proposition~6.4 and Theorems~5.6 and~9.1]{CSS}. For differentiable real-valued functionals on Euclidean Wasserstein spaces, Parker proves equivalence of displacement, generalized-geodesic and acceleration-free convexity \cite[Theorem~1.1]{Par}.

Other generation results on Wasserstein spaces over curved or bounded bases rest on different hypotheses. Under generic solvability, Savar\'e's announced theorem applies on Wasserstein space to proper lower semicontinuous \(\lambda\)-convex energies when squared distance on the base is semiconcave and the base satisfies the local angle condition. His semiconcavity estimate from a negative lower curvature bound uses finite diameter \cite[examples after Definitions~4 and~6 and Theorem~7]{Sav}. On compact Alexandrov
bases of curvature bounded below, Ohta constructs gradient curves for proper
lower semicontinuous energies convex with a modulus on every geodesic, and
Gigli and Ohta establish their EVI and contraction
\cite[Theorem~5.11]{Ohta}\cite[Theorem~2.6, Proposition~4.1 and Theorem~4.2]{GO}.
For mobility-weighted Wasserstein distances on nonconvex bounded domains, Murai proves an EVI for a regularized diffusion and applies it to minimizing movements \cite[Corollary~3.4 and Theorems~4.1--4.2]{Mur}. His earlier construction treats quasilinear Keller--Segel systems with nonlinear mobility \cite[Theorems~1.1--1.2]{MurKS}.
Wu and Slep\v{c}ev give existence, contraction and the EVI for
\(C^1\) potentials and coordinate-difference interaction kernels on possibly
unbounded geodesically convex Riemannian domains, under their metric,
convexity and growth hypotheses (M1)--(M2), (NL1)--(NL7)
\cite[Theorems~1.3--1.4 and (1.20)]{WS}. For Riemannian volume entropy
on a connected complete \(C^3\) Riemannian manifold with Ricci curvature
at least \(K\), Erbar obtains the \(\EVI_K\) heat flow
\cite[Theorems~1--2 and Remark~4.5]{Erb}.

The argument of Theorem~\ref{t:hyp-w2} uses the hyperbolic plane only through uniqueness of geodesics, a two-parameter family of perturbations and a Lipschitz bound for geodesic interpolation. On the surface of Theorem~\ref{t:surface} the same three facts are available, and the result supplies the second class of energies for Theorem~\ref{t:w2-arrival}.

\begin{proposition}[Continuous energies over the surface of Theorem~\ref{t:surface}]\label{p:surface-continuous}
Let \(M^2\) be the surface of Theorem~\ref{t:surface}, with distance \(d_M\) and geodesic interpolation \(I_t\) as in item~(3) of that theorem, let \(\lambda\in\mathbb R\), and let \(\Phi:W_2(M^2)\to\mathbb R\) be finite, \(W_2\)-continuous and weakly displacement \(\lambda\)-convex. Then \eqref{e:hyp-couplings}, with \(\Phi\), \(M^2\) and \(d_M\) in place of \(\phi\), \(\mathbb H^2\) and \(d\), holds for every coupling \(\pi\) of any two laws in \(\mathcal P_2(M^2)\) and every \(0\le t\le1\). Consequently \(\Phi\) satisfies the hypothesis \eqref{e:glued-conv} of Theorem~\ref{t:w2-arrival}\textup{(2)} over \(Y=M^2\), for every choice of the plans and of \(\Pi\), and the conclusions of that item hold for \(\Phi\).
\end{proposition}
\begin{proof}
We follow the first three steps of the proof of Theorem~\ref{t:hyp-w2}; by Theorem~\ref{t:surface}\textup{(2)} the maps \(\exp_p^{-1}\) and \(I_t\) are defined and smooth. The first step, for empirical couplings whose particles never collide, uses only that two points of the base are joined by a unique geodesic, which holds on \(M^2\).

In the second step the isometries of the hyperbolic plane are replaced as follows. Let \(c_i\) be the geodesic from \(x_i\) to \(y_i\), parametrized on \([0,1]\), let \((e_1,e_2)\) be an orthonormal frame at \(x_i\) and \((e_1',e_2')\) its parallel transport along \(c_i\) to \(y_i\), and for \(u\in\mathbb R^2\) put
\[
 H(u,t)=I_t\big(\exp_{x_i}(u_1e_1+u_2e_2),\,\exp_{y_i}(u_1e_1'+u_2e_2')\big).
\]
The derivative \(D_uH(0,t)\) sends \(u\) to the value at \(t\) of the Jacobi field along \(c_i\) with boundary values \(u_1e_1+u_2e_2\) and \(u_1e_1'+u_2e_2'\). If \(x_i=y_i\) it is the identity. Otherwise the tangential component of this field is constant, and its normal component is the normal boundary value times \(j_0+j_1\), where \(j_0\) and \(j_1\) are the normal Jacobi coefficients with boundary values \((1,0)\) and \((0,1)\). Since there are no conjugate points, \(j_0>0\) on \([0,1)\) and \(j_1>0\) on \((0,1]\). So \(D_uH(0,t)\) is invertible for every \(t\in[0,1]\). The map \((u,t)\mapsto(H(u,t),t)\) is then a local diffeomorphism near \(\{0\}\times[0,1]\) and is injective on this compact set, hence injective on \(B_\delta(0)\times[0,1]\) for some \(\delta>0\). For each previously treated path \(c_j\), the set of \(u\in B_\delta(0)\) with \(H(u,t)=c_j(t)\) for some \(t\) is the image, under the inverse of this map followed by the projection to \(u\), of the part of the smooth curve \(t\mapsto(c_j(t),t)\) that lies in the image of \(B_\delta(0)\times[0,1]\), which is open in \(M^2\times[0,1]\); it is therefore a countable union of images of smooth curves and has measure zero. Choosing \(u\to0\) outside these finitely many sets moves the pair \((x_i,y_i)\) to a pair whose path avoids the previous ones; endpoints, interpolated points and the cost converge by continuity. Continuity of \(\Phi\) gives \eqref{e:hyp-couplings} for all equal-weight empirical couplings.

In the third step, Busemann convexity is replaced by Theorem~\ref{t:surface}\textup{(3)}: if empirical couplings \(\pi_n\) converge to \(\pi\) in the Wasserstein distance of the squared-sum product distance, then \((I_t)_\#\pi_n\to(I_t)_\#\pi\) in \(W_2\), because \(I_t\) is Lipschitz. Continuity gives \eqref{e:hyp-couplings} for every coupling \(\pi\). Applied to the law of \((X,W)\) under a law \(\Pi\) as in Theorem~\ref{t:w2-arrival}\textup{(1)}, it is \eqref{e:glued-conv}. By Theorem~\ref{t:w2-arrival}\textup{(4)} the surface satisfies \eqref{e:base-sc}, so Theorem~\ref{t:w2-arrival}\textup{(2)} applies.
\end{proof}

\begin{remark}[The choice of comparison curves]
In the language of Section~\ref{s:step}, an anchor-dependent curve satisfying \eqref{e:ags} supplies the joint credit, and with this credit the arrival test holds for the whole incoming increment. This is how Theorem~\ref{t:hyp-w2} is proved: the full increment is assigned to arrival, and continuity gives the lower bound on a ball required by the AGS generation theorem \cite[(2.4.10), (4.0.1), Assumption~4.0.1 and Theorem~4.0.4(i),(iii)]{AGS}. On ordinary geodesics, by contrast, Theorem~\ref{t:hyp-chain} shows that even the summed hypothesis of Theorem~\ref{t:chain-generation} fails near Dirac masses. When part of the increment is charged to departure, an outgoing increment \(G_w(b)-G_w(x)\) still uses the ordinary geodesic from \(x\) to \(b\), since that same edge is the incoming edge at \(b\). Section~\ref{s:arrival} therefore combined an edge assignment on the moving geodesics with comparison curves chosen from the anchor, for energies that are convex along those curves. For a barycentric alternative in which the interpolation can depend on the base, see \cite[Remark~4.3]{CHS}.
\end{remark}

\subsection{Glued curves over a CAT(0) base}\label{s:cat0-base}
This subsection completes the positive side of the first limitation. Theorem~\ref{t:hyp-w2} uses isometry perturbations and continuity over the hyperbolic plane; for potential and interaction energies neither is needed, and glued curves give the joint comparison, with first-order error, over every complete separable \(\CAT(0)\) base.

Let \(Y\) be complete, separable, geodesic and CAT(0). For lower semicontinuous \(U_1:Y\to(-\infty,+\infty]\) and \(U_2:Y^2\to(-\infty,+\infty]\) set
\[
 \Phi(\mu)=\int U_1(y)\,d\mu(y)+\tfrac12\iint U_2(y,z)\,d\mu(y)d\mu(z),\qquad \mu\in W_2(Y).
\]
Assume that \(U_1\) and \(U_2\) are respectively \(\lambda_1\)- and \(\lambda_2\)-convex, the latter along geodesics of \(Y\times Y\) with the squared-sum product distance \(\sqrt{d^2(y,y')+d^2(z,z')}\). Assume that for some \(o\in Y\) and \(c<\infty\),
\[
 U_1^-(y)\le c(1+d^2(o,y)),\qquad U_2^-(y,z)\le c(1+d^2(o,y)+d^2(o,z)),
\]
and that \(\Phi\) is finite somewhere.

\begin{proposition}[Glued curves over a \(\CAT(0)\) base]\label{p:cat0-base}
With \(\lambda=\lambda_1+\lambda_2\), the joint comparison \eqref{e:ags} along glued curves holds for every step \(\tau>0\) with \(1/\tau+\lambda>0\). The exact scheme converges to the unique \(\EVI_\lambda\) flow on \(\overline{D(\Phi)}\). The grid error from finite initial slope is \(O_T(\tau)\). For \(\lambda\ge0\), it is at most \(\tau|\partial\Phi|(\mu_0)/\sqrt2\) at every grid time, where \(|\partial\Phi|\) is the descending slope of \(\Phi\) (Section~\ref{s:step}).
\end{proposition}
\begin{proof}
Glue optimal plans from \(a\) to \(\mu_0,\mu_1\) at their common coordinate, obtaining \((Z,X_0,X_1)\). Move \(X_t\) along the unique geodesic of \(Y\) from \(X_0\) to \(X_1\). This defines a measurable interpolation by CAT(0) comparison, with finite second moments, and \(W_2(\mu_s,\mu_t)\le|s-t|\sqrt Q\) for \(Q=\mathbb E d^2(X_0,X_1)\) \cite[Lemmas~5.3.2 and~9.2.1]{AGS}\cite[Proposition~II.2.2]{BH}. The coupling \((Z,X_t)\) gives
\[
 F_a(\mu_t)\le(1-t)F_a(\mu_0)+tF_a(\mu_1)-t(1-t)Q/2 .
\]
For the Euclidean potential and interaction energy computations see \cite[Propositions~9.3.2 and~9.3.5]{AGS}. Integrate the convexity of \(U_1\) over the particle paths. To integrate the convexity of \(U_2\), take a second, independent copy of the entire path. The squared endpoint distance in the product has expectation \(2Q\), which cancels the factor \(1/2\) in the energy. The energy comparison therefore has the same cost \(Q\) and modulus \(\lambda\). Adding the penalty before replacing \(Q\ge W_2^2(\mu_0,\mu_1)\) gives \eqref{e:ags} for either sign of \(\lambda\). The negative-part bounds give a lower bound on bounded balls and lower semicontinuity under \(W_2\) convergence by convergence of second moments and narrow lower semicontinuity after adding the quadratic majorants. The space \(W_2(Y)\) is complete. Apply \cite[Theorems~4.0.4, 4.0.9 and~4.0.10]{AGS}. For \(\lambda\ge0\) the stated grid bound follows from \cite[Theorem~4.0.7 and Corollary~4.4.3]{AGS}.
When \(\lambda>0\), the nonnegative-modulus grid bound also follows by applying \cite[Theorem~4.0.4(v), (4.0.15)]{AGS} with modulus zero. Glued curves give the full joint comparison \eqref{e:ags}, not only a split, which is why the grid error is of first order here.
\end{proof}

The glued curves of the proof are the analogue of the generalized geodesics of Ambrosio, Gigli and Savar\'e. In discussing these Euclidean curves, Villani singles out their displacement inequalities and their role in Euler error estimates, and invites further study; he compares them with \(c\)-segments \cite[p.~911]{Vil}. The Hilbert-base construction glues a three-plan over the common marginal and retains its integrated particle cost \cite[Lemma~9.2.1, (9.2.7a)--(9.2.7c), Definitions~9.2.2 and~9.2.4, and Lemma~9.2.7]{AGS}. The construction above gives such curves on any complete separable \(\CAT(0)\) base for the stated potential and interaction energies. The two couplings are chosen from the anchor, and their induced interpolation need not be an ordinary Wasserstein geodesic, so its use here goes beyond Theorem~\ref{t:split}. Over the hyperbolic plane, Theorem~\ref{t:hyp-w2} establishes the comparison for all finite continuous weakly displacement \(\lambda\)-convex energies. L\'eger, Todeschi and Vialard glue two optimal plans over the observer and move along base segments in their theory of nonnegative cross-curvature, with EVI flows as an application \cite[\S1.5, Lemma~2.27 and Definition~3.2]{LTV}. For squared metric cost their hypothesis implies nonnegative Alexandrov curvature \cite[Proposition~1.3]{LTV}. We use the same gluing with ordinary segments and the upper curvature bound on the base. For a Dirac observer on a Hadamard manifold, Kim and Pass obtain convexity even along their quasi-geodesics with a moving Dirac observer \cite[Definition~2.3 and Theorem~2.7]{KP}. For geometry of probability measures over nonpositively curved spaces see \cite{Stu03} and \cite[Proposition~2.9 and Remark~2.10]{BK}.

The hypothesis of Proposition~\ref{p:cat0-base} concerns convexity along glued curves, and it does not include the entropy. On the three-arm metric star the entropy lies outside the weak convexity assumption: its unique displacement geodesic in the example of Erbar, Forkert, Maas and Mugnolo violates every finite lower convexity bound \cite[Example~4.1 and Lemma~4.2]{EFMM}. The EVI would imply convexity on that geodesic \cite[Theorem~3.10(4)]{MS}, as in the implication from EVI to geodesic convexity in \cite[Theorem~3.2]{DS}. Their compactness theorem nevertheless yields subsequential weak convergence to diffusion \cite[Theorem~5.14]{EFMM}. For the heat flow of the graph, Krautz proves a weak EVI in which the initial squared distance carries a time-dependent factor \cite[Theorems~4.3--4.4]{Kra}.

\subsection{An affine energy on a normed plane}\label{s:normed}
This subsection proves the second limitation, which concerns the angle inequality \eqref{e:star}. On a smooth strictly convex normed plane that is not Euclidean, two consecutive exact steps of a single affine energy violate \eqref{e:star} for every split with the regularity of Theorem~\ref{t:split}, and no trajectory of that energy satisfies the evolution variational inequality, although its Euler scheme converges.

\begin{proposition}[A single affine energy]\label{p:normed}
Let \(V\) be a real two-dimensional space with a symmetric strictly convex norm differentiable away from zero. Fix any nonzero covector \(l\) and set \(\phi(x)=-l(x)\). Write \(q(y)=\|y\|^2/2\) and let \(v\) be the unique minimizer of \(q-l\). The exact resolvent is \(x\mapsto x+\tau v\), and its limit is the translation semigroup \(\mathsf S_t x=x+tv\). The energy has an \(\EVI_\lambda\) trajectory for some \(\lambda\in\mathbb R\) on a nontrivial interval if and only if the norm is Euclidean. In that case \(\mathsf S_t\) satisfies \(\EVI_0\) with equality. For a non-Euclidean norm, on every ball there is a fixed observer for which every spatial split with the regularity of Theorem~\ref{t:split} fails \eqref{e:star}, already on two consecutive exact steps.
\end{proposition}

The proposition separates convergence of the scheme from the evolution variational inequality: the scheme converges to a semigroup of isometries, yet no trajectory satisfies the inequality. Unlike the hyperbolic example, no other choice of curves can help, since the inequality itself fails. The obstruction is the asymmetry of the duality map of the norm: two opposite arms at zero turn have pairings with a fixed observer of strictly negative sum. A correction cannot repair this, because where it is differentiable along the line its derivatives on the two opposite arms cancel.

\emph{Idea of the proof.} The affine energy selects one velocity \(v\) for every step. The evolution variational inequality tests this velocity against every observer displacement; testing opposite displacements forces the duality pairing to be symmetric in the slot occupied by \(v\), and in a plane this determines the norm. The same asymmetry appears in the angle test on a straight exact chain.
\begin{proof}
Let \(\|l\|_*:=\sup_{\|y\|=1}l(y)\) be the dual norm on \(V^*\) and write \(J=Dq:V\to V^*\) for the duality map (Fr\'echet differential of \(q(y)=\|y\|^2/2\)), with \(J(0)=0\). Finite-dimensional convexity gives continuity of \(J\). It is odd, one-homogeneous, and \(\|J(z)\|_*=\|z\|\), \(J(z)[z]=\|z\|^2\). Coercivity and strict convexity give the unique \(v\) with \(J(v)=l\). For a displacement \(\tau b\), the proximal objective differs from its value at the anchor by \(\tau(q(b)-l(b))\). This proves the resolvent formula. Its iterates agree with \(\mathsf S_t\) at every grid time, and translation preserves the norm distance. Strict convexity of the norm makes every minimizing geodesic a straight segment, so the energy is geodesically affine.

Suppose an EVI trajectory \(u\) exists. At a positive interior differentiability time of this locally absolutely continuous curve write \(b=\dot u_t\). The pointwise inequality \eqref{e:evi} with observer \(u_t+y\), for each fixed \(y\in V\), gives
\[
 -J(y)[b]+\lambda q(y)\le-l(y).
\]
Replacing \(y\) by \(\varepsilon y\), dividing by \(\varepsilon>0\), and letting \(\varepsilon\) tend to zero gives \(J(y)[b]\ge l(y)\). Apply the same inequality at \(-y\) to obtain equality. The identity \(J(y)[b]=l(y)\) is the linear-functional case of the duality-map test in \cite[(2.6)]{vRT}. Thus \(\|l\|_*=\sup_{\|y\|=1}|J(y)[b]|=\|b\|\), where \(b\ne0\) and equality is attained at \(y=b/\|b\|\). Testing at \(y=b\) gives \(l(b)=\|b\|^2\). It follows from \(q(z)-l(z)\ge-\|l\|_*^2/2\) that \(b=v\).
Consequently \(J(y)[v]=l(y)\) for every \(y\). For \(z\in\ker l\), integrate
\(Dq(z+sv)[v]=s\|v\|^2\) to get
\[
 \|z+sv\|^2=\|z\|^2+s^2\|v\|^2 .
\]
Since \(\ker l\) is a line and \(l(v)>0\), this is an inner-product norm on the whole plane. Conversely an inner-product norm gives \(J(y)[v]=J(v)[y]=l(y)\). Substitution gives the EVI equality for \(\mathsf S_t\) at modulus zero.

Finally take a non-Euclidean norm. Some \(z\) satisfies \(J(v)[z]\ne J(z)[v]\), since the preceding integration would otherwise make the norm Euclidean. For straight arms with displacements \(v,z\), the cosine quotient in Section~\ref{s:step} equals
\[
 [q(sv)+q(tz)-q(sv-tz)]/(st).
\]
Along \(t/s\to0\) its limit is \(J(v)[z]\), and along \(s/t\to0\) it is \(J(z)[v]\). Since \(P\) is a lower limit over independent \(s,t\downarrow0\), \(P(v,z)\le\min\{J(v)[z],J(z)[v]\}\). The same two limits for \(-v,z\), using \(q(-sv)=q(sv)\) and oddness of \(J\), give \(P(-v,z)\le-\max\{J(v)[z],J(z)[v]\}\). Adding,
\[
 P(v,z)+P(-v,z)\le -|J(v)[z]-J(z)[v]|.
\]
Fix a ball about \(x_0\) and scale \(z\) so \(w=x_0+z\) lies in it. The strict mismatch persists at \(z-sv\) for \(s\) in an open interval about zero. The restriction of \(A_w\) to the line \(x_0+sv\) is Lipschitz and differentiable at some interior point of this interval. At that point its derivatives on the two arms \(\pm h v\) sum to zero. The arm pair has zero turn, while its two pairings with the fixed observer have strictly negative sum by the displayed estimate and homogeneity. This contradicts \eqref{e:star} for every constant \(C\). The same arms violate the hypothesis of Corollary~\ref{c:near-straight}, since the turn vanishes and the deficit is a positive multiple of \(h\). Any sufficiently small \(h>0\) keeps the nodes in the ball, and the resolvent formula identifies them as consecutive exact steps of duration \(h\).
\end{proof}

Several known results characterize Hilbert norms through angles or gradient flows. In a Banach space the local angle condition characterizes Hilbert norms \cite[p.~153, examples after Definition~6]{Sav}. Ohta proves that contraction for all gradient curves of all finite convex functions forces a strictly convex finite-dimensional norm to be induced by an inner product \cite[Theorem~3.1]{OhtaN}. For the heat flow on a smooth strongly convex Minkowski space, contraction in the reverse quadratic Wasserstein distance for some real exponential rate likewise forces an inner product \cite[Theorem~1.1]{OS}. Von Renesse and T\"olle consider the EVI curves of one proper lower semicontinuous functional on a Banach space. Their Hypothesis~3.3 includes weak density of velocities. Under that hypothesis, if the set of test directions is symmetric or the norm is smooth, the space is Hilbert \cite[Hypothesis~3.3 and Theorem~3.6]{vRT}. Proposition~\ref{p:normed} differs from these results in that a single affine energy tests the EVI, even when its Euler limit preserves every distance.

The obstruction to \eqref{e:star} on the full family of ordinary geodesics uses only the norm. It therefore applies for every choice of energy when the split is tested on this family. For a constant energy each stationary trajectory satisfies \(\EVI_0\) with equality. For the nonconstant affine energy of Proposition~\ref{p:normed}, even consecutive exact steps witness the obstruction, and the EVI fails for every real modulus.

\subsection{Open questions}\label{s:open}

We close with the questions that the results above leave open. They concern general split criteria and anchor-dependent incoming curves (items~1 and~8), graph links and scalar rules (items~2--3), sharp distance rates (item~4), and the hyperbolic Wasserstein, graph-complex Wasserstein and Hellinger--Kantorovich settings (items~5--7).
\begin{enumerate}
\item What properties of a space and energy determine the existence of \(A_w,G_w\) with the observer-uniform bounds of \eqref{e:H} and the angle inequality \eqref{e:star}? The graph formula uses explicit inward slopes on each sector. A general construction is missing. We know of no space on which the hypothesis of Corollary~\ref{c:near-straight} holds for some split while \eqref{e:star} fails for every split.
\item On a graph with short cycles, which links admit joint comparisons for every extended-valued weakly convex energy? Small diameter gives a positive answer and an isometrically embedded circle of length in \((\pi,2\pi)\) gives a negative one. A cycle with shortcuts need not supply such an isometric circle. Do an obtuse isometrically embedded link circle and branching alone force a single extended-valued energy to defeat both pure rules?
\item\label{i:scalar-open} On the tetrahedral cone, can the static test hold for a weight on the whole oriented edge with the initial-drop or joint credit, for a weight without an apex limit for the witnessing observers, or for a kernel depending on the edge position with an available credit? These classes are also open if both a priori estimates must hold at the same time, if the successor must be proximal, or if the outgoing edge may meet the branching set only at an endpoint. Pure departure on all exact chains is open. The tests also leave open sampling fractions \(\theta\in[25/27,1]\) across the family of potentials and fractional resolvents at \(\theta\ge\epsilon_{\max}/C\) for the corresponding fixed \(C\). For averaged curves between the two minimizers, what is the optimal defect at mean action \(\kappa D^2\) for \(\kappa>1\), and can an action bound yield a sufficient EVI criterion?
\item Does the first-order rate extend to graph cones of girth at most \(\pi\) when the energy has a genuine cut-locus obstruction? The apex sublevel argument used \(g>\pi\). Can the finite-time constant at negative modulus in Theorem~\ref{t:firstorder} be sharpened?
Does first-order distance error extend to the diffuse tetrahedral Wasserstein energy of Section~\ref{s:transport}, to general weakly convex HK energies on a base of diameter less than \(\pi/2\), or to the compact complexes of Theorem~\ref{t:compact-complex}? The available general bound in these cases is \(O_T(\sqrt\tau)\).
\item\label{i:hyp-open} Does every proper lower semicontinuous weakly displacement \(\lambda\)-convex energy on \(W_2(\mathbb H^2)\) generate an \(\EVI_\lambda\) flow? The proof of Theorem~\ref{t:hyp-w2} uses full domain on the perturbed particle curves and continuity to recover the endpoint energies. For a restricted domain even the empirical approximating energies can be infinite.
For the ordinary-geodesic split on \(W_2(\mathbb H^2)\), what changes with constants depending on the individual observer, on balls centred at non-Dirac laws, under a uniform third-moment bound, or with moving geodesics restricted to Euler steps of a fixed energy?
\item Does every proper lower semicontinuous weakly displacement convex energy on the whole \(W_2(\Tcone)\) generate an EVI flow? Theorem~\ref{t:compact-complex} treats compact complexes. The diffuse example of Section~\ref{s:transport} gives one energy on the full noncompact cone. Does Theorem~\ref{t:compact-complex} extend to higher-dimensional finite Euclidean complexes or to noncompact complexes?
\item For HK, can a space-level correction reach zero on larger bases? Does weak geodesic convexity on the Hellinger--Kantorovich space imply joint comparison for nonlinear energies below the diameter cutoff?
\item What replaces Theorem~\ref{t:w2-arrival} when the squared distance of the base does not satisfy \eqref{e:base-sc}, for instance in the presence of a cut locus? On which complete surfaces of curvature bounded below do the curves glued over the anchor, with some bounded edge assignment, form an arrival family in the sense of Definition~\ref{d:arrival-family}? Are the relative entropy and the internal energies convex along the glued curves over the surface of Theorem~\ref{t:surface}?
\end{enumerate}


\begin{thebibliography}{LMS18}
\small
\setlength{\itemsep}{1.7pt plus .2pt minus .2pt}
\bibitem[AKP]{AKP} S. Alexander, V. Kapovitch and A. Petrunin.
\href{https://doi.org/10.1090/gsm/236}{\emph{Alexandrov Geometry: Foundations}}. Graduate Studies in Mathematics 236, American Mathematical Society, 2024. Theorem numbers refer to \href{https://arxiv.org/abs/1903.08539v6}{arXiv:1903.08539v6}.
\bibitem[AB]{AB} L. Ambrosio and J. Bertrand. DC calculus. \href{https://doi.org/10.1007/s00209-017-1926-8}{\emph{Math. Z.} \textbf{288} (2018), 1037--1080}. Numbering of \href{https://arxiv.org/abs/1505.04817v1}{arXiv:1505.04817v1}.
\bibitem[AGS]{AGS} L. Ambrosio, N. Gigli and G. Savar\'e.
\emph{Gradient Flows in Metric Spaces and in the Space of Probability Measures}.
Lectures in Mathematics ETH Z\"urich, Birkh\"auser, 2005.
\href{https://doi.org/10.1007/b137080}{doi:10.1007/b137080}.
\bibitem[AGS14]{AGSrcd} L. Ambrosio, N. Gigli and G. Savar\'e. Metric measure spaces with Riemannian Ricci curvature bounded from below. \emph{Duke Math. J.} \textbf{163} (2014), 1405--1490. Numbering of \href{https://arxiv.org/abs/1109.0222v2}{arXiv:1109.0222v2}.
\bibitem[AFSS]{AFSS} P.-C. Aubin-Frankowski, G. E. Sodini and U. Stefanelli. Evolution variational inequalities with general costs. \href{https://doi.org/10.1016/j.jfa.2026.111469}{\emph{J. Funct. Anal.} \textbf{291} (2026), 111469}. Numbering of \href{https://arxiv.org/abs/2505.00559v2}{arXiv:2505.00559v2}.
\bibitem[Bac]{Bac} M. Ba\v{c}\'ak. \emph{Convex Analysis and Optimization in Hadamard Spaces}. \href{https://doi.org/10.1515/9783110361629}{De Gruyter Series in Nonlinear Analysis and Applications 22, De Gruyter, 2014}.
\bibitem[BMNN]{BMNN} M. Bauer, F. M\'emoli, T. Needham and M. Nishino. Metric geometry of Lebesgue, Wasserstein, and Gromov--Wasserstein spaces: submetries, curvature, and geodesics. \href{https://arxiv.org/abs/2608.11680v1}{arXiv:2608.11680v1}, 2026.
\bibitem[BK]{BK} J. Bertrand and B. Kloeckner. A geometric study of Wasserstein spaces: Hadamard spaces. \href{https://doi.org/10.1142/S1793525312500227}{\emph{J. Topol. Anal.}} \textbf{4} (2012), 515--542. Numbering of \href{https://arxiv.org/abs/1010.0590v2}{arXiv:1010.0590v2}.
\bibitem[Bis]{Bis} R. L. Bishop. \emph{Riemannian Geometry}. Lecture notes, \href{https://arxiv.org/abs/1303.5390v2}{arXiv:1303.5390v2}, 2013.
\bibitem[BKar]{BKar} C. Bjorndahl and Y. Karshon. Revisiting Tietze--Nakajima: local and global convexity for maps. \emph{Canad. J. Math.} \textbf{62} (2010), 975--993. \href{https://doi.org/10.4153/CJM-2010-052-5}{doi:10.4153/CJM-2010-052-5}.
\bibitem[BH]{BH} M. R. Bridson and A. Haefliger.
\href{https://doi.org/10.1007/978-3-662-12494-9}{\emph{Metric Spaces of Non-positive Curvature}}. Grundlehren der mathematischen Wissenschaften 319, Springer, 1999.
\bibitem[BHP]{BHP} M. Burger, I. Humpert and J.-F. Pietschmann. Dynamic optimal transport on networks. \href{https://doi.org/10.1051/cocv/2023027}{\emph{ESAIM Control Optim. Calc. Var.} \textbf{29} (2023), article 54}. Numbering of \href{https://arxiv.org/abs/2101.03415v2}{arXiv:2101.03415v2}.
\bibitem[CL]{CL} M. Caselli and Z. Lihn. Tetrahedral points and classification of Almgren-minimizing sets in \(\mathbb R^3\). \href{https://arxiv.org/abs/2610.24362v1}{arXiv:2610.24362v1}, 2026.
\bibitem[CSS]{CSS} G. Cavagnari, G. Savar\'e and G. E. Sodini.
A Lagrangian approach to totally dissipative evolutions in Wasserstein spaces.
\href{https://doi.org/10.1016/j.jde.2026.114395}{\emph{J. Differential Equations}} \textbf{470} (2026), 114395.
Numbering of \href{https://arxiv.org/abs/2305.05211v3}{arXiv:2305.05211v3}.
\bibitem[CPSV]{CPSV} L. Chizat, G. Peyr\'e, B. Schmitzer and F.-X. Vialard. An interpolating distance between optimal transport and Fisher--Rao metrics. \emph{Found. Comput. Math.} \textbf{18} (2018), 1--44. \href{https://doi.org/10.1007/s10208-016-9331-y}{doi:10.1007/s10208-016-9331-y}.
\bibitem[Cl\'e]{Cle} P. Cl\'ement. \href{https://igk.math.uni-bielefeld.de/sites/default/files/study_materials/notes2.pdf}{\emph{Introduction to Gradient Flows in Metric Spaces (II)}}. Lecture notes, 2010.
\bibitem[CD]{CD} P. Cl\'ement and W. Desch. A Crandall--Liggett approach to gradient flows in metric spaces. \emph{J. Abstr. Differ. Equ. Appl.} \textbf{1} (2010), no.~1, 46--60.
\bibitem[CHS]{CHS} L. Conger, F. Hoffmann and G. Savar\'e. Dissipative evolutions in metric spaces. \href{https://arxiv.org/abs/2609.20998v1}{arXiv:2609.20998v1}, 2026.
\bibitem[Cra]{Cra} K. Craig. The exponential formula for the Wasserstein metric. \href{https://doi.org/10.1051/cocv/2014069}{\emph{ESAIM Control Optim. Calc. Var.} \textbf{22} (2016), 169--187}. Numbering of \href{https://arxiv.org/abs/1310.2912v2}{arXiv:1310.2912v2}.
\bibitem[DS]{DS} S. Daneri and G. Savar\'e. Eulerian calculus for the displacement convexity in the Wasserstein distance. \emph{SIAM J. Math. Anal.} \textbf{40} (2008), 1104--1122. \href{https://doi.org/10.1137/08071346X}{doi:10.1137/08071346X}.
\bibitem[DeG]{DeG} E. De Giorgi. New problems on minimizing movements. In \emph{Boundary Value Problems for PDE and Applications}, C. Baiocchi and J.-L. Lions (eds.), Masson, 1993, 81--98.
\bibitem[Dib]{Dib} J. Dibble. The convexity radius of a Riemannian manifold. \href{https://arxiv.org/abs/1412.0341v3}{arXiv:1412.0341v3}, 2017.
\bibitem[Erb]{Erb} M. Erbar. The heat equation on manifolds as a gradient flow in the Wasserstein space.
\emph{Ann. Inst. Henri Poincar\'e Probab. Stat.} \textbf{46} (2010), 1--23.
\href{https://doi.org/10.1214/08-AIHP306}{doi:10.1214/08-AIHP306}.
\bibitem[EFMM]{EFMM} M. Erbar, D. Forkert, J. Maas and D. Mugnolo.
Gradient flow formulation of diffusion equations in the Wasserstein space over a metric graph.
\href{https://doi.org/10.3934/nhm.2022023}{\emph{Netw. Heterog. Media}} \textbf{17} (2022), 687--717.
Numbering of \href{https://arxiv.org/abs/2105.05677v2}{arXiv:2105.05677v2}.
\bibitem[FOV]{FOV} L. S. Fox, P. Oberly and J. J. P. Veerman.
One-sided derivative of distance to a compact set. \emph{Rocky Mountain J. Math.} \textbf{51} (2021), 491--508.
\href{https://doi.org/10.1216/rmj.2021.51.491}{doi:10.1216/rmj.2021.51.491}.
Numbering of \href{https://arxiv.org/abs/2001.01154v3}{arXiv:2001.01154v3}.
\bibitem[GP]{GP} H. G\'al and M. P\'alfia. Convergence of semi-convex functions in CAT(1)-spaces. \href{https://doi.org/10.1007/s00526-024-02823-4}{\emph{Calc. Var. Partial Differential Equations} \textbf{63} (2024), article 213}.
\bibitem[GN]{GN} N. Gigli and F. Nobili. A differential perspective on gradient flows on \(\CAT(\kappa)\)-spaces and applications.
\href{https://doi.org/10.1007/s12220-021-00701-5}{\emph{J. Geom. Anal.}} \textbf{31} (2021), 11780--11818. Numbering of \href{https://arxiv.org/abs/2012.12952v1}{arXiv:2012.12952v1}.
\bibitem[GO]{GO} N. Gigli and S. Ohta.
First variation formula in Wasserstein spaces over compact Alexandrov spaces.
\emph{Canad. Math. Bull.} \textbf{55} (2012), 723--735.
\href{https://doi.org/10.4153/CMB-2011-110-3}{doi:10.4153/CMB-2011-110-3}.
\bibitem[GPT]{GPT} G. G\"otzmann, J.-F. Pietschmann and A. Tribuzio. Perturbed minimizing movements of time-dependent functionals on metric spaces. \href{https://arxiv.org/abs/2611.37556v1}{arXiv:2611.37556v1}, 2026.
\bibitem[Gul]{Gul} R. Gulliver. On the variety of manifolds without conjugate points. \emph{Trans. Amer. Math. Soc.} \textbf{210} (1975), 185--201. \href{https://doi.org/10.1090/S0002-9947-1975-0383294-0}{doi:10.1090/S0002-9947-1975-0383294-0}.
\bibitem[Jos95]{Jos95} J. Jost. Convex functionals and generalized harmonic maps into spaces of non positive curvature. \href{https://doi.org/10.1007/BF02566027}{\emph{Comment. Math. Helv.} \textbf{70} (1995), 659--673}.
\bibitem[Jos97]{Jos97} J. Jost. \emph{Nonpositive Curvature: Geometric and Analytic Aspects}. \href{https://doi.org/10.1007/978-3-0348-8918-6}{Lectures in Mathematics ETH Z\"urich, Birkh\"auser, 1997}.
\bibitem[Jos]{Jos} J. Jost. Nonlinear Dirichlet forms. In \href{https://doi.org/10.1090/amsip/008/01}{\emph{New Directions in Dirichlet Forms}}, AMS/IP Studies in Advanced Mathematics 8, American Mathematical Society, 1998, 1--47.
\bibitem[KP]{KP} Y.-H. Kim and B. Pass. Nonpositive curvature, the variance functional, and the Wasserstein barycenter. \href{https://doi.org/10.1090/proc/14840}{\emph{Proc. Amer. Math. Soc.}} \textbf{148} (2020), 1745--1756. Numbering of \href{https://arxiv.org/abs/1503.06460v1}{arXiv:1503.06460v1}.
\bibitem[KMV]{KMV} S. Kondratyev, L. Monsaingeon and D. Vorotnikov. A new optimal transport distance on the space of finite Radon measures. \emph{Adv. Differential Equations} \textbf{21} (2016), 1117--1164. \href{https://doi.org/10.57262/ade/1476369298}{doi:10.57262/ade/1476369298}.
\bibitem[Kra]{Kra} J. Krautz. Weak curvature conditions on metric graphs. \href{https://doi.org/10.3934/nhm.2026031}{\emph{Netw. Heterog. Media} \textbf{21} (2026), 725--754}.
\bibitem[LaM]{LaM} V. Laschos and A. Mielke. Geometric properties of cones with applications on the Hellinger--Kantorovich space, and a new distance on the space of probability measures. \href{https://doi.org/10.1016/j.jfa.2018.12.013}{\emph{J. Funct. Anal.}} \textbf{276} (2019), 3529--3576.
Numbering of \href{https://arxiv.org/abs/1712.01888v2}{arXiv:1712.01888v2}.
\bibitem[LaM26]{LaM22} V. Laschos and A. Mielke. Evolutionary variational inequalities on the Hellinger--Kantorovich and spherical Hellinger--Kantorovich spaces. \href{https://doi.org/10.1080/03605302.2026.2650715}{\emph{Comm. Partial Differential Equations}} \textbf{51} (2026), nos.~2--3, 193--235. Numbering of \href{https://arxiv.org/abs/2207.09815v3}{arXiv:2207.09815v3}.
\bibitem[Lee]{Lee} J. M. Lee. \emph{Introduction to Riemannian Manifolds}. Second edition, Graduate Texts in Mathematics 176, Springer, 2018. \href{https://doi.org/10.1007/978-3-319-91755-9}{doi:10.1007/978-3-319-91755-9}.
\bibitem[LTV]{LTV} F. L\'eger, G. Todeschi and F.-X. Vialard. Nonnegative cross-curvature in infinite dimensions: synthetic definition and spaces of measures. \href{https://doi.org/10.1007/s00039-025-00725-x}{\emph{Geom. Funct. Anal.} \textbf{35} (2025), 1638--1711}. Numbering of \href{https://arxiv.org/abs/2409.18112v3}{arXiv:2409.18112v3}.
\bibitem[Lem]{Lem} A. Lemenant. Energy improvement for energy minimizing functions in the complement of generalized Reifenberg-flat sets.
\href{https://doi.org/10.2422/2036-2145.2010.2.05}{\emph{Ann. Sc. Norm. Super. Pisa Cl. Sci.}} (5) \textbf{9} (2010), 351--384.
\bibitem[LMS16]{LMS16} M. Liero, A. Mielke and G. Savar\'e.
Optimal transport in competition with reaction: the Hellinger--Kantorovich distance and geodesic curves.
\href{https://doi.org/10.1137/15M1041420}{\emph{SIAM J. Math. Anal.}} \textbf{48} (2016), 2869--2911. Numbering of \href{https://arxiv.org/abs/1509.00068v2}{arXiv:1509.00068v2}.
\bibitem[LMS18]{LMS} M. Liero, A. Mielke and G. Savar\'e.
Optimal entropy-transport problems and a new Hellinger--Kantorovich distance between positive measures.
\href{https://doi.org/10.1007/s00222-017-0759-8}{\emph{Invent. Math.}} \textbf{211} (2018), 969--1117. Numbering of \href{https://arxiv.org/abs/1508.07941v2}{arXiv:1508.07941v2}.
\bibitem[LMS23]{LMSfine} M. Liero, A. Mielke and G. Savar\'e. Fine properties of geodesics and geodesic \(\lambda\)-convexity for the Hellinger--Kantorovich distance. \href{https://doi.org/10.1007/s00205-023-01941-1}{\emph{Arch. Ration. Mech. Anal.}} \textbf{247} (2023), article 112. Numbering of \href{https://arxiv.org/abs/2208.14299v3}{arXiv:2208.14299v3}.
\bibitem[Lot]{Lot} J. Lott. Some geometric calculations on Wasserstein space. \href{https://doi.org/10.1007/s00220-007-0367-3}{\emph{Comm. Math. Phys.} \textbf{277} (2008), 423--437}.
\bibitem[LV]{LV} J. Lott and C. Villani. Ricci curvature for metric-measure spaces via optimal transport.
\href{https://doi.org/10.4007/annals.2009.169.903}{\emph{Ann. of Math.}} \textbf{169} (2009), 903--991.
\bibitem[Lyt]{Lyt} A. Lytchak. Open map theorem for metric spaces.
\emph{Algebra i Analiz} \textbf{17} (2005), no.~3, 139--159.
English translation, \href{https://doi.org/10.1090/S1061-0022-06-00916-2}{\emph{St. Petersburg Math. J.}} \textbf{17} (2006), 477--491.
\bibitem[May]{May} U. F. Mayer. Gradient flows on nonpositively curved metric spaces and harmonic maps. \emph{Comm. Anal. Geom.} \textbf{6} (1998), 199--253. \href{https://doi.org/10.4310/CAG.1998.v6.n2.a1}{doi:10.4310/CAG.1998.v6.n2.a1}.
\bibitem[MS-I]{MS} M. Muratori and G. Savar\'e. Gradient flows and evolution variational inequalities in metric spaces. I: Structural properties.
\href{https://doi.org/10.1016/j.jfa.2019.108347}{\emph{J. Funct. Anal.}} \textbf{278} (2020), 108347.
Numbering of \href{https://arxiv.org/abs/1810.03939v1}{arXiv:1810.03939v1}.
\bibitem[MurKS]{MurKS} K. Murai. Minimizing movements for quasilinear Keller--Segel systems with nonlinear mobility in weighted Wasserstein metrics. \href{https://arxiv.org/abs/2512.19137v1}{arXiv:2512.19137v1}, 2025.
\bibitem[Mur]{Mur} K. Murai. The evolution variational inequality for weighted Wasserstein metrics in non-convex bounded domains. \href{https://arxiv.org/abs/2605.13420v1}{arXiv:2605.13420v1}, 2026.
\bibitem[NSV]{NSV} R. H. Nochetto, G. Savar\'e and C. Verdi. A posteriori error estimates for variable time-step discretizations of nonlinear evolution equations. \emph{Comm. Pure Appl. Math.} \textbf{53} (2000), 525--589.
\bibitem[Oht]{Ohta} S. Ohta. Gradient flows on Wasserstein spaces over compact Alexandrov spaces.
\href{https://doi.org/10.1353/ajm.0.0048}{\emph{Amer. J. Math.}} \textbf{131} (2009), 475--516.
The journal numbering for Theorems~3.6 and~5.11 is identified in \cite[\S2 and Theorem~2.6]{GO}. In the \href{https://www.math.kyoto-u.ac.jp/preprint/2006/19ohta.pdf}{Kyoto version}, these are Theorems~3.5 and~5.9, with standing condition (4.1).
\bibitem[OhtN]{OhtaN} S. Ohta. How does the contraction property fail for convex functions on normed spaces?
In \emph{Facets of Contemporary Analysis, Geometry and Non-Euclidean Statistics}, Tohoku Series in Mathematical Sciences 1, Springer, 2026, 283--297. \href{https://doi.org/10.1007/978-981-95-2550-8_11}{Published chapter}. Theorem numbering of \href{https://arxiv.org/abs/2311.15152v2}{arXiv:2311.15152v2}.
\bibitem[OhtH]{OhtH} S. Ohta. Discrete-time gradient flows in Gromov hyperbolic spaces. \href{https://doi.org/10.1007/s11856-025-2809-z}{\emph{Israel J. Math.} \textbf{272} (2026), 209--230}. Numbering of \href{https://arxiv.org/abs/2205.03156v3}{arXiv:2205.03156v3}.
\bibitem[OP15]{OP15} S. Ohta and M. P\'alfia. Discrete-time gradient flows and law of large numbers in Alexandrov spaces. \href{https://doi.org/10.1007/s00526-015-0837-y}{\emph{Calc. Var. Partial Differential Equations} \textbf{54} (2015), 1591--1610}. Numbering of \href{https://arxiv.org/abs/1402.1629v2}{arXiv:1402.1629v2}.
\bibitem[OP]{OP} S. Ohta and M. P\'alfia. Gradient flows and a Trotter--Kato formula of semi-convex functions on CAT(1)-spaces.
\href{https://doi.org/10.1353/ajm.2017.0025}{\emph{Amer. J. Math.}} \textbf{139} (2017), 937--965.
Numbering of \href{https://arxiv.org/abs/1411.1461v2}{arXiv:1411.1461v2}.
\bibitem[OS]{OS} S. Ohta and K.-T. Sturm. Non-contraction of heat flow on Minkowski spaces.
\href{https://doi.org/10.1007/s00205-012-0493-8}{\emph{Arch. Ration. Mech. Anal.}} \textbf{204} (2012), 917--944. Numbering of \href{https://arxiv.org/abs/1009.2312v4}{arXiv:1009.2312v4}.
\bibitem[O'S74]{OSu74} J. J. O'Sullivan. Manifolds without conjugate points. \emph{Math. Ann.} \textbf{210} (1974), 295--311. \href{https://doi.org/10.1007/BF01434284}{doi:10.1007/BF01434284}.
\bibitem[O'S76]{OSu} J. J. O'Sullivan. Riemannian manifolds without focal points. \emph{J. Differential Geom.} \textbf{11} (1976), 321--333. \href{https://doi.org/10.4310/jdg/1214433590}{doi:10.4310/jdg/1214433590}.
\bibitem[Par]{Par} G. Parker. Some convexity criteria for differentiable functions on the 2-Wasserstein space. \href{https://doi.org/10.1112/blms.13030}{\emph{Bull. Lond. Math. Soc.}} \textbf{56} (2024), 1839--1858. Numbering of \href{https://arxiv.org/abs/2306.09120v2}{arXiv:2306.09120v2}.
\bibitem[Per]{Per} G. Perelman. DC structure on Alexandrov space. Preprint, 1994.
\bibitem[PP]{PP} G. Perelman and A. Petrunin. \href{https://anton-petrunin.github.io/papers/qg_ams.pdf}{\emph{Quasigeodesics and gradient curves in Alexandrov spaces}}. Preprint, 1994.
\bibitem[Pet]{Pet} A. Petrunin. Semiconcave functions in Alexandrov's geometry. \href{https://doi.org/10.4310/SDG.2006.v11.n1.a6}{\emph{Surv. Differ. Geom.}} \textbf{11}, International Press, 2007, 137--201. Numbering of \href{https://arxiv.org/abs/1304.0292v2}{arXiv:1304.0292v2}.
\bibitem[RZ]{RZ} J. Rataj and L. Zaj\'{i}\v{c}ek. Properties of distance functions on convex surfaces and applications. \href{https://doi.org/10.1007/s10587-011-0010-5}{\emph{Czechoslovak Math. J.} \textbf{61} (2011), 247--269}. Numbering of \href{https://arxiv.org/abs/0902.1414v3}{arXiv:0902.1414v3}.
\bibitem[Rul]{Rul} J. Rulla. Error analysis for implicit approximations to solutions to Cauchy problems. \emph{SIAM J. Numer. Anal.} \textbf{33} (1996), 68--87. \href{https://doi.org/10.1137/0733005}{doi:10.1137/0733005}.
\bibitem[Sav]{Sav} G. Savar\'e. Gradient flows and diffusion semigroups in metric spaces under lower curvature bounds.
\href{https://doi.org/10.1016/j.crma.2007.06.018}{\emph{C. R. Math. Acad. Sci. Paris}} \textbf{345} (2007), 151--154.
\bibitem[Stu03]{Stu03} K.-T. Sturm. Probability measures on metric spaces of nonpositive curvature. In \href{https://doi.org/10.1090/conm/338/06080}{\emph{Heat Kernels and Analysis on Manifolds, Graphs, and Metric Spaces}}, P. Auscher, T. Coulhon and A. Grigor'yan (eds.), Contemporary Mathematics 338, American Mathematical Society, 2003, 357--390.
\bibitem[Stu06]{Stu06} K.-T. Sturm. On the geometry of metric measure spaces. I. \emph{Acta Math.} \textbf{196} (2006), 65--131. \href{https://doi.org/10.1007/s11511-006-0002-8}{doi:10.1007/s11511-006-0002-8}.
\bibitem[Stu18]{Stu18} K.-T. Sturm. Gradient flows for semiconvex functions on metric measure spaces: existence, uniqueness, and Lipschitz continuity. \href{https://doi.org/10.1090/proc/14061}{\emph{Proc. Amer. Math. Soc.}} \textbf{146} (2018), 3985--3994. Numbering of \href{https://arxiv.org/abs/1410.3966v4}{arXiv:1410.3966v4}.
\bibitem[Stu26]{Stu26} K.-T. Sturm. Sectional curvature for Kantorovich--Wasserstein and Hellinger--Kantorovich geometries. \href{https://arxiv.org/abs/2606.14318v2}{arXiv:2606.14318v2}, 2026.
\bibitem[Tay]{Tay} J. E. Taylor. The structure of singularities in soap-bubble-like and soap-film-like minimal surfaces. \emph{Ann. of Math.} (2) \textbf{103} (1976), 489--539. \href{https://doi.org/10.2307/1970949}{doi:10.2307/1970949}.
\bibitem[Vil]{Vil} C. Villani. \emph{Optimal Transport: Old and New}. Grundlehren der mathematischen Wissenschaften 338, Springer, 2009.
\href{https://doi.org/10.1007/978-3-540-71050-9}{doi:10.1007/978-3-540-71050-9}.
\bibitem[vRT]{vRT} M.-K. von Renesse and J. M. T\"olle. On an EVI curve characterization of Hilbert spaces. \emph{J. Math. Anal. Appl.} \textbf{385} (2012), 589--598. \href{https://doi.org/10.1016/j.jmaa.2011.06.080}{doi:10.1016/j.jmaa.2011.06.080}.
\bibitem[WS]{WS} L. Wu and D. Slep\v{c}ev. Nonlocal interaction equations in environments with heterogeneities and boundaries.
\emph{Comm. Partial Differential Equations} \textbf{40} (2015), 1241--1281.
\href{https://doi.org/10.1080/03605302.2015.1015033}{doi:10.1080/03605302.2015.1015033}.
\end{thebibliography}
\end{document}